\documentclass[11pt,a4paper]{article}
\providecommand{\CC}{\mathbf C}
\providecommand{\RR}{\mathbf R}
\providecommand{\op}[1]{\mathop{\rm #1}\nolimits}
\providecommand{\rank}{\op{rank}}
\providecommand{\Span}{\op{span}}
\providecommand{\Sym}{\op{Sym}}
\providecommand{\im}{\op{im}}
\providecommand{\Mat}{\op{Mat}}
\providecommand{\Herm}{\op{Herm}}
\providecommand{\adj}{\op{adj}}
\providecommand{\tr}{\op{tr}}

\providecommand{\Rea}{\op{Re}}
\providecommand{\Ima}{\op{Im}}
\providecommand{\Zar}{\mathrm{Zar}}
\providecommand{\trans}{\top}
\providecommand{\eqref}[1]{(\ref{#1})}
\providecommand{\text}[1]{\mbox{#1}}
\providecommand{\binom}[2]{{{#1}\choose{#2}}}
\providecommand{\boxed}[1]{#1}
\newtheorem{theorem}{Theorem}[section]
\newtheorem{lemma}[theorem]{Lemma}
\newtheorem{proposition}[theorem]{Proposition}
\newtheorem{corollary}[theorem]{Corollary}
\makeatletter
\@ifundefined{proof}{%
  \newenvironment{proof}{\par\noindent\textbf{Proof.}\ }{\hfill$\diamond$\par\medskip}%
}{%
  \renewenvironment{proof}{\par\noindent\textbf{Proof.}\ }{\hfill$\diamond$\par\medskip}%
}
\makeatother
\providecommand{\KK}{\mathcal K}
\providecommand{\Dset}{\mathcal D}
\providecommand{\Cr}{\mathrm{Cr}}

\providecommand{\Id}{\op{id}}

\providecommand{\End}{\op{End}}

\providecommand{\ev}{\op{ev}}
\providecommand{\operatorname}[1]{\op{#1}}
\providecommand{\tfrac}[2]{{\textstyle\frac{#1}{#2}}}
\providecommand{\Schur}{\mathcal S}
\providecommand{\substack}[1]{\begin{array}{c}#1\end{array}}
\providecommand{\mathbb}[1]{\mathbf{#1}}
\newtheorem{definition}[theorem]{Definition}
\newtheorem{remark}[theorem]{Remark}

\makeatletter
\newcommand{\compactheading}[3]{%
  \par\addvspace{0.9ex plus 0.2ex minus 0.1ex}%
  \noindent{#1 #2}\par
  \protected@edef\@currentlabel{\unexpanded{``#3''}}%
  \@afterheading
}
\def\compactsubsection{\@ifnextchar[\compactsubsection@with\compactsubsection@without}
\def\compactsubsection@with[#1]#2{%
  \compactheading{\normalfont\normalsize\bfseries}{#2}{#1}%
}
\def\compactsubsection@without#1{%
  \compactheading{\normalfont\normalsize\bfseries}{#1}{#1}%
}
\def\compactsubsubsection{\@ifnextchar[\compactsubsubsection@with\compactsubsubsection@without}
\def\compactsubsubsection@with[#1]#2{%
  \compactheading{\normalfont\normalsize\itshape}{#2}{#1}%
}
\def\compactsubsubsection@without#1{%
  \compactheading{\normalfont\normalsize\itshape}{#1}{#1}%
}
\renewcommand{\subsection}{\@ifstar{\compactsubsection}{\compactsubsection}}
\renewcommand{\subsubsection}{\@ifstar{\compactsubsubsection}{\compactsubsubsection}}
\makeatother

\title{$CR$ Quadrics and the Interplay of Five Methods}
\author{V. K. Beloshapka}
\date{December 2026}
\begin{document}
\maketitle
\vspace{-1.5em}
\begin{abstract}
We explore how five methods can be combined in the study of CR quadrics. 
These are graded Lie algebras, the Ehrenpreis--Palamodov fundamental principle, the symmetry principle and Segre varieties, algebraic subgroups of the Cremona group, and invariant theory. 
We apply these methods to the lattice of complete types $\{(n,k,\ell,d,\delta)\}$. The five entries of a type are the CR dimension, the codimension, the length, the Cremona degree, and the maximum degree of the reduced common denominator.
We investigate which types can occur and which are forbidden.
We derive an exact formula for the maximum length of the positive part of the algebra at fixed codimension and a sharp universal bound on the degree of solutions of the auxiliary odd system. We study degree spectra and the role of the fifth parameter in generating new types by direct products.
For each positive even length we determine the least codimension in which it occurs. We also pose several open questions.
\end{abstract}
\setcounter{tocdepth}{1}
\begingroup\footnotesize\tableofcontents\endgroup
\medskip

\section{Introduction and main results}

Consider the quadric
\begin{equation}
 Q:\quad \Ima w=H(z,\bar z),\qquad
 (z,w)\in V\times W=\CC^n\times\CC^k.
 \label{eq:rootQ}
\end{equation}
In standard matrix notation the components of the defining form are $H_\alpha(z,\bar z)=z^\dagger H_\alpha z$, where the $H_\alpha$ are Hermitian matrices. We impose two nondegeneracy conditions.
Linear independence of the forms means that their values span the entire normal space $W$.
The condition $\bigcap_{\alpha=1}^k\ker H_\alpha=\{0\}$ means that no nonzero tangent vector lies in the kernels of all the forms. In the complexification we write $H_\alpha(z,\chi)=\chi^\top H_\alpha z$.
Here $\top$ denotes the ordinary transpose and $A^\dagger=\overline A^\top$ the conjugate transpose. In the complexification $\chi$ is independent of $z$, and $\tau$ is independent of $w$. The complexification of $Q$ is given by
\begin{equation}
 \mathcal Q:\quad w-\tau=2iH(z,\chi).
 \label{eq:incidence}
\end{equation}
For a holomorphic function or map $F$, the symbol $\#$ denotes componentwise conjugation of the coefficients, leaving the independent holomorphic arguments unchanged. For example, if $F(Z)=\sum_\alpha F_\alpha Z^\alpha$, then $F^\#(\widehat Z)=\sum_\alpha\overline{F_\alpha}\widehat Z^\alpha$.
For a matrix-valued function this operation likewise conjugates only the coefficients and does not transpose the matrix. We write $V^*$ for the dual space and $B^*$ for the dual linear map. The star denotes neither the Hermitian adjoint nor conjugation of the coefficients.

A holomorphic transformation $F=(f,\psi)$ preserves the quadric precisely when
\begin{equation}
 \psi(z,w)-\psi^\#(\chi,\tau)
 =2iH\bigl(f(z,w),f^\#(\chi,\tau)\bigr),
 \qquad w-\tau=2iH(z,\chi).
 \label{eq:finiteidentity}
\end{equation}
For fixed $(\chi,\tau)$, equation~\eqref{eq:incidence} defines a Segre variety. We may choose $z$ freely, and this choice determines $w$. Fixing $(z,w)$ gives the conjugate family. We choose $\chi$ freely, and this determines $\tau$.
A Segre chain is obtained by choosing successive points alternately in these two families. Its parameters describe the entire chain, whereas the iterated Segre map records the endpoint.
For the definitions and the first few steps of the construction, see the subsection~\ref{geo_chain_geometry}. Substituting $F_\varepsilon=\mathrm{id}+\varepsilon X+O(\varepsilon^2)$ into \eqref{eq:finiteidentity} gives the linear tangency condition for the vector field.
Decomposing this condition according to the weights $[z]=1$ and $[w]=2$ gives the graded algebra $g$ of infinitesimal automorphisms of the quadric,
\[
 g=\bigoplus_{j\ge-2}g_j,
 \qquad [g_i,g_j]\subset g_{i+j}.
\]
We write $g_j$ for the real vector space of vector fields of weight $j$.
We distinguish the negative and positive parts,
\[
 g_{-}=g_{-2}\oplus g_{-1},\qquad
 g_{+}=\bigoplus_{j>0}g_j,
 \qquad g=g_{-}\oplus g_0\oplus g_{+}.
\]
We denote the corresponding groups by $G_{-}, \; G_0$ and $G_{+}$. Let $G$ denote the full automorphism group of the quadric. The translation group $G_{-}$ of the quadric is generated by the flows of vector fields in $g_{-}$. Its elements are affine automorphisms of $Q$, and $G_{-}$ acts freely and transitively on $Q$. This group is naturally identified with $Q$.  $G_0$ is the linear subgroup of the stabilizer of the origin. The positive subgroup $G_{+}$ of the stabilizer is generated by the flows of fields in $g_+$. Equivalently, it consists of transformations whose weighted principal part is the identity. The ordinary linear part of such a transformation may have a nonzero block $w\mapsto z$. For a field of weight one with $a(w)=Aw$, the first jet of the flow is $\left(\begin{array}{cc}I_n&tA\\0&I_k\end{array}\right)$.
These real groups are realized by birational transformations of bounded degree in the Cremona group $\Cr_N$. Their Zariski closures are algebraic subgroups \cite{B24}. We distinguish the real action, its complexification, and its Zariski closure. Below we define the degree invariants using the real positive group.

\medskip
\noindent\begin{tabular}{|p{38mm}|p{107mm}|}
\hline
Approach&Main objective\\\hline
Graded algebras&Determine the graded components, their brackets, the highest weight, and the order of the determining jet.\\\hline
Segre varieties&Determine how many steps are needed for a chain to attain full dimension and which directions it determines.\\\hline
Fundamental principle&Establish that the solutions of the linear system are polynomial, bound their degrees, and determine the number of free parameters.\\\hline
Cremona group&Recover the transformations in $G_{+}$, their common denominator, and the degree of the entire group action.\\\hline
Invariant theory&Distinguish changes in the quadric itself from changes of coordinates, and identify the parameters and invariant subspaces of the quadric.\\\hline
\end{tabular}
\medskip

The tangent directions of the two Segre families can be written down directly on the complexification. Their bracket already encodes the Levi form.
For $c\in V$ and $\chi_{\rm dir}\in\Xi$, for example, we may take the following vector fields in the coordinates $(z,\chi,w)$ on \eqref{eq:incidence}.
\[
 \mathcal Z_c=\partial_{z,c}+2iH(c,\chi)\partial_w,
 \qquad \mathcal X_{\chi_{\rm dir}}=\partial_{\chi,\chi_{\rm dir}}.
\]
Then $[\mathcal Z_c,\mathcal X_{\chi_{\rm dir}}]=-2iH(c,\chi_{\rm dir})\partial_w$.
Thus the same bilinear form $H$ determines the negative part of the graded algebra and the geometry of the two families.

\subsection[Notation]{Notation}\label{sec:notation}

Set
\[
 B_\chi z=H(z,\chi),\qquad L_\chi=\im B_\chi,
 \qquad r=\max_\chi\rank B_\chi.
\]
Let $\Sigma$ denote the Zariski closure of the image $H(V,\Xi)$, where $\Xi$ is an independent copy of the complex conjugate of $V$.
Write
\[
 \Sigma_j=\overline{\underbrace{\Sigma+\cdots+\Sigma}_{j}}^{\Zar},
 \quad \Sigma_0=\{0\},\quad
 s=\min\{j:\Sigma_j=W\},\quad \delta_\Sigma=k-\dim\Sigma.
\]
The value $2iH(c,\chi)$ is the normal increment obtained by replacing $z$ with $z+c$ on a single Segre variety. Thus $\Sigma_j$ is the closure of the set of sums of $j$ normal increments with the factor $2i$ removed. Thus we are considering a subset of $W$, distinct from the space of chains.
We distinguish the image itself from its Zariski closure. See the subsection~\ref{geo_normal_increments} for the precise definition.

We write $\nu$ for the least number of steps for which the iterated Segre map $v^\nu$, starting with $v^1(\omega^1)=(\omega^1,0)$, has generic rank $n+k$ with respect to all the parameters taken together.
The number $j$ of summands is not the number of steps in the chain. Below we prove that $\overline{\im v^{2j+1}}=V\times\Sigma_j$ and $\nu\in\{2s,2s+1\}$.

The condition that the forms have trivial common kernel is equivalent to
\[
 \bigcap_{\chi\in\Xi}\ker B_\chi
   =\bigcap_{\alpha=1}^k\ker H_\alpha=\{0\}.
\]
Since $H$ is linear in $\chi$, it suffices to test finitely many values of $\chi$, for instance the elements of a basis of $\Xi$.
Let $c$ be the least length of a tuple $\chi^{(1)},\ldots,\chi^{(c)}$ for which
\[
 \bigcap_{j=1}^{c}\ker B_{\chi^{(j)}}=\{0\}.
\]
The matrix of the combined map $z\mapsto(B_{\chi^{(1)}}z,\ldots,B_{\chi^{(c)}}z)$ then has rank $n$.
A nonzero minor of order $n$ shows that the condition holds for a generic tuple of the same length. Here ``generic'' means that the tuple belongs to the nonempty Zariski open set on which this minor does not vanish. Special tuples may have a larger common kernel.
Lemma~\ref{geo_finite_kernel} gives a detailed proof.

In \cite{B88} (see also \cite{B22}), the fundamental principle was used to derive a criterion for $g$ to be finite-dimensional. In that argument the condition that a vector field be tangent to $Q$ was expressed as two systems of linear PDEs with constant coefficients. The first system, in the parameters $(C(w),b(w))$, determines the components of even weight. The second, in $(a(w),A(w))$, determines those of odd weight. We call them the even and odd systems, respectively.  
Let $p_1$ denote the maximum degree of a solution of the second equation of the odd system and $p_2$ the maximum degree of a parameter $a(w)$ satisfying the full odd system.
For $g_{+}\ne0$ set
\[
\ell=\max\{j:g_j\ne0\},\qquad
D=\max_{0\ne X\in g}\deg X,
 \qquad d=\max_{F\in G_{+}}\deg_{\rm Cr}F.
\]
For $g_{+}=0$ we adopt the conventions $\ell=0$ and $d=1$.
In computing $D,d$ we assign ordinary degree one to every coordinate.
We compute the Cremona degree by bringing all coordinates to a common denominator and cancelling common factors. Given a reduced representation $F=P_F/R_F$, where $P_F$ is a vector of polynomials, we introduce the fifth basic parameter
\[
 \delta=\max_{F\in G_+}\deg R_F,\qquad 0\le\delta\le d.
\]
For a rigid quadric we have $\delta=0$. We call $(n,k,\ell,d,\delta)$ the complete type and $(n,k,\ell,d)$ its four-parameter projection. We denote the order of the determining jet by $q$. The maxima of the degrees are taken independently. We do not require a single element to attain them all. We have $\delta$ if and only if every element of the positive group is polynomial. Under an admissible invertible linear change of coordinates $L$, the transformation $F$ becomes $L\circ F\circ L^{-1}$. Its reduced denominator is $R_F\circ L^{-1}$ up to a nonzero constant factor. Invertibility of $L$ precludes a new common factor after taking linear combinations of the numerators. Thus $\delta$ is an invariant of the linear equivalence class of the quadric.

To obtain a bound, we first study the directions $L_\chi$ and the Segre chains. These control the degrees of the unknown polynomials.
We next solve a linear system for the fields. We then use commutators and Cramer's rule to recover the transformations in $G$.
We check the conditions for cancellation in the common denominator using the original identity \eqref{eq:finiteidentity}. Thus information about the group leads us back to the defining equation of the quadric and helps us identify further relations among the leading coefficients.

We use the geometric results on the ranks of chains in the form of Theorem 1.1 of \cite{BER2003}. For the general relationship between solutions of a linear PDE with constant coefficients and the spectrum of the equation, see \cite{AHMS2023}. 

\vspace{5ex}

We address three problems. We seek to bound and compute the length of the graded algebra, describe the finite transformations of the positive group, and determine which combinations of the resulting invariants can occur.

\paragraph{1. The exact maximum length at fixed codimension.}
For nondegenerate CR quadrics $Q$ of codimension $k$, let $L(k)$ denote the maximum of $\ell(Q)$ over all admissible CR dimensions $n$.
We obtain the exact formula
\begin{equation}\label{eq:sharp-main-intro}
 L(1)=2,\qquad
 L(k)=2\bigl(\lfloor\sqrt{k}\rfloor+\lfloor\sqrt{k-1}\rfloor-1\bigr)
 \quad(k\ge2).
\end{equation}
Set $P(k)=L(k)/2$. For every integer $m\ge2$ we have $L(m^2)=4m-4$, whereas $L(k)=4m-2$ whenever $m^2<k<(m+1)^2$. In particular, $L(k)=4\sqrt{k}+O(1)$. All these bounds are attained.
The maximum is two for $k=1,2,3$, four for $k=4$, and six for $5\le k\le8$. For nonsquare codimensions $m^2<k<(m+1)^2$ it suffices to take the product of the extended matrix model of codimension $m^2+1$ with independent hyperquadrics. For square codimensions $k=m^2$ the bound is attained by a quotient model of codimension $m^2$ constructed from matrices of size $m$.
Section~\ref{app:sharp-length} gives the full proof, including the argument that rules out the limiting degree in the odd system and a separate treatment of square codimensions.

For an individual quadric we can combine the sharp universal bound with estimates in terms of the geometric parameters $(\nu,s,c)$. Here $\nu$ is the least number of steps needed for a Segre chain to attain full generic rank, $s$ the least number of summands $H(z,\chi)$ whose sums are Zariski dense in the normal space, and $c$ the least number of maps $z\mapsto H(z,\chi)$ with trivial common kernel.
Thus
\[
 \ell\le2\min\{\nu-1,\ s+c-1,\
 \lfloor\sqrt{k}\rfloor+\lfloor\sqrt{k-1}\rfloor-1\},\qquad k\ge2.
\]
See Theorems \ref{mb:hybrid-bound}, \ref{thm:sg-degree}, and \ref{weights:thm:uniform}, together with Section~\ref{app:sharp-length}. In that section we also prove that $\max_Q p_1=\max_Q p_2=L(k)/2$. Corollary~\ref{thm:min-codim-even} gives the minimum codimension for each positive even length.

\paragraph{2. Degree bounds for solutions of PDEs.}
For odd weights the tangency condition yields, in particular, the constant-coefficient linear system \eqref{mb:n2} for a polynomial $a(w)$ with values in the tangent space.
A nonzero admissible parameter $a(w)$ that is homogeneous of ordinary degree $j\ge1$ gives rise to a vector field of odd weight $2j-1$.

We distinguish two exact invariants and an a priori upper bound for them. The invariant $p_1$ is the maximum ordinary degree of a solution of the auxiliary system (the second equation of the odd system), and $p_2$ is the maximum ordinary degree of a solution of the full odd system consisting of \eqref{mb:n1} and \eqref{mb:n2}. We obtain
\[
p_0(H)=\min\{\nu-1,s+c-1,P(k)\},\qquad p_2\le p_1\le p_0(H)\quad(k\ge2).
\]
Therefore, the number of unknown coefficients is finite. We determine the odd fields by solving a succession of finite linear systems for homogeneous polynomials. We may stop as soon as the solution space in a given degree is zero.
In particular, to prove rigidity it suffices to show that there are no nonzero solutions of degree one. 

Once all odd fields are known, one can recover the even fields by choosing the columns of their matrix coefficients from the odd solutions and solving the remaining finite linear system of compatibility conditions.  If $p_2=0$, then $\ell=0$. If $p_2>0$, the highest odd weight is $2p_2-1$, leaving exactly two possibilities for the length,
\[
 \ell=2p_2-1\qquad\hbox{or}\qquad\ell=2p_2.
\]
See Section~\ref{sec:mb-calculation} and Theorem~\ref{ev:reconstruction}.

\paragraph{3. Bounding degrees via Segre geometry.}
The preceding bounds depend on the distinction between the number of steps in a chain and the number of independent normal increments. If $\Sigma_j$ is the Zariski closure of the set of sums of $j$ values of the complexified form $H$, the image of the odd chain $v^{2j+1}$ has closure $V\times\Sigma_j$, whence $\nu\in\{2s,2s+1\}$.
Let $r$ be the generic rank of $z\mapsto H(z,\chi)$ and set $\Sigma=\Sigma_1$. Then
\[
 \nu-1\le\min\{k-r+1,k-\dim\Sigma+2,2s\},\qquad
 c\le n-r+1.
\]
These bounds give information about the differential systems without requiring an explicit computation of all the chains. In terms of the characteristic modules, the same bounds restrict the degrees in which the homogeneous components can be nonzero.

The geometric bound for the auxiliary system need not give the exact length, since equation~\eqref{mb:n1} can sharply reduce the space of admissible solutions. For example, the full Hermitian quadric of type $(m,m^2)$ has $p_1=m$, but $p_2=1$ and $\ell=2$.
This example explains why both equations must be taken into account.
See Sections \ref{sec:segre-bridge} and \ref{sec:collected} and the subsection~\ref{app:weights} of Appendix A.

The moving kernel $\ker B_\chi$ also provides information about the auxiliary odd system.
The quadratic solutions are described by polynomial syzygies $B_\chi v(\chi)=0$ and quadratic relations on the image of $H$. The higher-degree solutions are obtained by taking symmetric prolongations of the space of quadratic solutions. This gives another finite algorithm for computing $p_1$ and testing which higher weights can occur. For the quadric of type $(4,4)$ we obtain $\mu_1(2)=4$ and $\mu_2(2)=3$. See Section~\ref{sec:mb-moving-kernels} and the subsection~\ref{app:syz} of Appendix A. The spectral variable must be distinguished from the parameter $\chi$ of the Levi form.

\paragraph{4. The half-spin series and the realization of all lengths.}
Can $\ell$ be bounded independently of $n$ and $k$? We obtain the following answer.
\emph{Every integer $\ell\ge0$ occurs as the exact length of the positive part of the algebra of a nondegenerate CR quadric.}
Thus when the CR type is allowed to vary there are no parity restrictions or gaps in the length spectrum.

A single half-spin series realizes all lengths $\ell\ge2$,
\[
 (n,k,\ell)=\left(2m,{m(m-1)\over2}+2,m-2\right),\qquad m\ge4.
\]
To obtain any such length $\ell$, take $m=\ell+2$.
For example, $m=5$ gives a quadric of type $(10,12)$ and length three, while $m=7$ gives a quadric of type $(14,23)$ and length five.
Rigid quadrics and null quadrics realize lengths zero and one, respectively.
The key point is that we compute the full Tanaka prolongation of the half-spin series. This proves both the existence of a field of the required weight and the absence of fields of higher weight.
See Theorem~\ref{thm:all-lengths} and Appendix~\ref{app:spinor}, subsection~\ref{sp:all-lengths-proof}. This construction leaves open the problem of finding the smallest $n,k$ for a prescribed length. The Cremona degree of the series is also unknown in general, although it equals three for $m=5$.

\paragraph{5. From the algebra $g_{+}$ to the group $G_{+}$.}
We must distinguish the length, the ordinary degree of the coefficients of vector fields, and the degree of rational transformations.
Suppose the positive group is nontrivial. Let $D$ be the maximum ordinary degree of the vector fields in the algebra and $q$ the least order of an ordinary jet at the origin that uniquely determines each element of the positive group. Then
\[
 D=1+\lceil\ell/2\rceil,\qquad q=1+\lfloor\ell/2\rfloor.
\]
Thus the length determines both invariants exactly.
The group $G_{+}$ is realized as a unipotent algebraic group. We recover its rational transformations by finitely many commutators and Cramer's rule, without integrating the nonlinear flow equations. Hence the general bound
\[
 d\le(n+k)D.
\]
If $d\ge2$, then $D\le d$, and therefore $\ell\le2d-2$.
This bounds the length in terms of the Cremona degree. The length alone, however, does not determine $d$.

For length one we obtain a more precise result. From a solution $a(w)=Aw$ of the full odd system we construct the matrix operator $B_A(z)=2iM_H(z)A^\#$, where $M_H(z)\chi=H(z,\chi)$.
Let $m_{B_A(z)}$ be its minimal polynomial over $\CC(z)$.
Then
\[
 d=\max_A\deg m_{B_A(z)}\le\min\{k,r+1\},
\]
where the maximum is taken over all admissible parameters $A$.
The formula gives the exact degree of the entire group and thus goes beyond a bound for individual generators. 
See Propositions \ref{cb:degree-and-jets} and \ref{cb:Cramer}, together with Theorem~\ref{ft:length1}.

In particular, $d\le k$ holds for every quadric of length one. What is known about the conjecture $d \leq k$ ({\it the degree conjecture}) for $\ell \geq 2$?  We prove $d\le k$ for all quadrics of codimension $k\le3$. For $k=3$ the bound is attained for every $n\ge3$, while for $n=2$ we have $d\le2$. For $k=4$ the conjecture holds whenever the map $z\mapsto H(z,\chi)$ has generic rank four, and for all quadrics of types $(2,4)$ and $(3,4)$.
Thus in codimension four a counterexample is still possible only if $r=3$, $n\ge4$, and $\ell\ge2$.
See the subsection~\ref{app:k3} of Appendix A, Appendix~\ref{app:k4}, and Theorem~\ref{lat:thm:34}.

\paragraph{6. Examples with explicitly determined length, profile, and degree.}

 The complete types of the full Hermitian quadric and the extended matrix model are, respectively,
\[
 (m,m^2,2,m,m),\qquad (2m,m^2+1,4m-2,2m,2m)\quad(m\ge2).
\]
The exceptional quadric of type $(4,4)$ and its extensions yield type $(n,4,4,4,2)$ for $n\ge4$. The half-spin quadric yields $(10,12,3,3,3)$.
We also compute the dimension profiles of the models $(4,5)$, $(n,4)$ and $(10,12)$.

The following examples show that the length and even the entire positive profile need not determine the Cremona degree.
The full Hermitian quadrics all have length two, while the degree of the group grows without bound as $m$ increases. Even for fixed $n,k$ and identical positive profiles, the Cremona degrees may differ. On the boundary $k=(n-1)^2+1$ we describe two models of length two with the same dimensions in weights one and two, but with degrees three and $n$, which differ for $n\ge4$. The Cremona degree therefore carries information that the profile does not capture.

Generalizing the half-spin construction (see Appendix~\ref{app:spinor}, subsection~\ref{sp:all-lengths-proof}) gives a series of quadrics with invariants
\[
(n,k,\ell)=
\left(2m,\frac{m(m-1)}{2}+2,m-2\right),
\qquad m\geq4.
\]
We compute the full profile. In particular, 
\[
\dim g=(m+1)(2m+1)+2^{(m+1)}+2.
\]
For \(m=5\) we also compute the Cremona degree, obtaining the complete type \((10,12,3,3,3)\). For general \(m\) the computation of the degree remains open.

\paragraph{7. From individual examples to the classification of complete types.}
We propose studying the entire lattice of complete types $(n,k,\ell,d,\delta)$ and its projections in addition to the maximum length and degree.
We divide it into three regions corresponding to realizable types, forbidden types, and those for which neither an example nor an obstruction is yet known.
A bound rules out cells, an explicit example with exact invariants realizes a cell, and a complete classification of a slice settles every cell in that slice.

For $n\ge4$ we classify the realizable pairs $(\ell,d)$ in the upper strip of codimensions $(n-1)^2\le k\le n^2$.
Set $a=n^2-k$ (the number of missing Hermitian forms) and, for $a>0$, set $b=n+1-\lceil\sqrt a\rceil$. The following table summarizes the result.
\begin{center}
\small
\begin{tabular}{|c|p{100mm}|}\hline
Value of $a$&All realizable pairs $(\ell,d)$\\\hline
$0$&$(2,n)$\\\hline
$1\le a\le2n-3$&$(0,1)$; $(2,d)$ for $2\le d\le b$\\\hline
$2n-2$&$(0,1)$; $(2,d)$ for $d\in\{2,\ldots,b\}\cup\{3,n\}$\\\hline
$2n-1$&$(0,1)$; $(2,d)$ for $2\le d\le n$\\\hline
\end{tabular}
\end{center}
All other pairs in this strip are forbidden. Corollary~\ref{ft:five-upper} lists the exact values of the fifth parameter for these series.
The classification uses the orthogonal complement of the space of forms and an analysis of the first odd equation. This illustrates how bounds on the dimension of the space of forms yield a structural description of the quadric and allow us to compute its complete type.

In particular, the degree spectrum for fixed $n,k,\ell$ may have gaps. For example, for $(n,k,\ell)=(5,17,2)$ the realizable degrees are precisely $2,3,5$, and degree four is forbidden. Thus determining the maximum degree alone cannot settle the classification of complete types.
See Section~\ref{sec:full-types} and Appendix~\ref{app:lattice}.

\medskip
\noindent\textbf{Conclusions and open problems.}
Combining the five methods, we pass from the geometry of the defining forms to a finite computation of the algebra, from the algebra to rational transformations, and from exact computations to the classification of complete types.
Open problems include proving or disproving the conjecture $d\le k$ (in particular, settling the remaining case for $k=4$), determining the possible profiles and degrees in codimension four, deciding whether type $(n,3,1,3)$ occurs for $n\ge4$, and computing the Cremona degree of the half-spin series in general. Realizability of every length when $n,k$ vary does not imply realizability for fixed $n,k$.
The classification of exceptional pairs $(n,k)$ in \cite{AB26} is likewise distinct from the classification of complete types. 

\vspace{5ex}

\section{The linear action and its invariants}
\label{sec:invariants-bridge}

\vspace{3ex}

Write $H=(H_1,\ldots,H_k)$, where the $H_\alpha$ are Hermitian matrices of size $n\times n$. We consider the group
\[
 G_{n,k}=\op{SL}(n,\CC)\times\op{GL}(k,\RR).
\]
We write its right action as
\begin{equation}
 (H\cdot(A,B))_\alpha
   =\sum_\beta(B^{-1})_{\alpha\beta}A^{\dagger}H_\beta A.
 \label{eq:inv-action}
\end{equation}
Thus a pair stabilizes the tuple of forms precisely when $A^{\dagger}H_\alpha A=\sum_\beta B_{\alpha\beta}H_\beta$.

Replacing $\op{SL}(n,\CC)$ by $\op{GL}(n,\CC)$ leaves the orbits of tuples of forms unchanged, since we can rescale the normal coordinates. Indeed, for any invertible $A$ choose $c_A\ne0$ with $c_A^n=\det A$ and set $A_0=c_A^{-1}A$.
Then $\det A_0=1$ and $A^{\dagger}H_\alpha A=|c_A|^2A_0^{\dagger}H_\alpha A_0$. The matrix $B$ absorbs the factor $|c_A|^2$.

We compute the infinitesimal stabilizer by solving a real linear system. Define the map
\begin{equation}
 \delta_H(C,J_b)_\alpha
  =C^{\dagger}H_\alpha+H_\alpha C
       -\sum_\beta(J_b)_{\alpha\beta}H_\beta,
 \label{eq:inv-delta}
\end{equation}
where $\op{tr}C=0$ and $J_b\in\op{Mat}_k(\RR)$. For a field of weight zero the normal component has the form $b(w)=J_b w$.
The kernel of $\delta_H$ is the Lie algebra of the stabilizer in $G_{n,k}$, and its image is the tangent space to the orbit at the given tuple. Therefore,
\[
 \dim_\RR(G_{n,k}\cdot H)
 =2(n^2-1)+k^2-\dim_\RR\ker\delta_H.
\]
We compute these dimensions by reducing the real matrix to echelon form.

To obtain the full component $g_0$, we drop the condition $\op{tr}C=0$.
Two additional directions are always present,
\[
 (C,J_b)=(iI_n,0),\qquad (C,J_b)=(I_n,2I_k).
\]
corresponding to phase rotation of $z$ and weighted dilation, respectively. Subtracting the scalar part of any $C$ and adjusting $J_b$ accordingly gives
\begin{equation}
 \dim_\RR g_0=\dim_\RR\ker\delta_H+2.
 \label{eq:inv-two-directions}
\end{equation}
For example, consider the quadric $Q_{4,4}$ defined by the matrices
\[
 H_1=E_{12}+E_{21},\quad H_2=i(E_{21}-E_{12}),\quad H_3=E_{22},
\]
\[
 H_4=E_{14}+E_{41}+E_{23}+E_{32},
\]
where $E_{ij}$ are the standard matrix units. This is one normalization of the example in \cite{B26}.
For this quadric the linear system for the full infinitesimal stabilizer has $48$ unknowns and rank $34$. Hence $\dim_\RR g_0=14$. The stabilizer in $\op{SL}(4,\CC)\times\op{GL}(4,\RR)$ has dimension $12$, and the orbit has dimension $46-12=34$.

\vspace{3ex}

Every scalar polynomial invariant of the full group $G_{n,k}$ on the space of tuples of forms is constant.
Indeed, the group contains the scaling $H\mapsto \gamma_{\rm sc}H$ for every $\gamma_{\rm sc}>0$. If the polynomial $I_{\rm pol}$ is invariant, then
\[
 I_{\rm pol}(H)=I_{\rm pol}(\gamma_{\rm sc}H)\longrightarrow I_{\rm pol}(0)\quad\hbox{as }\gamma_{\rm sc}\longrightarrow0.
\]
This observation concerns polynomial functions defined on the entire coefficient space. It does not make the linear equivalence problem trivial.

Useful data therefore include relative invariants, which transform by a prescribed scalar factor, invariant ratios of polynomials, and the geometry of the pencil.
The ratio of two relative invariants is invariant if every group element multiplies both by the same factor. Equal degrees ensure that overall scaling cancels in the ratio. They do not by themselves guarantee invariance under the full group.
We may dispense with the choice of a basis of forms and consider the subspace
\[
 S_H=\Span_\RR\{H_1,\ldots,H_k\}
       \subset\op{Herm}_n(\CC).
\]
The group $\op{GL}(k,\RR)$ changes only the basis of this subspace.
The remaining action is by \emph{Hermitian congruence}:
\[
 S\longmapsto A^{\dagger}SA,\qquad A^{\dagger}=\overline A^{\top}.
\]
This is how the matrix of a Hermitian form transforms under the invertible change of variables $z=A\widetilde z$. For a subspace of forms, $A^{\dagger}S_HA$ denotes the set of all $A^{\dagger}SA$ with $S\in S_H$.

The first quantity we can compute directly is the determinant of the pencil
\[
 H(\lambda)=\sum_\alpha\lambda_\alpha H_\alpha,
 \qquad \Delta_H(\lambda)=\det H(\lambda).
\]
It follows from \eqref{eq:inv-action} that
\begin{equation}
 \Delta_{H\cdot(A,B)}(\lambda)
   =|\det A|^2\Delta_H(B^{-\top}\lambda).
 \label{eq:inv-pencil-covariance}
\end{equation}
Here $B^{-\top}=(B^{-1})^{\top}$ denotes the inverse transpose and $\lambda$ is a column vector.
For $A\in\op{SL}(n,\CC)$ the first factor is one.
Thus $\Delta_H$ transforms by a change of variables and is not itself a numerical invariant. Its form up to this substitution, the degrees and multiplicities of its factors, and the resulting stratification of the parameter space are invariant.
The induced action on the projective parameter space of the pencil is the projective transformation $[\lambda]\mapsto[B^{-\top}\lambda]$.

For more detailed information we consider the loci
\[
 \{\lambda:\rank H(\lambda)\leq r_0\},\qquad 0\leq r_0<n,
\]
defined by the vanishing of minors. We can study these sets in $\CC^k$ and, for real parameters, also record the numbers of positive and negative eigenvalues.
Congruence preserves these numbers. We must compare the entire signature function up to a single real linear change of $\lambda$, rather than compare signatures at individual choices of $H_\alpha$.
See also \cite[\S 5]{B02} for the geometry of the rank stratification of the pencil.

The determinant may vanish identically even if the forms have trivial common kernel. For example, the pencil
\[
 H(\lambda)=
 \left(\begin{array}{ccc}
 0&\lambda_1&\lambda_2\\
 \lambda_1&0&0\\
 \lambda_2&0&0
 \end{array}\right)
\]
has determinant zero for every $\lambda$, although the kernels of the two coefficient matrices intersect only at the origin.
In this case we need the rank information supplied by lower-order minors, together with the signatures.
Even when the determinant is not identically zero, it need not capture all the relevant information about the pencil. For example, when $k=1$ the forms $I_4$ and $\op{diag}(1,1,-1,-1)$ have the same pencil determinant $\lambda^4$ but are inequivalent. The first is definite and the second indefinite, a distinction that rescaling the normal coordinate cannot remove.

\vspace{3ex}

The numbers $r,c,s,\nu$ are also invariants of linear equivalence. Changes of variables preserve the ranks of the maps $B_\chi$, the dimensions of their common kernels, and the ranks of Segre chains.
An invertible linear change of coordinates in $W$ carries the sets $\Sigma_j$ of one quadric onto the corresponding sets of the other.
Bounds expressed in terms of these numbers therefore apply to the entire linear equivalence class of a quadric.

We can record more information than just the maximum degree of a solution. Fix a degree $d$ and write
\[
 a_d(w)=\sum_{|\alpha|=d}a_\alpha w^\alpha,\qquad a_\alpha\in\CC^n.
\]
There are $n{{k+d-1}\choose d}$ complex coefficients.
Substitution into the equations gives a finite linear system for these coefficients. Let $\mu_1(d)$ denote the dimension of this solution space when we impose only the second odd equation (the auxiliary system). Let $\mu_2(d)$ denote its dimension for the full odd system, which also requires the existence of a quadratic form $\Gamma^\#$.
The first odd equation imposes additional conditions, so
\[
 \mu_2(d)\le \mu_1(d).
\]

We call the sequences $\mu_1(0),\mu_1(1),\ldots$ and $\mu_2(0),\mu_2(1),\ldots$ the
\emph{Hilbert functions} of the corresponding modules.
Their generating series are
\[
 \op{Hilb}_1(\upsilon)=\sum_{d\ge0}\mu_1(d)\upsilon^d,\qquad
 \op{Hilb}_2(\upsilon)=\sum_{d\ge0}\mu_2(d)\upsilon^d.
\]
For a nondegenerate quadric both series terminate.
Their last nonzero coefficients occur in degrees $p_1$ and $p_2$, respectively.
The number $\mu_2(d)$ counts the free complex parameters of an odd field of weight $2d-1$. The corresponding real dimension is $2\mu_2(d)$.

The term ``module'' refers to the following formulation of the same linear problem.
The symbols $\zeta_i$ represent differentiation with respect to $w_i$ and generate the polynomial ring $R_{\partial}=\CC[\zeta_1,\ldots,\zeta_k]$.
We regard the rows of the equations for the $n$ components of $a$ as elements of $R_{\partial}^n$.
We then take the quotient by the submodule consisting of the original equations and all their differential consequences with constant coefficients.
The degree-$d$ component of this quotient has dimension equal to the number of free coefficients in a homogeneous solution of degree $d$. For the definitions and an explanation of this duality, see formulas \eqref{mod_two_modules}--\eqref{mod_duality} in Appendix A.
Thus the Hilbert function records, degree by degree, the number of free coefficients left by the equations.

An invertible linear change of variables carries solutions for one quadric to solutions for the equivalent quadric and preserves degree.
Hence the Hilbert functions, and consequently $p_1$ and $p_2$, are invariants of linear equivalence.

The stabilizer also helps simplify the computation. If $(A,B)$ defines a linear automorphism of a fixed quadric, it acts on the parameter of an odd field by
\begin{equation}
 a_d(w)\longmapsto A\,a_d(B^{-1}w).
 \label{eq:inv-action-on-solutions}
\end{equation}
Thus the action preserves the solution space in each degree.
For diagonal symmetries we may group the monomials by weight and solve the coefficient equations separately for each weight.
We seek all solutions, including those that are not fixed by the stabilizer.

For the even system an analogous coefficient calculation gives the numbers $\mu_3(d)=\dim_\RR g_{2d}$.
This calculation supplies the even dimensions and the compatibility conditions that the odd series alone cannot determine.

\vspace{3ex}

We now consider a family for which it is convenient to group the coordinates into blocks. Choose $m\ge2$ and set
\[
 V=\CC^m_x\oplus\CC^m_y,\qquad
 z=(x,y),\qquad \chi=(\xi,\eta),\qquad n=2m.
\]
The vectors $x,y$ are both complex CR variables.
In the complexified equation $\xi,\eta$ are independent of these variables. On the real quadric we have $\xi=\overline x$ and $\eta=\overline y$.
The real normal space and its complexification are
\[
 W_\RR=\op{Herm}_m(\CC)\oplus\RR,\qquad
 W=\op{Mat}_m(\CC)\oplus\CC,\qquad k=m^2+1.
\]
We therefore write the normal coordinates as $w=(M,w_0)$, where $M$ is a complex matrix of size $m\times m$.
The matrix collects $m^2$ complex normal coordinates, leaving one further coordinate $w_0$.
For example, $m=2$ gives type $(n,k)=(4,5)$.

The defining form of the family is
\[
 H((x,y),(\xi,\eta))
   =(x\xi^{\top},\ x\cdot\eta+y\cdot\xi).
\]
The first component is a matrix of rank at most one. The second is a scalar coupling the two blocks.
On the real quadric, they are $xx^{\dagger}$ and $x^{\dagger}y+y^{\dagger}x$, respectively.
At this stage the splitting $z=(x,y)$ is part of our choice of coordinates.
We shall see that the determinant recovers the subspace $V_y=\{x=0\}$ intrinsically from the geometry of the quadric. The choice of a complement remains arbitrary.

The parameters of the pencil are denoted by $(K_{\rm p},t)$, where $K_{\rm p}\in\op{Herm}_m(\CC)$ and $t\in\RR$. The subscript ${\rm p}$ labels the pencil.
These parameters specify a real linear combination of the components of the form,
\[
 x^{\dagger}K_{\rm p}x+t(x^{\dagger}y+y^{\dagger}x).
\]
Thus the pencil of Hermitian matrices is
\begin{equation}
 H(K_{\rm p},t)=\left(\begin{array}{cc}K_{\rm p}&tI_m\\tI_m&0\end{array}\right),
 \qquad K_{\rm p}\in\op{Herm}_m(\CC),\quad t\in\RR.
 \label{eq:inv-matrix-pencil}
\end{equation}
For $t\ne0$, interchanging the two blocks of rows gives
\begin{equation}
 \det H(K_{\rm p},t)=(-1)^m t^{2m}.
 \label{eq:inv-matrix-determinant}
\end{equation}
Since this is a polynomial identity, it holds also for $t=0$.
For $t\ne0$ the signature is $(m,m)$. Indeed, the change of variables $y\mapsto y+(2t)^{-1}K_{\rm p}x$ eliminates the block $K_{\rm p}$.
For $t=0$, the signature is determined by the matrix $K_{\rm p}$, and there are at least $m$ zero eigenvalues.

Formula \eqref{eq:inv-matrix-determinant} singles out the hyperplane $t=0$ intrinsically in the parameter space.
The common kernel of the corresponding forms is
\[
 V_y=\bigcap_{K_{\rm p}}\ker H(K_{\rm p},0)=\{0\}\oplus\CC^m.
\]
Every linear automorphism of the quadric therefore preserves $V_y$.
This recovers the subspace $V_y$ and quotient $V/V_y$. The splitting $V=V_x\oplus V_y$ requires a choice of complement.
The same hyperplane in the parameter space determines a line in the dual space, namely the normal line corresponding to $w_0$ in our coordinates.

This gives an explicit description of the full linear stabilizer with tangential matrix in $\op{GL}(2m,\CC)$. To obtain the stabilizer for the original $\op{SL}$ action, we impose the additional condition $\det A=1$.
The tangential matrix of any element of the full linear stabilizer has the form
\[
 A=\left(\begin{array}{cc}A_{11}&0\\A_{21}&A_{22}\end{array}\right),
 \qquad A_{11},A_{22}\in\op{GL}(m,\CC).
\]
Apply the Hermitian congruence $H(0,1)\mapsto A^{\dagger}H(0,1)A$.
The off-diagonal blocks of the transformed matrix have the required common real scalar form if and only if
\[
 A_{11}^{\dagger}A_{22}=\gamma_0I_m,
 \qquad A_{22}=\gamma_0(A_{11}^{\dagger})^{-1},\qquad \gamma_0\in\RR\setminus\{0\}.
\]
The block $A_{21}$ is arbitrary. Its contribution to the upper left Hermitian block is $A_{11}^{\dagger}A_{21}+A_{21}^{\dagger}A_{11}$. In particular,
\[
 \dim_\RR g_0=4m^2+1.
\]
For $m=2$ we recover the value $17$ found earlier.
The stabilizer in $\op{SL}(2m,\CC)\times
\op{GL}(m^2+1,\RR)$ has dimension $4m^2-1$.

Such a linear automorphism acts on the matrix normal coordinate by $M\mapsto A_{11}MA_{11}^{\dagger}$. This follows from $xx^{\dagger}\mapsto A_{11}xx^{\dagger}A_{11}^{\dagger}$ and extends by linearity to every $M$.
Therefore,
\begin{equation}
 \det(A_{11}MA_{11}^{\dagger})=|\det A_{11}|^2\det M.
 \label{eq:inv-normal-determinant}
\end{equation}
Thus $\det M$ is a relative invariant of the linear stabilizer.
Its zero set is the hypersurface $\Sigma_{m-1}$ in the normal space. Thus, the determinant connects linear symmetries with the geometry of sums of Segre images.

The determinants in \eqref{eq:inv-matrix-determinant} and \eqref{eq:inv-normal-determinant} are defined on different spaces. The first depends on the pencil parameters $(K_{\rm p},t)$ and the second on the normal coordinate $M$. Their roles must be distinguished.
Likewise, the fact that the linear stabilizer preserves these blocks does not by itself show that nonlinear automorphisms preserve the foliation by the fibers of the projection
\[
 \pi_{\rm base}(x,y,M,w_0)=(x,M)
\]
and induce transformations of the base quadric.
For positive weights we establish this property by solving the full odd system and checking the tangency conditions.

\vspace{3ex}

In practice, linear invariants provide coordinates, symmetries and preliminary constraints. The Segre chains and the auxiliary system then bound the degrees we need to consider. The full system determines the admissible fields, and their flows give the corresponding rational transformations.

\section{Constant coefficients and polynomial solutions}
\label{sec:mb-ep}

For a constant-coefficient system we consider exponential solutions $c\exp(\theta(w))$ with $c\in V$ and $\theta\in W^*$.
If zero is the only possible frequency, the solution space is finite-dimensional and consists entirely of polynomials. For the general statement see \cite[Theorem~3.8 and Proposition~5.4]{AHMS2023}.
For this quadric we can prove polynomiality and bound the degree directly, without invoking the general theory of module decompositions.

Recall the two equations of the full odd system for the parameter $a(w)\in V$.
\begin{eqnarray}
 H\bigl(z,\Gamma^\#(w)(\chi,\chi)\bigr)
 &=&-2iH\bigl(\partial_{H(z,\chi)}a(w),\chi\bigr),
 \label{mb:n1}\\
 B_\chi \partial_{H(z,\chi)}^2a(w)&=&0.
 \label{mb:n2}
\end{eqnarray}
Here $\Gamma^\#$ is an unknown form quadratic in $\chi$. Once it is known, we recover $\Gamma$.
In the complexification the variables $z$ and $\chi$ are independent.
We call \eqref{mb:n2} the auxiliary system.
The existence of $\Gamma^\#$ in \eqref{mb:n1} imposes an additional condition on the first derivatives of $a$. Moreover, $\Gamma^\#$ is unique. Indeed, $H(z,\Gamma^\#(\chi,\chi))=0$ for every $z$ implies $\Gamma^\#(\chi,\chi)=0$ since the Hermitian forms have trivial common right kernel. These equations constitute the odd part of the tangency conditions for the quadric used in \cite{B22}.

\begin{proposition}\label{mb:frequency}
The auxiliary system has no nonzero solution $a(w)=c\exp(\theta(w))$ with $\theta\ne0$.
\end{proposition}

\begin{proof}
Substitution gives the identity
\[
 H(c,\chi)\bigl[\theta(H(z,\chi))\bigr]^2=0.
\]
Linear independence of the components of $H$ implies that for $\theta\ne0$ the polynomial $\theta(H(z,\chi))$ does not vanish identically.
Since the ring of polynomials in $z,\chi$ has no zero divisors, $H(c,\chi)=0$ for every $\chi$. The common kernel is trivial, so $c=0$.
\end{proof}

The next lemma yields both polynomiality and an explicit degree bound.

\vspace{3ex}

\begin{lemma}\label{mb:cubic}
Every solution of the auxiliary system satisfies
\begin{equation}
 \partial_{H(z,\chi)}^3a=0
 \qquad\hbox{for all }z,\chi.
 \label{mb:cubic-equation}
\end{equation}
\end{lemma}

\begin{proof}
Fix $z,\chi,\chi_{\rm dir}$ and set $h=H(z,\chi)$ and $\widetilde h=H(z,\chi_{\rm dir})$.
Differentiating \eqref{mb:n2} with respect to $\chi$ in the direction $\chi_{\rm dir}$ gives
\[
 B_{\chi_{\rm dir}}\partial_h^2a
       +2B_\chi\partial_h\partial_{\widetilde h}a=0.
\]
Apply $\partial_h$. The second term in the differentiated equation vanishes, since it is $2\partial_{\widetilde h}(B_\chi\partial_h^2a)$.
Therefore, $B_{\chi_{\rm dir}}\partial_h^3a=0$ for each $\chi_{\rm dir}$.
The maps $B_{\chi_{\rm dir}}$ have trivial common kernel, whence $\partial_h^3a=0$.
\end{proof}

\begin{corollary}\label{mb:elementary-polynomiality}
Every analytic solution of the auxiliary system is a polynomial of degree at most $2k$. In particular, the same bound holds for every analytic solution of the full odd system.
\end{corollary}

\begin{proof}
The vectors $H(z,\chi)$ span $W$. Choose a basis $h_1,\ldots,h_k$ from among these vectors and write $w=\kappa_1h_1+\cdots+\kappa_kh_k$.
By the lemma, $\partial_{\kappa_j}^3a=0$ for every $j$.
Thus each variable $\kappa_j$ occurs to degree at most two in the Taylor series. The series is finite, and its total degree is at most $2k$.
The same argument applies to formal solutions.
\end{proof}

\vspace{3ex} 

Thus the fundamental principle and the cubic identity both lead to the conclusion that the solution space is finite-dimensional. 
It remains to bound $\ell$.

\medskip
\noindent{\it The spectral parameter and moving kernels.}\label{sec:mb-moving-kernels}
Since $0$ is the only frequency, it is important to distinguish between two parameters. In the Ehrenpreis--Palamodov representation the Noetherian operators may depend on the spectral point $\zeta\in W^*$. When the support is $\{0\}$, however, their restrictions to the characteristic set reduce to operators with constant coefficients. Indeed, once we write an operator in the standard form $\sum_\alpha c_\alpha(\zeta)\partial_\zeta^\alpha$, its value at $0$ is determined by the numbers $c_\alpha(0)$. Thus in our problem there is no further variation along the spectrum.

The parameter $\chi$ of the complexified Levi form behaves differently. We have $B_\chi:V\to W$, $B_\chi z=H(z,\chi)$. The kernel $K_\chi=\ker B_\chi$ may vary nontrivially with $\chi$. The auxiliary equation~\eqref{mb:n2} says that
\[
   \partial_{H(z,\chi)}^2a(w)\in K_\chi.
\]
In particular, if $B_\chi$ is generically surjective, then $\partial_h^2 a=0$ for every $h\in W$. Indeed, for each such $\chi$ the directions $H(z,\chi)$ fill $W$, and the intersection of the subspaces $K_\chi$ over all generic $\chi$ is trivial. Hence $g_3=0$ and $\ell\le2$. This special case of the known rank bound discussed in Appendix~\ref{app:k4} is our starting point for the analysis of moving kernels.

Define $\Xi=\bar V$ (an independent copy of the conjugate space) and $\Sigma=\overline{H(V,\Xi)}^{\Zar}\subset W$.
Let $I(\Sigma)_2\subset S^2W^*$ denote the space of homogeneous quadratic relations vanishing on $\Sigma$. Consider the graded components of the module of polynomial syzygies,
\[
 \op{Syz}_j(B)=\{v(\chi)\in V\otimes S^j\Xi^*:
                              B_\chi v(\chi)=0\},
\]
and let $T_H\subset V\otimes S^2W^*$ denote the space of homogeneous quadratic solutions of the auxiliary system.
The substitution
\[
 E_H(a)(z,\chi)=a(H(z,\chi))
\]
gives an exact sequence
\begin{equation}\label{mb:syz:seq-main}
 0\longrightarrow V\otimes I(\Sigma)_2
 \longrightarrow T_H\stackrel{E_H}{\longrightarrow}
 \op{Im} E_H\cap
     \bigl(S^2V^*\otimes\op{Syz}_2(B)\bigr)
 \longrightarrow0.
\end{equation}
On the right we take the intersection in the space of polynomials of bidegree $(2,2)$ in $(z,\chi)$ with values in $V$.
For the proof and a description of the higher-degree solutions, see the subsection~\ref{app:syz} of Appendix A.

In particular, if $I(\Sigma)_2=0$ and $\op{Syz}_2(B)=0$, then $T_H=0$ and $\ell\le2$.
A syzygy alone does not yield an odd vector field. One must first check membership in the image of $E_H$ and then impose the first equation~\eqref{mb:n1} of the full odd system.

\medskip
\noindent{\it Symmetric prolongations.}
Let $T_H^{(r)}\subset V\otimes S^{r+2}W^*$ consist of symmetric $(r+2)$-linear forms whose contractions in any $r$ arguments belong to $T_H$.
For the homogeneous solutions of degree $j\ge2$ of the auxiliary system we obtain the following identification and dimension formula
\begin{equation}\label{mb:syz:prolong-main}
 \{a_j:\ a_j\ \hbox{solves}\ \eqref{mb:n2},\ \deg a_j=j\}
       \simeq T_H^{(j-2)},\qquad
 \mu_1(j)=\dim_\CC T_H^{(j-2)}.
\end{equation}
In particular, $T_H^{(r)}=0$ implies
\begin{equation}\label{mb:syz:bound-main}
       p_1\le r+1,\qquad p_2\le r+1,
       \qquad \ell(Q)\le2(r+1).
\end{equation}
This procedure computes sharp bounds for a fixed quadric by a finite recursion on linear spaces. It gives no new universal a priori bound.

When $(n,k)=(4,4)$, the exceptional case $g_3\ne0$ can occur only if $\det B_\chi\equiv0$. If the generic rank is three, a primitive polynomial generator $\kappa(\chi)$ of the kernel has degree $q_{\rm ker}\in\{1,2,3\}$.
If $\Sigma=W$ and $q_{\rm ker}=3$, then $\op{Syz}_2(B)=0$ and hence $\ell\le2$. The cases $q_{\rm ker}=1,2$ require additional compatibility conditions. For the standard exceptional quadric of type $(4,4)$ we obtain $\dim_\CC T_H=4$. The full system leaves three complex quadratic parameters, so $\dim_\RR g_3=6$. The calculation in the subsection~\ref{app:syz} of Appendix A agrees with that in Appendix~\ref{app:exceptional-four}.

The degree $q_{\rm ker}$ of the rational map $[\chi]\mapsto[\kappa(\chi)]$ must be distinguished from the Cremona degree $d(G_+)$. Neither the bound $d\le q$ nor the bound $d\le k$ follows from this argument. To investigate these bounds one must analyze the full vector fields, their commutators, and the rational expressions for their flows in lowest terms.

\section{Combining directions and their kernels}
\label{sec:mb-joint-kernel}

Recall that $s$ is the least number of summands for which $\Sigma_s=W$, and $c$ is the least length of a generic tuple $\chi^{(1)},\ldots,\chi^{(c)}$ for which
\[
 \ker B_{\chi^{(1)}}\cap\cdots\cap\ker B_{\chi^{(c)}}=0.
\]
Thus $s$ counts the directions $H(z,\chi)$ needed to represent a generic normal vector, whereas $c$ counts the maps $B_\chi$ whose values determine a vector in $V$.

\begin{lemma}\label{mb:c-estimate}
If $r=\max_\chi\rank B_\chi$, then
\[
 1\le c\le n-r+1.
\]
For a fixed number of maps $B_{\chi^{(j)}}$, triviality of their common kernel is a Zariski open condition on the parameters.
\end{lemma}

\begin{proof}
Choose $B_{\chi^{(1)}}$ of rank $r$. Its kernel has dimension $n-r$.
If the current intersection of kernels is nonzero, some $B_{\chi_{\rm dir}}$ does not vanish identically on it. Otherwise all $B_\chi$ would have a nontrivial common kernel.
Each such choice reduces the dimension by at least one.
Thus we need at most $n-r$ further maps.
The common kernel is trivial if and only if the matrix obtained by stacking the matrices of the maps has rank $n$.
Equivalently, at least one of its minors of order $n$ must be nonzero.
\end{proof}

\begin{theorem}\label{mb:hybrid-bound}
The degrees of solutions satisfy the bounds
\begin{equation}
 p_2\le p_1\le\min\{2s,\ s+c-1\}.
 \label{mb:hybrid}
\end{equation}
\end{theorem}

\begin{proof}
The operators have constant coefficients and the conditions are homogeneous.
It therefore suffices to consider a homogeneous solution $a_d$ of degree $d$.
For arbitrary pairs $(z^{(j)},\chi^{(j)})$ set
\[
 h_j=H(z^{(j)},\chi^{(j)}),\qquad
 \widetilde a(\kappa_1,\ldots,\kappa_s)=a_d(\kappa_1h_1+\cdots+\kappa_sh_s).
\]
By the cubic lemma, the degree of $\widetilde a$ in each $\kappa_j$ is at most two. It follows that $d\le2s$ whenever $a_d\ne0$. Indeed, if the degree exceeded this bound, we would have $\widetilde a=0$ for every choice of parameters. Since sums of $s$ vectors from $\Sigma$ are dense in $W$, the original polynomial would vanish identically.

If $c>s$, the second bound is no stronger than the first. Suppose that $c\le s$.
Choose $\chi^{(1)},\ldots,\chi^{(s)}$ so that for every subtuple of length $c$ the corresponding maps have trivial common kernel.
Such tuples form a nonempty Zariski open set $\mathcal U_{\rm ker}$. Indeed, for each choice of $c$ positions, the coordinate projection onto those positions is surjective. The inverse image of the nonempty open set of tuples with the required property is therefore nonempty and open. The intersection of these finitely many sets is nonempty because the parameter space is irreducible.

Write $\widetilde a=\sum_\alpha\widetilde a_\alpha \kappa^\alpha$.
The original equation gives
\[
 B_{\chi^{(j)}}\partial_{\kappa_j}^2\widetilde a=0.
\]
Thus if $\alpha_j=2$, the coefficient $\widetilde a_\alpha$ belongs to $\ker B_{\chi^{(j)}}$. If at least $c$ entries of $\alpha$ are equal to two, then $\widetilde a_\alpha=0$ by the choice of $\mathcal U_{\rm ker}$.
For each nonzero coefficient the multi-index has at most $c-1$ entries equal to two, with all remaining entries zero or one. Hence
\[
 |\alpha|\le2(c-1)+(s-c+1)=s+c-1.
\]

If $d>s+c-1$, it follows that $\widetilde a=0$ for all $z^{(j)}$ and all $(\chi^{(1)},\ldots,\chi^{(s)})\in\mathcal U_{\rm ker}$.
In particular, setting $\kappa_1=\cdots=\kappa_s=1$, we find that the polynomial
\[
 a_d\bigl(H(z^{(1)},\chi^{(1)})+\cdots+H(z^{(s)},\chi^{(s)})\bigr)
\]
vanishes on a dense open set of parameters, hence identically. By the definition of $s$ the sum map has dense image in $W$. Hence $a_d=0$.
This proves the second bound. Imposing the first odd equation can only reduce the solution space, so $p_2\le p_1$.
\end{proof}

Crucially, the proof does not require $L_{\chi^{(1)}}+\cdots+L_{\chi^{(s)}}=W$ for a single fixed tuple $\chi^{(j)}$. We use density of the image as all the pairs $(z^{(j)},\chi^{(j)})$ vary.

For the full Hermitian form $H(x,\xi)=x\xi^\top$ on $\CC^m$ we have $c=1$ and $s=m$. Indeed, each $B_\xi$ with $\xi\ne0$ is injective, and a generic matrix is a sum of $m$ rank-one matrices.
Hence $p_1\le m$. Equality is attained by the solution $a(M)=(\det M)c$ for any nonzero constant vector $c\in V$.
For the extended matrix family
\[
 H\bigl((x,y),(\xi,\eta)\bigr)
   =(x\xi^\top,\ x\cdot\eta+y\cdot\xi)
\]
we have $s=c=m$. A matrix of generic rank $m$ requires $m$ rank-one summands, and the scalar component can be chosen independently.
Indeed, when $\xi\ne0$, the kernel of $B_{(\xi,\eta)}$ consists of the vectors $(0,y)$ satisfying $y\cdot\xi=0$. For $m$ generic choices of $\xi$ the intersection of these kernels is trivial. Thus \eqref{mb:hybrid} gives $p_1\le2m-1$, the sharp bound for this family.

\section{A rigidity criterion}
\label{sec:mb-calculation}

Let $p_0$ be any established upper bound on the degree of the solutions, for instance $p_0=\min\{2s,s+c-1\}$. Other estimates may allow us to choose a smaller $p_0$. All solutions have the form
\[
 a(w)=\sum_{|\alpha|\le p_0}a_\alpha w^\alpha, \qquad
 \Gamma^\#(w)(\chi,\chi)
 =\sum_{|\alpha|\le p_0-1}\Gamma_\alpha^\#(\chi,\chi)w^\alpha.
\]
Substituting these expressions into \eqref{mb:n1}--\eqref{mb:n2} and comparing coefficients of monomials in $w,z,\chi$ gives a finite linear system over the complex numbers.
Finding the unknown coefficients requires no nonlinear search.
We solve separately in each degree $d$. Let $\mu_2(d)$ denote the complex dimension of the resulting space of parameters $a_d$.
Since $\Gamma^\#$ is unique, the auxiliary unknowns $\Gamma_\alpha^\#$ do not increase this dimension.

If $\mu_2(d_0)=0$, all subsequent $\mu_2(d)$ are also zero.
Indeed, a suitable partial derivative of any nonzero homogeneous solution of degree $d>d_0$ would give a nonzero solution of degree $d_0$.
Thus we can stop at the first vanishing homogeneous component. The bound $p_0$ guarantees that the procedure terminates.
Ordinary Gaussian elimination over the coefficient field gives an exact answer. Nonzero minors and explicit linear dependencies certify the ranks.

\begin{proposition}\label{mb:last-even}
If $p_2=0$, then $g_{+}=0$.
If $p_2\ge1$, then $ \ell\in\{2p_2-1,\ 2p_2\}.$ Moreover, $\dim_{\RR}g_{2d-1}=2\mu_2(d).$
\end{proposition}

\begin{proof}
The odd parameter $a_d$ uniquely determines a field of weight $2d-1$. The parameter is complex and the Lie algebra of infinitesimal automorphisms is real, which accounts for the factor of two.
When the maximum degree is positive, the highest nonzero odd component is $g_{2p_2-1}$, and $g_{2p_2+1}=0$.
By transitivity of the graded algebra of a nondegenerate quadric, once a component of positive weight vanishes, all higher components vanish. Indeed, the next component then commutes with $g_{-1}$ and must vanish as well. The assertion follows by induction.
Thus the only component that can still occur above the highest odd weight is the even component $g_{2p_2}$.
For $p_2=0$, the same argument starts with $g_1=0$.
\end{proof}

Once the odd system has been solved, determining the highest weight requires checking just one even component.
Theorem~\ref{ev:reconstruction} gives the precise procedure. We choose the columns of $C(w)$ from the known odd solutions, check finitely many linear compatibility conditions, and recover $b(w)$. To compute the entire algebra, we repeat the calculation in every admissible even degree and use \eqref{ev:action} for the mixed brackets.

\vspace{3ex}

In degree one we have $a(w)=a'(0)w$, where $a'(0):W\to V$ is a constant matrix and $\Gamma^\#$ is independent of $w$.
Equation \eqref{mb:n2} holds automatically.
Let $\op{Eq}_{\rm lin}(H)$ denote the coefficient matrix of the identity
\[
 H(z,\Gamma^\#(\chi,\chi))
       +2iH(a'(0)H(z,\chi),\chi)=0
\]
with respect to the unknown entries of $a'(0)$ and the unknown coefficients of $\Gamma^\#$.
Its number of columns is
\[
 N_1=nk+\frac{n^2(n+1)}2.
\]
By the uniqueness of $\Gamma^\#$ we have
\[
 \mu_2(1)=N_1-\rank\op{Eq}_{\rm lin}(H).
\]
Consequently
\begin{equation}
 g_{+}=0
 \quad\Longleftrightarrow\quad
 \rank\op{Eq}_{\rm lin}(H)=N_1.
 \label{mb:rigidity-certificate}
\end{equation}
A nonzero minor of order $N_1$ confirms the absence of positive weights.

\begin{proposition}\label{mb:diagonal-rigid}
Assume that $k=2$, $n\ge3$ and
\[
 H_1(z,\chi)=\sum_{j=1}^n z_j\chi_j,
 \qquad
 H_2(z,\chi)=\sum_{j=1}^n\sigma_jz_j\chi_j,
\]
where the $\sigma_j$ are real and pairwise distinct.
Then $g_{+}=0$.
\end{proposition}

\begin{proof}
Write $a(w)=c_1w_1+c_2w_2$ with $c_1,c_2\in V$ and set $K_{\rm diag}=\op{diag}(\sigma_1,\ldots,\sigma_n)$.
The first component of \eqref{mb:n1} uniquely determines the quadratic form,
\[
 \Gamma^\#(\chi,\chi)
   =-2i\bigl[(c_1^\top\chi)\chi+(c_2^\top\chi)K_{\rm diag}\chi\bigr].
\]
Substituting this expression into the second component and comparing coefficients of $z_j\chi_j\chi_l$ gives
\[
 (\sigma_j-\sigma_l)((c_1)_l+\sigma_j(c_2)_l)=0,
 \qquad j\ne l.
\]
For each $l$ we can choose two distinct indices $j\ne l$.
The corresponding values of $\sigma_j$ are distinct, so $(c_1)_l=(c_2)_l=0$.
Thus $a=0$, or equivalently $\mu_2(1)=0$.
The statement follows from \eqref{mb:rigidity-certificate}.
\end{proof}

In an algebraic family of forms $H$, a minor that is nonzero at a given parameter value remains nonzero on a relatively Zariski open neighborhood of that value.
Thus a single calculation establishes rigidity throughout that neighborhood.
The existence of a rigid example must still be established separately for each new family.

\vspace{3ex}

When the component of weight one vanishes, the complete type is $(n,k,0,1,0)$. Thus a single finite matrix calculation, together with transitivity of the graded algebra, determines three entries of the complete type. Invariant theory then extends this conclusion to open sets of parameters.

\section{Segre chains and the degree of solutions of the auxiliary system}
\label{sec:segre-bridge}

\subsection[Indexing Segre chains]{Indexing and explicit formulas for Segre chains}\label{geo_chain_geometry}

\vspace{3ex}

In the complexified equation $w-\tau=2iH(z,\chi)$ we use two groups of independent variables, $(z,w)\in V\times W$ and $(\chi,\tau)\in\Xi\times W$, where $\Xi$ is an independent copy of the complex conjugate of $V$.
Fixing the second group gives the Segre variety
\[
 \mathcal S_{\chi,\tau}=\{(z,w):w=\tau+2iH(z,\chi)\}.
\]
We may choose $z$ freely on this variety, and this determines $w$.
Fixing the first group gives the conjugate family
\[
 \widetilde{\mathcal S}_{z,w}=\{(\chi,\tau):\tau=w-2iH(z,\chi)\}.
\]
Here we choose $\chi$ freely, and this determines $\tau$.

We construct a chain by choosing successive points alternately in the two families. The point obtained at each step parametrizes the next fiber. For example, starting at $(\chi,\tau)=(0,0)$, we obtain the following points in the first three steps.
\[
 (\omega^1,0),\qquad
 (\omega^2,-2iH(\omega^1,\omega^2)),\qquad
 (\omega^3,2iH(\omega^3-\omega^1,\omega^2)).
\]
The first and third points are expressed in the coordinates $(z,w)$ and the second in the coordinates $(\chi,\tau)$.
Thus the two Segre families alternate. The term ``alternating'' does not refer to the signs in the final formula.

We use the standard recursion for iterated Segre maps given in \cite[formula (2)]{BER2003}. This recursion records the result of each step in the same copy of $V\times W$,
\[
 \op{Seg}((\chi,\tau),z)=(z,\tau+2iH(z,\chi)),\qquad
 v^1(\omega^1)=(\omega^1,0),\qquad
 v^{j+1}=\op{Seg}((v^j)^\#,\omega^{j+1}).
\]
In the last formula we conjugate the coefficients of $v^j$ while keeping its parameters as independent complex variables.
For this starting point and fixed parameters, the endpoint is $v^j(\omega^1,\ldots,\omega^j)$ for odd $j$ and $(v^j)^\#(\omega^1,\ldots,\omega^j)$ for even $j$.
Conjugating the coefficients gives a single recursion for both parities and preserves the generic rank.

The tuple $(\omega^1,\ldots,\omega^j)$ specifies the entire chain. With our convention, the map $v^j$ records only its endpoint.
Different parameter tuples can yield the same endpoint.
We must therefore distinguish the parameter space of the chains, the image $\im v^j$, and the closure of that image.
Here independence means that the parameters can be chosen separately. The vectors $\omega^i$ need not be linearly independent.

We compute all ranks below with respect to the full tuple of chain parameters at a generic point. In particular, we do not evaluate the differential at the origin to compute these ranks.
Let $\nu$ be the least index for which $\rank_{\rm gen}v^\nu=n+k$.
Full generic rank means that the family of endpoints has full dimension. It does not imply that the local map reaches every point of a neighborhood of the origin.
For a quadric the maps $v^j$ are polynomial. In the image formulas below we use the extensions to the entire parameter space. Their generic ranks coincide with those of the corresponding germs at the origin.

Applying the recursion directly gives
\begin{eqnarray}
 v^{2j+1}(\omega^1,\ldots,\omega^{2j+1})
 &=&\left(\omega^{2j+1},\,
    2i\sum_{a=1}^jH(\omega^{2a+1}-\omega^{2a-1},\omega^{2a})\right),
 \label{eq:sg-odd-chain}\\
 v^{2j}(\omega^1,\ldots,\omega^{2j})
 &=&\left(\omega^{2j},\,
    2i\sum_{a=1}^jH(\omega^{2a}-\omega^{2a-2},\omega^{2a-1})\right),
 \label{eq:sg-even-chain}
\end{eqnarray}
where $\omega^0=0$ in the second formula.
In particular, $v^2=(\omega^2,2iH(\omega^2,\omega^1))$ and $v^3=(\omega^3,2iH(\omega^3-\omega^1,\omega^2))$.

\vspace{3ex}

\subsection[Normal increments]{Normal increments and the sets $\Sigma_j$}\label{geo_normal_increments}

Replacing $z$ by $z+c$ within $\mathcal S_{\chi,\tau}$ changes the normal coordinate by $2iH(c,\chi)$.
Omitting the constant factor $2i$, we denote the set of normal increments by
\[
 \mathcal I_1=\{H(c,\chi):c\in V,\ \chi\in\Xi\}.
\]
For $j$ independently chosen increments, set
\[
 \mathcal I_j=\left\{\sum_{a=1}^jH(c^{(a)},\chi^{(a)}):
                c^{(a)}\in V,\ \chi^{(a)}\in\Xi\right\},
 \qquad \mathcal I_0=\{0\}.
\]
Here $j$ counts summands in the normal coordinate, rather than steps of the Segre chain. Formulas \eqref{eq:sg-odd-chain} and \eqref{eq:sg-even-chain} relate the two counts.

Now define
\[
 \Sigma_j=\overline{\mathcal I_j}^{\Zar},\qquad
 \Sigma=\Sigma_1,\qquad s=\min\{j:\Sigma_j=W\}.
\]
This agrees with the earlier definition as the closure of the sum of $j$ copies of $\Sigma$.
Here and below a bar over a set denotes its Zariski closure, the smallest set defined by polynomial equations that contains the given set.
If $\Sigma_j=W$, every polynomial vanishing on all the sums in $\mathcal I_j$ vanishes identically on $W$.
The set $\mathcal I_j$ need not coincide with $W$. We use this closure property in the proof of the degree bound.

\begin{proposition}
\label{prop:sg-images}
For odd chains, before taking closures, we have $\im v^{2j+1}=V\times\mathcal I_j$.
Consequently, we have the two identities
\[
 \overline{\im v^{2j+1}}^{\Zar}=V\times\Sigma_j,
 \qquad
 \rank_{\rm gen}v^{2j+1}=n+\dim\Sigma_j.
\]
For the even chain $v^{2j}$, fix the final tangential coordinate $z$. The set of possible values of $w/(2i)$ is $L_z^++\mathcal I_{j-1}$, and its closure is
\begin{equation}
 \overline{L_z^++\Sigma_{j-1}}^{\Zar},
 \qquad L_z^+=H(z,\Xi).
 \label{eq:sg-even-fibre}
\end{equation}
In particular,
\begin{equation}
 \nu\in\{2s,2s+1\},
 \label{eq:sg-two-indices}
\end{equation}
and $\nu=2s$ if and only if $\overline{L_z^++\Sigma_{s-1}}^{\Zar}=W$ for generic $z$.
\end{proposition}

\begin{proof}
In \eqref{eq:sg-odd-chain} the quantities
\[
 z=\omega^{2j+1},\qquad
 c^{(a)}=\omega^{2a+1}-\omega^{2a-1},\qquad \chi^{(a)}=\omega^{2a}
\]
are obtained from the original parameters by an invertible linear change of variables.
Thus the final value of $z$ is independent of all $c^{(a)},\chi^{(a)}$, and the normal component is $2i\sum_aH(c^{(a)},\chi^{(a)})$.
Multiplication by $2i$ does not change the set $\mathcal I_j$ or its closure $\Sigma_j$.
This proves the assertion for odd chains.
In particular, we can choose the final value of $z$ and the $j$ normal increments independently.

In \eqref{eq:sg-even-chain}, define $c^{(a)}=\omega^{2a}-\omega^{2a-2}$ and $\chi^{(a)}=\omega^{2a-1}$.
Then the even chain takes the form
\begin{equation}
 \left(\sum_{a=1}^j c^{(a)},\,
              2i\sum_{a=1}^jH(c^{(a)},\chi^{(a)})\right).
 \label{eq:sg-even-sum}
\end{equation}
Under the constraint $\sum_a c^{(a)}=z$ we have
\[
 \sum_{a=1}^jH(c^{(a)},\chi^{(a)})
 =H(z,\chi^{(j)})+\sum_{a=1}^{j-1}H(c^{(a)},\chi^{(a)}-\chi^{(j)}).
\]
The parameters on the right can be chosen independently. The set of normal values is therefore $L_z^++\mathcal I_{j-1}$. Taking its closure gives \eqref{eq:sg-even-fibre}.
Thus at an even step the final value of $z$ is linked to the increments by the condition $\sum_a c^{(a)}=z$.
We retain the closure in \eqref{eq:sg-even-fibre} since the sum of a linear subspace and a closed variety need not be closed.

The map $v^{2s-1}$ does not yet have full rank, whereas $v^{2s+1}$ does. The generic ranks of the chains are nondecreasing \cite[Theorem 1.1]{BER2003}. Thus full rank is first attained at one of the two indices in \eqref{eq:sg-two-indices}.
The criterion for an even index follows from \eqref{eq:sg-even-fibre}.
\end{proof}

\vspace{3ex}

Combining the explicit chain formulas with a differential constraint on solutions of the auxiliary system gives the following theorem.
The argument requires Hermitian symmetry of $H$ in addition to bilinearity of the complexified map.

\begin{theorem}
\label{thm:sg-degree}
For a nondegenerate Hermitian quadric we have
\begin{equation}
 p_1\leq\nu-1,
 \qquad \ell(Q)\leq 2\nu-2.
 \label{eq:sg-degree-bound}
\end{equation}
\end{theorem}

\begin{proof}
It suffices to consider a nonzero homogeneous polynomial solution $a$ of degree $d$ of the auxiliary system. We recall the consequence needed here. If $h=H(z,\chi)$, then
\[
 B_\chi \partial_h^2a=0,\qquad \partial_h^3a=0.
\]
The first equality is part of the system itself. The second is the cubic lemma proved above by differentiation with respect to $\chi$.

Choose $h_i=H(z^{(i)},\chi^{(i)})$, $1\leq i\leq s$, and consider
\[
 \widetilde a(\kappa_1,\ldots,\kappa_s)=a\left(\sum_{i=1}^s \kappa_i h_i\right).
\]
By the cubic lemma, $\widetilde a$ has degree at most two in each variable $\kappa_i$.
It follows that $d\leq2s$. Indeed, if $d>2s$, the homogeneous polynomial $\widetilde a$ would vanish identically for every choice of directions. Since the sums $\sum_i h_i$ are dense in $W$, the original solution would vanish identically as well.
If $\nu=2s+1$, we already have the desired bound.

Now suppose that $\nu=2s$. We rule out $d=2s$ by contradiction. Suppose that equality holds.
Homogeneity and the degree bounds in the individual variables give
\begin{equation}
 \widetilde a(\kappa_1,\ldots,\kappa_s)
 =\kappa_1^2\cdots \kappa_s^2\,a(w),
 \qquad w=\sum_{i=1}^s h_i.
 \label{eq:sg-top-monomial}
\end{equation}
Differentiating twice with respect to $\kappa_j$ and setting all $\kappa_i=1$, we obtain $\partial_{h_j}^2a(w)=2a(w)$. Consequently,
\[
 B_{\chi^{(j)}}a(w)=0\quad(1\leq j\leq s),
 \qquad
 H\left(a(w),\sum_{j=1}^s\chi^{(j)}\right)=0.
\]

Since the even chain has full generic rank, the map
\[
 \Pi_s^z:(z^{(1)},\ldots,z^{(s)},\chi^{(1)},\ldots,\chi^{(s)})
 \longmapsto
 \left(\sum_{j=1}^s z^{(j)},\,
                 \sum_{j=1}^s H(z^{(j)},\chi^{(j)})\right)
\]
has Zariski dense image in $V\times W$.
Hermitian symmetry allows us to interchange the two sets of parameters and conjugate the coefficients. Thus the following map also has Zariski dense image.
\[
 \Pi_s^\chi:(z^{(1)},\ldots,z^{(s)},\chi^{(1)},\ldots,\chi^{(s)})
 \longmapsto
 \left(\sum_{j=1}^s\chi^{(j)},\,
                 \sum_{j=1}^s H(z^{(j)},\chi^{(j)})\right)
 \quad\hbox{taking values in }\Xi\times W.
\]
Writing $(z^{(1)},\ldots,z^{(s)})$ and $(\chi^{(1)},\ldots,\chi^{(s)})$ as $z^{(\bullet)}$ and $\chi^{(\bullet)}$, respectively, we obtain
\[
 \Pi_s^\chi(z^{(\bullet)},\chi^{(\bullet)})
   =(\Pi_s^z)^\#(\chi^{(\bullet)},z^{(\bullet)}).
\]
Here conjugation of the coefficients in $W$ is defined by the real structure of the quadric.

By density, the polynomial identity $H(a(w),\chi)=0$ holds for all independent pairs $(\chi,w)\in\Xi\times W$.
Since the forms $H$ have trivial common kernel, $a=0$.
There is no nonzero solution of degree $2s$, and consequently $p_1\leq2s-1=\nu-1$.

As shown above, the odd system and transitivity of the grading relate the degree of $a$ to the weight of the field and give $\ell(Q)\leq2p_1$.
For the original formulation of the odd system, see
\cite[Proposition 1]{B22}.
\end{proof}

\vspace{3ex}

The chain formulas give
\[
 \rank_{\rm gen}v^2=n+r,\qquad
 \rank_{\rm gen}v^3=n+\dim\Sigma=n+k-\delta_\Sigma.
\]
The first equality uses the fact that $H(z,\cdot)$ and $H(\cdot,\chi)$ have the same maximum rank by Hermitian symmetry.
The vectors in $H(V,\Xi)$ span $W$, so the quadric is of finite type. By Theorem 1.1 of \cite{BER2003}, the generic rank of the chains increases strictly at each step until it reaches $n+k$.
Counting the remaining rank increases from the second or the third step gives
\[
 \nu\leq k-r+2,\qquad \nu\leq\delta_\Sigma+3.
\]
Combining these inequalities with $\nu\leq2s+1$ and Theorem~\ref{thm:sg-degree} gives the following corollary.
\begin{corollary}
\label{cor:sg-old-bounds}
\begin{eqnarray}
 p_1&\leq&\min\{k-r+1,\ \delta_\Sigma+2,\ 2s\},
 \label{eq:sg-all-degree-bounds}\\
 \ell(Q)&\leq&2\min\{k-r+1,\ \delta_\Sigma+2,\ 2s\}.
 \label{eq:sg-all-weight-bounds}
\end{eqnarray}
If the index $\nu$ itself is known, we can directly apply the sharper bound \eqref{eq:sg-degree-bound}.
\end{corollary}

In the following special case we can show that an even number of steps suffices without computing the entire chain.

\begin{corollary}
\label{cor:sg-hypersurface}
If $s\geq2$ and $\Sigma_{s-1}$ is a hypersurface in $W$, then
\[
 \nu=2s,\qquad p_1\leq2s-1,
 \qquad \ell(Q)\leq4s-2.
\]
\end{corollary}

\begin{proof}
Choose a smooth point $w^\circ$ of the variety $\Sigma_{s-1}$.
The tangent space $T_{w^\circ}\Sigma_{s-1}$ is a hyperplane in $W$.
Together the spaces $L_z^+=H(z,\Xi)$ span $W$. Hence for generic $z$ the space $L_z^+$ is not contained in $T_{w^\circ}\Sigma_{s-1}$.
At this point the differential of the map $(\chi,w)\longmapsto H(z,\chi)+w$, with $w\in\Sigma_{s-1}$, has image $L_z^++T_{w^\circ}\Sigma_{s-1}=W$.
Hence $\overline{L_z^++\Sigma_{s-1}}^{\Zar}=W$.
Proposition~\ref{prop:sg-images} gives $\nu=2s$, and Theorem~\ref{thm:sg-degree} completes the proof.
\end{proof}

\vspace{3ex}

The index $\nu$ measures how many steps an alternating chain needs to reach full rank in the normal directions. The number $c$ measures how many fixed values of $\chi$ are needed to recover a tangent vector $z$ from the corresponding values of the form.

We first relate this number to the original nondegeneracy condition.
In standard matrix notation each component of the form is given by $H_\alpha(z,\chi)=\chi^\top H_\alpha z$.
The Hermitian forms have trivial common kernel if and only if
\begin{equation}
 \bigcap_{\chi\in\Xi}\ker B_\chi
   =\bigcap_{\alpha=1}^k\ker H_\alpha=\{0\},
 \qquad B_\chi c=H(c,\chi).
 \label{geo_global_kernel}
\end{equation}
Equivalently, for every nonzero $c$ there exists $\chi$ such that $H(c,\chi)\ne0$.
An individual map $B_\chi$ may nevertheless have a nontrivial kernel.

\begin{lemma}
\label{geo_finite_kernel}
Condition \eqref{geo_global_kernel} is equivalent to the existence of a finite tuple $\chi^{(1)},\ldots,\chi^{(j_0)}$ such that
\[
 \bigcap_{j=1}^{j_0}\ker B_{\chi^{(j)}}=\{0\}.
\]
If such a tuple of length $j_0$ exists, a generic tuple of this length has the same property.
\end{lemma}

\begin{proof}
For the forward implication, take any basis $\chi^{(1)},\ldots,\chi^{(n)}$ of $\Xi$.
If $H(c,\chi^{(j)})=0$ for every basis vector, linearity in $\chi$ gives $H(c,\chi)=0$ for every $\chi$, whence $c=0$.
Conversely, the intersection of the kernels over all $\chi$ is contained in the intersection over the chosen finite tuple.

The combined map
\[
 c\longmapsto(B_{\chi^{(1)}}c,\ldots,B_{\chi^{(j_0)}}c)
\]
is injective if and only if its matrix has rank $n$.
If the matrix has this rank for even one tuple, some minor of order $n$ is a nonzero polynomial in the parameters $\chi^{(j)}$.
The minor remains nonzero on a nonempty open set of tuples, proving the assertion for a generic tuple.
\end{proof}

Thus $c$ is the least integer $j_0$ for which the map
\[
 z\longmapsto
 \bigl(H(z,\chi^{(1)}),\ldots,H(z,\chi^{(j_0)})\bigr)
\]
is injective for a generic choice of the parameters.
There is then no need to test every value of $\chi$.
Injectivity need not hold for every tuple of length $c$. A special choice of parameters can enlarge the common kernel.

A simple example is the scalar form $H(z,\chi)=z_1\chi_1+\cdots+z_n\chi_n$.
It is nondegenerate, yet for $n>1$ each nonzero $B_\chi$ is a linear functional with kernel of dimension $n-1$.
We need $n$ generic parameters to make the common kernel trivial, so $c=n$.

We may also interpret this number in terms of covectors conormal to the Segre variety $w=\tau+2iH(z,\chi)$.
They have the form $(-2iB_\chi^*\zeta,\zeta)$ with $\zeta\in W^*$, and their projections onto $V^*$ constitute $\im B_\chi^*$.
Thus $c$ is the least number of subspaces $\im B_{\chi^{(j)}}^*$, with the parameters $\chi^{(j)}$ chosen generically, whose sum is $V^*$.
The symbol $*$ in $B_\chi^*$ denotes the dual linear map $W^*\longrightarrow V^*$.
Neither this number nor $\nu$ is to be identified with the highest weight of a vector field. They provide distinct data for bounding that weight.

Consider two matrix families with $m\geq2$.
For the full Hermitian quadric
\[
 H(x,\xi)=x\xi^\top,\qquad W=\op{Mat}_m(\CC),
\]
we have $\Sigma_j=\{M:\rank M\leq j\}$, $s=m$ and $c=1$.
The last equality follows because $x\mapsto x\xi^\top$ is injective whenever $\xi\ne0$.
The set $\Sigma_{m-1}$ is given by the equation $\det M=0$, so $\nu=2m$.

For the extended matrix family
\[
 H((x,y),(\xi,\eta))
   =(x\xi^\top,\ x\cdot\eta+y\cdot\xi)
\]
we have, for $j\geq1$,
\[
 \Sigma_j=\{M:\rank M\leq j\}\times\CC.
\]
For $j=0$ we have $\Sigma_0=\{0\}$ by definition. Again $s=m$ and $\nu=2m$.
However, for generic $(\xi,\eta)$
\[
 \ker B_{(\xi,\eta)}
      =\{(0,y):y\cdot\xi=0\},
\]
so $c=m$.
Thus two quadrics with the same $s$ and $\nu$ may require different numbers of evaluations to recover a tangent vector.
The bound involving both $s$ and $c$ retains this additional information.

Segre chains and characteristic modules bound $p_1$ and hence $\ell$, but they do not determine $d,\delta$. To compute the highest even component we need the brackets and the full tangency system.

\section{The even system and recovery of the entire algebra}
\label{sec:even-system}

The odd solutions restrict the possible columns of the matrix coefficient of an even field.
We now recover the even solutions from the odd ones, determine the length and jet order more precisely, and identify fields with polynomial flows.

\vspace{3ex}

For the quadric \eqref{eq:rootQ} an even field has the form
\begin{equation}
 X=(C(w)z)\partial_z+b(w)\partial_w.
 \label{ev:field}
\end{equation}
As usual, it is the real part of the corresponding holomorphic vector field that is tangent to the real quadric. In weight $2d$ we have $\deg C=d$ and $\deg b=d+1$ whenever the corresponding components are nonzero.

Let $u\in\RR^k$ and set $h=H(z,\bar z)$.
The full system for \eqref{ev:field} has the form
\begin{eqnarray}
 \Ima b(u)&=&0,\nonumber\\
 b'(u)[h]&=&2\Rea H(C(u)z,\bar z), \label{ev:E1}\\
 \Ima H((\partial_hC(u))z,\bar z)&=&0, \label{ev:E2}\\
 \partial_h^3b(u)&=&0. \label{ev:E3}
\end{eqnarray}
This is system (2.4) in Proposition 1 of \cite{B22}.
All derivatives are taken with respect to the normal variables $u$. Comparing coefficients of monomials in $z,\bar z$ gives linear differential equations with constant coefficients.

Equation \eqref{ev:E3} does not imply that $b$ has total degree at most two. It involves differentiation only in the directions $H(z,\bar z)$. For example, if $h_M$ is a rank-one matrix, the polynomial $\det(M+\varepsilon_{\rm lin}h_M)$ is affine in the scalar parameter $\varepsilon_{\rm lin}$. Thus $b(M)=\det(M)^2$ satisfies $\partial_{h_M}^3b=0$ even though its total degree is $2m$.

\vspace{3ex}

In the complexification set $h=H(z,\chi)$ and introduce an independent unknown $\widehat C$ corresponding to coefficientwise conjugation of $C$.
Equations \eqref{ev:E1}--\eqref{ev:E3} then become
\begin{eqnarray}
 \partial_hb&=&H(Cz,\chi)+H(z,\widehat C\chi), \label{ev:complex1}\\
 H((\partial_hC)z,\chi)&=&H(z,(\partial_h\widehat C)\chi), \label{ev:complex2}\\
 \partial_h^3b&=&0. \label{ev:complex3}
\end{eqnarray}
On the real form we reimpose $\widehat C=C^\#$ and $b=b^\#$, where $\#$ denotes conjugation of coefficients.

\begin{proposition}
At any nonzero frequency $\theta\in W^*$ the complexified even system has no nonzero solution of the form $(C,\widehat C,b)=(C_\theta,\widehat C_\theta,b_\theta)e^{\theta(w)}$.
\end{proposition}

\begin{proof}
The polynomial $\theta(H(z,\chi))$ is nonzero by linear independence of the components of $H$.
The third equation gives $\theta(H(z,\chi))^3b_\theta=0$, from which $b_\theta=0$. The first two now give
\[
 H(C_\theta z,\chi)+H(z,\widehat C_\theta\chi)=0,
\]
\[
 \theta(H(z,\chi))
 \bigl(H(C_\theta z,\chi)-H(z,\widehat C_\theta\chi)\bigr)=0.
\]
Cancelling the nonzero polynomial factor in the second identity shows that the two terms in the first identity have both zero sum and zero difference. Hence both vanish. Since the common left and right kernels are trivial, $C_\theta=\widehat C_\theta=0$.
\end{proof}

The fundamental principle implies that the solution space is finite-dimensional and consists of polynomials. Its simultaneous application to the two systems is noted in \cite{B22}. For a modern general formulation see \cite{AHMS2023}. Knowing that $0$ is the only frequency determines neither the maximum degree nor the dimension of the solution space in each degree.
The analysis of the even system below supplies precisely this information.

\vspace{3ex}

\subsection[The linear stabilizer]{Direct relation to the linear stabilizer}\label{sec:even-g0}

The full real Lie algebra of the linear stabilizer consists of the pairs $(C,J_b)$ satisfying
\begin{equation}
 J_bH(z,\bar z)=2\Rea H(Cz,\bar z).
 \label{ev:g0}
\end{equation}
Here $C$ is a complex matrix and $J_b$ is the real matrix of the linear normal component $b(w)=J_bw$.
Thus the first even equation is equivalent to the condition
\begin{equation}
 \boxed{(C(u),b'(u))\in g_0\quad\text{for all real }u.}
 \label{ev:g0map}
\end{equation}
The unknown function therefore takes values in the Lie algebra of the full linear stabilizer described in Section~\ref{sec:invariants-bridge}. We impose no trace condition on the tangential matrix. We use the entire component $g_0$, including phase rotation and dilation.

Choose a real basis $(C_a,J_a)$ of the space $g_0$, $1\le a\le N_0=\dim_\RR g_0$, where the $J_a$ are the matrices of the normal components of the basis fields, and write
\[
 C(u)=\sum_a f_a(u)C_a,\qquad
 J_b(u)=\sum_a f_a(u)J_a.
\]
Here $J_b=b'$. The unknown scalar functions $f_a$ take real values for real $u$.
Three groups of equations remain:
\begin{eqnarray}
 (\partial_{h_1}J_b)h_2&=&(\partial_{h_2}J_b)h_1
       \quad(h_1,h_2\in W), \label{ev:closed}\\
 \Ima H((\partial_hC)z,\bar z)&=&0, \label{ev:F2}\\
 (\partial_h^2J_b)h&=&0,\qquad h=H(z,\bar z). \label{ev:F3}
\end{eqnarray}
The first group is the integrability condition for $J_b$ to be the differential of a map.
When this condition holds,
\begin{equation}
 b(w)=b_0+\int_0^1J_b(\vartheta w)w\,d\vartheta.
 \label{ev:integral}
\end{equation}
If $J_{b,d}$ is the homogeneous component of degree $d$, then
\begin{equation}
 \boxed{b_{d+1}(w)=\frac{J_{b,d}(w)w}{d+1}.}
 \label{ev:radial}
\end{equation}
Differentiation using \eqref{ev:closed} verifies both formulas. The constant $b_0\in\RR^k$ accounts for the normal translations of weight $-2$.

The system \eqref{ev:closed}--\eqref{ev:F3} for the functions $f_a$ again has constant coefficients and involves only first and second derivatives. Using the previously computed $g_0$ thus reduces the number of unknowns.

\vspace{3ex}

Let $\mathcal A_d$ be the space of homogeneous parameters $a(w)$ of degree $d$ satisfying the \emph{full} odd system, and set
\[
 \mu_2(d)=\dim_\CC\mathcal A_d,\qquad
 \mathcal A=\bigoplus_{d\ge0}\mathcal A_d,\qquad
 p_2=\max\{d:\mathcal A_d\ne0\}.
\]
The constants give $\mathcal A_0=V$. The maximum $p_2$ refers to the full odd system. The corresponding maximum for the auxiliary system is $p_1$.

\begin{proposition}\label{ev:columns}
For every even tangent vector field, each column of $C(w)$ belongs to $\mathcal A$. In particular,
\[
 \deg C\le p_2,\qquad \deg b\le p_2+1,\qquad
 \dim_\RR g_{2d}\le2n \mu_2(d)\quad(d\ge0).
\]
\end{proposition}

\begin{proof}
For $c\in V$ the field of negative weight
\[
 X_c^-=c\partial_z+2iH(z,\bar c)\partial_w
\]
is tangent to the quadric. The parameter of the odd field $[X_c^-,X]$, that is, its tangential component at $z=0$, is equal to $C(w)c$.
This proves the first statement. From \eqref{ev:E1} we obtain a bound on the degree of $b$.
If $C=0$, then $b'$ vanishes on all the directions $H(z,\chi)$, which span $W$. So $b$ is constant.
A homogeneous field of nonnegative weight cannot have a nonzero constant normal component.
Hence the map $X\mapsto C$ is injective in each nonnegative weight, giving the dimension bound.
\end{proof}

Appendix~\ref{app:even-columns} also gives a direct proof by differentiation that the columns of $C$ satisfy both odd equations.

\vspace{3ex}

Choose a basis $a^{(1)},\ldots,a^{(\mu_2(d))}$ of $\mathcal A_d$.
We seek each column of $C_d$ as a linear combination of these basis elements.
This gives $n \mu_2(d)$ complex or, equivalently, $2n \mu_2(d)$ real unknown coefficients. The following conditions are then checked.

\begin{enumerate}
\item For each real $u$ the expression
\[
 H(C_d(u)z,\bar z)+H(z,\overline{C_d(u)z})
\]
must have the form $J_{b,d}(u)H(z,\bar z)$.
If $J_{b,d}$ exists, it is unique.
This is precisely the condition that $(C_d,J_{b,d})$ belong to $g_0$.

\item The matrix $J_{b,d}$ must satisfy
\[
 (\partial_{h_1}J_{b,d})h_2=(\partial_{h_2}J_{b,d})h_1
       \quad(h_1,h_2\in W).
\]
We then set $b_{d+1}=J_{b,d}(w)w/(d+1)$.

\item Finally, we require the second even equation
\[
 \Ima H((\partial_{H(z,\bar z)}C_d)z,\bar z)=0.
\]
\end{enumerate}

\begin{theorem}\label{ev:reconstruction}
These three conditions are necessary and sufficient for recovering all fields in $g_{2d}$. Once a basis of odd solutions has been chosen, they form a finite real linear system.
\end{theorem}

\begin{proof}
Necessity follows from the preceding proposition and the even equations.
The first two conditions ensure \eqref{ev:E1}. The third is \eqref{ev:E2}. Differentiating \eqref{ev:complex1} twice in the direction $h$ and using the directional derivative of \eqref{ev:complex2} in the same direction, we obtain
\[
 \partial_h^3b=2H((\partial_h^2C)z,\chi).
\]
Each column of $C$ already satisfies the auxiliary odd equation $H(\partial_h^2a,\chi)=0$. Therefore, the right side is zero, and the third even equation holds automatically.
\end{proof}

Once we have solved the full odd system, there is no need to solve a third-order system again. Only compatibility conditions of orders zero and one remain.

\vspace{3ex}

For the hyperquadric in $\CC^2$ given by the equation $\Ima w=|z|^2$, take $C(w)=iw$, $b=0$.
The column $a(w)=iw$ is an admissible odd parameter. The first equation holds with $\Gamma^\#(\chi,\chi)=2\chi^2$, and the second derivatives of $a$ vanish.
The first even equation also holds for real $u$.
However,
\[
 \Ima H((\partial_{|z|^2}C)z,\bar z)=|z|^4\ne0.
\]
Thus the field $iwz\partial_z$ is not tangent to the quadric.
Even when each column is an admissible odd parameter, the columns need not combine to give an even field.

\vspace{3ex}

If $p_2\ge1$, the highest odd weight is $2p_2-1$.
Transitivity of the graded Lie algebra gives
\[
 \ell\in\{2p_2-1,\,2p_2\}.
\]
Set $\mu_3(d)=\dim_\RR g_{2d}$.
Solving the even system in the single degree $d=p_2$ distinguishes the two possibilities.
\begin{center}
\begin{tabular}{|c|c|c|c|}
\hline
Condition&$\ell$&Jet order $q$&Field degree $D$\\\hline
$\mu_3(p_2)=0$&$2p_2-1$&$p_2$&$p_2+1$\\\hline
$\mu_3(p_2)>0$&$2p_2$&$p_2+1$&$p_2+1$\\\hline
\end{tabular}
\end{center}
The entries in the last two columns follow from \eqref{cb:exact-jet} and \eqref{cb:exact-D}, proved in Proposition~\ref{cb:degree-and-jets} below.
The order $q$ refers to the real positive group.
The full odd system already determines the maximum ordinary degree $D$ of the field coefficients. The even system resolves the remaining ambiguity in the length and jet order.
If $p_2=0$, the positive part vanishes.

For the dimension of the entire algebra we obtain
\begin{equation}
 \dim_\RR g=k+2\sum_{d\ge0}\mu_2(d)+\sum_{d\ge0}\mu_3(d).
 \label{ev:dimension}
\end{equation}
The factor of two accounts for the complex parameters of odd fields.
The dimensions $\mu_3(d)$ of the even components are already real dimensions.

The dimensions of the odd components alone do not determine those of the even components.
For example, consider two quadrics of type $(4,2)$. Take $H_1=I_4$ in both cases and choose $H_2$ diagonal with spectrum $(0,1,2,3)$ in the first case and $(0,0,1,2)$ in the second.
In both cases the only odd weight that occurs is $-1$.
Indeed, let $\sigma_i$ be the eigenvalues of $H_2$. For a linear component $a_i=a_{i1}w_1+a_{i2}w_2$ the first odd equation gives
\[
 (\sigma_i-\sigma_j)
 (a_{i1}+\sigma_ja_{i2})=0.
\]
For each $i$ there are two distinct values $\sigma_j\ne\sigma_i$. Hence $a_{i1}=a_{i2}=0$, and transitivity rules out all higher weights.
On the other hand, the dimension
\[
 \dim_\RR g_0=1+\sum_{\sigma}m_{\sigma}^2
\]
takes the values $5$ and $7$, respectively.
To verify this formula, use the first stabilizer equation to express the Hermitian part of $C$ in terms of $I,H_2$.
The second equation forces the skew-Hermitian part to be block diagonal with respect to the eigenspace decomposition. The polynomial of degree at most two arising from the diagonal entries vanishes at three or more distinct values of $\sigma$ and hence vanishes identically. This leaves an overall dilation and arbitrary skew-Hermitian blocks of sizes $m_\sigma\times m_\sigma$.

\vspace{3ex}

The even fields form a Lie subalgebra, and the bracket of an even field with an odd field is odd. With the convention $[X,Y]=Y'X-X'Y$, evaluation at $z=0$ gives
\begin{equation}
 \boxed{a_{[X,Y_a]}=a'(w)b(w)-C(w)a(w).}
 \label{ev:action}
\end{equation}
This defines a complex-linear operator on the finite-dimensional space $\mathcal A$. A field of weight $2d_1$ maps $\mathcal A_d$ into $\mathcal A_{d+d_1}$.

This representation of the real Lie algebra of even fields of nonnegative weight is faithful.
Indeed, if the operator \eqref{ev:action} vanishes, applying it to constants $a=c$ gives $Cc=0$ and hence $C=0$.
Then $b'=0$, and the nonnegative weight condition rules out a nonzero constant normal component.
Thus the even fields act by explicit linear operators on the polynomial space obtained by solving the odd system.

\vspace{3ex}

The flow of an even field has the form
\[
 (z,w)\longmapsto
       (A_{{\rm fl},\varepsilon}(w)z,\psi_\varepsilon(w)).
\]
We first solve the autonomous equation $\dot w=b(w)$ and then the linear equation $\dot z=C(w(\varepsilon))z$.
The map $X\mapsto b(w)\partial_w$ preserves Lie brackets.
Its kernel consists of fields that leave all normal coordinates fixed.

For example, the field $wz\partial_z+w^2\partial_w$ on the hyperquadric has the fractional linear flow
\[
 (z,w)\longmapsto\left(\frac{z}{1-\varepsilon w},\frac{w}{1-\varepsilon w}\right).
\]
Thus the normal component $b$ plays an essential role in the analysis of denominators.

\begin{theorem}\label{ev:polynomial-flow}
Let $X=C(w)z\partial_z$ be a positive even field with $b=0$. We allow sums of components of positive even weights. Then
\[
 C(w)^{p_2+1}=0,\qquad
 \exp(\varepsilon X):(z,w)\longmapsto(\exp(\varepsilon C(w))z,w).
\]
The matrix exponential is a finite sum, and this polynomial automorphism has degree at most $p_2+1$.
If $C$ is homogeneous of degree $d_1>0$, then $C^j=0$ whenever $jd_1>p_2$.
\end{theorem}

\begin{proof}
For $b=0$, the operator \eqref{ev:action} is equal to $a\mapsto-Ca$.
Iterating this operator on constants shows that every column of $C^j$ belongs to $\mathcal A$ and has degree at most $p_2$.
Since $C$ has no constant term, every nonzero term of $C^j$ has degree at least $j$. For $j=p_2+1$ these two degree bounds are incompatible unless the matrix vanishes.
Each entry of the finite sum $\exp(\varepsilon C)$ has degree at most $p_2$, and multiplication by $z$ adds one to the degree. Replacing $\varepsilon$ by $-\varepsilon$ gives the inverse transformation.
In the homogeneous case the degree of $C^j$ is $jd_1$ whenever this matrix is nonzero.
\end{proof}

The same bound holds for the subgroup generated by these fields. The positive Lie algebra is nilpotent, so the finite commutator formula expresses a product of exponentials as the exponential of another field with $b=0$.
Thus $p_2+1$ is a uniform bound on the Cremona degree of this subgroup, considerably more specific than the general bound in terms of the number of coordinates.

\vspace{3ex}

Recall the sets $\Sigma_j$ of normal increments and the number $s$ introduced in the subsection~\ref{sec:notation} and in Section~\ref{sec:segre-bridge}.
The third even equation gives the bound
\begin{equation}
 \boxed{\deg b\le2s.}
 \label{ev:b-bound}
\end{equation}
Indeed, the restriction of the homogeneous polynomial $b_d$ to $\sum_{j=1}^s\kappa_jH(z^{(j)},\chi^{(j)})$ has degree at most two in each $\kappa_j$. For $d>2s$ the restriction vanishes. Density of the sums then gives $b_d=0$.
Combining this with the bound from the odd system gives $\deg b\le\min\{p_2+1,2s\}$.

Thus a homogeneous field with $b\ne0$ has weight at most $4s-2$.
Nonzero fields with $b=0$ require separate consideration.

\vspace{3ex}

Consider
\[
 \mathcal N_H=\{c:H(c,\bar c)=0\}.
\]
This is the set of common isotropic vectors. It must be distinguished from the common kernel of the matrices. The condition $\mathcal N_H=\{0\}$ is stronger than the original nondegeneracy assumption.
This holds, for example, if the real pencil contains a definite form.

\begin{theorem}\label{ev:null-cone}
If $\mathcal N_H=\{0\}$, every positive even field is determined by its normal component $b$. Moreover,
\begin{equation}
 \boxed{\ell\le\min\{2\nu-2,\;4s-1\}.}
 \label{ev:improvement}
\end{equation}
Here $\nu$ is the least number of steps for which the Segre map $v^\nu$ has generic rank $N=n+k$. We use the normalization of $v^1(\omega^1)=(\omega^1,0)$ fixed in Section~\ref{sec:segre-bridge}. If $\nu=2s+1$, we obtain $\ell\le2\nu-3$.
\end{theorem}

\begin{proof}
Suppose that $b=0$. By Theorem~\ref{ev:polynomial-flow}, $C(w)$ is nilpotent.
For real $u$, the first even equation says that $C(u)$ is skew-adjoint with respect to each form $H_a$.
Suppose that $C(u_0)\ne0$ for some real $u_0$.
Let $N_{\rm nil}\ge2$ be the least integer for which $C(u_0)^{N_{\rm nil}}=0$, and choose a vector $c_0$ such that $c_1=C(u_0)^{N_{\rm nil}-1}c_0\ne0$. Then for each component of the form
\[
 H_a(c_1,\bar c_1)
 =(-1)^{N_{\rm nil}-1}
 H_a(c_0,\overline{C(u_0)^{2N_{\rm nil}-2}c_0})=0.
\]
This gives a nonzero common isotropic vector, contrary to the hypothesis.
Thus $C(u)=0$ for every real $u$, so $C\equiv0$.

Every nonzero homogeneous field of positive even weight therefore has $b\ne0$, so its weight is at most $4s-2$ by \eqref{ev:b-bound}.
The odd weights are at most $2p_2-1\le4s-1$.
Combine this with the bound $\ell\le2\nu-2$ proved in \eqref{eq:sg-degree-bound} and the relation $\nu\in\{2s,2s+1\}$ from \eqref{eq:sg-two-indices}.
\end{proof}

In individual examples the earlier bounds may improve on \eqref{ev:improvement}. We make no claim that this conditional bound is sharp.

We also have a necessary condition for the existence of a field of highest even weight with $b=0$.
For a positive homogeneous field $X\in g_{2p_2}$ with $b=0$ we have $C^2=0$.
For real $u$ we have
\[
 H(C(u)c_1,\overline{C(u)c_2})
 =-H(c_1,\overline{C(u)^2c_2})=0.
\]
Thus the image of $C(u)$ is a common totally isotropic subspace for all the forms. We have thus obtained an invariant geometric condition necessary for the highest even weight to be realized by a field with zero normal component.

\vspace{3ex}

For the quadric of type $(4,4)$ introduced in Section~\ref{sec:invariants-bridge} the forms have the bilinear expressions
\[
 H_1=z_1\chi_2+z_2\chi_1,\quad
 H_2=i(z_1\chi_2-z_2\chi_1),\quad H_3=z_2\chi_2,
\]
\[
 H_4=z_1\chi_4+z_4\chi_1+z_2\chi_3+z_3\chi_2
\]
For this quadric we have $s=1$ and $\nu=3$.
Define $w_\pm=w_1\pm iw_2$ and $L_Q(w,z)=2w_3z_1-w_-z_2$.
The field of highest weight from \cite{B26}
\begin{equation}
 X_4=iw_+L_Q\,\partial_{z_3}-2iw_3L_Q\,\partial_{z_4}
 \label{ev:Q44}
\end{equation}
has weight four and satisfies $b=0$.

Tangency can be checked directly. On the complexification $w-\tau=2iH(z,\chi)$ the functions
\[
 L_Q(w,z)=2w_3z_1-w_-z_2,\qquad
 U_Q(w,\chi)=w_+\chi_2-2w_3\chi_1
\]
remain unchanged when $w$ is replaced by $\tau$.
Let $f_4$ be the tangential component of \eqref{ev:Q44}. The variations of the first three forms vanish. For the fourth form the contributions from the field and its conjugate are $iL_QU_Q$ and $-iL_QU_Q$, respectively. Their sum is zero.
The only possibly nonzero block of $C$ is the lower left one, so $C^2=0$ and the image lies in the common isotropic subspace $\Span\{e_3,e_4\}$.
This example attains $\ell=4s=4$ and shows why the equation for $b$ alone does not suffice.

\vspace{3ex}

Reconstructing the even components distinguishes between the two consecutive lengths $2p_2-1$ and $2p_2$. This takes us from linear PDEs to the graded Lie algebra. To determine $d,\delta$ we must now pass from vector fields to finite transformations.

\section{From vector fields to jets and rational transformations}

Set $N=n+k$ and write $Z=(z,w)$ for the combined coordinate vector.
The tangential and normal coordinates have weights $1$ and $2$, respectively. Let $g$ denote the real algebra of infinitesimal automorphisms of a nondegenerate quadric, $\ell$ its highest weight, and $D$ the maximum ordinary degree of the coefficients of its fields.
The group $G_{+}$ is generated by the flows of fields of positive weight.
In this section $d$ denotes the maximum degree of its rational transformations after reduction to a common denominator and cancellation of common factors.
This degree should be distinguished from the degrees $p_1$ and $p_2$ of polynomial solutions of the corresponding systems.

\vspace{3ex}

\begin{proposition}
\label{cb:degree-and-jets}
For a nondegenerate quadric we have
\begin{equation}
\label{cb:exact-D}
D=\left\lceil{\ell\over2}\right\rceil+1.
\end{equation}
If $G_{+}$ is nontrivial, the least order of an ordinary jet at the origin that uniquely determines each group element is
\begin{equation}
\label{cb:exact-jet}
q=\left\lfloor{\ell\over2}\right\rfloor+1.
\end{equation}
\end{proposition}

\begin{proof}
A field of weight $2d$ has the form $C(w)z\,\partial_z+b(w)\,\partial_w$.
Each nonzero term has ordinary degree $d+1$.
A field of weight $2d-1$ has the form
\[
\bigl(a(w)+\Gamma(w)(z,z)\bigr)\partial_z+
2iH(z,a^\#(w))\partial_w,
\qquad \deg a=d.
\]
In $a^\#$ only the coefficients are conjugated.
The first term has ordinary degree $d$, and the remaining terms, when nonzero, have ordinary degree $d+1$.
A nonzero odd field necessarily has $a\ne0$. Indeed, if $a=0$, the first odd equation gives $H(\Gamma(w)(z,z),\chi)=0$, so $\Gamma=0$ by nondegeneracy.
If $a\ne0$, then $H(z,a^\#(w))$ is also nonzero.
That proves \eqref{cb:exact-D}.

The same argument shows that the $q$-jet of a nonzero field of positive weight cannot vanish. Components of different weights cannot cancel in this test, since weighted dilations preserve the ideal generated by monomials of ordinary degree greater than $q$.

To pass to the group, consider substitution on polynomials in $Z$, discarding terms of ordinary degree greater than $q$.
In the monomial basis ordered by weight, a vector field with only positive weight components acts by a strictly triangular matrix. The exponential of this matrix and the logarithm of the resulting unipotent matrix are therefore finite sums. Since the positive Lie algebra is nilpotent, the product of exponentials is itself an exponential, with exponent given by a finite sum of iterated commutators. Thus if an element of $G_{+}$ has the identity jet, the logarithm of its jet vanishes. The corresponding field has zero jet and hence vanishes by injectivity of the jet map on fields. The group element is therefore the identity.

A nonzero field of highest weight vanishes to order exactly $q$. Its flow has the identity $(q-1)$-jet but is nontrivial for every sufficiently small nonzero time.
Thus no smaller jet order suffices.
\end{proof}

In particular, when $\ell$ is odd, $q$ and $D$ differ by one. On complexifying the algebra, the coefficients $a$ and $a^\#$ become independent. Thus the
\emph{complex holomorphic} jet representation is faithful at order $D$ without any further argument. In the proof of \eqref{cb:exact-jet} we regard the jet matrices as real matrices.

\vspace{3ex}

\begin{lemma}
\label{cb:quasitranslation}
Let $\mathcal L$ be a finite-dimensional graded algebra of polynomial vector fields in coordinates of weights $1$ and $2$. Suppose its highest weight is $\ell$ and it contains all constant fields $\partial_{Z_i}$ and the ordinary Euler field $E=\sum_i Z_i\partial_{Z_i}$.
If
\[
X=v_X(Z)\partial_Z\in
\bigoplus_{j>(\ell+2)/2}\mathcal L_j,
\]
then
\begin{equation}
\label{cb:flow}
v_X'(Z)v_X(Z)=0,\qquad
\Phi_{\varepsilon}(Z)=Z+\varepsilon v_X(Z).
\end{equation}
The transformation $\Phi_{\varepsilon}$ is polynomial with inverse $\Phi_{-\varepsilon}$.
Any two fields $v_X\partial_Z$, $v_Y\partial_Z$ in this sum satisfy $v_X'v_Y=v_Y'v_X=0$. Denote their flows at time $\varepsilon=1$ by $\Phi_X,\Phi_Y$. Then $\Phi_X\circ\Phi_Y=Z+v_X+v_Y$.
\end{lemma}

\begin{proof}
Define $J_X=v_X'$. Weight considerations give $[X,[X,\partial_{Z_i}]]=0$ and $[X,[X,E]]=0$.
Indeed, each term has weight greater than $\ell$ even after subtracting the weight of a coordinate, which is at most two.
Expanding the first double bracket gives
\[
v_X''(v_X,e_i)=J_X^2e_i.
\]
Multiplying these equations by $Z_i$ and adding, we obtain $v_X''(v_X,Z)=J_X^2Z$. The second double bracket now gives
\[
0=-v_X''(v_X,Z)-J_Xv_X+J_X^2Z=-J_Xv_X.
\]
Thus $X^2Z_i=0$ for every coordinate. The flow series terminates after the term linear in the time parameter, giving \eqref{cb:flow}. Invertibility also follows from the group property of the flow.

Any two fields in this sum commute for weight reasons.
Polarizing $v_X'v_X=0$ gives $v_X'v_Y+v_Y'v_X=0$, while commutativity gives $v_X'v_Y-v_Y'v_X=0$.
The two products therefore vanish separately, proving the composition formula.
\end{proof}

For a quadric the hypotheses of the lemma hold in $\mathcal L=g\otimes_{\RR}\CC$, the complexification of $g$.
The negative components supply all constant fields.
The ordinary Euler field is a complex linear combination of the weighted Euler field $z\partial_z+2w\partial_w$ and the phase rotation field $iz\partial_z$.

\begin{corollary}
\label{cb:lower-degree}
If $\ell>2$, the flow of every nonzero real field in $g_\ell$ is polynomial of degree exactly $D$ at each nonzero time. Therefore,
\[
d\ge D\quad(\ell>2),\qquad
D\le\max(d,2)\quad\hbox{for any nondegenerate quadric}.
\]
\end{corollary}

\begin{proof}
For $\ell>2$, Lemma~\ref{cb:quasitranslation} applies to $g_\ell$. The proof of \eqref{cb:exact-D} shows that every nonzero real field in this component has degree $D$.
If $\ell\le2$, then $D\le2$.
\end{proof}

\vspace{3ex}

The following formula was established in \cite[Proposition~2.1, formula~(2.2)]{IK2012}.
For a local transformation $F$ preserving the Lie algebra, let $J_F(Z)$ denote the matrix whose columns are the coefficients of the pullbacks of the constant coordinate fields, and $E_F(Z)$ the coefficient vector of the pullback of $E$.
Then
\begin{equation}
\label{cb:Kaup}
J_F=(F')^{-1},\qquad E_F=(F')^{-1}F,\qquad
F=J_F^{-1}E_F .
\end{equation}
Here we use the general formula in that paper and its applicability to quadrics. We do not rely on the earlier special claims concerning degree two.

For $X\in g_{+}\otimes\CC$ the pullbacks in \eqref{cb:Kaup} are given by the finite sum
\begin{equation}
\label{cb:finite-commutators}
Y\longmapsto
Y+[X,Y]+{1\over2!}[X,[X,Y]]+\cdots .
\end{equation}
All terms of order greater than $\ell+2$ vanish, since each bracket raises the weight by at least one and the lowest initial weight is $-2$.
For fields $X=v_X\partial_Z$ and $Y=v_Y\partial_Z$ we use the convention $[X,Y]=(v_Y'v_X-v_X'v_Y)\partial_Z$. The displayed sum gives the pullback of the second field by the time-one flow of $X$.
To recover $F$ we therefore need only compute Lie brackets, a determinant, and an adjugate matrix. No integration of the nonlinear flow equations is required.

\begin{proposition}
\label{cb:Cramer}
If the coefficients of all the fields have degree at most $D$, then
\begin{equation}
\label{cb:ND}
d\le ND.
\end{equation}
\end{proposition}

\begin{proof}
The columns of $J_F$ and the vector $E_F$ are coefficient vectors of fields in $g\otimes\CC$. By Cramer's rule
\[
F={\op{adj}(J_F)E_F\over\det J_F}.
\]
The denominator and each numerator have degree at most $ND$, and cancelling a common factor cannot increase the degree.
\end{proof}

\vspace{3ex}

The triangular jet matrices described above have ones on the diagonal.
Writing their action in terms of real and imaginary parts gives real unipotent matrices.
We denote such a jet matrix by $J_{\rm jet}$.
Within the group of these triangular matrices the condition
\[
\log J_{\rm jet}\in j^q_0g_{+}
\]
is polynomial, since the logarithm is a finite sum and the right-hand side is a real linear space.
Exponentiation gives the inverse polynomial parametrization.
Thus $G_{+}$ has the structure of a real unipotent algebraic group.
The ordinary first jet of a group element may nevertheless have the form
\[
\left(\begin{array}{cc}I_n&L_{\rm jet}\\0&I_k\end{array}\right),
\]
with a nonzero off-diagonal block.
The general theory of algebraic jet representations of the stabilizer is contained in \cite[Theorem~2.1.14]{BER1999}.

For the complexified group we can use $D$-jets.
Formulas \eqref{cb:finite-commutators} and \eqref{cb:Kaup} give its rational action. Replacing $X$ by $-X$ gives the inverse.
This defines an algebraic homomorphism into the Cremona group. Its image is closed and has uniformly bounded degree by \cite[Lemma~2.19]{BF2013}.

For an arbitrary subgroup of the Cremona group the relevant assertion is the following. If the degrees of \emph{all} its elements are uniformly bounded, its closure is an algebraic subgroup.
Indeed, the transformations of degree $\le d$ form a closed set, the closure of a subgroup is a subgroup, and every closed subgroup of bounded degree is algebraic \cite[Corollaries~2.8, 2.18]{BF2013}.
The application of this statement to CR geometry is described in \cite{B24}. Bounding the degrees of the chosen generators does not suffice. The transformation $(Z_1,Z_2)\mapsto(Z_2,Z_2^2-Z_1)$ has degree two, but the degrees of its positive iterates grow exponentially, with degree $2^j$ for the $j$-th iterate.

\vspace{3ex}

The grading and jets give a finite-dimensional algebraic description of $G_+$, and Cramer's rule bounds its Cremona degree. The exact value of $\delta$, however, depends on the common denominators and the factors that cancel. Therefore, the length or profile alone is not sufficient to classify complete types.

\section{Invariants of the action on a fixed quadric}
\label{sec:actual-action-invariants}

Invariants of the action on the coefficients of $H$ allow us to compare different quadrics.
A different problem is to find functions on the ambient space of a fixed quadric that are invariant under its automorphisms. A holomorphic rational function $I$ is invariant under the connected group generated by the fields $X$ if and only if $X(I)=0$ for every generating field.
We first determine the invariants of a normal subgroup and then study the induced action on these invariants.

For the extended matrix quadric we use coordinates $x,y\in\CC^m$, $M\in\op{Mat}_m(\CC)$, $w_0\in\CC$, with $m\ge2$. Its equations are
\[
 M-M^{\dagger}=2ixx^{\dagger},\qquad
 w_0-\overline{w_0}=2i(x^{\dagger}y+y^{\dagger}x).
\]
The symbol $\dagger$ denotes the conjugate transpose. Define $\Delta=\det M$.
As shown in the subsection~\ref{app:matrix-proof} of Appendix A, the positive group $G_{+}$ contains a normal abelian subgroup $G_{\rm vert}$ of vertical translations
\[
 (x,M,y,w_0)\longmapsto(x,M,y+F_{\rm v}(x,M),w_0+G_{\rm v}(x,M)).
\]
To compute its invariants we need only the following vector fields in its Lie algebra.
\begin{eqnarray*}
 X_{\rm top}&=&(\Delta \adj(M)x)\cdot\partial_y+\Delta^2\partial_{w_0},\\
 Z_c&=&\bigl[\Delta \adj(M)c+2i\adj(M)x(c^{\dagger}\adj(M)x)\bigr]\cdot\partial_y
             +2i\Delta(c^{\dagger}\adj(M)x)\partial_{w_0},
 \qquad c\in\CC^m.
\end{eqnarray*}
These are the even field of highest weight and the corresponding odd fields of highest odd weight.
These formulas follow from the full tangency system. We also use them to compute the degree in Section~\ref{sec:collected}.
Here and below a dot denotes summation over the corresponding coordinates.

\begin{proposition}\label{prop:vertical-invariants}
For the field of holomorphic rational functions $\mathcal K_{\rm rat}=\CC(x,y,M,w_0)$ we have
\[
 \mathcal K_{\rm rat}^{G_{\rm vert}}=\CC(x,M),\qquad
 \CC[x,y,M,w_0]^{G_{\rm vert}}=\CC[x,M].
\]
\end{proposition}

\begin{proof}
Since $G_{\rm vert}$ fixes $x,M$, both inclusions from right to left are immediate.
Assume that $I$ is invariant. Since $Z_c(I)=Z_{ic}(I)=0$, we obtain
\[
 (Z_c-iZ_{ic})(I)=2\Delta(\adj(M)c)\cdot\partial_y I=0.
\]
On the open set $\Delta\ne0$, the matrix $\Delta \adj(M)$ is invertible.
Thus all partial derivatives of $I$ with respect to the components of $y$ vanish.
Now $X_{\rm top}(I)=0$ gives $\Delta^2\partial_{w_0} I=0$, so $\partial_{w_0} I=0$. For rational functions over a field of characteristic zero this implies $I\in\CC(x,M)$.
Intersecting with the ring $\CC[x,y,M,w_0]$ gives the assertion for polynomials.
\end{proof}

For the remaining part of $G_{+}$ we use fields depending on $\beta\in\CC^m$ and a Hermitian matrix $K_{\rm b}=K_{\rm b}^{\dagger}$. The subscript ${\rm b}$ refers to the action on the base.
These fields have the form
\begin{eqnarray*}
 X_{\beta}&=&(M\beta+2i(\beta^{\dagger}x) x)\cdot\partial_x
       +(2ix\beta^{\dagger}M)\cdot\partial_M\\
    &&+ (w_0 \beta+4i(\beta^{\dagger}x) y)\cdot\partial_y
       +2i((\beta^{\dagger}x)w_0+\beta^{\dagger}My)\partial_{w_0},\\
 Y_{K_{\rm b}}&=&(MK_{\rm b}x)\cdot\partial_x+(MK_{\rm b}M)\cdot\partial_M\\
    &&+\bigl[w_0 K_{\rm b}x-K_{\rm b}My+2\op{tr}(MK_{\rm b})y\bigr]\cdot\partial_y
       +2\op{tr}(MK_{\rm b})w_0\partial_{w_0}.
\end{eqnarray*}
For the matrix coordinate $M$ the dot denotes the contraction $U_M\cdot\partial_M=\sum_{i,j}(U_M)_{ij}\partial_{M_{ij}}$.

\begin{proposition}\label{prop:full-positive-invariants}
The full positive group of this family admits no nonconstant holomorphic rational first integrals.
\[
 \mathcal K_{\rm rat}^{G_{+}}=\CC.
\]
In particular, all of its holomorphic polynomial invariants are constant.
\end{proposition}

\begin{proof}
By the preceding proposition every invariant $I$ belongs to $\CC(x,M)$.
The explicit formula gives
\[
 X_{\beta}-iX_{i\beta}=2(M\beta)\cdot\partial_x+2w_0 \beta\cdot\partial_y.
\]
The second term annihilates $I(x,M)$. When $\det M\ne0$, the vectors $M\beta$ range over $\CC^m$, so $\partial_xI=0$.
Thus $I=I(M)$, and the conditions $Y_{K_{\rm b}}(I)=0$ become
\[
 \partial_{MK_{\rm b}M}I(M)=0\qquad(K_{\rm b}=K_{\rm b}^{\dagger}).
\]
The Hermitian matrices span the full matrix space over the complex numbers.
For invertible $M$ the map $K_{\rm b}\mapsto MK_{\rm b}M$ is itself invertible.
Thus all derivatives of $I$ with respect to the entries of $M$ vanish and the rational function $I$ is constant.
\end{proof}

In this proof we took complex linear combinations of vector fields depending on real parameters. This is legitimate for
\emph{holomorphic} first integrals. It does not imply that the real orbits of $G_{+}$ are open in the ambient complex space.
Even when the full field of invariants consists only of constants, this intermediate step is useful. The invariants of the normal subgroup $G_{\rm vert}$ give explicit coordinates $(x,M)$ in which the remaining action can be studied separately.

\vspace{3ex}

Let $(A,B)$ be a linear automorphism of the fixed quadric, so that $H(Az,\overline A\chi)=BH(z,\chi)$.
Its action on the odd parameters is given by
\[
 a_d(w)\longmapsto A a_d(B^{-1}w).
\]
This action preserves the solution space of the full linear system.
We may thus decompose this space into known invariant subspaces and solve the corresponding blocks separately.
For example, for diagonal symmetries, it suffices to group monomial columns by their weights. This reduction requires only elementary linear algebra. No general results from representation theory are needed.
An individual solution $a_d$ need not be fixed. Restricting to invariant coefficients would discard some fields.

\section{Maximum length and the degree of solutions of PDEs}
\label{app:sharp-length}

The geometry of the normal image and the auxiliary odd system give a sharp universal bound. The grading and explicit fields show that the bound is attained. The preliminary bound used only the generic rank of $B_\chi$. We now use the minimum rank of a positive semidefinite preimage of a normal vector. As before, $s$ denotes the least number of normal increments whose sums are Zariski dense in the normal space. In this proof we write $\rho=s$ and $m=\lfloor\sqrt{k}\rfloor$.

\begin{theorem}[Sharp universal bound]\label{thm:sharp-global-length}
Take the maxima over all nondegenerate CR quadrics of codimension $k$ and arbitrary CR dimension. Set
\[
 P(1)=1,\qquad P(k)=\lfloor\sqrt{k}\rfloor+\lfloor\sqrt{k-1}\rfloor-1\quad(k\ge2).
\]
Then
\[
 L(k)=\max_Q\ell(Q)=2P(k),\qquad
 \max_Q p_1(Q)=\max_Q p_2(Q)=P(k).
\]
For each $k$ there is a quadric on which all three maxima are attained simultaneously.
\end{theorem}

\begin{lemma}[Spaces of matrices of rank at most one]\label{sharp:rank-one-space}
Let $S\subset\Mat_{p\times q}(\CC)$ be a linear subspace consisting of matrices of rank at most one. Then at least one of the following inclusions holds.
\[
 S\subset u\otimes(\CC^q)^*\quad\hbox{for }u\ne0,\qquad
 S\subset\CC^p\otimes v\quad\hbox{for }v\ne0,
\]
where $u$ is a fixed column and $v$ a fixed row.
\end{lemma}
\begin{proof}
For $S=0$, the statement is obvious. The sum of the two matrices $u_1v_1,u_2v_2$ has rank two if the columns $u_1,u_2$ are linearly independent and so are the rows $v_1,v_2$. Thus if two nonzero elements of $S$ have independent column factors, their row factors are proportional. The row factor of any third nonzero element must be proportional to the same row. Otherwise its column factor would be proportional to each of two independent columns. If there is no such pair, all nonzero columns are proportional. This gives one of the two alternatives stated above.
\end{proof}

\noindent\textbf{Proof of Theorem~\ref{thm:sharp-global-length}.}

\par\medskip\noindent\textit{Odd weights and matrices of low rank.}\par
In the complexification we write $H(x,\chi)$, treating $x\in V$ and $\chi\in\bar V$ as independent variables. We denote differentiation in the normal variable in the direction $h\in W_{\CC}$ by $D_h$. By \cite[Proposition~1, Lemma~4]{B22} an odd field is determined by its coefficient $a:W_{\CC}\to V$.
A nonzero homogeneous solution of the full odd system with $\deg a=p$ corresponds to a field of weight $2p-1$.
Conjugating the second equation in (2.3) of \cite{B22} on the real diagonal and then complexifying gives
\begin{equation}
 H(D_h^2 a(w),\chi)=0,\qquad h=H(x,\chi).
 \label{sharp:eq:odd}
\end{equation}
In particular,
\begin{equation}
 D_h^3a(w)=0 \quad \hbox{for all }h=H(x,\chi).
 \label{sharp:eq:cubic}
\end{equation}
Indeed, replace $\chi$ with $\chi+t\eta$ in (\ref{sharp:eq:odd}) and define $h'=H(x,\eta)$. The coefficient of $t$ is $H(D_h^2a,\eta)+2H(D_hD_{h'}a,\chi)$. Applying $D_h$ eliminates the second term by (\ref{sharp:eq:odd}). Then $H(D_h^3a,\eta)=0$ holds for all $\eta$, which proves (\ref{sharp:eq:cubic}).

Set $\Sigma_j=\overline{\{h_1+\cdots+h_j:\ h_i=H(x_i,\chi_i)\}}$, where the bar denotes Zariski closure in $W_{\CC}$, and put $\Sigma_0=\{0\}$.
Let $\rho$ be the least $j$ such that $\Sigma_j=W_{\CC}$.
The polynomial $a(\sum t_i h_i)$ has degree at most two in each $t_i$.
Thus a homogeneous solution $a$ of degree $p>2j$ vanishes on $\Sigma_j$.
In particular, $p\le2\rho$. If $p\le p_*$ for every solution of the auxiliary system, then $g_{2p_*+1}=0$. Since $g_{-1}$ generates the negative part and the prolongation is transitive, the components of all weights $j\ge2p_*+1$ vanish. So,
\begin{equation}
 \ell(Q)\le4\rho . \label{sharp:eq:rho}
\end{equation}

Choose a basis of $V$ and define the linear map $\Lambda:\Herm_n\to W$ by $\Lambda(B)=(\tr(H_jB))_{j=1}^k$.
The same letter denotes its complexification: $\Lambda(x\chi^{\rm t})=H(x,\chi)$, where the coordinates of $\chi$ are written in a column.
The map is surjective by linear independence of $H_j$.
The image of the positive definite cone $B_0>0$ contains a nonempty real open set.
In the fiber over $w=\Lambda(B_0)$ choose a positive semidefinite matrix $B\ge0$ of least rank $t$.
Set $E=\im B$. The restriction $\Lambda|_{\Herm(E)}$ is injective. Otherwise we could perturb $B$ along a nonzero element of the kernel supported on $E$ until the restriction to $E$ reached the boundary of the positive semidefinite cone, decreasing the rank without changing the image. So $t^2\le k$.
Writing $B$ as a sum of $t$ rank-one matrices gives a representation of each point of this real open set by that many normal increments. Since the set is Zariski dense in the complexification, we obtain
\begin{equation}
 \rho\le\lfloor\sqrt{k}\rfloor. \label{sharp:eq:rank}
\end{equation}

\par\medskip\noindent\textit{Excluding the limiting degree for the auxiliary system.}\par
\noindent\textbf{Lemma.} Suppose that $m=\lfloor\sqrt{k}\rfloor\ge1$. Then \eqref{sharp:eq:odd} has no nonzero homogeneous solution of degree $2m$.

\par\noindent\textbf{Proof.}\  Assume that such a solution exists. Then $a=0$ on $\Sigma_{m-1}$, and $\rho=m$ by (\ref{sharp:eq:rank}). Choose $w_0=\Lambda(B_0)$ with $B_0>0$ such that $a(w_0)\ne0$. This is possible because a real open subset is Zariski dense in the complexification.
In particular, $w_0\notin\Sigma_{m-1}$. The least rank of a positive semidefinite preimage of this point is therefore $m$. Let $E$ be the range of such a preimage. Complexifying the injective restriction above gives an isomorphism $\Lambda:\Mat(E)\longrightarrow U\subset W_{\CC}$, where $\Mat(E)$ is the complexification of $\Herm(E)$. In particular, $w_0\in U$. Let $f$ denote the determinant in these matrix coordinates on $U$.

\par\smallskip\noindent\textit{Restriction to $U$.}\ 
Consider the matrices $M=P\mathop{\rm diag}(t_1,\ldots,t_m)P^{-1}$ for a fixed invertible $P$. Each $t_i$ corresponds to a rank-one direction, so (\ref{sharp:eq:cubic}) bounds the degree in $t_i$ by two. In total degree $2m$ only the monomial $t_1^2\cdots t_m^2$ remains. Denote its vector coefficient by $v_P$. Setting $t_1=\cdots=t_m=1$ gives $v_P=a(\Lambda(I_m))$ for every invertible $P$. Here $\Lambda(I_m)$ is the normal vector corresponding to the identity matrix in $U$. Thus $v_P$ is independent of the choice of diagonalization. Diagonalizable matrices are dense in $U$. Since $a(w_0)\ne0$, we have
\begin{equation}
 a|_U=v f^2,\qquad 0\ne v\in V. \label{sharp:eq:det}
\end{equation}
For any nonzero direction $T\in U$ we have $D_T^2 f^2\not\equiv0$.
Otherwise $f(M+tT)^2$ would be affine in $t$ for every $M$, forcing $D_Tf\equiv0$. This is impossible. Indeed, after invertible row and column operations the direction $T$ takes the form $\mathop{\rm diag}(I_q,0)$ with $q>0$. In these coordinates, one can take $M=I_m$.

For nonzero $x\in E$ and $y\in\bar E$ the vector $h=H(x,y)$ corresponds to a nonzero rank-one matrix in $U$. Equations (\ref{sharp:eq:odd}) and (\ref{sharp:eq:det}) give $H(v,y)D_h^2 f^2=0$. Consequently,
\begin{equation}
 H(v,\bar E)=0,\qquad H(E,\bar v)=0,\qquad H(v,\bar v)=0. \label{sharp:eq:null}
\end{equation}
The second equality follows from the first by Hermitian symmetry. For the third assertion set $\chi=y+\bar v$ in (\ref{sharp:eq:odd}). This leaves the direction $H(x,\chi)=H(x,y)$ unchanged.

\par\smallskip\noindent\textit{Two mixed blocks.}\ 
Choose $\xi\in V$ with $H(v,\bar\xi)\ne0$. Consider the maps
\[
 E\longrightarrow W_{\CC}/U,\quad x\longmapsto H(x,\bar\xi)\bmod U,
 \qquad
 \bar E\longrightarrow W_{\CC}/U,\quad y\longmapsto H(\xi,y)\bmod U.
\]
Both are injective. If $x\ne0$ and $H(x,\bar\xi)\in U$, take $y\in\bar E$ so that $h=H(x,y+\bar\xi)\in U$ is nonzero.
Restricting (\ref{sharp:eq:odd}) to $U$ then gives $H(v,\bar\xi)D_h^2 f^2=0$, a contradiction. The second map is injective by conjugation, which preserves $U$.

Their images intersect trivially. Indeed, suppose $h'=H(x,\bar\xi)+H(\xi,y)\in U$ for some nonzero $x\in E$ and $y\in\bar E$.
Substitute the pair $x+t\xi,y+t\bar\xi$ into (\ref{sharp:eq:odd}) and take the coefficient of $t$. On $U$, by (\ref{sharp:eq:det}), this coefficient equals
\[
 H(v,\bar\xi)D_{h}^2 f^2+2H(v,y)D_hD_{h'}f^2,\qquad h=H(x,y).
\]
The second term vanishes by (\ref{sharp:eq:null}), whereas the first does not vanish identically. This contradiction proves the claim. In particular,
\[
 k\ge m^2+2m .
\]
Since $k<(m+1)^2$, the only remaining possibility is $k=m^2+2m$.

\par\smallskip\noindent\textit{The one-dimensional kernel in the limiting case.}\ 
Set $S=E+\CC\xi$. Write the restriction $\Lambda_S$ to matrices of size $m+1$ in a basis obtained by adjoining $\xi$ to a basis of $E$. The matrix $(m_{ij})$ corresponds to $\sum m_{ij}H(e_i,\bar e_j)$, where $e_{m+1}=\xi$.
The upper left block and the two mixed blocks together map isomorphically onto $W_{\CC}$. Hence $\Lambda_S$ is surjective, and its kernel is generated by the unique matrix $B$ satisfying $B_{m+1,m+1}=1$. In the rest of this proof a star on a matrix or vector denotes the conjugate transpose. Since $B^*$ has the same image and the same normalization as the generator, uniqueness implies that the generator is Hermitian.

We claim that $\rank B=1$. Suppose that $b=\rank B\ge2$. For a generic positive definite matrix $M$ the polynomial $\det(M+tB)$ has $b$ distinct simple roots. To see this, diagonalize the Hermitian matrix $B$ and choose a positive diagonal matrix $M$ so that the ratios of its diagonal entries to the corresponding nonzero entries of $B$ are pairwise distinct.
This property persists on an open set. Two distinct roots give matrices of rank $m$ with the same image $w=\Lambda_S(M)$ but with distinct row spaces, both hyperplanes. Indeed, if these hyperplanes coincided, the two matrices would have a common nonzero right null vector. This vector would then lie in the kernel of the invertible matrix $M$, a contradiction.

For any decomposition of either matrix into $m$ rank-one summands we have $w=\sum_{i=1}^m h_i$, $h_i=H(x_i,\chi_i)$. For each $i$ the polynomial
\[
 H\left(a\left(\sum_{j=1}^m t_j h_j\right),\chi_i\right)
\]
has degree at most one in $t_i$ by (\ref{sharp:eq:odd}) and at most two in each remaining variable by (\ref{sharp:eq:cubic}). Since the polynomial is homogeneous of total degree $2m$, these bounds force it to vanish identically. Thus $H(a(w),\cdot)$ vanishes on the row space of the matrix, which is spanned by the $\chi_i$. Two distinct hyperplanes span $\bar S$.
Thus $H(a(w),\bar S)=0$ on a nonempty real open set of images of matrices $M$, since $\Lambda_S$ maps the Hermitian matrices openly onto the real normal space. The identity therefore holds everywhere. On $U$ this contradicts (\ref{sharp:eq:det}) and our choice of $\xi$. We conclude that $\rank B=1$.

\par\smallskip\noindent\textit{Variation of the additional vector.}\ 
Multiply $\xi$ by a complex scalar of modulus one so that $\mathop{\rm Re}H(v,\bar\xi)\ne0$. The preceding argument still applies.
For $t\in\RR$, we define $\xi_t=\xi+tv$. By (\ref{sharp:eq:null}) we have $H(v,\bar\xi_t)=H(v,\bar\xi)\ne0$, and the mixed blocks are unchanged. Indeed, $H(E,\bar\xi_t)=H(E,\bar\xi)$ pointwise, and similarly for the second block. The image of the last diagonal matrix unit is
\[
 H(\xi_t,\bar\xi_t)=H(\xi,\bar\xi)+2t\mathop{\rm Re}H(v,\bar\xi).
\]
For each $t$, in the basis $(e_1,\ldots,e_m,\xi_t)$ there exists a normalized Hermitian matrix $B(t)$ of rank one in the kernel. Its last diagonal entry is one. The remaining entries are uniquely determined by applying the same inverse linear map on the three blocks to $-H(\xi_t,\bar\xi_t)$. Thus $B(t)$ is affine in $t$.

On the other hand, every Hermitian matrix of rank one with this normalization has the form
\[
 B(t)=\left(\begin{array}{cc} c(t)c(t)^*&c(t)\\ c(t)^*&1\end{array}\right).
\]
The column $c(t)$ is affine in $t$, and $\|c(t)\|^2$ is affine since it is the trace of the upper block. Comparing coefficients of $t^2$ gives $c'(t)=0$. Therefore, $B(t)$ is constant. It follows that $H(\xi_t,\bar\xi_t)$ is constant, contrary to our choice of the phase of $\xi$. This proves the lemma.

Thus $p_1\le2m-1$, and consequently $\ell(Q)\le4m-2$ whenever $m^2\le k<(m+1)^2$.

\par\medskip\noindent\textit{Upper bound for square codimension.}\par
Suppose that $k=m^2$, $m\ge2$. We will prove $p_1\le2m-2$ and therefore $\ell(Q)\le4m-4$. If $\rho\le m-1$, this follows from the bound $p\le2\rho$. If $\rho=m$, choose $w_0=\Lambda(B_0)$ outside $\Sigma_{m-1}$ with $B_0>0$. As before, we obtain a subspace $E$ of dimension $m$ and an isomorphism $\Mat(E)\simeq W_{\CC}$.
In these coordinates $H(x,y)=xy^{\rm t}$ for $x\in E$ and $y\in\bar E$.
The set $\Sigma_{m-1}$ is irreducible because it is the closure of the image of an affine space. It contains the irreducible hypersurface $\det=0$ and is a proper subset of $W_{\CC}$. Hence $\Sigma_{m-1}=\{\det=0\}$.
Every value $H(x,\chi)$ has rank at most one. Indeed, to a matrix of rank $b\ge2$ we could add $m-b$ rank-one matrices to obtain an invertible matrix. Each added matrix is itself a value of the form on the chosen subspace. The resulting invertible matrix would thus be a sum of at most $m-1$ values, a contradiction.

We now show that $V=E$. For a fixed $0\ne y\in\bar E$, the linear subspace $H(V,y)$ contains all the matrices $e y^{\rm t}$, $e\in E$. It consists of matrices of rank at most one. By Lemma~\ref{sharp:rank-one-space} the column direction or the row direction must be fixed. Since there are $m\ge2$ independent column directions, the row direction is fixed, and the subspace is exactly the family just described.
Thus $H(x,y)=P(x)y^{\rm t}$ for $x\in V$ and $y\in\bar E$. Here $P(x)$ is independent of the choice of nonzero $y$, as follows by comparing the values of the linear map in $y$ on two independent vectors $y_1,y_2$ and their sum. The map $P:V\to E$ is linear and restricts to the identity on $E$. Suppose $P(x)=0$ and fix $0\ne e\in E$. Both $H(x+e,\bar V)$ and $H(e,\bar V)$ consist of matrices whose columns lie in $\CC e$. Indeed, restricting the second argument to $\bar E$ already gives every matrix $e y^{\rm t}$, so the lemma on rank-one matrices applies again. Taking differences shows that every column of every matrix in $H(x,\bar V)$ belongs to $\CC e$ for each such $e$. Since $m\ge2$, they are zero. By nondegeneracy, $x=0$. Hence $P$ is injective and $n=m$.

For $n=m$, the form is given by $H(x,\chi)=x\chi^{\rm t}$ on the entire space.
For $\chi\ne0$, the equation (\ref{sharp:eq:odd}) then gives $D_h^2a=0$.
Every matrix is a sum of at most $m$ rank-one matrices. Along each such direction the solution is affine, so $p_1\le m\le2m-2$ and $\ell(Q)\le4m-4$. This completes the proof of the upper bound. For the stronger assertion $g_3=0$ when $k=n^2$, see \cite[Proposition~20]{B22}.

\par\medskip\noindent\textit{Attainment of the bounds.}\par
We use the following two constructions. For the matrix normal coordinate we write $\mathop{\rm Im}W$ for $(W-W^*)/(2i)$.
We write $\adj W$ for the classical adjugate.

\par\smallskip\noindent\textit{Codimension $m^2+1$.}\ 
For $m\ge1$, consider the variables $z,y\in\CC^m$, $W\in\Mat_m(\CC)$, $t\in\CC$ and the quadric
\[
 \mathop{\rm Im}W=zz^*,\qquad \mathop{\rm Im}t=z^*y+y^*z .
\]
Nondegeneracy follows from independence of the coordinate forms and nondegeneracy of the last mixed form. Define an even vector field by setting $\dot z=\dot W=0$,
\[
 \dot y=(\det W)\adj(W)z,\qquad \dot t=(\det W)^2 .
\]
We verify tangency of the real part directly. Write $W=B+i zz^*$ with $B=B^*$ and set $d_0=\det B$ and $c=z^*\adj(B)z$. Both numbers are real.
The rank-one determinant formula gives $\det W=d_0+ic$ and $\adj(W)z=\adj(B)z$, first for invertible matrices and then for all matrices by polynomial continuation. Then $\mathop{\rm Im}\dot t=2d_0c
=2\mathop{\rm Re}(z^*\dot y)$. The weight of the field is $4m-2$.
In their series Gregorovi\v{c} and Meylan obtained a field of this weight by representation-theoretic methods \cite[\S\,5, before Theorem~18]{GM22}.
Taking the product with independent hyperquadrics and extending the field by zero in the new variables gives the same lower bound for all $k>m^2$.

\par\smallskip\noindent\textit{Codimension $m^2$.}\ 
For $m\ge2$, set $J=e_me_m^*$ and take the matrix normal coordinate modulo the complex line $\CC J$. Let $\pi$ denote the quotient map. The quadric defined by the form $(\pi(zz^*),\ z^*y+y^*z)$ has type $(2m,m^2)$ and is nondegenerate for the same reasons as before. Define
\[
 K(W)=\adj(W)J\adj(W),\qquad \dot y=iK(W)z,
 \qquad \dot z=\dot W=\dot t=0.
\]
The last column and the last row of $\adj(W)$ are independent of $W_{mm}$, so $K$ is well defined on the quotient. At any point of the quadric we may choose a representative $W=B+i zz^*$ with $B=B^*$. The identities $\adj(W)z=\adj(B)z$ and $z^*\adj(W)=z^*\adj(B)$ give $z^*K(W)z=|e_m^*\adj(B)z|^2$. Thus $\mathop{\rm Re}(z^*\dot y)=0$, as required for tangency.
The coefficient of the field is nonzero and has degree $2(m-1)$ in $W$. The weight of the field is $4(m-1)$. For $m=2$ this realizes length four in type $(4,4)$.

Finally, for $k=1$ the auxiliary system has only affine solutions. Indeed, for generic $\chi$ we can choose $x$ with $H(x,\chi)\ne0$, and \eqref{sharp:eq:odd} then gives $H(a''(w),\chi)=0$. The trivial common kernel gives $a''=0$. The hyperquadric has length two \cite{B22}.
Combining the lower and upper bounds gives (\ref{eq:sharp-main-intro}) for every $k$. Since the extremal models have even length $2P(k)$, Theorem~\ref{ev:reconstruction} gives $p_2=P(k)$ for these models. The bounds $p_2\le p_1\le P(k)$ then imply $p_1=P(k)$ as well. This completes the proof of Theorem~\ref{thm:sharp-global-length}.

\begin{corollary}\label{thm:min-codim-even}
Let $K_{\min}(\ell)$ denote the minimum codimension of a nondegenerate quadric of length exactly $\ell$, with no restriction on $n$. Then
\[
 K_{\min}(2)=1,\qquad K_{\min}(4j)=(j+1)^2\ (j\ge1),
 \qquad K_{\min}(4j-2)=j^2+1\ (j\ge2).
\]
\end{corollary}
\begin{proof}
The formula for $L(k)$ rules out smaller codimensions. For the stated values of $k$ the extremal constructions in the proof above have exactly the prescribed lengths.
\end{proof}
Thus, the problem of minimum codimension is solved for all positive even lengths. Apart from the known cases of small odd length, the exact minimum for odd lengths remains open. Minimizing $n$ is a separate problem.

\vspace{3ex}

Three approaches contribute to this result. The geometry of normal increments bounds the number of rank-one summands, the differential system rules out the limiting degrees, and the grading and explicit fields establish sharpness. We have bounded $\ell$ for fixed $k$ and determined the least $k$ for each positive even length. These results alone do not determine the corresponding values of $d,\delta$.

\section{Bounds and examples}
\label{sec:collected}

Theorem~\ref{thm:sharp-global-length} gives sharp universal bounds for $p_1,p_2$ and the length. We now combine these with the geometric bounds and the information obtained from the Cremona action.

For $k\ge2$, define
\begin{equation}
 p_0(H)=\min\{\nu-1,\ s+c-1,\ \lfloor\sqrt{k}\rfloor+\lfloor\sqrt{k-1}\rfloor-1\}.
 \label{eq:jointP}
\end{equation}
The last term comes from the sharp universal bound proved in Section~\ref{app:sharp-length}. The first two bounds were proved earlier.
All three quantities are preserved by our linear action on the forms.
We obtain
\begin{equation}
 p_2\le p_1\le p_0(H),\qquad
 \ell\le2p_0(H),\qquad D\le p_0(H)+1.
 \label{eq:allbounds}
\end{equation}
If $G_{+}$ is nontrivial, the determining jet has order at most $p_0(H)+1$, and the degree of the group satisfies
\[
 d\le(n+k)(p_0(H)+1)\le(n+k)\bigl(\lfloor\sqrt{k}\rfloor+\lfloor\sqrt{k-1}\rfloor\bigr).
\]
If $d\ge2$ is also known, then
\begin{equation}
 \ell\le2\min\{p_0(H),d-1\}.
 \label{eq:combinedlength}
\end{equation}
For $k=1$ we have $p_1\le1$ and $\ell\le2$. The hyperquadric has $d=1$, so the bound $\ell\le2d-2$ does not apply here.

The even system gives two refinements of these bounds.
First, when the positive part is nonzero, the highest possible even component decides between $\ell=2p_2-1$ and $\ell=2p_2$ by Theorem~\ref{ev:reconstruction}.
Second, if the common isotropic cone $\mathcal N_H=\{c:H(c,\bar c)=0\}$ equals $\{0\}$, Theorem~\ref{ev:null-cone} gives
\[
 \ell\le\min\{2p_0(H),4s-1\}.
\]
If in addition $d\ge2$, we may include $2d-2$ in this minimum.
As the field \eqref{ev:Q44} shows, the hypothesis on $\mathcal N_H$ is essential for the bound $4s-1$.

We can bound the index $\nu$ without writing out all the chains,
\[
 \nu-1\le\min\{k-r+1,\ \delta_\Sigma+2,\ 2s\}.
\]
Computing $\nu$ itself or the number $c$ can sometimes yield a substantially sharper bound. In particular, $c\le n-r+1$ gives the additional bound $p_1\le s+n-r$.

\vspace{3ex}

\subsection[The matrix family]{Recovering the blocks of the matrix family from the determinant}\label{sec:matrix-family}

For $m\ge2$ we compare the full Hermitian quadric
\[
 Q_m^0:\quad M-M^{\dagger}=2ixx^{\dagger}
\]
with the extended quadric
\[
 Q_m:\quad M-M^{\dagger}=2ixx^{\dagger},\qquad
 w_0-\overline{w_0}=2i(x^{\dagger}y+y^{\dagger}x).
\]
The basic invariants are
\begin{center}
\small
\setlength{\tabcolsep}{4pt}
\begin{tabular}{|c|c|c|c|c|c|c|c|}
\hline
Quadric&$(n,k)$&$\nu$&$c$&$p_1$&$p_2$&$\ell$&$d$\\\hline
$Q_m^0$&$(m,m^2)$&$2m$&$1$&$m$&$1$&$2$&$m$\\\hline
$Q_m$&$(2m,m^2+1)$&$2m$&$m$&$2m-1$&$2m-1$&$4m-2$&$2m$\\\hline
\end{tabular}
\end{center}
The degrees of solutions of the full odd system and the highest weights are computed in the subsection~\ref{app:weights} of Appendix A. For the origin of the extended exceptional examples see\ \cite{GM22}. We established the values of $\nu,c$ above. For the full Hermitian quadric the first odd system gives $a(M)=a_0+M\beta$, where $a_0,\beta\in\CC^m$. This explains why $p_2=1$ when $p_1=m$.

This comparison illustrates three ways in which the methods complement one another.
First, the number of Segre steps does not determine the highest weight.
Second, the number $c$ distinguishes the two families even before we solve the full system. Third, imposing the first odd equation can reduce the maximum degree sharply, from $m$ to one in the first row.

In the extended family, the invariant geometry of the pencil distinguishes the subspace $V_y$ and the relative invariant $\Delta=\det M$.
They suggest the vector field
\begin{equation}
 X_{\rm top}=(\Delta\,\adj(M)x)\partial_y+\Delta^2\partial_{w_0}.
 \label{eq:top-invariant-field}
\end{equation}
The weight of the field is $4m-2$. Once tangency is verified, this gives a lower bound for the highest weight. Segre geometry and the bound in terms of $c$ give the matching upper bound. The flow of this field is $\mathrm{id}+\varepsilon X_{\rm top}$ and has ordinary degree $2m$ for nonzero time. Thus the invariants suggest the field, the grading gives its weight, and the tangency equations verify that it is an infinitesimal automorphism. The Segre chains establish maximality of the weight, and the Cremona degree describes the resulting finite transformation.

We also need an upper bound on the degree of the entire group $G_{+}(Q_m)$.
The subsection~\ref{app:matrix-proof} of Appendix A gives the decomposition of the positive Lie algebra and derives the formulas for the mixed flow on the base and its lift to $(y,w_0)$.
After complexifying and factoring out the linear transformation, set
\[
 P=2ix\gamma^\top+MB,\quad \Lambda=I_m-\varepsilon P,
 \quad \Delta_{\rm den}=\det\Lambda,\quad R_0=w_0x-My.
\]
The corresponding mixed flow is then given by
\[
 x'=\Lambda^{-1}x,\quad M'=\Lambda^{-1}M,
 \quad y'=\frac{y+\varepsilon B R_0}{\Delta_{\rm den}^2},
 \quad w_0'=\frac{w_0-2i\varepsilon\gamma^\top R_0}{\Delta_{\rm den}^2}.
\]
All vertical translations satisfy
\[
 \deg F_{\rm v},\quad \deg G_{\rm v},\quad
 \deg(G_{\rm v}x-MF_{\rm v})\le2m.
\]
The third bound rules out the extra term of higher degree that might otherwise arise under composition. The same appendix proves that the decomposition is exhaustive, bounds the numerators over the common denominator and shows that degree $2m$ is attained. Hence $d(G_{+}(Q_m))=2m$.
For the full Hermitian quadric $Q_m^0$ the corresponding calculation with a single matrix denominator gives $d=m$ (see also Lemma~\ref{ft:collinear}).

\vspace{3ex}

\subsection[Even profile $(4,5)$]{The full even profile of the quadric of type $(4,5)$}\label{sec:even-matrix-profile}

We return to the extended matrix family $Q_m$. The variables $x,y\in\CC^m$, $M\in\Mat_m(\CC)$ and $w_0\in\CC$ have the same meaning as in subsection~\ref{sec:matrix-family}:
\[
 M-M^\dagger=2ixx^\dagger,\qquad
 w_0-\overline{w_0}=2i(x^\dagger y+y^\dagger x).
\]
As proved in the subsection~\ref{app:matrix-proof} of Appendix A, each positive field decomposes into a part acting on the base $(x,M)$ and a vertical part.
A vertical even field has the form
\[
 X=(C_{\rm v}(M)x)\partial_y+b_{\rm v}(M)\partial_{w_0}.
\]
Here $C_{\rm v}$ is the matrix coefficient and $b_{\rm v}$ is the scalar normal component. Define the gradient using the trace pairing,
\[
 \partial_{h_M}b_{\rm v}(M)
       =\tr\bigl((\nabla b_{\rm v}(M))h_M\bigr).
\]
For Hermitian $M$ the first even system gives
\[
 C_{\rm v}+C_{\rm v}^\dagger=\nabla b_{\rm v},\qquad
 C_{\rm v}=\frac12\nabla b_{\rm v}+iS_{\rm v},
\]
where $S_{\rm v}(M)$ is Hermitian whenever $M$ is Hermitian.
The remaining equations split into two independent systems,
\begin{equation}
 \partial_{h_M}^3b_{\rm v}=0,\qquad
 \tr\bigl((\partial_{h_M}S_{\rm v})h_M\bigr)=0
       \quad(\rank h_M=1).
 \label{ev:matrix-split}
\end{equation}
Initially the direction is $h_M=xx^\dagger$. Complexification allows arbitrary rank-one matrices.
The contribution of $\frac12\partial_{h_M}\nabla b_{\rm v}$ to the second even equation is real, which explains the independence of the systems.

\vspace{3ex}

Let
\[
 M=\left(\begin{array}{cc}m_{11}&m_{12}\\m_{21}&m_{22}\end{array}\right),
 \qquad \mathbf m=(m_{11},m_{12},m_{21},m_{22})^\top,
\]
\[
 \Delta(M)=\det M=m_{11}m_{22}-m_{12}m_{21}.
\]
Identifying the matrix with the vector of its entries, we also write $\Delta(\mathbf m)$. A matrix has rank at most one precisely when $\Delta(h_M)=0$.
For the first equation in \eqref{ev:matrix-split} the dimensions of the homogeneous solution spaces in degrees $0,1,2,3,4$ are, respectively,
\begin{equation}
 1,\ 4,\ 10,\ 4,\ 1.
 \label{ev:beta-profile}
\end{equation}
Every polynomial of degree at most two is admissible. In higher degrees we have
\[
 b_{{\rm v},3}=\Delta L_{\rm lin},\qquad
 b_{{\rm v},4}=c_\Delta\Delta^2,\qquad
 b_{{\rm v},d}=0\quad(d\ge5),
\]
where $L_{\rm lin}$ is an arbitrary linear polynomial of $\mathbf m$ and $c_\Delta$ is a constant.

\begin{proof}
For a homogeneous cubic we have $\partial_{h_M}^3b_{{\rm v},3}=6b_{{\rm v},3}(h_M)$.
Vanishing on $\Delta(h_M)=0$ implies divisibility by the irreducible quadratic polynomial $\Delta$, whence $b_{{\rm v},3}=\Delta L_{\rm lin}$.
The derivatives of $b_{{\rm v},4}$ are divisible by $\Delta$. Euler's formula therefore gives $b_{{\rm v},4}=\Delta P_{{\rm fac},2}$ for some quadratic polynomial $P_{{\rm fac},2}$. Differentiate this identity. Since the first derivatives on the left are divisible by $\Delta$ and the irreducible polynomial $\Delta$ cannot divide any of its nonzero first derivatives, it must divide $P_{{\rm fac},2}$.
Hence $b_{{\rm v},4}=c_\Delta\Delta^2$.
In degree five the gradient with respect to $\mathbf m$ has the form $\Delta^2c_{\rm grad}$ for a constant vector $c_{\rm grad}$.
The symmetry of the second derivatives gives
\[
 (c_{\rm grad})_i\partial_j\Delta
       =(c_{\rm grad})_j\partial_i\Delta.
\]
Since the gradient of $\Delta$ ranges over the entire four-dimensional space, $c_{\rm grad}=0$. Differentiation then rules out all higher degrees.
\end{proof}

For the second system, set
\[
 \mathbf s_{\rm v}
   =((S_{\rm v})_{11},(S_{\rm v})_{21},
                    (S_{\rm v})_{12},(S_{\rm v})_{22})^\top,
 \qquad
 \Delta(\mathbf m)=\frac12\mathbf m^\top G_\Delta\mathbf m,
\]
where $G_\Delta$ is a constant nonsingular symmetric matrix.
The general solution is
\begin{eqnarray}
 \mathbf s_{\rm v}(\mathbf m)
 &=&c_s+L_{\rm skew}\mathbf m
       +\rho_{{\rm v},0}G_\Delta\mathbf m\nonumber\\
 &&{}+(c_{s,1}^\top\mathbf m)G_\Delta\mathbf m
       -\Delta(\mathbf m)c_{s,1},
 \qquad L_{\rm skew}^\top=-L_{\rm skew}.
 \label{ev:S-solution}
\end{eqnarray}
Here, $c_s,c_{s,1}\in\CC^4$ and $\rho_{{\rm v},0}\in\CC$ are constant. The index $s$ of these parameters refers to the vector $\mathbf s_{\rm v}$. The dimensions of the solution spaces in degrees $0,1,2$ are, respectively,
\begin{equation}
 4,\ 7,\ 4;
 \label{ev:S-profile}
\end{equation}
all higher homogeneous components vanish.

\begin{proof}
Let $\mathbf h_M$ be the vector of entries of $h_M$ in the same order as in $\mathbf m$.
Requiring $\mathbf h_M^\top\mathbf s_{\rm v}'\mathbf h_M=0$ whenever $\Delta(\mathbf h_M)=0$ is equivalent to the system
\[
 \partial_j(\mathbf s_{\rm v})_i+\partial_i(\mathbf s_{\rm v})_j
       =2\rho_{\rm v}(\mathbf m)(G_\Delta)_{ij}.
\]
All derivatives, including the Jacobian, are taken with respect to the coordinates $\mathbf m$.
Differentiating and permuting the three indices gives
\[
 \partial_j\partial_l(\mathbf s_{\rm v})_i
 =(G_\Delta)_{ij}\partial_l\rho_{\rm v}
  +(G_\Delta)_{il}\partial_j\rho_{\rm v}
  -(G_\Delta)_{jl}\partial_i\rho_{\rm v}.
\]
Differentiating once more and using symmetry of the derivatives, we contract with $G_\Delta^{-1}$. In dimension $4$ this gives
\[
 2\partial_j\partial_a\rho_{\rm v}
 +(G_\Delta)_{ja}\tr(G_\Delta^{-1}\rho_{\rm v}'')=0.
\]
A second contraction shows that the trace vanishes. The preceding equation then gives $\rho_{\rm v}''=0$. So, $\rho_{\rm v}=\rho_{{\rm v},0}+c_{s,1}^\top\mathbf m$.
Integrating the formula for the second derivatives gives \eqref{ev:S-solution}. The remaining affine term has constant skew-symmetric Jacobian.
Direct substitution verifies all the terms.
\end{proof}

The parameters above are those of the complexified system.
The real form of the solution space is specified by $b_{\rm v}(M)\in\RR$ and $S_{\rm v}(M)^\dagger=S_{\rm v}(M)$ whenever $M=M^\dagger$.
Its real dimension equals the complex dimension just computed, with no additional factor of two.

\vspace{3ex}

In weight $2d$ the contributing terms are the part of $b_{\rm v}$ of degree $d+1$ and the part of $S_{\rm v}$ of degree $d$.
Thus the dimensions of the vertical components in weights $-2,0,2,4,6$ are $1,8,17,8,1$, respectively.
The full Hermitian quadric on the base contributes $4,8,4,0,0$, and independent scaling of $(y,w_0)$ contributes one further dimension in weight zero.
For positive weights this follows from the decomposition proved above. In weight zero one verifies it directly from the linear stabilizer.

\begin{center}
\begin{tabular}{|c|rrrrr|}
\hline
Weight&$-2$&$0$&$2$&$4$&$6$\\\hline
Vertical fields&1&8&17&8&1\\
Base fields&4&8&4&0&0\\
Independent scaling&0&1&0&0&0\\\hline
Entire even part&5&17&21&8&1\\\hline
\end{tabular}
\end{center}

Combining these dimensions with those of the odd components gives the full profile,
\[
\begin{array}{c|rrrrrrrrr}
j&-2&-1&0&1&2&3&4&5&6\\ \hline
\dim_\RR g_j&5&8&17&20&21&16&8&4&1.
\end{array}
\]
The dimensions sum to $100$.
The odd and even calculations together thus determine the dimension of every graded component. The resulting profile is consistent with \cite{B26}.
As an additional check of \eqref{ev:beta-profile}--\eqref{ev:S-profile}, we computed the ranks of the coefficient matrices over $\CC$ exactly, using their rational entries. No numerical approximations were used.

\vspace{3ex}

For the previously considered exceptional quadric of type $(4,4)$ we have $\nu=3$, $p_1=p_2=2$, $\ell=4$.
This example and its profile are described in \cite{B26}.
The field \eqref{ev:Q44} of highest weight generates a polynomial flow of degree three. The full positive group has larger degree. Appendix~\ref{app:exceptional-four} establishes the exact value $d(G_{+})=4$ by considering arbitrary mixed elements. Thus, the complete type of this quadric is $(4,4,4,4,2)$.
Adding a nondegenerate form in new tangential variables to the fourth component preserves $\ell=4,d=4,\delta=2$.
The combined bound gives $\ell\le4$ for $k=4$.
For this type the problem is therefore to describe the orbits of the forms with ${\cal G}_3\ne0$, since the maximum possible weight is already known.

The linear system for the stabilizer identifies the directions arising from coordinate changes. The linear system for fields of weight three gives the condition for exceptionality.
Both calculations use the entries of the four Hermitian matrices. This allows exceptional families to be studied in selected transverse directions while maintaining a verifiable rank condition.
Computing a single orbit or family establishes neither completeness of the classification nor uniqueness of the exceptional quadric.
 
 \vspace{3ex}
 
The models show that neither $\ell$ nor even the full positive profile determines $d$. Alongside the bounds for vector fields we need information about the finite transformations, including the degree of the denominator. We therefore consider all five parameters together.

\section{Realizable and forbidden types in the lattice of complete types}
\label{sec:full-types}

We now apply these methods to determine which sets of invariants can occur for a quadric.
We collect the main results here. The appendices give detailed normal form calculations and the proofs needed to classify the cells.  

\vspace{3ex}

Recall that the complete type of a nondegenerate quadric is the five-tuple $(n,k,\ell,d,\delta)$ introduced at the beginning of the paper. The four-parameter projection $(n,k,\ell,d)$ remains important, since earlier classifications of pairs $(\ell,d)$ concern precisely this projection. For a rigid quadric we set $(\ell,d,\delta)=(0,1,0)$.
We divide the lattice of integer five-tuples into three regions.
\begin{itemize}
\item $A$ consists of the realizable types for which an example with all five invariants determined exactly is given.
\item $B$ consists of the types proved to be impossible.
\item $C$ consists of the remaining types, for which the author knows neither an example nor an obstruction.
\end{itemize}
For the projection onto the first four coordinates we use the analogous partition $A_4,B_4,C_4$. A projected type is realizable if it occurs for at least one value of $\delta$ and forbidden if it is impossible for every value of $\delta$. Even when the fifth parameter is unknown, the four-parameter projection may already be determined. Write
\[
 \mathcal T(n,k,\ell)=\{(d,\delta): (n,k,\ell,d,\delta)\in A\},\qquad
 \mathcal D(n,k,\ell)=\{d:(n,k,\ell,d)\in A_4\}.
\]

Theorem~\ref{thm:sharp-global-length} gives a further universal restriction. For fixed codimension $k$ every cell with $\ell>L(k)$ belongs to region $B$, regardless of $n$ and $d$.

We have $1\le k\le n^2$, $\ell\ge0$, $d\ge1$, $0\le\delta\le d$, $\ell=0\Rightarrow(d,\delta)=(1,0)$. By Section~\ref{sec:collected} and Proposition~\ref{cb:degree-and-jets}, for $k\ge2$ we have
\begin{eqnarray*}
 \ell&\le&2p_0(H)=2\min\{\nu-1,s+c-1,\lfloor\sqrt{k}\rfloor+\lfloor\sqrt{k-1}\rfloor-1\},\\
 D&=&1+\lceil\ell/2\rceil,\qquad d\le(n+k)D,\\
 d\ge2&\Longrightarrow& D\le d,\quad \ell\le2d-2.
\end{eqnarray*}
The fifth parameter yields a further independent restriction,
\[
 \delta=0\quad\Longrightarrow\quad d\ge D=1+\lceil\ell/2\rceil.
\]
Indeed, if $\delta=0$, every element of $G_+$ is a polynomial map of degree at most $d$. Along each one-parameter subgroup the coefficients of all monomials of degree greater than $d$ vanish identically. Their time derivatives therefore vanish at time zero as well. Thus every field in $g_+$ has degree at most $d$. The components of nonpositive weight have degree at most one. In particular, $d=1,\delta=0$ entails $\ell=0$.
If $d=1$, then $D\le2$. For $k\ge2$ we even have $\ell\le1$, as shown below. For $k=1$ we always have $(\ell,d,\delta)=(2,1,1)$.
Any cell violating one of these necessary conditions is therefore forbidden. In particular, for fixed $n,k,\ell$ there are only finitely many possible pairs $(d,\delta)$. If only the length is fixed, there may be infinitely many such pairs. The full Hermitian quadrics have $\ell=2$ and $d=m$. Products of $m$ projective quadrics of type $(3,2)$ have $\ell=1$ and $d=m$. Applying a bound involving $p_0(H)$ requires information about the individual quadric beyond the values of $n,k$.

As before, let $r=\max_\chi\rank B_\chi$ denote the generic Hermitian rank.
Tumanov's result \cite[Propositions 6.3, 6.4]{Tum22} implies
\[
 r=\min(n,k)\quad\Longrightarrow\quad g_3=0,\quad\ell\le2.
\]
Aminev and Beloshapka \cite{AB26} describe the range in which exceptional quadrics exist, namely $n\ge4$ and $4\le k\le(n-2)^2+1$.
Outside this range all types with $\ell\ge3$ are forbidden. Within this range the existence of an exceptional quadric does not by itself determine the values of $\ell$ and $d$.

\vspace{3ex}

The fifth parameter $\delta$ is especially important for direct products. Knowing the maximum degree $d$ of each factor does not suffice to determine the degree of the product. The following proposition describes the behavior of the complete type under direct products.

\begin{proposition}\label{ft:product}
The complete types $(n_i,k_i,\ell_i,d_i,\delta_i)$ of two nondegenerate quadrics determine the complete type of their direct product by the formulas
\[
 \begin{array}{ll}
 n=n_1+n_2,& k=k_1+k_2,\\
 \ell=\max(\ell_1,\ell_2),&\delta=\delta_1+\delta_2,\\
 d=\max(d_1+\delta_2,
                 d_2+\delta_1).&
 \end{array}
\]
\end{proposition}
\begin{proof}
The positive group of the product is the direct product of the positive groups of the two factors (see \cite{B02}). Fix two transformations in disjoint sets of variables and write their reduced representations as $F_i=P_i/R_i$. The common denominator is $R_1R_2$, and the numerators are the entries of $P_1R_2$ and $P_2R_1$.
No irreducible factor of the denominator divides all the numerators. Indeed, each irreducible factor of $R_i$ fails to divide at least one entry of $P_i$ and cannot divide the denominator in the other set of variables.
Thus for the chosen transformations the degree of the product is the larger of the two sums in the displayed formula, with the individual degrees in place of their maxima. Here the degree of each transformation includes the degree of its denominator in the maximum. In taking the maximum over transformations we may independently choose a transformation of maximal degree in one factor and a transformation of maximal denominator degree in the other. This proves the formula. Neither factor needs a single transformation attaining both maxima.
\end{proof}

A hyperquadric has complete type $(n,1,2,1,1)$ for $n\ge1$. Taking the product with $r_{\rm hyp}$ hyperquadrics of total tangential dimension $p\ge r_{\rm hyp}$ gives
\[
 (n+p,k+r_{\rm hyp},\max(\ell,2),d+r_{\rm hyp},
                                  \delta+r_{\rm hyp}).
\]
Taking the product with a rigid quadric gives the new degree $\max(d,\delta+1)$. Thus each model of known complete type generates entire families of cells in $A$.

\vspace{3ex}

Define $M_H(z)\chi=H(z,\chi)$. For $\ell\le2$ every positive field is a sum of an odd field and an even field of the respective forms
\[
 X_1=(Aw+\Gamma(z),2iH(z,A^\#w)),\qquad
 Y=(C(w)z,b(w)),
\]
where $A$ is constant, $\Gamma,b$ are quadratic, and $C$ is linear in $w$.
In this case, the ordinary degree of all fields is at most two. Denote the linear part of $X_1$ by $S_1=(Aw,0)$ and its quadratic part by $T$.
Both belong to the complex span of the algebra, since the ordinary Euler field yields the decomposition by ordinary degree. Weight considerations show that $[S_1,T]$ is central in the positive Lie algebra and that $[S_1,Y]=[T,Y]=0$. With the convention $[U,V]=V'U-U'V$ and composition from right to left, we obtain
\[
 \exp(S_1+T+Y)=\exp S_1\circ\exp(T+Y+\frac12[S_1,T]).
\]
The formal logarithm of a positive automorphism belongs to $g_{+}$. Indeed, at each finite weighted jet order the logarithm is a finite sum. The identities expressing preservation of the ideal and multiplicativity of the substitution operator are polynomial in the exponent of the operator. They hold for nonnegative integer exponents and hence identically. Differentiating at exponent zero gives preservation of the ideal and the Leibniz rule for the logarithm. The factorization therefore applies to every group element. The linear factor leaves the degree unchanged.

For a mixed homogeneous quadratic field $V_2=T+\widetilde Y$ with complex parameters, define $L_Z=\frac12 V_2'(Z)$. The subsection~\ref{app:k3} of Appendix A establishes the exact formula
\begin{equation}\label{ft:cyclic}
 \begin{array}{c}
 F_\varepsilon(Z)=(I-\varepsilon L_Z)^{-1}Z,\\[1mm]
 \deg_{\rm Cr} F_\varepsilon=
 \dim_{\CC(Z)}\Span\{Z,L_ZZ,L_Z^2Z,\ldots\},\qquad\varepsilon\ne0.
 \end{array}
\end{equation}
The key observation is that homogeneous quadratic fields in the ordinary grading commute, since their brackets would be cubic and no cubic fields occur. The Jacobi identity for quadratic and constant fields gives the Jordan identity for the product $x\circ y=L_xy$.
Power-associativity allows us to sum the flow series as a resolvent. The monic cyclic relation of least degree gives a common denominator. Its coefficients are polynomials by Gauss's lemma and are homogeneous of the corresponding degrees. For the reverse inequality, replace $Z$ by $\varepsilon Z$ in the reduced expression for the flow and compare homogeneous components. This explains why the cyclic rank enters the formula in place of the size of the resolvent matrix.
In particular, $d\le n+k$ whenever $\ell\le2$.

If $r=k$, we obtain a sharper bound from the fact that the mixed field preserves the Segre planes $w=H(z,\chi)$. Set $\mathcal S_H=\Span_\CC\{H_1,\ldots,H_k\}$ and define
\[
 E_z=\{v:\mathcal S_Hv\subset\mathcal S_Hz\},\qquad
 e(H)=\dim_{\rm gen} E_z.
\]
For generic $(z,w)$ the intersection of all such planes through $(z,w)$ is the graph of $v\mapsto H(v,\chi_0)$ over $E_z$, where $H(z,\chi_0)=w$.
Differentiating the tangency condition along each of these linear subspaces shows that all the cyclic vectors in \eqref{ft:cyclic} belong to their intersection. Hence $d\le e(H)$. If $\mathcal S_H$ contains an invertible matrix, then $e(H)\le k$. This argument combines the grading, Segre geometry, and the analysis of the Cremona action.

\begin{theorem}\label{ft:length1}
Suppose $\ell=1$. For each admissible odd parameter $A$ set $B_A(z)=2iM_H(z)A^\#$. Then
\[
 d=\max_A\deg_\lambda m_{B_A(z)}(\lambda)
           \le\min\{k,r+1\},
\]
where $m_{B_A(z)}$ is the minimal polynomial over $\CC(z)$.
\end{theorem}
\begin{proof}
When $\ell=1$ the linear and quadratic parts commute. For $\alpha=2iA^\#$ the conjugate of the first odd equation reads $M_H(\Gamma)=M_H(z)\alpha M_H(z)$. Along the quadratic flow we have $\dot M_H=M_H\alpha M_H$ and $\dot w=M_H\alpha w$. Hence
\[
 M_{H,\varepsilon}=(I-\varepsilon B_A)^{-1}M_H,\qquad
 w_\varepsilon=(I-\varepsilon B_A)^{-1}w.
\]
The map $z\mapsto M_H(z)$ is linear and, by nondegeneracy, injective.
The minimal polynomial of $B_A$ gives a recurrence for all coefficients of the flow series. The normal variable $w$ is a generic vector for the operator $B_A$ over $\CC(z)$. Its monic annihilating polynomial of least degree therefore coincides with the minimal polynomial of the operator, as is clear from the rational canonical form.
Thus the cyclic rank in \eqref{ft:cyclic} equals the degree of $m_{B_A}$. The degree is at most $k$ by the size of the matrix. It is also bounded by $\rank B_A+1\le r+1$, since every cyclic vector after the first lies in the image of $B_A$.
\end{proof}
Thus all quadrics of length one satisfy the conjectured bound $d\le k$. The corresponding four-parameter types of degree greater than $k$ belong to $B_4$.

\paragraph{The degree-one slice.}
For $k\ge2$ a nontrivial positive group of degree one can occur only if $\ell=1,n\ge k+1$. Indeed, the quadratic part of an infinitesimal projective transformation is radial. For a field of weight two this gives $C(w)=L(w)I$ and $b(w)=wL(w)$. The first even equation requires $wL(h)=hL(w)$ for every $h\in W$. Since $k\ge2$, this forces $L$ to vanish.
For a nonzero field of weight one, radiality gives $M_H(z)A^\#=l(z)I_k$. Hence $A$ is injective. For real $u,v$ Hermitian symmetry gives $l(Au)v=\overline{l(Av)}u$. Taking independent vectors shows that $lA=0$, so $k\le n-1$. Conversely, the quadrics with forms
\[
 H_j=2\Rea(x\bar y_j)+\delta_{j1}\sum_{\alpha=1}^{m}|\zeta_\alpha|^2,\quad
 z=(x,y,\zeta),\qquad k\ge2,\quad m\ge0,
\]
where $y\in\CC^k$ and $\zeta\in\CC^m$, have $(\ell,d,\delta)=(1,1,1)$ for $n=k+1+m$ (the sum is empty if $m=0$). In positive weights the full odd system gives $A(w)=c(0,w,0)$, and the even system has only the zero solution. Appendix~\ref{app:lattice} gives the fractional linear flow and verifies that the calculation is exhaustive.
\begin{theorem}[The slice $d=1$]\label{ft:d1-complete}
The following types exhaust the slice $d=1$ of the five-dimensional lattice.
\[
 \begin{array}{ll}
 (n,k,0,1,0),& n\ge3,\quad 2\le k<n^2,\quad\hbox{and }(n,k)=(2,3);\\
 (n,1,2,1,1),& n\ge1;\\
 (n,k,1,1,1),& k\ge2,\quad n\ge k+1.
 \end{array}
\]
All other cells of this slice are forbidden.
\end{theorem}
\begin{proof}
The hyperquadric has length two and its automorphisms are fractional linear. For $k\ge2$, Theorem~\ref{lat:thm:d1} establishes necessity and sufficiency in the nonrigid case. In particular, the construction covers the boundary value $n=k+1$. The rigid types are listed in the subsection~\ref{lat:sec:one} of Appendix B. The classifications for $n\le2$ and for $k=1$, together with the full Hermitian model for $k=n^2$, exclude all remaining cases. For a rigid quadric the group $G_+$ is trivial, so $d=1,\delta=0$. A nontrivial positive group of degree one must have $\delta=1$, since we have just ruled out $\delta=0$ in this case.
\end{proof}

Appendix~\ref{app:lattice} constructs polynomial models with $(n,k,1,2,0)$ for $n\ge4$ and $k=3,4$. Here and below a five-tuple denotes a complete type. Products of these models with projective quadrics give unbounded degrees even for $\ell=1$.

\paragraph{The diagonal series.}
Let $H(z,\bar z)=\sum_j h_j|z_j|^2$, where the vectors $h_j\in\RR^k\setminus\{0\}$ span $\RR^k$. Group together proportional directions. Let $r_{\rm ind}$ count the directions outside the span of all the others. In the odd equation $M_H(\Gamma)=M_H\alpha M_H$, comparing the $j$-th columns gives $\alpha_i(h_j)=0$ whenever $h_i,h_j$ are not proportional. Here $\alpha_i$ is row $i$. Thus a nonzero parameter can occur only in the distinguished directions counted above. Each such direction contributes a separate hyperquadric factor. The remaining factor is rigid.
Proposition~\ref{ft:product} gives
\[
 \begin{array}{c|ccc}
 &\ell&d&\delta\\\hline
 r_{\rm ind}=0&0&1&0\\
 0<r_{\rm ind}<k&2&r_{\rm ind}+1&r_{\rm ind}\\
 r_{\rm ind}=k&2&k&k
 \end{array}
\]
The case $r_{\rm ind}=k-1$ is impossible, since the remaining factor cannot have codimension one. Thus for $n\ge k+1$ every degree $2\le d\le k$ occurs at length $\ell=2$. For degrees below $k$ we take $d-1$ distinguished directions and use the system $e_1,\ldots,e_s,e_1+\cdots+e_s$ on the remaining factor. For $n=k$ we also use products with a rigid quadric of type $(s,s)$ and a skew-symmetric quadric of type $(3,3)$ and degree two (see Appendix~\ref{app:lattice} and the subsection~\ref{app:k3} of Appendix A). Thus
\[
 \boxed{n\ge k\ge2,\quad 2\le d\le k
 \quad\Longrightarrow\quad (n,k,2,d)\in A_4.}
\]
This proves existence for all the listed types. A universal upper bound on the degree for these $n,k$ would require a separate argument.

{\it The upper strip and the space of missing forms.}
Invariant theory gives us another way to organize the odd system. We denote by $\mathcal S_{H,\RR}$ the real span of the original Hermitian forms and put
\[
 \begin{array}{c}
 \mathcal K=\mathcal S_{H,\RR}^{\perp}\subset\Herm(n),\qquad
 a=n^2-k=\dim_\RR\mathcal K,\\
 U=\bigcap_{K\in\mathcal K}\ker K,\qquad t=\dim_\CC U.
 \end{array}
\]
We take orthogonal complements with respect to the trace pairing.
Under the change of forms $H\mapsto A^\dagger HA$, the space $\mathcal K$ transforms by the dual action $K\mapsto A^{-1}KA^{-\dagger}$. Hence $t$ is invariant.
In matrix normal coordinates we have $H(z,\chi)=\pi(z\chi^\top)$, where $\pi:\Mat_n(\CC)\to
\Mat_n(\CC)/\mathcal K_\CC$ is the quotient map.
Below we regard the matrix coordinate $W$ as defined modulo $\mathcal K_\CC$.

We need the general rank bound proved in the subsection~\ref{app:weights} of Appendix A, namely $k\le r^2$. For $r\ge2$, equality and nondegeneracy imply $n=r$ and $\mathcal S_H=\Mat_n(\CC)$.
We recall the proof of the inequality. For generic $z$ set $V_0=\mathcal S_H z$ and $p_0=\op{pr}_{V_0}z\ne0$.
By maximality of the rank, every $H\in\mathcal S_H$ satisfying $Hz=0$ has image contained in $V_0$, as we see by comparing values at $z+\varepsilon v$. If $H$ is Hermitian, it is therefore supported on $V_0\cap p_0^\perp$.
The real evaluation map has kernel of dimension at most $(r-1)^2$ and image of dimension at most $2r-1$, since $z^\dagger Hz$ is real.
The same subsection treats the equality case. Thus if $n\ge3$ and $a\le2n-1$, then $r=n$, and Tumanov's result gives $\ell\le2$.

\begin{lemma}\label{ft:collinear}
Suppose that $r=n$ and that for every solution of the first odd equation
\begin{equation}\label{ft:odd}
 B_\chi A B_\chi=B_{\eta(\chi)}
\end{equation}
the quadratic vector $\eta(\chi)$ is collinear with $\chi$. Here the constant factor in the odd equation has been absorbed into $\eta$. Then for $a>0$ we have
\[
 \begin{array}{c|ccc|cc}
 &\ell&d&\delta&\dim_\RR g_1&\dim_\RR g_2\\\hline
 t=0&0&1&0&0&0\\
 t>0&2&t+1&t&2t&t^2
 \end{array}
\]
For $a=0$ we have $(\ell,d,\delta)=(2,n,n)$ with profile $(2n,n^2)$.
\end{lemma}
\begin{proof}
Collinearity means that $\eta(\chi)=l(\chi)\chi$ for a linear form $l$.
For generic $\chi$, the map $B_\chi$ is injective. Equation \eqref{ft:odd} gives $AB_\chi=l(\chi)I$. Writing $l(\chi)=\chi^\top c$, we obtain $A\pi(z\chi^\top)=z\chi^\top c$. Rank-one matrices span the entire matrix space. Thus $A(W)=Wc$ and $c\in U$. Conversely, all such parameters are admissible.

By the column property of even fields, $C(W)z=WBz$ for a constant matrix $B$ with $\im B\subset U$. The first even equation reads $b'(W)[h]=\pi(WBh+hB^\dagger W)$ for rank-one matrices and hence, by linearity, for all matrices. The symmetry of the second derivatives gives $\pi(hD_0h'-h'D_0h)=0$ for all $h,h'$, where $D_0=B-B^\dagger$.
If $U=0$, then $B=0$. Otherwise set $h=I$ and choose $0\ne u\in U$. Applying the preceding identity to this vector gives $D_0h'u=h'D_0u$. First vary $h'$ subject to $h'u=0$. This shows that the image of the chosen vector under the skew-Hermitian part is proportional to that vector. Now allow $h'u$ to vary arbitrarily. It follows that $D_0$ is scalar. For $a>0$ the block on $U^\perp$ vanishes, so $D_0=0$. For $a=0$ the same symmetry condition implies that the matrix is Hermitian, since a scalar multiple of every commutator must vanish (for $n=1$ use the second even equation).
Thus $B=B^\dagger$ and $BK=KB=0$ for every $K\in\mathcal K$, and the even field is $Y=(WBz,\pi(WBW))$. Direct substitution verifies tangency.

After the linear shear is separated, the mixed flow is given by the equation
\[
 R=(z\ W),\quad \dot R=R E R,\qquad
 E=\left(\begin{array}{c}\alpha^\top\\ B\end{array}\right),
 \quad\rank E\le t.
\]
Here $\alpha^\top K=0$ and $KB=BK=0$. The flow is $(I-\varepsilon RE)^{-1}R$. Adding $K$ to $W$ leaves $RE$ unchanged, and $(I-\varepsilon RE)^{-1}K=K$. Thus the flow is well defined on the quotient. All minors of $RE$ of order greater than $t$ vanish. Hence both the determinant and the adjugate in the inverse matrix have degree at most $t$. This gives $\delta\le t$ and $d\le t+1$. In the full case we obtain $d\le n$, since the adjugate has degree at most $n-1$.
To see that the bounds are sharp, take $B=\op{pr}_U$ and $\alpha=0$. On the diagonal block corresponding to $U$, the normal coordinates $u_j$ transform into $u_j/(1-\varepsilon u_j)$.
Their common denominator has degree $t$. If $U^\perp$ is nonzero, a fixed tangential coordinate on this section gives a numerator of degree $t+1$. In the full case the same diagonal flow gives degree $n$. The parameter counts also give the stated dimensions of the graded components.
\end{proof}

\vspace{3ex}

\begin{lemma}\label{ft:planes}
Assume either $n\ge3$ and $a\le2n-2$, or $n\ge4$ and $a=2n-1$. If there is a solution of \eqref{ft:odd} for which $\eta(\chi)$ is not collinear with $\chi$ for generic $\chi$, then $a\ge2n-2$. For $a=2n-2,2n-1$, after a change of coordinates, the system contains a subsystem in $m=n-1$ variables. It is the full Hermitian system in the first case and has codimension $m^2-1$ in the second.
In both cases, there is only one additional form.
\end{lemma}
\begin{proof}
For generic values of the parameter, $P_\chi=\Span\{\chi^\top,\eta(\chi)^\top\}$ is a two-dimensional space of rows. For any row space $P$ let $\mathcal K(P)$ denote the subspace of $\mathcal K_\CC$ consisting of matrices whose rows belong to $P$. Equation \eqref{ft:odd} implies $z\eta(\chi)^\top-(AB_\chi z)\chi^\top\in\mathcal K(P_\chi)$.
These matrices span a space of dimension $n$. For generic $\chi$ we have $\dim\mathcal K(P_\chi)=n$, since $B_\chi$ is injective.
Hence $\dim\mathcal K(P_\chi\cap P_\psi)\ge2n-a\ge1$.
Any two distinct planes in the family therefore meet in a line. A family of pairwise intersecting planes either has a common line $L$ or lies in a fixed three-dimensional space. To see this, take two distinct planes and consider a third plane that does not contain their line of intersection. Every further plane either meets the first two in distinct lines or contains their common line and meets the third in a different line. In either case it lies in the sum of the first two planes. The second alternative is impossible for $n\ge4$, since $\chi$ is generic. For $n=3,a\le4$, three planes with no common line give three independent lines of intersection. Each line contributes at least two dimensions to $\mathcal K_\CC$, and these contributions are independent, again a contradiction.

Set $b_L=\dim\mathcal K(L)$. Taking the quotient of the row space by $L$ and choosing $n-1$ independent directions, we obtain
\begin{equation}\label{ft:dimension}
 a-b_L\ge(n-1)(n-b_L),\qquad a\ge2b_L-1.
\end{equation}
The second inequality follows from invariance of $\mathcal K_\CC$ under taking adjoints. In unitary coordinates with $L=\CC e_0^\top$, the matrices in $\mathcal K(L)$ and their conjugate transposes overlap in a block of dimension at most one. For $a\le2n-2$, the inequalities \eqref{ft:dimension} give $b_L=n-1$ and $a=2n-2$. For $a=2n-1$ we obtain $b_L\in\{n-1,n\}$. But $b_L=n$ would force $\mathcal K_\CC$ to contain all matrices supported on the first row or the first column, giving the original forms a nontrivial common kernel. Hence again $b_L=n-1$.

We conclude with the following structural argument.
Write $\mathcal K(L)=V_L e_0^\top$, $\dim V_L=m$, and $\eta(\chi)=l(\chi)\chi+Q_2(\chi)e_0$, $Q_2\not\equiv0$.
For generic values of the parameter, $D_\chi=AB_\chi-l(\chi)I$ has rank one and fixed kernel $V_L$. Indeed, deleting the first column in $\mathcal K(P_\chi)$ leaves a one-dimensional image, and $D_\chi z=0$ together with $Q_2(\chi)\ne0$ implies $z\in V_L$.
We can therefore write $D_\chi=v(\chi)f$ with a vector-valued linear map $v$ and a fixed linear functional $f$. After deletion of the first column the image of $\mathcal K_\CC$ contains all matrices $v(\chi)\xi^\top$ with $\chi=(\chi_0,\xi)$.
In the two boundary cases this image has dimension $m$ and $m+1$, respectively. If $v$ has rank at least two, multiplying two independent linear components by the coordinates of $\xi$ gives at least $2m-1$ independent quadratic polynomials. Essential dependence on $\chi_0$ cannot lower this bound. This exceeds the dimension of the image in both cases, since $m\ge2$ on the first boundary and $m\ge3$ on the second.
Therefore, $v$ has a one-dimensional image $\CC u$. The projected space contains $u\CC^{1\times m}$. Invariance of the original space under taking adjoints implies that it also contains the projection of $e_0V_L^\dagger$, of dimension at least $m-1$. If $u,e_0$ are independent, the sum has dimension at least $2m-1$, again a contradiction.
Thus $u\in\CC e_0$, and the compression of $\mathcal K_\CC$ to the complementary block of size $m$ has dimension zero or one, respectively.
Taking orthogonal complements gives the required subsystem.
\end{proof}

For $1\le a\le2n-3$, Lemmas \ref{ft:collinear} and \ref{ft:planes} show that $t$ determines the complete type. All values $0\le t\le n-\lceil\sqrt{a}\rceil$ occur. Necessity follows from $a\le(n-t)^2$. For sufficiency choose a space of missing forms on $U^\perp$ containing the identity on this block and extend the forms by zero on $U$.
The nondegeneracy of the original forms follows from $k>(n-1)^2$.

On the first boundary $a=2n-2$, Lemma~\ref{ft:planes} reduces the noncollinear case to two models with $x\in\CC^{n-1}$ and $y\in\CC$,
\[
 H^{\rm I}=(x\xi^\top,y\eta),\qquad
 H^{\rm II}=(x\xi^\top,y\xi_1+x_1\eta).
\]
The first model is a direct product of the full Hermitian quadric and a hyperquadric, with $(\ell,d,\delta)=(2,n,n)$.
For the second model, the full calculation of the odd and even components and of the general mixed flow in Appendix B, subsection~\ref{lat:sec:edge1}, gives $(2,3,2)$.
Both models have the same positive profile $(2n,(n-1)^2+1)$.
Thus even the dimensions of all positive components together with the CR type do not determine the Cremona degree.

On the second boundary $a=2n-1$, with $n\ge4$, the structural reduction leaves a subsystem $\pi_0(x\xi^\top)$ with $\ker\pi_0=\CC K$ and $K=K^\dagger\ne0$, together with one additional form. Completing the square and applying a linear normalization lead to three cases.
\[
 |y|^2,\qquad |y|^2+x^\dagger Jx,\qquad
 2\Rea(x_1\bar y)+x^\dagger Jx.
\]
In the second case we require $\tr(JK)\ne0$. The first case is a direct product of a quadric of type $(m,m^2-1)$ and a hyperquadric. If $t_0=\dim\ker K$, the degree is $t_0+2$. This realizes all degrees from two to $n$ at length two. In the second case the model is either rigid or has $(\ell,d,\delta)=(2,t_0+1,t_0)$. The third case gives $(2,2,0)$ or $(2,3,2)$. The completeness of these calculations, including all mixed elements, is proved in Appendix B, subsection~\ref{lat:sec:edge2}.
For a rigid example on this boundary, take $\mathcal K$ containing $I_n$ and a Hermitian matrix $J_0$ with simple spectrum. In the noncollinear case their compressions to a hyperplane would be proportional, forcing $J_0-\lambda I_n$ to have rank at most two, which is impossible for $n\ge4$.
The collinear branch is rigid because the common kernel of $\mathcal K$ is zero.

\paragraph{Results for the upper strip.}
The following result combines the parameters computed above with the calculations in Appendix~\ref{app:lattice}. This determines the complete type and refines the earlier classification of pairs $(\ell,d)$. For $n=3$ the proofs for the four-parameter projections cover $a\le2n-2$. The boundary computations require independent review.

\begin{corollary}\label{ft:five-upper}
For $n\ge4$ and $(n-1)^2\le k\le n^2$ the following table of triples $(\ell,d,\delta)$ determines all complete types. Here $a=n^2-k$, and we set $b_a=n+1-\lceil\sqrt a\rceil$ for $a>0$.
\begin{center}
\small
\begin{tabular}{|c|p{107mm}|}\hline
$a$&All realizable triples $(\ell,d,\delta)$\\\hline
$0$&$(2,n,n)$\\\hline
$1\le a\le2n-3$&$(0,1,0)$; $(2,d,d-1)$, $2\le d\le b_a$\\\hline
$2n-2$&$(0,1,0)$; $(2,d,d-1)$, $2\le d\le b_a$; $(2,3,2)$; $(2,n,n)$\\\hline
$2n-1$&$(0,1,0)$; $(2,d,d-1)$, $2\le d\le n$; $(2,2,0)$\\\hline
\end{tabular}
\end{center}
\end{corollary}
\begin{proof}
Up to and including the first boundary, the assertion follows from Lemma~\ref{ft:collinear} and the two noncollinear models with triples $(2,n,n)$ and $(2,3,2)$. On the second boundary, Case I in Appendix~\ref{app:lattice}, subsection~\ref{lat:sec:edge2}, yields every triple $(2,d,d-1)$ with $2\le d\le n$. Case II gives either a trivial positive group or a triple of the same form. Case III yields $(2,3,2)$ or $(2,2,0)$. For example, the latter occurs in the model with a cross term when $K=I_{n-1}$ and $J=0$. Indeed, $Ke\ne0$, and there exists a nonzero Hermitian matrix $P$ satisfying $PKe=0$. Nondegeneracy follows from that of the matrix subsystem together with the cross term. The collinear branch does not add new triples. The appendix gives a rigid model. Completeness follows from the structural classification used for the pairs $(\ell,d)$.
\end{proof}
The fifth parameter can distinguish models of the same length and Cremona degree. On the second boundary, for $d=2$, both $\delta=0$ and $\delta=1$ occur. By the corollary, region $C$ of the five-dimensional lattice is also empty in this strip. This stronger result relies on the completeness of the structural classification in Appendix~\ref{app:lattice}.

In particular, the degree spectrum can have gaps. For example,
\[
 \mathcal D(5,17,2)=\{2,3,5\}.
\]
The four-parameter cells of degrees three and five belong to $A_4$, and the cell of degree four belongs to $B_4$.
For $n\ge5$ and $k=(n-1)^2+1$ the gap immediately below degree $n$ has size $\lceil\sqrt{2n-2}\rceil-2$ and grows without bound as $n$ increases.
A change in codimension can close the gap, as the following table shows.
\[
 \begin{array}{c|c}
 k&\mathcal D(6,k,2)\\\hline
 27&\{2,3,4\}\\
 26&\{2,3,6\}\\
 25&\{2,3,4,5,6\}
 \end{array}
\]
Realizability therefore need not be monotone in $k$.
A study confined to the maximum degree would miss precisely these phenomena.

\vspace{3ex}

When $n$ and $k$ are allowed to vary, the projection of the lattice of realizable types onto the $\ell$-axis has no gaps. This is a much stronger statement than the existence of a single example of odd length.

\begin{theorem}\label{thm:all-lengths}
For every integer $\ell\ge0$ there exists a nondegenerate CR quadric whose positive Lie algebra has length exactly $\ell$.
For every $m\ge4$ the quadric in coordinates $z,\zeta\in\CC^m$, $w_{ij}\in\CC$ ($1\le i<j\le m$), $u,v\in\CC$ defined by the equations
\begin{eqnarray*}
 \Ima w_{ij}&=&i(z_i\bar z_j-z_j\bar z_i),\\
 \Ima u&=&\sum_{i=1}^{m}(z_i\bar\zeta_i+\zeta_i\bar z_i),\\
 \Ima v&=&i\sum_{i=1}^{m}(z_i\bar\zeta_i-\zeta_i\bar z_i),
\end{eqnarray*}
is nondegenerate and has invariants
\begin{equation}\label{eq:all-lengths}
 \boxed{(n,k,\ell)=\left(2m,\ {m(m-1)\over2}+2,\ m-2\right).}
\end{equation}
Moreover, $\dim_\RR g=(m+1)(2m+1)+2^{m+1}+2$.
\end{theorem}

\begin{proof}
We compute the full Tanaka prolongation of this family in Appendix~\ref{app:spinor}, subsection~\ref{sp:all-lengths-proof}.
Its highest weight is $m-2$ for $m\ge4$. Thus for any prescribed $\ell\ge2$ we need only take $m=\ell+2$.
For $\ell=0$ we use a rigid quadric of type $(2,3)$ and for $\ell=1$ a null quadric of type $(3,2)$. See the subsection~\ref{lat:sec:small} of Appendix B. This completes the proof.
\end{proof}

In particular, we have the explicit choice
\[
 n=2\ell+4,\qquad k={ (\ell+2)(\ell+1)\over2}+2\qquad(\ell\ge2).
\]
Corollary~\ref{thm:min-codim-even} determines the least codimension for each positive even length. For odd lengths the general problem remains open. Minimizing $n$ is a separate problem. The theorem leaves the degrees $d,\delta$ of the general half-spin model undetermined. It establishes realizability of the triple $(n,k,\ell)$, which specifies only the first three entries of the complete type. For $m=5$ the same appendix gives $d=\delta=3$.

The table lists the first members of the series and the dimensions of their full Lie algebras. The entries follow from the formulas in Theorem~\ref{thm:all-lengths}. A dash indicates that the corresponding degrees are not computed in this paper.
\begin{center}
\small
\begin{tabular}{|c|c|c|c|r|c|}\hline
$m$&$n$&$k$&$\ell$&$\dim_\RR g$&$(d,\delta)$\\\hline
4&8&8&2&79&---\\
5&10&12&3&132&$(3,3)$\\
6&12&17&4&221&---\\
7&14&23&5&378&---\\
8&16&30&6&667&---\\
9&18&38&7&1216&---\\\hline
\end{tabular}
\end{center}
This series complements the extremal matrix examples of Section~\ref{app:sharp-length}. There, the degree of the PDE solutions and explicit fields yield the prescribed even lengths in the least possible codimension. Here, representation theory and the full Tanaka prolongation give all lengths, including odd ones. Computing $d,\delta$ also requires studying the Cremona action of the finite transformations.

\vspace{3ex}

We now list the principal families of complete types. The following table includes only models for which all five invariants have been computed.
\begin{center}
\small
\begin{tabular}{|p{65mm}|p{78mm}|}\hline
$(n,k,\ell,d,\delta)$&Model or condition\\\hline
$(n,1,2,1,1)$&hyperquadric, $n\ge1$\\\hline
$(n,k,0,1,0)$&rigid quadrics whenever they exist\\\hline
$(n,k,1,1,1)$&projective null quadrics, $2\le k<n$\\\hline
$(n,k,1,2,0)$&polynomial models, $n\ge4$, $k=3,4$\\\hline
$(m,m^2,2,m,m)$&full Hermitian quadric\\\hline
$(2m,m^2+1,4m-2,2m,2m)$&extended matrix quadric, $m\ge2$\\\hline
$(4,5,6,4,4)$&Meylan's quadric ($m=2$)\\\hline
$(n,4,4,4,2)$&exceptional quadric and its extensions, $n\ge4$\\\hline
$(10,12,3,3,3)$&half-spin quadric\\\hline
$(m,m,2,m,m)$&product of $m$ hyperquadrics of type $(1,1)$\\\hline
$(3m,2m,1,m,m)$&product of $m$ projective quadrics of type $(3,2)$\\\hline
\end{tabular}
\end{center}
For comparison with earlier results we also give a more extensive table of four-parameter projections. For a given projection the fifth parameter may vary or may be unknown.
\begin{center}
\small
\begin{tabular}{|p{60mm}|p{83mm}|}\hline
$(n,k,\ell,d)$&Model or condition\\\hline
$(n,1,2,1)$&hyperquadric, $n\ge1$\\\hline
$(n,k,0,1)$&rigid quadrics, $n\ge3$, $2\le k<n^2$, and also $(2,3,0,1)$\\\hline
$(n,k,1,1)$&$2\le k<n$, projective null quadrics\\\hline
$(n,k,1,2)$&$n\ge4$, $k=3,4$, polynomial models\\\hline
$(n,k,2,d)$&$n\ge k\ge2$, $2\le d\le k$\\\hline
$(n,n^2,2,n)$&full Hermitian quadric\\\hline
$(n,4,4,4)$&$n\ge4$, exceptional quadric and its extensions (Appendix~\ref{app:exceptional-four})\\\hline
$(2m,m^2+1,4m-2,2m)$&$m\ge2$, extended matrix quadric (Section~\ref{sec:collected})\\\hline
$(10,12,3,3)$&half-spin example (Appendix~\ref{app:spinor})\\\hline
\end{tabular}
\end{center}
The last example belongs to the half-spin series of Theorem~\ref{thm:all-lengths}, which realizes all lengths when $n,k$ are allowed to vary.
Of this series the two tables include only the case $m=5$, for which the exact values of $d$ and $\delta$ are known. By Proposition~\ref{ft:product}, the exceptional family of codimension four yields $(n,k,4,k)$ for $n\ge k\ge4$.

The classifications of Shevchenko and Palinchak and the calculations in Appendix~\ref{app:lattice} and the subsection~\ref{app:k3} of Appendix A completely determine the slices $k=1,2$. For $k=3$ they give $\ell\le2$ and $d\le3$. In this latter slice the possible pairs for $n=2$ are $(0,1),(2,2)$, and those for $n=3$ are $(0,1),(2,2),(2,3)$. For $n\ge4$ the pairs $(1,1),(1,2)$ also occur. The remaining question for $k=3$ is whether $(n,3,1,3)$ is realizable for $n\ge4$. Absence from the tables alone does not rule out a type.

For $k=4$, Appendix~\ref{app:k4} proves $d\le4$ when $r=4$. When $r=2$ we have the full Hermitian quadric of type $(2,4)$ and degree two.
The subsection~\ref{lat:sec:small} of Appendix B also proves $d\le4$ for type $(3,4)$ independently of the completeness of Anisova's list. For example, this still leaves open whether the pair $(2,4)$ occurs for $(n,k)=(3,4)$.
The remaining case of the degree conjecture for $k=4$ is confined to $n\ge4$, $r=3$ and $\ell\in\{2,3,4\}$, with a primitive polynomial relation of degree one or two among the columns $H_jz$. The classification of the lattice poses further questions about specific lengths and degrees, including the realizability of $(n,4,3,3)$ and $(n,4,4,3)$.

\paragraph{How the five methods interact.}
The grading determines the admissible components and translates the length into bounds on the degrees of vector fields. Segre geometry imposes rank restrictions and controls the cyclic subspaces. The fundamental principle and characteristic modules constrain the solution space and bound the highest weight. Invariant theory identifies the space of missing forms and the normal forms of the boundary families. The Cremona action gives the exact degrees and the direct product formula, which yields new cells in $A$.
To obtain bounds we use several structural invariants in addition to the five main parameters. These are $r$, the dimension profile $(\dim_\RR g_j)$, the indices $s,c,\nu$ and, in the upper strip, $t$. The ordinary degree of the fields and the order of the determining jet are already expressible in terms of the length and hence are not independent coordinates.

\clearpage
\section*{Appendices}
\addcontentsline{toc}{section}{Appendices}
\appendix

\section{Characteristic modules, Hilbert functions, and finite operators}
\label{sec:mb-optional-module}

The module formulation brings together three operations already used above. We write down linear equations, differentiate them, and count the free coefficients in a solution. This connection with finite linear systems is sufficient to understand the Hilbert function.

\paragraph{The ring and the module generators.}
Set
\begin{equation}
 R_{\partial}=\CC[\zeta_1,\ldots,\zeta_k]=\Sym W,
 \qquad \zeta_i\longleftrightarrow\partial_{w_i}.
 \label{mod_ring}
\end{equation}
This is the polynomial ring in the formal symbols for differentiation.
For example, $\zeta_1^2\zeta_2$ represents the operator $\partial_{w_1}^2\partial_{w_2}$.
The subscript $\partial$ indicates that we are working with differential symbols. Denote the homogeneous component of degree $d$ by $R_{\partial,d}$. Below, $\mathcal R_1,\mathcal R_2$ denote rows of equations, not additional rings.

The unknown function $a=(a_1,\ldots,a_n)$ has $n$ components.
To describe operators acting on these components, introduce
\[
 \mathcal F_{\partial}
       =R_{\partial}\otimes V^*
       =R_{\partial}e^1\oplus\cdots\oplus R_{\partial}e^n.
\]
The generator $e^j$ selects the $j$-th component.
The vector $\varpi=\sum_j\varpi_j(\zeta)e^j$ defines one scalar row of the system:
\[
 \varpi(\partial)a=\sum_j\varpi_j(\partial_w)a_j.
\]
For example, $\zeta_1e^1+\zeta_2e^2$ represents the equation $\partial_{w_1}a_1+\partial_{w_2}a_2=0$.
Thus the free module $\mathcal F_{\partial}$ has rank $n$, whereas the ring $R_{\partial}$ has $k$ variables.

\paragraph{Equations and their consequences.}
Multiplying a row by $\zeta_i$ amounts to differentiating the corresponding equation with respect to $w_i$.
All polynomial linear combinations of the original rows form a submodule $\mathcal M_{\rm rel}\subset \mathcal F_{\partial}$.
In other words, the submodule contains the initial equations and all their consequences with constant coefficients.
In the quotient $\mathcal F_{\partial}/\mathcal M_{\rm rel}$ the rows of $\mathcal M_{\rm rel}$ are set equal to zero. They are precisely the \emph{relations} among the generators.

For the auxiliary system, $\mathcal R_2\subset R_{\partial,2}\otimes V^*$ is the space of quadratic rows obtained by equating coefficients of like monomials in $z,\chi$ in \eqref{mb:n2}.
For the full odd system, first eliminate $\Gamma^\#$ from \eqref{mb:n1}. The conditions for the existence of $\Gamma^\#$ are linear in $a'$.
Their rows form $\mathcal R_1\subset R_{\partial,1}\otimes V^*$.
Thus,
\begin{eqnarray}
 \mathcal C_1
 &=&\mathcal F_{\partial}/(R_{\partial}\mathcal R_2),\nonumber\\
 \mathcal C_2
 &=&\mathcal F_{\partial}/(R_{\partial}\mathcal R_1+R_{\partial}\mathcal R_2).
 \label{mod_two_modules}
\end{eqnarray}
The additional relations from the first system induce a natural surjection from $\mathcal C_1$ onto $\mathcal C_2$.
The auxiliary module is useful for general degree bounds. The full odd module determines the parameters of the odd vector fields on the quadric.

\paragraph{Degrees and the Hilbert function.}
Assign degree one to each $\zeta_i$ and degree zero to each $e^j$.
Let $(\mathcal F_{\partial})_d$ denote the space of homogeneous rows of degree $d$.
In this grading the degree equals the order of the differential operator and corresponds to the ordinary degree of $a_d(w)$ in $w$.
The reconstructed odd field has weight $2d-1$.

Since the relations are homogeneous, the quotient inherits the grading $\mathcal C_d=(\mathcal F_{\partial})_d/(\mathcal M_{\rm rel})_d$.
For the full system
\[
 (\mathcal M_{\rm rel})_d=R_{\partial,d-1}\mathcal R_1+R_{\partial,d-2}\mathcal R_2,
 \qquad R_{\partial,j}=0\quad(j<0).
\]
The Hilbert function is a sequence of integers
\begin{equation}
 \mu_{\mathcal C}(d)=\dim_\CC\mathcal C_d
   =n{{k+d-1}\choose d}-\dim_\CC(\mathcal M_{\rm rel})_d.
 \label{mod_hilbert_function}
\end{equation}
The last term is calculated as the rank of the matrix of rows of this degree.
For the auxiliary system, retain only the term $R_{\partial,d-2}\mathcal R_2$ in the space of relations.
The Hilbert series encodes these numbers in a single formula.
\begin{equation}
 \op{Hilb}_{\mathcal C}(\upsilon)=\sum_{d\ge0}\mu_{\mathcal C}(d)\upsilon^d.
 \label{mod_hilbert_series}
\end{equation}
The degree bound proved above ensures that this series is a polynomial.

\paragraph{Why these numbers count solutions.}
The row $\varpi\in (\mathcal F_{\partial})_d$ acts on a homogeneous polynomial $a_d$ and gives the number
\begin{equation}
 \langle \varpi,a_d\rangle
       =\sum_j\bigl(\varpi_j(\partial)a_{d,j}\bigr)(0).
 \label{mod_pairing}
\end{equation}
This pairing is nondegenerate because $\partial^\alpha$ extracts the coefficient of $w^\alpha$ multiplied by the nonzero factor $\alpha!$.
A polynomial $a_d$ satisfies the system if and only if \eqref{mod_pairing} is zero for all $\varpi\in(\mathcal M_{\rm rel})_d$.
Indeed, the rows in $(\mathcal M_{\rm rel})_d$ test every coefficient of each polynomial obtained by applying an original operator to $a_d$.
Consequently,
\begin{equation}
 (\mathcal C_d)^*
   \simeq
   \{\hbox{homogeneous solutions of degree }d\hbox{ of the corresponding system}\}.
 \label{mod_duality}
\end{equation}
Here $*$ denotes the usual dual of a complex vector space. The quotient encodes the differential relations, and its dual encodes the admissible solutions.

Therefore, $\mu_1(d)$ and $\mu_2(d)$ are equal to the number of free complex coefficients of the solutions of their respective systems.
We always have
\[
 \mu_2(d)\le \mu_1(d),\qquad
 \mu_1(0)=\mu_2(0)=n,\qquad \mu_1(1)=nk.
\]
For the full odd module,
\[
 \dim_\RR g_{2d-1}=2\mu_2(d).
\]
The index of the last nonzero coefficient gives $p_1$ or $p_2$. The value $\op{Hilb}_{\mathcal C}(1)$ is the dimension of the entire space of polynomial parameters of the corresponding system.

The simplest illustration is the scalar equation $a''(w)=0$.
It corresponds to $R_{\partial}=\CC[\zeta]$ and $\mathcal C=R_{\partial}/(\zeta^2)$.
The classes $1,\zeta$ survive in the quotient, so the Hilbert series is $1+\upsilon$ and the solutions are $c_{{\rm sc},0}+c_{{\rm sc},1}w$.
Adding the equation $a'(w)=0$ imposes the new relation $\zeta=0$. The series then reduces to $1$, and only constants remain.

\paragraph{Support and finite operators.}
We may also regard $R_{\partial}$ as the ring of polynomial functions on the frequency space $W^*$.
Proposition~\ref{mb:frequency} means that the support of each of the two modules is $\{0\}\subset W^*$.
The frequency space differs from $W$, which contains the cone of directions $\Sigma$.
Knowing only that the support is $\{0\}$ does not determine the maximum degree of the solutions.
The maximum degree is one less than the smallest integer ${N_{\mathcal C}}$ such that $\mathcal J_0^{N_{\mathcal C}}\mathcal C=0$, where $\mathcal J_0=(\zeta_1,\ldots,\zeta_k)$.
Equivalently, every product of ${N_{\mathcal C}}$ differentiation symbols acts as zero on the quotient. Here
\[
 {N_{\mathcal C}}=1+\max\{d:\mathcal C_d\ne0\}.
\]

Let $[e^j]$ denote the classes of the generators in $\mathcal C$ and $U_i$ the operators of multiplication by $\zeta_i$ on this finite-dimensional vector space.
These operators commute, and every product of $N_{\mathcal C}$ of them vanishes.
For a complex linear functional $\varphi\in\mathcal C^*$, define the components of the solution by
\begin{equation}
 a_{\varphi,j}(w)
 =\varphi\left(\exp\left(\sum_{i=1}^k w_iU_i\right)[e^j]\right)
 =\sum_{|\alpha|<N_{\mathcal C}}
       \frac{\varphi(U^\alpha[e^j])}{\alpha!}w^\alpha.
 \label{mb:finite-exponential}
\end{equation}
Here $U^\alpha=U_1^{\alpha_1}\cdots U_k^{\alpha_k}$, and the index $j$ selects the component of the vector $a_\varphi$.
This is a finite sum, and it gives all the solutions of the corresponding system.
The inverse map assigns to a solution $a$ the functional
\[
 \left[\sum_j\varpi_je^j\right]
       \longmapsto\sum_j\bigl(\varpi_j(\partial)a_j\bigr)(0).
\]
The equations and their differential consequences ensure that the map is well defined. Taylor's formula shows that the two maps are mutually inverse.
Moreover,
\[
 \partial_{w_i}a_\varphi=a_{\varphi\circ U_i}.
\]
The Hilbert function counts solutions degree by degree.
The operators $U_i$ also describe how differentiation takes one solution to another.
For Lie brackets, the form $H$ and reconstructed vector fields are also needed.

In the terminology of Ehrenpreis and Palamodov, the vectors $a_\varphi$ are polynomial multipliers at frequency $0$.
The corresponding Noetherian operators have the form
\[
 N_\varphi(\varpi)=\sum_{j,\alpha}
    \frac{\varphi(U^\alpha[e^j])}{\alpha!}
                 (\partial_\zeta^\alpha\varpi_j)(0).
\]
They simply evaluate $\varphi([\varpi])$.
For a basis of the dual space, $\varpi\in\mathcal M_{\rm rel}$ holds if and only if all these values vanish.
This is a finite-dimensional special case of the correspondence in \cite[Theorem~4.4]{AHMS2023}.

Finally, the cubic lemma has a symbolic version.
The matrix symbol of the auxiliary system is
\[
 P_{\rm sym}(z,\chi;\zeta)=\zeta(H(z,\chi))^2B_\chi.
\]
For fixed $z$ and an arbitrary increment $\chi_{\rm dir}$, differentiation with respect to $\chi$ gives
\begin{eqnarray*}
 &&\zeta(H(z,\chi))\partial_{\chi,\chi_{\rm dir}}P_{\rm sym}
       -2\zeta(H(z,\chi_{\rm dir}))P_{\rm sym}\\
 &&\hspace{20mm}=\zeta(H(z,\chi))^3B_{\chi_{\rm dir}}.
\end{eqnarray*}
Here $\partial_{\chi,\chi_{\rm dir}}$ denotes the directional derivative with respect to $\chi$ in the direction $\chi_{\rm dir}$.
The rows on the left are consequences of the original quadratic rows.
Since the rows of all the $B_{\chi_{\rm dir}}$ span $V^*$, we obtain
\[
 \bigl(\zeta(h)^3:\ h\in\Sigma\bigr)
       \subset\op{Ann}\mathcal C_1.
\]
The annihilator $\op{Ann}\mathcal C$ consists of the polynomials that annihilate every class in the module.
Thus the geometry of the directions $\Sigma$ bounds the degree of the admissible differential data at $0$.

{\it The even characteristic module.}
The system for $f_a$ in subsection~\ref{sec:even-g0} defines an ordinary graded module over $R_{\partial}=\CC[\zeta_1,\ldots,\zeta_k]$, where $\zeta_j$ corresponds to $\partial_{w_j}$.
\[
 \mathcal C_3
       =R_{\partial}^{N_0}/\mathcal R_3,
 \qquad N_0=\dim_\RR g_0.
\]
The submodule $\mathcal R_3$ is generated by rows of degrees one and two.
When complexifying the unknowns $f_a$ we must write
\[
 C=\sum_a f_a C_a,\qquad
 \widehat C=\sum_a f_a C_a^\#;
\]
where $C_a^\#$ denotes entrywise conjugation of a constant matrix.
In the second formula the $f_a$ themselves are not conjugated.
Otherwise, the complex linearity of the system would be lost.

This module has support $\{0\}$, and
\[
 \dim_\CC(\mathcal C_3)_d=\mu_3(d)=\dim_\RR g_{2d}.
\]
The normal constants $b_0$, i.e. $g_{-2}$, are added separately.
In the series of the odd and even modules the exponent records the degree in $w$.
Substituting $\upsilon^2$ and accounting for the shift in odd weights, we obtain the dimension series of the entire algebra
\[
 k \upsilon^{-2}+2\upsilon^{-1}\op{Hilb}_{\rm odd}(\upsilon^2)
             +\op{Hilb}_3(\upsilon^2).
\]
For example,
\begin{eqnarray*}
 Q_{4,4}:\quad \op{Hilb}_{\rm odd}(\upsilon)&=&4+7\upsilon+3\upsilon^2,\\
 \op{Hilb}_3(\upsilon)&=&14+11\upsilon+\upsilon^2;\\[2mm]
 Q_{4,5}:\quad \op{Hilb}_{\rm odd}(\upsilon)&=&4+10\upsilon+8\upsilon^2+2\upsilon^3,\\
 \op{Hilb}_3(\upsilon)&=&17+21\upsilon+8\upsilon^2+\upsilon^3.
\end{eqnarray*}
The first profile is taken from \cite{B26}. The second is computed together with the odd part in subsection~\ref{sec:even-matrix-profile}.

The module of coefficients $f_a$ describes solutions up to normal translations. It loses the relation to derivatives of lower order. For instance, constant $f_a$ may correspond to $b=J_bw$ whose derivative is a nonzero translation.
To retain this information, use the original system for $(C,\widehat C,b)$ and grade the dual generators.
Denote by $e_{C,ij},e_{\widehat C,ij},e_{b,a}$ the generators selecting the components $C_{ij},\widehat C_{ij},b_a$, respectively.
They are assigned degrees
\[
 \deg e_{C,ij}=\deg e_{\widehat C,ij}=0,\qquad
 \deg e_{b,a}=-1.
\]
These are the degrees of the generators of the free module, distinct from the degrees of the functions $C,b$.
For example, for a homogeneous field of weight $2d$ the functions $C,\widehat C$ have degree $d$ and the function $b$ has degree $d+1$.
The corresponding differential rows all have the same degree $d$ in the module.
In the shifted grading, degrees $d\ge-1$ correspond to weights $2d$. Degree $-1$ accounts for exactly $k$ normal translations.
We do not need this refinement for the calculations presented here.

{\it Direct proof by differentiation for the columns of $C$.}
\label{app:even-columns}

In the system \eqref{ev:complex1}--\eqref{ev:complex3}, choose a constant vector $c\in V$ and set
\[
 h_z=H(z,\chi),\qquad h_c=H(c,\chi).
\]
The symmetry of the second derivatives $b$ gives
\begin{eqnarray*}
 H((\partial_{h_c}C)z,\chi)+H(z,(\partial_{h_c}\widehat C)\chi)
 &=&H((\partial_{h_z}C)c,\chi)\\
 &&{}+H(c,(\partial_{h_z}\widehat C)\chi).
\end{eqnarray*}
Polarizing \eqref{ev:complex2} in $z,c$ gives
\begin{eqnarray*}
 H((\partial_{h_c}C)z,\chi)+H((\partial_{h_z}C)c,\chi)
 &=&H(z,(\partial_{h_c}\widehat C)\chi)\\
 &&{}+H(c,(\partial_{h_z}\widehat C)\chi).
\end{eqnarray*}
By subtracting these equations, we obtain
\[
 H((\partial_{h_z}C)c,\chi)=H(z,(\partial_{h_c}\widehat C)\chi).
\]
This is the first odd system for $a_c=Cc$ with quadratic coefficient
\[
 \Gamma_c^\#(\chi,\chi)=-2i(\partial_{h_c}\widehat C)\chi.
\]
Differentiating the resulting bilinear identity with respect to $h_z$ and equation~\eqref{ev:complex2} with respect to $h_c$, and using \eqref{ev:complex1}, we obtain
\[
 \partial_{h_z}^2\partial_{h_c}b
       =2H((\partial_{h_z}^2C)c,\chi).
\]
Polarizing $\partial_{H(z,\chi)}^3b=0$ in $z$ with $\chi$ fixed shows that the left-hand side vanishes.
Thus the second odd system also holds.
This proves Proposition~\ref{ev:columns} within the constant coefficient method.

{\it Refining the degree bound using the coefficients of vector fields.}
The basic bound \eqref{cb:ND} does not require the following refinements, but they are useful when computing a specific group.
Choose a basis $X_1,\ldots,X_{M}$ of $g\otimes\CC$ and form the $N\times M$ matrix $V_{\rm ev}(Z)$ whose columns are the coefficient vectors of these fields.
Let $\delta_{\rm ev}$ be the maximum degree of a nonzero minor of order $N$ of this matrix.
Then
\begin{equation}
\label{cb:minor-bound}
d\le\delta_{\rm ev}\le ND.
\end{equation}
Indeed, each column of $J_F$ and of $E_F$ is a linear combination of the columns of $V_{\rm ev}$ with coefficients independent of $Z$. Expanding determinants by multilinearity expresses each numerator and denominator in Cramer's rule in terms of minors of $V_{\rm ev}$.

We can compute this bound by successively choosing independent columns. Since $E\in g\otimes\CC$, the space of fields is closed under passage to homogeneous components of ordinary degree.
We may therefore choose a basis of homogeneous fields.
Let $r_{{\rm ev},j}$ denote the rank over $\CC(Z)$ of the columns of degree at least $j$. Then
\begin{equation}
\label{cb:rank-sum}
\delta_{\rm ev}=\sum_{j=1}^{D}r_{{\rm ev},j}.
\end{equation}
To see this, first choose a maximal independent set of columns of highest degree, then extend it using columns of the next lower degree, and so on.
At each stage retain the columns already chosen and extend them to a basis of the corresponding space.
As a result, among the selected columns, exactly $r_{{\rm ev},j}$ have a degree at least $j$.
A nonzero minor of homogeneous columns has degree equal to the sum of their degrees, which gives \eqref{cb:rank-sum}.
For any other choice, the number of columns at each level does not exceed $r_{{\rm ev},j}$, so a greater degree cannot be obtained.

The ranks in \eqref{cb:rank-sum} account for dependencies among the leading coefficients and can improve the bound $ND$. No nonconstant polynomial divides
\emph{all} the minors of $V_{\rm ev}$, since the constant fields give a minor equal to one.
Common factors must be cancelled between the numerators and the denominator of a given transformation or of the generic member of a parametric family.

{\it Computing the exact degree and checking the formula.}

Let $\mathbf a_{\rm par}=(a_{{\rm par},\alpha})_\alpha$ be a parameter vector and let $X(\mathbf a_{\rm par})=\sum_\alpha a_{{\rm par},\alpha} X_\alpha^+$, where $X_\alpha^+$ is a real basis of $g_{+}$.
Compute $J_F(\mathbf a_{\rm par},Z)$ and $E_F(\mathbf a_{\rm par},Z)$ using \eqref{cb:finite-commutators}. We denote by $P_0=\det J_F$ and $P_1,\ldots,P_{N}$ the corresponding Cramer numerators.
Let $c_{\rm gcd}$ be their greatest common divisor in $\CC(\mathbf a_{\rm par})[Z]$ and set $\widehat P_i=P_i/c_{\rm gcd}$.
Then
\begin{equation}
\label{cb:generic-degree}
d(G_{+})=\max_{0\le i\le N}\deg_Z\widehat P_i .
\end{equation}
The right-hand side gives the degree of the generic member of the family.
This also bounds the degree for special parameter values. By \cite[Corollary~2.8]{BF2013} the condition that the degree be bounded by a given number is closed, and we have an algebraic family of birational maps over the entire parameter space.
Replacing $\mathbf a_{\rm par}$ by $-\mathbf a_{\rm par}$ gives the family of inverse maps.
Here $\det J_F(\mathbf a_{\rm par},0)=1$ since the first jet of a positive transformation has ones on its diagonal.
Therefore, the origin remains a common point of regularity for all parameters.
Since real parameter values are Zariski dense, the maximum degree is attained for real parameters as well.

Instead of expanding determinants and cancelling common factors, one may seek polynomial solutions directly
\[
J_F(\mathbf a_{\rm par},Z)
\left(\begin{array}{c}P_1\\ \vdots\\P_{N}\end{array}\right)
=E_F(\mathbf a_{\rm par},Z)P_0
\]
without a common factor. This is another module of polynomial relations; it should not be identified with the original characteristic module. The latter supplies the fields from which $J_F$ and $E_F$ are built.

An independent check is provided by the equation expressing preservation of the complexified quadric.
For $F=(P_z/P_0,P_w/P_0)$, it has the form
\begin{equation}
\label{cb:Segre-check}
P_wP_0^\#-P_0P_w^\#
-2iH(P_z,P_z^\#)=0
\quad\hbox{for}\quad w-\tau=2iH(z,\chi).
\end{equation}
Here we evaluate unmarked polynomials at $Z=(z,w)$ and polynomials with conjugated coefficients at $\widehat Z=(\chi,\tau)$. The transformation parameters are real.
Substituting $w=\tau+2iH(z,\chi)$ turns \eqref{cb:Segre-check} into a finite set of polynomial identities. Linearizing these identities gives the full tangency system.
Constructing the fields requires the full system, including the first odd equation. The auxiliary module alone does not suffice.

Thus the characteristic module yields a finite list of fields, and their commutators yield a rational formula. The Segre identity verifies this formula and helps identify factors that cancel from the common denominator.
Knowledge of $\ell$ alone does not determine these cancellations. The conjectured bound $d\le k$ was proposed in \cite[p.~22]{B02}. The estimates in this section leave the conjecture open.

\begin{lemma}
\label{cb:degree-implies-jet}
Suppose a group of birational germs fixing the origin has degree uniformly bounded by $d$.
Then its elements are determined by their jets of order $\max(d,2)$.
\end{lemma}

\begin{proof}
Applying the assertion to the composition of one element with the inverse of the other, we need only consider an element whose jet is the identity. Suppose that $d\ge2$ and $F=P/P_0$, where ${P=(P_1,\ldots,P_{N})}$, $P_0(0)=1$, $\deg P_i,\deg P_0\le d$, $j^{d}_0F=\op{id}$.
If $P_{0,d}$ is the homogeneous component of $P_0$ of degree $d$, then
\[
P_i=Z_i(P_0-P_{0,d}),\qquad
F(Z)={ZR_{\rm rad}(Z)\over R_{\rm rad}(Z)+P_{0,d}(Z)},\qquad R_{\rm rad}=P_0-P_{0,d} .
\]
If $P_{0,d}\ne0$, restriction to a generic line $Z=\rho_{\rm rad}v_{\rm rad}$ with parameter $\rho_{\rm rad}\in\CC$ and fixed generic direction $v_{\rm rad}\in\CC^{N}$ gives the rational function
\[
\rho_{\rm rad}\longmapsto {\rho_{\rm rad}R_{\rm rad}(\rho_{\rm rad}v_{\rm rad})\over R_{\rm rad}(\rho_{\rm rad}v_{\rm rad})+\rho_{\rm rad}^{d}P_{0,d}(v_{\rm rad})}
\]
of degree $d$. The numerator and denominator are coprime. Indeed, $R_{\rm rad}(0)=1$, and a common nonzero root would imply both $R_{\rm rad}(\rho_{\rm rad}v_{\rm rad})=0$ and $\rho_{\rm rad}^{d}P_{0,d}(v_{\rm rad})=0$.
But $F$ is birational and preserves the directions of lines. Its restriction to the generic line over the function field of directions must therefore have degree one. This contradiction implies $P_{0,d}=0$ and hence $F=\op{id}$.
For $d=1$, a second jet is sufficient, since $P_i-Z_iP_0$ has degree at most two.
\end{proof}

\subsection[Parametric kernels]{Parametric kernels, syzygies, and symmetric prolongations}
\label{app:syz}

\noindent{\it Distinguishing the two parameters.}
As shown above, the frequency support of the auxiliary characteristic module $\mathcal C_1$ is $\{0\}\subset W^*$.
Nonzero Noetherian multipliers of high degree can still occur. Their order reflects the nilpotent structure of $\mathcal C_1$ at $0$, even though the spectral point is fixed.
The parameter $\chi\in\Xi$ in $B_\chi$ is not a spectral frequency. It indexes the linear maps $B_\chi:V\to W$, their images $L_\chi$, and their kernels $K_\chi$.
The second odd equation encodes precisely how $K_\chi$ depends on $\chi$. Therefore, the analogy with parametrically dependent Noetherian operators is useful here as an indication of additional geometry, but not as a literal application of Palamodov's counterexample.

\noindent{\it Quadratic solutions and polynomial syzygies.}
We denote by $\mathcal T_j$ the complex space of homogeneous polynomial solutions of degree $j$ of the auxiliary odd system \eqref{mb:n2}. Define $T_H=\mathcal T_2$.
By definition, $\dim_\CC\mathcal T_j$ equals $\mu_1(j)$. The corresponding quantity for the full system equals $\mu_2(j)$.
Let $I(\Sigma)_j$ denote the homogeneous component of degree $j$ of the ideal of polynomials on $W$ vanishing on $\Sigma$.
Define
\[
 \op{Syz}_j(B)=
  \{v(\chi)\in V\otimes S^j\Xi^*:\ B_\chi v(\chi)=0\}.
\]
Thus $\op{Syz}_j(B)$ consists of polynomial sections of the moving kernel, as distinct from solutions in the variable $w$.

\begin{theorem}\label{syz:exact}
The substitution
\[
 E_H:V\otimes S^2W^*\longrightarrow
        S^2V^*\otimes V\otimes S^2\Xi^*,
 \qquad E_H(a)(z,\chi)=a(H(z,\chi))
\]
induces a short exact sequence
\begin{equation}\label{syz:exact-sequence}
 0\longrightarrow V\otimes I(\Sigma)_2
 \longrightarrow T_H\stackrel{E_H}{\longrightarrow}
   \op{Im}E_H\cap
     \bigl(S^2V^*\otimes\op{Syz}_2(B)\bigr)
 \longrightarrow0.
\end{equation}
In particular,
\begin{equation}\label{syz:dimformula}
\dim_\CC T_H=n\dim_\CC I(\Sigma)_2+
\dim_\CC\left(\op{Im}E_H\cap
  (S^2V^*\otimes\op{Syz}_2(B))\right).
\end{equation}
If $I(\Sigma)_2=0$ and $\op{Syz}_2(B)=0$, then $T_H=0$ and $\ell(Q)\le2$.
\end{theorem}

\begin{proof}
Suppose that $a\in V\otimes S^2W^*$, $h=H(z,\chi)$.
Euler's formula for a homogeneous quadratic polynomial gives $\partial_h^2a(w)=2a(h)$. Thus \eqref{mb:n2} is equivalent to
\begin{equation}\label{syz:quadratic-condition}
    B_\chi a(H(z,\chi))=0
    \qquad\hbox{for all }z,\chi.
\end{equation}
The left-hand side is a polynomial of bidegree $(2,3)$ in $(z,\chi)$.
Condition \eqref{syz:quadratic-condition} says precisely that $E_H(a)$ belongs to $S^2V^*\otimes\op{Syz}_2(B)$.
The kernel of $E_H$ itself consists of vector-valued quadratic polynomials vanishing on the image of $H(V,\Xi)$.
Since these polynomials also vanish on the closure $\Sigma$, we obtain $\ker E_H=V\otimes I(\Sigma)_2$.
This proves exactness of the sequence and the dimension formula.
If both spaces on the right and left are zero, then $T_H=0$.
Thus no nonzero quadratic solution exists. Repeated differentiation of any nonzero homogeneous solution of higher degree would yield a nonzero quadratic solution.
Hence $p_1\le1$, whence $\ell\le2$.
\end{proof}

The condition $\op{Syz}_2(B)\ne0$ alone does not ensure that $T_H$ is nonzero. Compatibility with the image of $E_H$ is also required. Even when $T_H\ne0$, the full system \eqref{mb:n1} may exclude some of the solutions.
Therefore, the values of $\mu_1(2)$ and $\mu_2(2)$ should not be identified.

\noindent{\it Prolongations and vanishing in higher degrees.}
For $r\ge0$ define the symmetric prolongation $T_H^{(r)}\subset V\otimes S^{r+2}W^*$ as follows. We say that $A\in T_H^{(r)}$ if for every $u_3,\ldots,u_{r+2}\in W$ the quadratic form $w\mapsto A(w,w,u_3,\ldots,u_{r+2})$ belongs to $T_H$.
Thus, $T_H^{(0)}=T_H$.

\begin{proposition}\label{syz:prolong}
In each degree $j\ge2$ polarization gives a natural isomorphism
\begin{equation}\label{syz:prolongation}
 \mathcal T_j\simeq T_H^{(j-2)},\qquad
 \mu_1(j)=\dim_\CC T_H^{(j-2)}.
\end{equation}
If $T_H^{(r)}=0$, then $\mathcal T_j=0$ for all $j\ge r+2$; in particular,
\begin{equation}\label{syz:length-bound}
 p_1\le r+1,\qquad p_2\le r+1,
 \qquad \ell(Q)\le2r+2.
\end{equation}
\end{proposition}

\begin{proof}
Suppose that $a_j(w)=A_j(w,\ldots,w)$, where $A_j$ is a symmetric $j$-linear form with values in $V$. Then
\[
 \partial_h^2a_j(w)=j(j-1)A_j(h,h,w,\ldots,w).
\]
Therefore, $a_j$ satisfies \eqref{mb:n2} if and only if for any $u_3,\ldots,u_j\in W$
\[
 B_\chi A_j(H(z,\chi),H(z,\chi),u_3,\ldots,u_j)=0.
\]
This is exactly the definition of $T_H^{(j-2)}$ by Theorem~\ref{syz:exact}; the polarization of the variables $w$ is invertible here in characteristic zero.
If $T_H^{(r)}=0$, every homogeneous solution of degree $r+2$ vanishes. A nonzero homogeneous solution of higher degree would have a nonzero iterated partial derivative of that degree, a contradiction.
The length bound follows from transitivity of the grading, as in Proposition~\ref{mb:last-even}.
\end{proof}

Thus vanishing of the prolongations gives an exact stopping criterion for the finite computation of coefficients.
It does not replace the first odd system, but it can reduce the number of unknowns in it in advance. One can also use prolongations of the space of quadratic solutions of the full system, provided one first verifies that this system is closed under all the partial derivatives involved.
In our case, such a closure is ensured by its constant coefficients and homogeneity.

\noindent{\it Rank and codimension four.}
\begin{lemma}\label{syz:surj}
If the generic rank of $B_\chi$ is $k$, then $T_H=0$, $g_3=0$ and $\ell\le2$.
\end{lemma}
\begin{proof}
The map $B_\chi$ is surjective on a nonempty open set of parameters $\chi$. For each such $\chi$, the direction $h=H(z,\chi)$ ranges over $W$. By \eqref{mb:n2}, every vector $\partial_h^2 a(w)$ lies in $\ker B_\chi$. The intersection of these kernels over generic $\chi$ is trivial. Indeed, the polynomial $B_\chi v$ vanishes on an open set and hence for all $\chi$. Nondegeneracy of $H$ then implies $v=0$.
Therefore, all the second derivatives of $a$ are zero.
\end{proof}

When $n=k=4$, the condition $g_3\ne0$ implies $\det B_\chi\equiv0$. The inequality $k\le r^2$ proved in the main text and the characterization of equality show that the generic rank is then exactly three. Indeed, if $r=2$ and $k=r^2$, nondegeneracy would force $n=r=2$.
Suppose $r=3$ and let $\kappa(\chi)$ be a primitive polynomial generator of the one-dimensional kernel of the matrix $B_\chi$ over the field $\CC(\chi)$.
The minors of order three give a kernel vector of degree at most three.
After removing the common factor, we obtain
\[
 1\le q_{\rm ker}=\deg\kappa\le3.
\]
The triviality of the common kernel rules out degree zero.
Since the coordinates of $\kappa$ have no common nonconstant factor, every polynomial syzygy is a multiple of $\kappa$ over $\CC[\chi]$. So,
\begin{equation}\label{syz:k4-syzdims}
 \dim_\CC\op{Syz}_2(B)=
 \left\{\begin{array}{ll}
 4,&q_{\rm ker}=1,\\
 1,&q_{\rm ker}=2,\\
 0,&q_{\rm ker}=3.
 \end{array}\right.
\end{equation}
Here four is the dimension of the space of linear forms in the four variables $\chi$.

If $\Sigma=W$, then $I(\Sigma)_2=0$, and Theorem~\ref{syz:exact} gives the necessary condition
\begin{equation}\label{syz:k4-obstruction}
 g_3\ne0\quad\Longrightarrow\quad q_{\rm ker}\le2.
\end{equation}
When $q_{\rm ker}=1,2$, one must still check membership in $\op{Im}E_H$ and verify the first odd equation.
When $\Sigma\ne W$, additional quadratic solutions may arise from $I(\Sigma)_2$. We therefore make no claim that \eqref{syz:k4-obstruction} holds without the hypothesis $\Sigma=W$. Classifying these families is also related to the study of linear spaces of matrices of bounded rank.

\noindent{\it Verification on the exceptional quadric $(4,4)$.}
We use the notation of Appendix~\ref{app:exceptional-four}, writing $z=(x,y)$, $x=(x_1,x_2)$, $y=(y_1,y_2)$ and $w=(u,v,s,\tau)$.
The complexified form is
\[
 H((x,y),(\xi,\eta))=
 (x_1\xi_1,\ x_2\xi_1,\ x_1\xi_2,
       x_1\eta_1+x_2\eta_2+y_1\xi_1+y_2\xi_2).
\]
In those coordinates
\[
 B_{(\xi,\eta)}=
 \left(\begin{array}{cccc}
 \xi_1&0&0&0\\
 0&\xi_1&0&0\\
 \xi_2&0&0&0\\
 \eta_1&\eta_2&\xi_1&\xi_2
 \end{array}\right),
 \qquad
 \kappa(\xi,\eta)=(0,0,-\xi_2,\xi_1).
\]
The generic rank is three, $q_{\rm ker}=1$. The image of $H$ is dense in $W$. Indeed, given $u\ne0$, $v$, $s$ and $\tau$, set $\xi_1=1$, $x_1=u$, $x_2=v$ and $\xi_2=s/u$, and choose $\eta_1$ appropriately with $y=0$. So $I(\Sigma)_2=0$.

For a quadratic $a_2=(a_x,a_y)$, the condition \eqref{syz:quadratic-condition} first gives $a_x=0$, and the last equation has the form $\xi_1(a_y)_1(H)+\xi_2(a_y)_2(H)=0$.
Since $u=x_1\xi_1$ and $s=x_1\xi_2$ and the image is dense, this is equivalent to the identity
\[
 u(a_y)_1(w)+s(a_y)_2(w)=0.
\]
Since $u$ and $s$ are coprime, we obtain
\begin{equation}\label{syz:q44-aux}
 a_2=(0,0,-s\,r(u,v,s,\tau),\ u\,r(u,v,s,\tau)),
 \quad r\in S^1W^*.
\end{equation}
Conversely, any such vector satisfies the auxiliary equation, so that $\mu_1(2)=4$.

The full system must still be imposed to obtain precisely the fields of weight three. By the first part of the full odd system (see the proof of Lemma~\ref{exc:q44:odd-lemma}), $a_x=0$ implies $\partial_\tau a_y=0$. Thus in \eqref{syz:q44-aux} the coefficient of $\tau$ in the linear form $r$ must vanish. Conversely, Lemma~\ref{exc:q44:odd-lemma} establishes compatibility with the first odd equation for each remaining parameter. So,
\begin{equation}\label{syz:q44-full}
 \mu_1(2)=4,\qquad \mu_2(2)=3,\qquad
 \dim_\RR g_3=6.
\end{equation}
This calculation illustrates the roles of the moving kernel, the restriction imposed by the image of $E_H$, and the additional compatibility condition in the full system.

\noindent{\it Application to complete types.}
The sequences $\dim T_H^{(r)}$ complement the Hilbert functions of the characteristic modules by giving precisely the coefficients $\mu_1(r+2)$ before the full system is imposed.
The resulting rank constraints help exclude individual layers of $g_j$ and thus some cells of the $(n,k,\ell,d,\delta)$ lattice. Here $q_{\rm ker}=\deg\kappa$ measures the degree of the rational map $[\chi]\longrightarrow[\kappa(\chi)]$. It does not measure the degree of a transformation in $G_+$. The value of $q_{\rm ker}$ alone does not justify a bound on the Cremona degree $d$. We still need to examine finite transformations and their common denominators.

\subsection[Hermitian rank]{Hermitian rank, a sharper length bound, and the odd module of matrix families}\label{app:weights}

\noindent This appendix supplements the bounds of Section~\ref{sec:collected}.
For the auxiliary system $B_\chi\partial_h^2 a=0$, $h=H(z,\chi)$, the corollary to Theorem~\ref{thm:sg-degree} gives
\begin{equation}\label{weights:eq:rankbound} \deg a\le k-r+1,\qquad \ell\le2k-2r+2,\end{equation}
\begin{equation}\label{weights:eq:secantbound}\deg a\le2s,\qquad \deg a\le2s-1\ \text{for a hypersurface }\Sigma_{s-1},\ s\ge2.\end{equation}
We also use the standard full odd equation (see formulas \eqref{mb:n1}, \eqref{mb:n2}):
\begin{equation}\label{weights:eq:first}
 H(z,\bar A(\chi,\chi))=-2iH(D_{H(z,\chi)}a,\chi),
\end{equation}
\begin{equation}\label{weights:eq:second}
 H(D_{H(z,\chi)}^2a,\chi)=0.
\end{equation}
Here $D_h$ denotes differentiation in the direction $h$, and $\bar A$ denotes the quadratic term of the odd field with its coefficients conjugated.
We use the module notation of Appendix~\ref{sec:mb-optional-module}. In particular, $C_1$ denotes the auxiliary module and $\mathrm m$ the homogeneous maximal ideal of the symbol ring.
In this appendix, as in the main text, $H^\dagger=\overline H^\top$;
$\mathcal S_\lambda$ is the Schur functor and $T$ is the Hilbert variable.

{\it Dimension of a space of Hermitian matrices and rank of evaluation.}
Suppose that $\mathcal A\subset\Herm(\CC^n)$ is a nonzero real linear space. Set
\begin{equation}
k=\dim_\RR\mathcal A,
\qquad
r=\max_{x\in\CC^n}\dim_\CC(\mathcal A_\CC x),
\qquad
\mathcal A_\CC=\mathcal A+i\mathcal A.
\label{weights:eq:evalrank}
\end{equation}
For the space spanned by the components of $H$, this is the parameter $r$ of \eqref{weights:eq:rankbound}.

\begin{theorem}\label{weights:thm:hermitian}
The space \eqref{weights:eq:evalrank} satisfies
\begin{equation}
k\le r^2.
\label{weights:eq:kr2}
\end{equation}
If $r\ge2$ and $k=r^2$, there exists a complex subspace $F\subset\CC^n$ of dimension $r$ such that $\mathcal A=\Herm(F)$, where all operators are extended by zero on $F^\perp$. In particular, when the common kernel is trivial, equality is possible only if
\begin{equation}
n=r,\qquad k=n^2,\qquad \mathcal A=\Herm(\CC^n).
\label{weights:eq:equality}
\end{equation}
\end{theorem}

\begin{proof}
Choose $x$ at which the rank is maximal and set
\[
W=\mathcal A_\CC x,\qquad\dim_\CC W=r,
\]
and further require $p=P_Wx\ne0$, where $P_W$ is the orthogonal projection relative to the standard positive Hermitian scalar product. Such a choice is possible. The points of maximal rank form a dense open set. For nonzero $A_0\in\mathcal A$ the real polynomial $x^{\dagger}A_0x$ does not vanish identically. The condition $x^{\dagger}A_0x\ne0$ ensures that $x$ is not orthogonal to $W$.

Consider the real linear mapping
\[
\ev_x:\mathcal A\longrightarrow W,\qquad A\longmapsto Ax.
\]
Let us show that
\begin{equation}
Ax=0\quad\Longrightarrow\quad\im A\subset W.
\label{weights:eq:range}
\end{equation}
Choose $B_1,\ldots,B_r\in\mathcal A_\CC$ so that $B_1x,\ldots,B_rx$ form a basis of $W$. For any $u$ and all sufficiently small $t$ the vectors $B_j(x+tu)$ remain independent. By maximality of the rank they form a basis of $\mathcal A_\CC(x+tu)$. If $Ax=0$, then $A(x+tu)=tAu$. Dividing by $t\ne0$ and passing to the limit gives $Au\in W$.

Since $A$ is Hermitian, \eqref{weights:eq:range} gives $A|_{W^\perp}=0$. Moreover, $Ax=0$ implies $Ap=0$. Therefore,
\[
\ker\ev_x\subset\Herm(E),\qquad
E=W\cap p^\perp,\qquad\dim_\CC E=r-1,
\]
and
\begin{equation}
\dim_\RR\ker\ev_x\le(r-1)^2.
\label{weights:eq:kerdim}
\end{equation}
On the other hand, $\Ima(x^{\dagger}Ax)=0$ holds for every $A\in\mathcal A$. Thus the image of $\ev_x$ lies in the real hyperplane
\[
\{v\in W:\Ima(x^{\dagger}v)=0\}.
\]
This is indeed a hyperplane, since the defining functional takes the value $\|p\|^2\ne0$ at $v=ip$. Consequently,
\begin{equation}
\rank_\RR\ev_x\le2r-1.
\label{weights:eq:imdim}
\end{equation}
The sum of \eqref{weights:eq:kerdim} and \eqref{weights:eq:imdim} gives \eqref{weights:eq:kr2}.

Now suppose that $k=r^2$ and $r\ge2$. Then equality holds in both estimates, and
\begin{equation}
\ker\ev_x=\Herm(E).
\label{weights:eq:fullkernel}
\end{equation}
Consider the quotient map $\pi:\CC^n\to\CC^n/E$ and the space of operators
\[
\mathcal T=\{\pi B:B\in\mathcal A_\CC\}.
\]
For $P_Eu\ne0$, the complex span of $\Herm(E)u$ is $E$. So $E\subset\mathcal A_\CC u$ and $\dim_\CC\mathcal T u\le1$. All minors of order two are polynomial in $u$, so the last inequality holds for every $u$.

We use the following elementary dichotomy. If a space of operators $\mathcal T$ satisfies $\dim\mathcal T u\le1$ for every $u$, then either $\dim_\CC\mathcal T\le1$ or the images of all operators lie in a fixed line. Indeed, two linearly independent maps whose values are pointwise collinear have rank one and the same image. If one map has rank at least two, comparing the values of the maps on pairs of vectors and their sums forces the other map to be proportional to it. If both have rank one and their images differ, their values cannot be collinear at any vector outside the union of their kernels. Applying this argument to any third map proves the dichotomy.

In the first case, the map $\mathcal A\to\mathcal T$ would have real rank at most two and kernel precisely $\Herm(E)$. Indeed, a Hermitian operator with image in $E$ vanishes on $E^\perp$, and all such operators already belong to \eqref{weights:eq:fullkernel}. We would obtain
\[
r^2=k\le(r-1)^2+2<r^2,
\]
which is impossible for $r\ge2$.

In the second case the images of all operators in $\mathcal A$ lie in a subspace $F\subset\CC^n$ of dimension at most $r$. Hermitian symmetry gives $\mathcal A\subset\Herm(F)$. Therefore,
\[
r^2=\dim_\RR\mathcal A\le(\dim_\CC F)^2\le r^2.
\]
Hence $\dim F=r$ and $\mathcal A=\Herm(F)$. If the common kernel is zero, then $F^\perp=0$, which proves \eqref{weights:eq:equality}.
\end{proof}

The assumption $r\ge2$ in the equality statement is essential. The space $\RR I_n$ satisfies $k=r^2=1$ and has trivial common kernel for every $n$. The argument in \eqref{weights:eq:range} is an elementary form of the Flanders--Atkinson lemma. For background on spaces of bounded rank, see \cite{Pazzis}. The dichotomy for pointwise linearly dependent operators is discussed in \cite{CS}. All the necessary steps for the theorem are given above.

{\it A sharper bound in terms of codimension alone.}

Let us first examine the exceptional case of equality from Theorem~\ref{weights:thm:hermitian}.

\begin{lemma}\label{weights:lem:fullherm}
For the quadric defined by the full space of Hermitian forms on $\CC^q$, $q\ge2$, solutions of the auxiliary system have degree at most $q$ and solutions of the full odd system have degree at most one. Hence $\ell(Q)\le2$.
\end{lemma}

\begin{proof}
In matrix normal coordinates, the complexified form is equal to $H(x,\xi)=x\xi^\trans$. For $\xi\ne0$ the map $B_\xi$ is injective, so the auxiliary system gives $D_R^2a=0$ for every rank-one matrix $R$. Writing a matrix as a sum of $q$ such matrices, we obtain a restriction that is affine in each of the $q$ parameters separately. All homogeneous components of degree greater than $q$ vanish. Hence $\deg a\le q$.

For the full system, the first part of \eqref{weights:eq:first} reads
\[
x\bar A(\xi,\xi)^\trans
=-2i\,Da(M)[x\xi^\trans]\xi^\trans.
\]
For fixed $\xi\ne0$, $Da(M)[x\xi^\trans]=\alpha(M,\xi)x$ follows. Linearity in $\xi$ gives $\alpha(M,\xi)=\xi^\trans b(M)$, so
\[
Da(M)[R]=Rb(M),\qquad
\frac{\partial a_i}{\partial M_{ab}}=\delta_{ia}b_b(M).
\]
The function $a_i$ depends only on the $i$-th row of $M$. For any row $c$, choose $i\ne c$. Then $b_b=\partial a_i/\partial M_{ib}$ is independent of row $c$. Because $c$ is arbitrary, $b$ is constant, and
\[
a(M)=u+Mb.
\]
The second system holds automatically. Thus, $\deg a\le1$, which gives $\ell(Q)\le2$.
\end{proof}

We include the following preliminary rank bound. Theorem~\ref{thm:sharp-global-length} gives the final refinement.
\begin{theorem}\label{weights:thm:uniform}
For every nondegenerate Hermitian quadric of codimension $k\ge2$ we have
\begin{equation}
\deg a\le k-\lfloor\sqrt{k}\rfloor
\quad\text{for all solutions of }\eqref{mb:n2},
\label{weights:eq:uniformdegree}
\end{equation}
\begin{equation}
\mathrm m^{\,k-\lfloor\sqrt{k}\rfloor+1}C_1=0,
\label{weights:eq:uniformmodule}
\end{equation}
\begin{equation}
\ell(Q)\le2k-2\lfloor\sqrt{k}\rfloor.
\label{weights:eq:uniform}
\end{equation}
For $k=1$ the separate bound $\ell(Q)\le2$ still holds.
\end{theorem}

\begin{proof}
Suppose that $q=\lfloor\sqrt k\rfloor$. If $k$ is not a square, Theorem~\ref{weights:thm:hermitian} gives $r\ge q+1$ and \eqref{weights:eq:rankbound} entails
\[
\deg a\le k-r+1\le k-q.
\]
Let $k=q^2$, where $q\ge2$. For $r\ge q+1$, the reasoning is the same. If $r=q$, equality holds in Theorem~\ref{weights:thm:hermitian}. By nondegeneracy, $n=q$ and the forms span the full space of Hermitian matrices. The assertion of Lemma~\ref{weights:lem:fullherm} for the auxiliary system gives $\deg a\le q\le q^2-q=k-q$. This proves \eqref{weights:eq:uniformdegree}.

Apolar duality and the fact that the module is generated in degree zero give \eqref{weights:eq:uniformmodule}. The transition from degree to highest weight gives \eqref{weights:eq:uniform}.

At $k=1$ we have $r=k$, so auxiliary solutions are affine and $\ell(Q)\le2$.
\end{proof}

\begin{corollary}\label{weights:cor:small}
For all nondegenerate quadrics of codimensions four and five, respectively, we have
\[
\ell(Q)\le4,\qquad\ell(Q)\le6.
\]
In particular, the exact maxima for quadrics of the indicated types are
\begin{equation}
\max_{Q\text{ of type }(4,4)}\ell(Q)=4,
\qquad
\max_{Q\text{ of type }(4,5)}\ell(Q)=6.
\label{weights:eq:exact45}
\end{equation}
\end{corollary}

The first bound is attained by the following quadric from \cite{B26}
\[
\begin{array}{ll}
H_1=z_1\bar z_2+z_2\bar z_1,&
H_2=iz_1\bar z_2-iz_2\bar z_1,\\[2pt]
H_3=|z_2|^2,&
H_4=z_1\bar z_4+z_4\bar z_1+z_2\bar z_3+z_3\bar z_2.
\end{array}
\]
Putting $\Theta=2w_3z_1-(w_1-iw_2)z_2$, we obtain a tangential field
\[
X_4=i(w_1+iw_2)\Theta\partial_{z_3}
-2iw_3\Theta\partial_{z_4}.
\]
On the quadric we have $(w_1+iw_2)\bar z_2-2w_3\bar z_1=-\bar\Theta$, so $H(f,\bar z)=(0,0,0,-i|\Theta|^2)$, and one can verify tangency directly. This field has weight four. We show in the next section that the second bound is also attained.

For comparison, we list the original bound $2k$, the intermediate bound \eqref{weights:eq:uniform} and the exact maximum from Theorem~\ref{thm:sharp-global-length}.
\[
\begin{array}{c|rrrrrrrrr}
k&2&3&4&5&6&7&8&9&10\\ \hline
2k&4&6&8&10&12&14&16&18&20\\
2k-2\lfloor\sqrt k\rfloor&2&4&4&6&8&10&12&12&14\\
L(k)&2&2&4&6&6&6&6&8&10
\end{array}
\]
The last row gives the exact maxima over all admissible CR dimensions.
The intermediate bound remains useful as an independent consequence of the rank method, although it is generally not sharp for $k\ge3$.

{\it The exact highest weight of the matrix family.}
Suppose that $m\ge2$, $x,y\in\CC^m$, $M\in\Mat_{m\times m}(\CC)$, and $\tau\in\CC$. Consider the quadric
\begin{equation}
M-M^{\dagger}=2ixx^{\dagger},\qquad
\tau-\bar\tau=2i(x^{\dagger}y+y^{\dagger}x).
\label{weights:eq:matrixQ}
\end{equation}
The star denotes the conjugate transpose. The real normal space is $\Herm(\CC^m)\oplus\RR$. Choosing a real basis in this space puts \eqref{weights:eq:matrixQ} in the standard form \eqref{eq:rootQ}. The quadric has type $(2m,m^2+1)$. Its complexified form is
\begin{equation}
H((x,y),(\xi,\eta))
=(x\xi^\trans,\ x\cdot\eta+y\cdot\xi).
\label{weights:eq:matrixH}
\end{equation}
This family is part of the construction of Gregorovi\v{c} and Meylan \cite{GM22}. The case $m=2$ corresponds to Meylan's quadric \cite{M20}.

For $j\ge1$, the closure of the bilinear image and its iterated sums are given by
\[
\Sigma_j=\{(M,\tau):\rank M\le j\}.
\]
For $j=0$ set $\Sigma_0=\{0\}$. Hence $s=m$, and $\Sigma_{m-1}$ is the hypersurface $\det M=0$. By \eqref{weights:eq:secantbound}
\begin{equation}
\deg a\le2m-1,\qquad\ell(Q_m)\le4m-2.
\label{weights:eq:familyupper}
\end{equation}

\begin{theorem}\label{weights:thm:familyexact}
For the family \eqref{weights:eq:matrixQ} we have
\begin{equation}
\ell(Q_m)=4m-2.
\label{weights:eq:familyexact}
\end{equation}
The following vector field realizes the highest weight
\begin{equation}
X_{\rm top}=(\Delta Jx)\partial_y+\Delta^2\partial_\tau,
\qquad\Delta=\det M,\quad J=\adj M.
\label{weights:eq:topfield}
\end{equation}
\end{theorem}

\begin{proof}
For a rank-one perturbation we have the identities
\begin{equation}
\begin{array}{l}
\det(M+t p\xi^\trans)
=\det M+t\xi^\trans J(M)p,\\[2pt]
J(M+t p\xi^\trans)p=J(M)p,\\[2pt]
\xi^\trans J(M+t p\xi^\trans)=\xi^\trans J(M).
\end{array}
\label{weights:eq:rankone}
\end{equation}
We verify them on invertible matrices and then extend them by polynomiality.

On the quadric $M^{\dagger}=M-2ixx^{\dagger}$. If $q=x^{\dagger}J(M)x$, then \eqref{weights:eq:rankone} gives
\[
J(M^{\dagger})x=J(M)x,\qquad
\bar q=x^{\dagger}J(M)^{\dagger}x=x^{\dagger}J(M^{\dagger})x=q.
\]
Thus, $q$ is real. The determinant formula gives
\begin{equation}
\Delta-\bar\Delta=2iq,
\qquad q=\Ima\Delta.
\label{weights:eq:deltaimag}
\end{equation}
The field \eqref{weights:eq:topfield} leaves $x$ and $M$ unchanged and hence preserves the first equation of the quadric. For the second equation the tangency condition reads
\[
\Ima(\Delta^2)=2\Rea(x^{\dagger}\Delta Jx).
\]
According to \eqref{weights:eq:deltaimag}, both parts are equal to $2\Rea\Delta\,q$.

With weights $[x]=[y]=1$ and $[M]=[\tau]=2$, the coefficient $\Delta Jx$ has weight $4m-1$ and $\Delta^2$ has weight $4m$. Therefore, the weight of the field is equal to $4m-2$. It is nonzero and reaches the upper bound of \eqref{weights:eq:familyupper}.
\end{proof}

The field can be integrated explicitly. For $t\in\RR$ its flow is given by
\begin{equation}
(x,y,M,\tau)\longmapsto
(x,\ y+t\Delta Jx,\ M,\ \tau+t\Delta^2).
\label{weights:eq:flow}
\end{equation}
For $t\ne0$ this transformation has ordinary polynomial degree $2m$. Replacing $t$ by $-t$ gives the inverse. Thus the same formula exhibits both the highest weight $4m-2$ and the polynomial degree $2m$ of this one-parameter group. The degree of the entire positive group is calculated in Appendix A, subsection~\ref{app:matrix-proof}.

At $m=2$ we obtain $n=4$, $k=5$ and a field of weight six. This proves that the second bound in \eqref{weights:eq:exact45} is attained. The highest weight of this family is known from \cite{GM22}. We verify it directly using the compact formula~\eqref{weights:eq:topfield}.

{\it The full odd module of the matrix family.}
\begin{proposition}\label{weights:prop:firstclassification}
For $m\ge2$, the function $a=(a_x,a_y)$ satisfies the first odd system \eqref{weights:eq:first} for some $\bar A$ if and only if
\begin{equation}
a_x=u+Mb,\qquad a_y=\tau b+G(M),
\label{weights:eq:aclass}
\end{equation}
where $u,b\in\CC^m$ are constant and $G$ is an arbitrary analytic function of the matrix variables. The second system is equivalent to
\begin{equation}
\xi^\trans D_{x\xi^\trans}^2G(M)=0
\qquad(x,\xi\in\CC^m).
\label{weights:eq:reduced}
\end{equation}
\end{proposition}

\begin{proof}
Write $\bar A=(P,Q)$. The matrix component of \eqref{weights:eq:first} is
\[
xP^\trans=-2i\bigl(D_{x\xi^\trans}a_x
+(x\cdot\eta+y\cdot\xi)(a_x)_\tau\bigr)\xi^\trans.
\]
Comparing the coefficients of $y$ gives $(a_x)_\tau=0$. Then, as in Lemma~\ref{weights:lem:fullherm}, we obtain $Da_x(M)[R]=Rb(M)$. For $m\ge2$, equality of mixed partial derivatives forces $b$ to be constant. Therefore,
\[
a_x=u+Mb,\qquad P=-2i(\xi^\trans b)\xi.
\]
In the scalar component, comparing the coefficients of $y$ gives $(a_y)_\tau=b$ and hence \eqref{weights:eq:aclass}.

To prove the converse, take
\begin{equation}
Q_a=-2i\left(2(\xi^\trans b)\eta_a
+\sum_j\xi_j\,\xi^\trans
\frac{\partial G}{\partial M_{aj}}\right).
\label{weights:eq:Aformula}
\end{equation}
This expression is quadratic in $(\xi,\eta)$ and satisfies \eqref{weights:eq:first} by direct substitution. The second system for affine terms in \eqref{weights:eq:aclass} holds automatically; for the remaining part it has exactly the form of \eqref{weights:eq:reduced}.
\end{proof}

Thus the first system leaves $m$ additional parameters of degree zero and $m$ additional parameters of degree one. The system \eqref{weights:eq:reduced} describes all the remaining parameters. This decomposition concerns graded solution spaces. We do not assert that the original module splits over the ring of all normal symbols.

{\it The module of the reduced system.}
Let $U,E$ be two complex vector spaces of dimension $m$. Identify the matrix directions with $U\otimes E$ and the values of $G$ with $E^*$. Set
\begin{equation}
S=\Sym(U\otimes E),\qquad
D=\frac{S\otimes E}
 {S\langle(u\otimes e)^2\otimes e:\ u\in U,\ e\in E\rangle}.
\label{weights:eq:Dmodule}
\end{equation}
The quadratic rows in the denominator form a natural copy of $\Sym^2U\otimes\Sym^3E$. The space of homogeneous solutions $G_d$ is dual to $D_d$.

Adjoin one row by setting $U'=U\oplus\CC e_0$ and
\begin{equation}
\mathcal R=\Sym(U'\otimes E),\qquad
I=\langle(u'\otimes e)^3:\ u'\in U',\ e\in E\rangle.
\label{weights:eq:extendedideal}
\end{equation}
The bigrading on $\mathcal R$ is given by the degrees in the original matrix variables and in the additional row $e_0\otimes E$. We have
\begin{equation}
D_d\simeq(\mathcal R/I)_{(d,1)}.
\label{weights:eq:onedegree}
\end{equation}

We verify that \eqref{weights:eq:onedegree} introduces no further relations. Write $\ell_e=u\otimes e$ and $y_e=e_0\otimes e$. Expanding $(\ell_e+t y_e)^3$ and comparing coefficients shows that the part of the ideal of degree one in the additional row is generated by the expressions
\[
\ell_e^2y_e,\qquad \ell_e^3y_f.
\]
The first type gives the module of relations $N$ from \eqref{weights:eq:Dmodule}. Polarizing its generators in $e$ in the direction $f$ gives
\[
2\ell_e\ell_f\otimes e+\ell_e^2\otimes f\in N.
\]
After multiplying by $\ell_e$ and subtracting the element $2\ell_f(\ell_e^2\otimes e)\in N$, $\ell_e^3\otimes f\in N$ remains. Thus the second type yields no new relations, proving \eqref{weights:eq:onedegree}.

{\it The exact formula for the Hilbert series}
Let $\Schur_\lambda$ denote the Schur functor corresponding to the Young diagram $\lambda$. $\lambda\nearrow\mu$ means the addition of one cell. We use the standard description of invariant ideals in the symmetric algebra of a matrix space. The ideal generated by the component indexed by $\nu$ consists of the components indexed by diagrams $\mu\supseteq\nu$. See \cite{DEP,HV}. In our case $\nu=(3)$. The Cauchy formula gives
\[
\mathcal R/I
=\bigoplus_{\mu_1\le2}\Schur_\mu U'\otimes\Schur_\mu E.
\]
Under restriction to $U'=U\oplus\CC$, the part of $\Schur_\mu U'$ of degree one in the last row is the direct sum of $\Schur_\lambda U$ over the diagrams $\lambda\nearrow\mu$. Therefore,
\begin{equation}
D_d=\bigoplus_{\begin{array}{c}\scriptstyle|\mu|=d+1,\ \mu_1\le2\\
                         \scriptstyle\lambda\nearrow\mu\end{array}}
\Schur_\lambda U\otimes\Schur_\mu E.
\label{weights:eq:Schur}
\end{equation}
The sum runs only over diagrams with at most $m$ rows, each with multiplicity one.

To express the dimensions without Schur functors, set
\begin{equation}
d_m(a,b)=\binom m{a+b}\binom m a
-\binom m{a+b+1}\binom m{a-1}.
\label{weights:eq:schurdim}
\end{equation}
For $a,b\ge0$ and $a+b\le m$ this is the dimension of $\Schur_{(2^a,1^b)}\CC^m$. For inadmissible indices set $d_m(a,b)=0$. Binomial coefficients with a lower index outside $[0,m]$ are also zero. Formula \eqref{weights:eq:Schur} gives
\begin{equation}
h_d(m):=\dim D_d
=\sum_{\begin{array}{c}\scriptstyle a,b\ge0,\ a+b\le m\\\scriptstyle2a+b=d+1\end{array}}
d_m(a,b)\bigl(d_m(a-1,b+1)+d_m(a,b-1)\bigr).
\label{weights:eq:hd}
\end{equation}
In particular,
\[
h_0=m,\qquad h_1=m^3,\qquad
h_{2m-1}=m,\qquad h_d=0\quad(d\ge2m).
\]
The last nonzero degree corresponds to $\mu=(2^m)$ and $\lambda=(2^{m-1},1)$.

We also have the symmetry $h_d=h_{2m-1-d}$. Pad the diagram $\lambda$ with zeros to obtain $m$ rows and set $\lambda^c=(2-\lambda_m,\ldots,2-\lambda_1)$. Take the complement in the rectangle $(2^m)$ and rotate it through $180$ degrees. This gives a bijection
\[
(\lambda,\mu)\longmapsto(\mu^c,\lambda^c).
\]
Passing to the complementary diagram replaces the representation by its dual twisted by the square of the determinant. Since $\dim U=\dim E=m$, interchanging the diagrams preserves the product of the dimensions in \eqref{weights:eq:Schur}. This operation takes index $d$ to $2m-1-d$.

\begin{theorem}\label{weights:thm:fullhilbert}
The full odd module of the quadric \eqref{weights:eq:matrixQ} has Hilbert series
\begin{equation}
\mathcal H_{C_2}(T)
=m(1+T)+\sum_{d=0}^{2m-1}h_d(m)T^d,
\label{weights:eq:fullhilbert}
\end{equation}
where $h_d(m)$ is given by formula~\eqref{weights:eq:hd}. Accordingly,
\begin{equation}
\dim_\RR g_{2d-1}=2\dim_\CC(C_2)_d.
\label{weights:eq:oddprofile}
\end{equation}
\end{theorem}

\begin{proof}
By Proposition~\ref{weights:prop:firstclassification} the parameters $u$ give $m$ independent solutions of degree zero, the parameters $b$ give $m$ independent solutions of degree one, and the remaining solutions form the dual of $D$. This proves \eqref{weights:eq:fullhilbert}. Formula \eqref{weights:eq:oddprofile} follows from the parametrization of odd fields by $a$.
\end{proof}

The first few Hilbert series are
\[
\begin{array}{c|l}
m&\mathcal H_{C_2}(T)\\ \hline
2&4+10T+8T^2+2T^3\\[2pt]
3&6+30T+75T^2+75T^3+27T^4+3T^5\\[2pt]
4&8+68T+344T^2+764T^3+764T^4+344T^5+64T^6+4T^7
\end{array}
\]

For $m=2$ the dimensions of the odd components follow directly from the series. Thus,
\[
\dim_\RR g_{-1}=8,\quad
\dim_\RR g_1=20,\quad
\dim_\RR g_3=16,\quad
\dim_\RR g_5=4.
\]

{\it The two highest components of the matrix family.}
\begin{theorem}\label{weights:thm:topdims}
For $m\ge2$ we have
\begin{equation}
\dim_\RR g_{4m-3}=2m,
\qquad
g_{4m-2}=\RR X_{\rm top}.
\label{weights:eq:topdims}
\end{equation}
In particular, $\dim_\RR g_{4m-2}=1$.
\end{theorem}

\begin{proof}
By Theorem~\ref{weights:thm:fullhilbert} the highest degree of the full odd module is $2m-1$, and the component of that degree has complex dimension $m$. All the relevant functions are
\begin{equation}
a_x=0,\qquad a_y=\Delta Jc,\qquad c\in\CC^m.
\label{weights:eq:topodd}
\end{equation}
Indeed, by \eqref{weights:eq:rankone} these functions satisfy \eqref{weights:eq:reduced}. Their dependence on $c$ is injective, so they account for the entire dimension computed above. This proves the first equality of \eqref{weights:eq:topdims}.

Consider an arbitrary field $X$ of weight $4m-2$. For even weight, evaluating the complexified tangency condition first at $\chi=0$ and then after differentiating once with respect to $\chi$ gives
\begin{equation}
f(z,w)=C(w)z,\qquad \psi(z,w)=b(w).
\label{weights:eq:evenform}
\end{equation}
Here $b$ is real on the real normal space. Indeed, parity gives $f(0,w)=0$, so the first substitution makes $\psi$ independent of $z$. After differentiation, $H(f(z,w),\chi)$ is linear in $z$. Since the forms have trivial common kernel, $f$ must also be linear in $z$.

For the negative field $T_p=p\partial_z+2iH(z,\bar p)\partial_w$, the odd field $[T_p,X]$ corresponds to the function $a(w)=C(w)p$. By \eqref{weights:eq:topodd}
\begin{equation}
f_x=0,\qquad f_y=\Delta J(Px+Qy),
\label{weights:eq:topf}
\end{equation}
where $P,Q$ are constant complex matrices. The matrix component $\psi_M$ of the normal part vanishes. For $f_x=0$ the first even system forces its differential to vanish on the bilinear image, which spans the entire space. Positive homogeneity then rules out a nonzero constant.

Only the scalar normal component $b(M,\tau)$ remains. On the real normal space $M=M^{\dagger}$, $\tau\in\RR$ the first even system has the form
\begin{equation}
db_{(M,\tau)}[xx^{\dagger},\,2\Rea(x^{\dagger}y)]
=2\Rea\bigl(x^{\dagger}\Delta J(Px+Qy)\bigr).
\label{weights:eq:evenfirst}
\end{equation}
The coefficients for $y$ give
\[
\Delta JQ=b_\tau I.
\]
For $M=I$ the matrix $Q$ must be scalar. Taking $M$ diagonal with distinct nonzero entries then forces $Q=0$. Hence also $b_\tau=0$.

The remaining part of \eqref{weights:eq:evenfirst}, first for Hermitian $R$ and then by complexification for all matrices $R$, gives
\begin{equation}
db_M(R)=\Delta\,\tr\bigl((JP+P^{\dagger}J)R\bigr).
\label{weights:eq:db}
\end{equation}
Define $A=P+P^{\dagger}$. Using the identities at $M=I$
\[
D\Delta_I(S)=\tr S,\qquad DJ_I(S)=(\tr S)I-S,
\]
and the symmetry of the second derivatives of $b$, we obtain
\begin{equation}
\begin{array}{rcl}
0&=&2\bigl(\tr S\tr(AR)-\tr R\tr(AS)\bigr)\\[2pt]
&&{}-\tr\bigl((P-P^{\dagger})[R,S]\bigr).
\end{array}
\label{weights:eq:hessian}
\end{equation}
For $S=I$, it follows that $A$ is scalar. Then the first row of \eqref{weights:eq:hessian} vanishes. Commutators span the space of traceless matrices, so $P-P^{\dagger}$ is also scalar. So $P=\lambda I$, $\lambda=s+it$, $s,t\in\RR$.

It now follows from \eqref{weights:eq:db} that $db=2s\Delta\,d\Delta$, and homogeneity gives $b=s\Delta^2$. On the quadric itself, using \eqref{weights:eq:deltaimag}, the discrepancy between the two sides of the full tangency condition is
\[
\Ima(s\Delta^2)-2\Rea((s+it)\Delta q)=2tq^2.
\]
There are points with $q\ne0$. For example, take $x=e_1$, $M=I+iE_{11}$, $y=0$, $\tau=0$. Hence $t=0$. Thus $X=sX_{\rm top}$ with $s$ real, proving the second assertion.
\end{proof}

For $m=2$ we obtain $\dim_\RR g_5=4$ and $\dim_\RR g_6=1$. For comparison, the full profile of this quadric, computed in \cite{GM22} and also presented in the author's report \cite{GMslides}, has the form
\begin{equation}
\begin{array}{c|rrrrrrrrr}
j&-2&-1&0&1&2&3&4&5&6\\ \hline
\dim_\RR g_j&5&8&17&20&21&16&8&4&1.
\end{array}
\label{weights:eq:profile45}
\end{equation}
These dimensions sum to one hundred. We derived the odd components and the two highest components directly from the full system and the explicit field of highest weight. The remaining even dimensions in \eqref{weights:eq:profile45} are taken from the cited source.

\subsection[The full positive group]{The full positive group of the extended matrix family}\label{app:matrix-proof}
Consider the quadric $Q_m$ of subsection~\ref{sec:matrix-family} for $m\ge2$, with normal variables $(M,w_0)$. In this appendix we write $\tau=w_0$, $J=\adj M$ and $\Delta=\det M$.
The complexified form is
\[
 H((x,y),(\xi,\eta))=(x\xi^\top,\ x^\top\eta+y^\top\xi).
\]
Conjugate transposition defines the real structure on the normal matrix coordinate. Below $\bar c^\top=c^\dagger$ for constant columns. On complexification we may use separate symbols for the independent parameters. The description of the full odd system in subsection~\ref{app:weights} of Appendix A gives
\begin{equation}\label{mp:odd}
 a_x=u+M\beta,\qquad a_y=\tau\beta+G(M),
 \qquad \xi^\top D_{x\xi^\top}^2 G(M)=0.
\end{equation}
Positive weight excludes the constant parameters. All odd fields of weight greater than one are vertical.

{\it Projection of even fields.}
Suppose that $X=(C(M,\tau)(x,y),b(M,\tau))$ is an even field of positive weight $2p$. By Proposition~\ref{ev:columns} its columns are odd parameters of degree $p$.
For $p=1$, this means that
\[
 \begin{array}{l}
 C_x=M(Bx+Dy),\\
 C_y=\tau(Bx+Dy)+P(M)x+Q(M)y,
 \end{array}
\]
where $B,D$ are constant matrices and $P,Q$ are linear in $M$.
In the matrix part of the first even equation, we compare the coefficients of $y\xi^\top$ and $x\eta^\top$. The left side depends on $y,\eta$ only through the scalar $x^\top\eta+y^\top\xi$, so $MDy\xi^\top$ must equal $(y^\top\xi)\partial_\tau b_M$.
For $y^\top\xi=0$ and $\xi\ne0$, we obtain $MDy=0$. Since $m\ge2$, for each $y$, such a choice of $\xi$ is possible; hence $D=0$.
Then $\partial_\tau b_M=0$. In the matrix direction $h=x\xi^\top$ we obtain
\[
 db_M[h]=MBh+hB^\dagger M.
\]
By linearity this identity extends to all $h$. The symmetry of the second derivatives gives $h(B-B^\dagger)h'-h'(B-B^\dagger)h=0$.
Substituting $h'=I_m$, we see that $B-B^\dagger$ is scalar; then select two non-commuting matrices. We obtain $B=B^\dagger$ and $b_M=MBM$.

For $p\ge2$, equation~\eqref{mp:odd} immediately gives $C_x=0$ and $C_y=P(M)x+Q(M)y$. The matrix part of the first equation gives $b_M=0$.
For the scalar normal component of the first even equation, a comparison of terms for $y,\eta$ in both cases gives
\[
 Q(M)+BM=(\partial_\tau b_\tau)I_m,
\]
where we set $B=0$ for $p\ge2$. The remaining terms in real $M$ give $\partial_M b_\tau[h]=\tr((2\tau B+P+P^\dagger)h)$.
Symmetry of the mixed derivatives with respect to $M,\tau$ gives $\partial_\tau b_\tau=2\tr(MB)$. This derivative is independent of $\tau$, and positive homogeneity rules out an additive constant.
Consequently,
\begin{equation}\label{mp:even}
 \begin{array}{l}
 \dot x=MBx,\quad \dot M=MBM,\\
 \dot y=\tau Bx-BMy+2\tr(MB)y+P(M)x,\\
 \dot\tau=2\tr(MB)\tau+b_{\rm v}(M).
 \end{array}
\end{equation}
Here for weights above two $B=0$. In weight two, $P$ is linear and $b_{\rm v}$ is quadratic. In weight $2p$ their respective degrees are $p,p+1$.
Subtracting the base field (checked below), we obtain a vertical field; its remaining tangency conditions are exactly the same as the even system of subsection~\ref{sec:even-matrix-profile}.

Thus the positive algebra projects onto the positive algebra of the full Hermitian quadric with coordinates $(x,M)$. Its kernel consists of vertical fields whose coefficients depend only on $x,M$.
In fact, for the odd parameter $a_x=0$, $a_y=G(M)$ the first odd equation defines $\Gamma_y$ only through $x,M$ (the matrix component $\Gamma_x$ is zero), and the normal part is $2iH(z,a^\#)$, with the zero matrix component. For an even parameter, the statement follows from \eqref{mp:even}. The kernel is therefore abelian, and its exponentials are translations
\[
 V_{F,G}:(x,M,y,\tau)\longmapsto (x,M,y+F(x,M),\tau+G(x,M)).
\]

{\it Lifting fields from the base and computing the mixed flow.}
The positive fields on the base lift as follows.
\begin{eqnarray*}
 X_\beta:&\dot x=M\beta+2i(\beta^\dagger x)x,&
 \dot M=2ix\beta^\dagger M,\\
 &\dot y=\tau\beta+4i(\beta^\dagger x)y,&
 \dot\tau=2i((\beta^\dagger x)\tau+\beta^\dagger My);\\[2pt]
 Y_B:&\dot x=MBx,&\dot M=MBM,\\
 &\dot y=\tau Bx-BMy+2\tr(MB)y,&
 \dot\tau=2\tr(MB)\tau,\quad B=B^\dagger.
\end{eqnarray*}
Substituting $a=(M\beta,\tau\beta)$ into the odd system gives the first field. For the second field the first even system follows from the derivation of \eqref{mp:even}. In the second even equation, we substitute $h_M=x\xi^\top$, $h_\tau=x^\top\eta+y^\top\xi$; the matrix variation is equal to $x(\xi^\top Bx)\xi^\top$ on both sides.
In the scalar component, both sides are equal to $2(\xi^\top Bx)(x^\top\eta+y^\top\xi)$: specifically $h_\tau Bx-Bh_My=(x^\top\eta)Bx$.
The third even equation holds because $b$ is quadratic. Thus the lift is indeed tangent to the quadric. The projections of these fields exhaust the positive fields on the base (see also Lemma~\ref{ft:collinear} for $a=0$).

The action of the ordinary Euler field shows that the linear and quadratic parts of $X_\beta$ in the ordinary grading both belong to the complex span of the algebra.
The linear part has a flow $(x,M,y,\tau)\mapsto(x+\varepsilon M\beta,M,y+\varepsilon\tau\beta,\tau)$.
Its degree is one. For the quadratic part, write the independent parameter $\gamma^\top$ instead of $\beta^\dagger$. Consider its sum with $Y_B$, allowing arbitrary complex values of $\gamma,B$. Set
\[
 P=2ix\gamma^\top+MB,\quad \Lambda_\varepsilon=I_m-\varepsilon P,
 \quad D_\varepsilon=\det\Lambda_\varepsilon,
 \quad R_0=\tau x-My.
\]
During the mixed flow
\[
 \dot x=Px,\quad \dot M=PM,\quad \dot P=P^2,
 \qquad \dot R_0=2\tr(P)R_0.
\]
The latter equality is obtained by direct differentiation of $\tau x-My$: the remaining terms of $B$ and $\gamma$ cancel. The normal and tangential vertical components take the form
\[
 \dot y=2\tr(P)y+B R_0,
 \qquad \dot\tau=2\tr(P)\tau-2i\gamma^\top R_0.
\]
Here $R_0$ along the flow denotes the same function of the coordinates. In the formulas below all quantities on the right are evaluated at the initial point. Since $\partial_\varepsilon D_\varepsilon=-D_\varepsilon\tr(P_\varepsilon)$, we have $R_{0,\varepsilon}=D_\varepsilon^{-2}R_0$ and
\begin{equation}\label{mp:flow}
 \begin{array}{ll}
 x_\varepsilon=\Lambda_\varepsilon^{-1}x,&
 M_\varepsilon=\Lambda_\varepsilon^{-1}M,\\[2pt]
 y_\varepsilon=(y+\varepsilon B R_0)/D_\varepsilon^2,&
 \tau_\varepsilon=(\tau-2i\varepsilon\gamma^\top R_0)/D_\varepsilon^2.
 \end{array}
\end{equation}
This proves the formula for the full mixed lift without using a particular geometric realization of the group.

{\it Degree bound.}
The positive algebra is nilpotent by the grading, and its exponential is the entire positive group. The argument using logarithms of finite weighted jets in subsection~\ref{app:k3} of Appendix A works for any finite length. After complexification, this statement is retained for the group generated by complex fields. The projection of Lie algebras takes exponentials to exponentials. The base has length two. By the Baker--Campbell--Hausdorff formula every element of its positive group is a composition of a linear shear and a single mixed quadratic flow. We lift each of these two factors using the fields given above. Composing the given element with the inverse of the product of the chosen lifts gives an element of the kernel of the projection. Its logarithm in the nilpotent Lie algebra projects to zero. Thus every element, in particular every real element, factors as a linear shear on the left, the flow \eqref{mp:flow} in the middle, and a vertical translation on the right. To bound the degree we may allow complex parameters in the lifts and the vertical translation.

From $\ell=4m-2$ and the formulas for ordinary degrees in \ref{cb:exact-D} we obtain $\deg F,\deg G\le2m$. For all vertical shifts, in addition,
\begin{equation}\label{mp:syzygy}
 \deg(Gx-MF)\le2m.
\end{equation}
Indeed, any field of weight less than $4m-3$ has ordinary degree at most $2m-1$. The highest even field is $F=\Delta Jx$, $G=\Delta^2$, so $Gx-MF=0$. In the highest odd fields $a_y=\Delta Jc$, $c\in\CC^m$, the first odd equation and the normal component give
\[
 F=\Delta Jc+2iJx(c^\dagger Jx),\qquad G=2i\Delta(c^\dagger Jx).
\]
To check the quadratic part, we use $D_{x\xi^\top}\Delta=\xi^\top Jx$ and $D_{x\xi^\top}Jx=0$. The latter follows from the identity for the adjugate under a rank-one perturbation. The scalar component of the first odd equation then gives precisely the term $2iJx(c^\dagger Jx)$.
We obtain $Gx-MF=-\Delta^2c$ because $MJ=\Delta I_m$.
Subsection \ref{app:weights} of Appendix A shows that these fields exhaust the highest components.
The vertical fields commute, so their coefficients add under composition. This proves \eqref{mp:syzygy} for an arbitrary translation.

When $y+F,\tau+G$ is substituted in \eqref{mp:flow}, the value of $R_0$ is replaced by $R_0+Gx-MF$. Therefore, the numerators of the last two coordinates have degrees at most $2m$. The common denominator $D_\varepsilon^2$ has degree at most $2m$. With this denominator, the numerators of the first two coordinates also have degree at most $2m$, since the entries of $\adj\Lambda_\varepsilon$ have degree at most $m-1$. The invertible linear factor does not affect the degree. This gives $d\le2m$. At any nonzero time the flow of the highest-weight field $X_{\rm top}$ has degree exactly $2m$, proving equality. For the full Hermitian quadric we need only $(x_\varepsilon,M_\varepsilon)$ with denominator $D_\varepsilon$. For diagonal $M$ the field $Y_{I_m}$ yields $m$ independent linear factors in the denominator. Therefore, its degree is exactly equal to $m$.
In fact, these same formulas define the fifth parameter. For the extended model at $\gamma=0$, $B=I_m$, $\varepsilon\ne0$ we obtain $\tau_\varepsilon=\tau/\det(I_m-\varepsilon M)^2$. The independent coordinate $\tau$ has no common factor with this denominator, whose degree is $2m$. Therefore, $\delta=2m$ (the upper estimate has already been proven for all elements). For the full Hermitian quadric, restricting the flow of $Y_{I_m}$ to diagonal matrices shows that none of the $m$ linear factors cancels on this section. Hence $\delta\ge m$. A common denominator of degree at most $m$ gives $\delta=m$.

\subsection[Codimension three]{Codimension three and the resolvent formula}\label{app:k3}
We prove the universal degree bound for $k=3$, the exact degree formula for a quadratic flow, and a stronger result for $(n,k)=(2,3)$.
The latter is necessary for the analysis of a quadric of type $(3,4)$.

Consider the CR quadric
\begin{equation}\label{k3:eq:quadric}
 Q_H=\{(z,w)\in\CC^n\times\CC^k:
             \operatorname{Im}w=H(z,\bar z)\},
 \qquad
 H(z,\chi)=(\chi^\top H_jz)_{j=1}^k,
 \qquad H_j^\dagger=H_j.
\end{equation}
$\chi\in\CC^n$ is an independent complex variable.
A quadric is called nondegenerate if the matrices $H_1,\ldots,H_k$ are linearly independent over $\RR$ and
\begin{equation}\label{k3:eq:nondeg}
 \bigcap_{j=1}^k\ker H_j=\{0\}.
\end{equation}
For Hermitian matrices, real and complex linear independence are equivalent. Indeed, split a complex linear relation into its Hermitian and skew-Hermitian parts. We use \eqref{k3:eq:nondeg} only to assert that the common kernel is trivial. We do not assume that some linear combination of the forms is invertible.

Assign weight $1$ to the variables $z$ and weight $2$ to the variables $w$.
The algebra of infinitesimal automorphisms is denoted by
\[
 g=\bigoplus_{j\ge-2}g_j.
\]
We call the highest weight $\ell=\sup\{j:g_j\ne0\}$ the length of the grading. If there are no positive components, $\ell=0$.
We specify a vector field by its holomorphic part $X=f\partial_z+\psi\partial_w$. The corresponding real field on the quadric is $2\operatorname{Re}X$. The fields $\partial_{z_j}$ have weight $-1$, and the fields $\partial_{w_j}$ have weight $-2$. For the holomorphic coefficients we fix the convention
\[
 [X_1,X_2]=X_2'X_1-X_1'X_2.
\]

\begin{definition}\label{k3:def:gplus}
The positive group $G_{+}$ consists of germs at the origin of holomorphic automorphisms of $Q_H$ of the form
\[
 \Phi(z,w)=(z+O_{\rm wt}(2),\ w+O_{\rm wt}(3)).
\]
We write $O_{\rm wt}(m)$ for a series in which every monomial has weight at least $m$. In particular, the term $a(w)$ in the first coordinate is allowed: its usual degree is $1$, and the weight is $2$.
\end{definition}

Let $N=n+k$ and write a rational map in reduced form with a common denominator
\[
 \Phi(Z)=\left(\frac{P_1(Z)}{P_0(Z)},\ldots,
                    \frac{P_{N}(Z)}{P_0(Z)}\right),
 \qquad \gcd(P_0,P_1,\ldots,P_{N})=1.
\]
Its Cremona degree is defined by
\[
 \deg_{\Cr}\Phi=\max_{0\le j\le N}\deg P_j.
\]
This is the degree of the extension to projective space. Composing on either side with an invertible affine map preserves this degree, since homogenization turns such a composition into an invertible linear change of source or target coordinates. For the group we set
\[
 d_{\Cr}(G_{+})=\sup_{\Phi\in G_{+}}\deg_{\Cr}\Phi.
\]
The rationality of all the elements considered will be obtained in the course of the proof. The identity map has degree $1$.

\begin{theorem}\label{k3:thm:main}
For any nondegenerate CR quadric of type $(n,3)$, every element $G_{+}$ is birational and
\begin{equation}\label{k3:eq:main}
 d_{\Cr}(G_{+})\le3.
\end{equation}
For $n=2$ the stronger bound $d_{\Cr}(G_{+})\le2$ holds.
For every $n\ge3$ there exist quadrics of type $(n,3)$ attaining equality in \eqref{k3:eq:main}.
\end{theorem}

The proof of Theorem~\ref{k3:thm:main} uses the following known vanishing theorem for higher weights
\begin{equation}\label{k3:eq:fivegrade}
 k=3\quad\Longrightarrow\quad
 g_j=0\quad(j\ge3).
\end{equation}
It is proved in \cite[Theorem~19, p.~23]{B22}; another proof follows from \cite[Theorem~5.2 and Proposition~7.1]{Tum22}.
The cited result \eqref{k3:eq:fivegrade} concerns the grading of the algebra.
Below we prove the degree bound \eqref{k3:eq:main}, justify the reduction to a mixed flow, and give the full analysis of Hermitian triples.

In the sections where this is specified, arbitrary codimension $k$ is allowed, but the condition $g_j=0$ at $j\ge3$ is expressly assumed.

We use $\top$ for transposition, $\dagger$ for conjugate transposition, and $\#$ for conjugation of the coefficients alone, leaving the independent variables unchanged. The flow parameter is denoted by $\varepsilon$; $\sigma$ is used for the even field parameter below.
The letter $q$ is not used for the denominator. All denominators are provided with the index $0$, for example $P_0$.

After deriving the tangency equations, we compute the flow of a field homogeneous of ordinary degree two and relate its degree precisely to the cyclic rank. Segre spaces then limit this rank. The main linear-algebraic lemma deals with triples with a generic rank $3$; the remaining rank $2$ is dealt with separately and completely.

\subsection[Tangency]{The tangency condition and weights}\label{k3:sec:tangency}

\subsubsection[Complexification and degree]{Complexification and degree in the tangential variables}
The complexification of \eqref{k3:eq:quadric} is given by
\begin{equation}\label{k3:eq:incidence}
 w-\tau=2iH(z,\chi).
\end{equation}
For a real infinitesimal automorphism the tangency condition takes the form
\begin{equation}\label{k3:eq:tangent-pair}
 \psi(z,w)-\psi^\#(\chi,\tau)
 =2i\{H(f(z,w),\chi)+H(z,f^\#(\chi,\tau))\},
 \qquad w=\tau+2iH(z,\chi).
\end{equation}
After complexifying the algebra we replace $f^\#,\psi^\#$ by the conjugate components extended complex linearly in the parameters of the original real basis. Let us call them $\widehat f,\widehat \psi$. In particular, this extension leaves the complex parameters unconjugated.

\begin{lemma}\label{k3:lem:zdegree}
For a real infinitesimal automorphism of a nondegenerate quadric we have
\[
 \deg_z f\le2,\qquad \deg_z \psi\le1.
\]
More precisely, there exist functions $a,C,\Gamma,b$ of $w$ such that
\begin{equation}\label{k3:eq:generalfield}
 f(z,w)=a(w)+C(w)z+\Gamma(w)(z,z),\qquad
 \psi(z,w)=b(w)+2iH(z,a^\#(w)),\quad b=b^\#.
\end{equation}
\end{lemma}
\begin{proof}
At $\chi=0$ we have $\tau=w$. Set $a(w)=f(0,w)$ and $b(w)=\psi(0,w)$. From \eqref{k3:eq:tangent-pair} we first obtain $b=b^\#$ and then the formula for $\psi$ in \eqref{k3:eq:generalfield}.
In particular,
\[
 \psi^\#(\chi,\tau)=b(\tau)-2iH(a(\tau),\chi).
\]
In \eqref{k3:eq:tangent-pair} replace $\tau$ by $w-2iH(z,\chi)$ and differentiate with respect to $\chi$ at $\chi=0$ in the direction $\theta$. If $C(w)=f_z(0,w)$, we obtain
\begin{equation}\label{k3:eq:tangent-derivative}
\begin{array}{rcl}
 H(f(z,w),\theta)&=&H(a(w),\theta)+b'(w)H(z,\theta)
                         -H(z,C^\#(w)\theta)\\[1mm]
 &&{}+2iH\bigl(z,(a^\#)'(w)H(z,\theta)\bigr).
\end{array}
\end{equation}
The right-hand side has degree at most two in $z$. By \eqref{k3:eq:nondeg} the map $\xi\mapsto H(\xi,\cdot)$ is injective.
Thus $f$ cannot contain terms of higher degree in $z$.
This proves both estimates and the decomposition of \eqref{k3:eq:generalfield}.
\end{proof}

{\it Positive components and their equations.}
For a field of weight $j$, the coefficients $f,\psi$ have weights $j+1,j+2$, respectively. From Lemma~\ref{k3:lem:zdegree} we obtain
\begin{equation}\label{k3:eq:g1form}
 X_1=(Aw+\Gamma(z,z))\partial_z
            +2iH(z,A^\#w)\partial_w,
\end{equation}
\begin{equation}\label{k3:eq:g2form}
 Y=(C(w)z)\partial_z+b(w)\partial_w,
\end{equation}
where $A$ is constant, $\Gamma$ is quadratic in $z$, $C$ is linear in $w$, and $b$ is a homogeneous quadratic map with real coefficients. The field $X_1$ is tangent if and only if
\begin{equation}\label{k3:eq:oddidentity}
 H(\Gamma(z,z),\chi)=2iH(z,A^\#H(z,\chi)).
\end{equation}
For the field $Y$ the tangency conditions are equivalent to
\begin{equation}\label{k3:eq:even1}
 b'(u)H(z,\chi)=H(C(u)z,\chi)+H(z,C^\#(u)\chi),
\end{equation}
\begin{equation}\label{k3:eq:even2}
 H(C(h)z,\chi)=H(z,C^\#(h)\chi),
 \qquad h=H(z,\chi).
\end{equation}
Indeed, substitute $w=u+ih$, $\tau=u-ih$ in \eqref{k3:eq:tangent-pair}. For \eqref{k3:eq:g1form} the terms containing $u$ cancel. The remaining terms of bidegrees $(2,1)$ and $(1,2)$ give \eqref{k3:eq:oddidentity} and its conjugate.
For \eqref{k3:eq:g2form} the left-hand side is $2ib'(u)h$ and the right-hand side is
\[
 2i\{H(C(u)z,\chi)+H(z,C^\#(u)\chi)\}
 -2\{H(C(h)z,\chi)-H(z,C^\#(h)\chi)\}.
\]
Comparison of terms with $u$ and without $u$ gives \eqref{k3:eq:even1}, \eqref{k3:eq:even2}. This calculation also proves the sufficiency of these conditions.

Assuming $u=h$ in \eqref{k3:eq:even1} and using $b'(h)h=2b(h)$, we have an important consequence:
\begin{equation}\label{k3:eq:even-diagonal}
 H(C(H(z,\chi))z,\chi)=b(H(z,\chi)).
\end{equation}

{\it Complex splitting of an odd component.}
The phase field $\mathcal J=iz\partial_z$ belongs to the real algebra of automorphisms. The action of $\operatorname{ad}\mathcal J$ on \eqref{k3:eq:g1form} separates two parts with eigenvalues of $-i$ and $i$. It follows that the image of the complexified algebra of holomorphic coefficients contains each of the fields
\begin{equation}\label{k3:eq:S-T}
 S_A=(Aw)\partial_z,\qquad
 T_\alpha=\Gamma_\alpha(z,z)\partial_z
                    +2iH(z,\alpha w)\partial_w.
\end{equation}
Their parameters must satisfy \eqref{k3:eq:oddidentity}.
We write $\alpha$ for the complex-linear extension of the parameter of the second half. In this notation
\begin{equation}\label{k3:eq:Tidentity}
 H(\Gamma_\alpha(z,z),\chi)
       =2iH(z,\alpha H(z,\chi)).
\end{equation}
The conjugate component of the field $T_\alpha$ on the second side of the complexification is equal to $(\alpha\tau,0)$.

For the first half of $S_A$, it is convenient to use an equivalent conjugate equation: there is a quadratic $\eta_A(\chi,\chi)$ for which
\begin{equation}\label{k3:eq:Sidentity}
 H(z,\eta_A(\chi,\chi))
       =-2iH(AH(z,\chi),\chi).
\end{equation}
Denote the space of such linear parameters by $\mathcal A_1$.
Equation \eqref{k3:eq:Sidentity} is sufficient: the conjugate equality restores the real field \eqref{k3:eq:g1form}, and there are no higher conditions for a linear $Aw$, as the substitution already performed in \eqref{k3:eq:tangent-pair} shows.

If $Y$ is an even field, then for every constant vector $c$ the linear map
\begin{equation}\label{k3:eq:columns}
 w\longmapsto C(w)c
\end{equation}
belongs to $\mathcal A_1$. For a negative translation $K_c=c\partial_z+2iH(z,\bar c)\partial_w$ we have
\[
 [K_c,Y]^z=C(w)c+2iC(H(z,\bar c))z.
\]
The part of the first component of ordinary degree one is $C(w)c$, and the bracket has weight $1$.
The bracket with the constant field $c\partial_z$ in the complexified algebra gives the same conclusion. Below we verify that all constant fields belong to this algebra.

Thus the homogeneous part of ordinary degree two of a general positive field has the form
\begin{equation}\label{k3:eq:mixed}
 v(z,w)=\bigl(\Gamma_\alpha(z,z)+C(w)z,
                         2iH(z,\alpha w)+b(w)\bigr).
\end{equation}
For complex parameters in \eqref{k3:eq:even1}, \eqref{k3:eq:even2}, instead of $C^\#$, the complex-linear extension of $\widehat C$ described above is used. The consequence \eqref{k3:eq:even-diagonal} and identity \eqref{k3:eq:Tidentity} remain valid.

\subsection{Quadratic fields, their flows, and the degree of the entire group}
We use the bound $\ell\le2$ established above, that is, \eqref{k3:eq:fivegrade}. As before, $g$ denotes the real Lie algebra of infinitesimal automorphisms and $g_j$ its graded components. Weights $\op{wt}z_a=1$ and $\op{wt}w_b=2$ are used.
We use the group $G_{+}$ of Definition \ref{k3:def:gplus}.
Throughout this section we assume $Z=(z,w)$.

For vector fields we use the convention
\begin{equation}
 [X_{v_1},X_{v_2}]
   =X_{v_2'v_1-v_1'v_2},
 \qquad X_v=\sum_{a=1}^{n+k}v_a(Z)\frac{\partial}{\partial Z_a}.
 \label{k3:flow:bracket-convention}
\end{equation}
In a composition of maps the rightmost map acts first.

\subsubsection[Ordinary degree]{Ordinary degree of the coefficients and the algebra of vector fields}\label{k3:flow:ordinary-grading}

Lemma~\ref{k3:lem:zdegree} gives the following bounds on the degrees in the tangential variables
\[
 \deg_z f\le2,\qquad \deg_z \psi\le1.
\]
We show how these bounds, together with $\ell\le2$, control the
\emph{ordinary} degree of all the coefficients.

For a field of weight $j$, the tangential component has weight $j+1$ and the normal component has weight $j+2$. Therefore, the monomial $z^\beta w^\alpha$ in the tangential component satisfies
\[
 2|\alpha|+|\beta|\le3,\qquad |\beta|\le2.
\]
Hence $|\alpha|+|\beta|\le2$. Similarly, in the normal component we have
\[
 2|\alpha|+|\beta|\le4,\qquad |\beta|\le1,
\]
which again gives ordinary degree at most $2$. If $D$ denotes the maximum ordinary degree of the coefficients of vector fields in the algebra, then
\begin{equation}
 D\le2.
 \label{k3:flow:D-two}
\end{equation}

Let $\mathcal V$ be the image of the complexification of $g$ in the space of holomorphic polynomial vector fields. For further analysis, it is not necessary to prove the injectivity of this mapping: its image is a complex Lie algebra, and all its coefficients have degree at most $2$.

The real Lie algebra $g$ contains the weighted Euler field and the infinitesimal generator of phase rotations.
\[
 E_{\rm wt}=\sum_a z_a\frac{\partial}{\partial z_a}
       +2\sum_b w_b\frac{\partial}{\partial w_b},
 \qquad
 \mathcal J= i\sum_a z_a\frac{\partial}{\partial z_a}.
\]
Thus the \emph{complex image} $\mathcal V$ contains the ordinary Euler field
\begin{equation}
 E_{\rm ord}=\frac12 E_{\rm wt}+\frac1{2i}\mathcal J
 =\sum_{a=1}^{n+k}Z_a\frac{\partial}{\partial Z_a}.
 \label{k3:flow:ordinary-euler}
\end{equation}
$E_{\rm ord}$ itself does not have to be a real infinitesimal quadric automorphism; it is complexification that is used here.

On a field with homogeneous coefficients of ordinary degree $d$ the operator $[E_{\rm ord},\,\cdot\,]$ acts by multiplication by $d-1$.
Its eigenvalues in $\mathcal V$ belong to the set $\{-1,0,1\}$. The spectral projections are polynomials in this operator. Hence every homogeneous component in the ordinary grading of a field in $\mathcal V$ also belongs to $\mathcal V$. We obtain the grading
\begin{equation}
 \mathcal V=\mathcal V_{-1}\mathbin\oplus\mathcal V_0
                  \mathbin\oplus\mathcal V_1,
 \label{k3:flow:three-grading}
\end{equation}
where the indices are the ordinary degree of the coefficients minus one.

Here, $\mathcal V_{-1}$ contains \emph{all} constant fields on $\CC^{n+k}$. Complexifying the real normal translations gives all constant normal fields. For tangential directions we use negative fields
\[
 X_c^-=c\frac{\partial}{\partial z}
             +2iH(z,\bar c)\frac{\partial}{\partial w}.
\]
We have
\[
 \frac12\bigl(X_c^- -iX_{ic}^-\bigr)
       =c\frac{\partial}{\partial z}.
\]
Thus, any constant direction is available in $\mathcal V_{-1}$. Finally,
\begin{equation}
 [\mathcal V_{-1},\mathcal V_{-1}]=0,
 \qquad [\mathcal V_1,\mathcal V_1]=0.
 \label{k3:flow:abelian-extremes}
\end{equation}
The second identity follows since a nonzero commutator of two homogeneous quadratic fields would have ordinary degree $3$, which does not occur in $\mathcal V$.

{\it Deriving the Jordan identity from the Jacobi identity.}

We fix the field $X_v\in\mathcal V_1$, where $v(Z)$ is a homogeneous quadratic vector polynomial. In the space of constant vectors, we introduce the product
\begin{equation}
 \xi\circ\eta=\frac12\{v(\xi+\eta)-v(\xi)-v(\eta)\}
         =\frac12v'(\xi)\eta,
 \qquad L_\xi\eta=\xi\circ\eta.
 \label{k3:flow:product}
\end{equation}
It is bilinear and commutative, and $c\circ c=v(c)$.

\begin{lemma}
\label{k3:lem:flow-jordan}
The product \eqref{k3:flow:product} satisfies the Jordan identity
\begin{equation}
 [L_c,L_{c\circ c}]=0.
 \label{k3:flow:jordan-identity}
\end{equation}
\end{lemma}

\begin{proof}
Denote the constant vector field in the direction $c$ by $U_c$, set $X=X_v$ and temporarily write
\[
 V_{c,0}=[U_c,X],\qquad V_{c,-1}=[V_{c,0},U_c],\qquad V_{c,1}=[V_{c,0},X].
\]
The fields $U_c,V_{c,-1}$ are constant, $V_{c,0}$ is linear, and the fields $X,V_{c,1}$ are quadratic.
By \eqref{k3:flow:abelian-extremes}
\[
 [U_c,V_{c,-1}]=0,\qquad [X,V_{c,1}]=0.
\]
Jacobi's identity gives
\[
 [U_c,V_{c,1}]=-[V_{c,-1},X],\qquad
 [U_c,[U_c,V_{c,1}]]=[V_{c,0},V_{c,-1}].
\]
Apply the operator $[U_c,\,\cdot\,]$ to the equation $[X,V_{c,1}]=0$ twice.
With $[U_c,V_{c,0}]=-V_{c,-1}$ in mind, we obtain
\[
 0=-[V_{c,-1},V_{c,1}]-2[V_{c,0},[V_{c,-1},X]]+[X,[V_{c,0},V_{c,-1}]].
\]
Another application of Jacobi's identity shows that
\[
 [V_{c,-1},V_{c,1}]=[X,[V_{c,0},V_{c,-1}]]+[V_{c,0},[V_{c,-1},X]].
\]
Consequently,
\begin{equation}
 [V_{c,0},[V_{c,-1},X]]=0.
 \label{k3:flow:jacobi-last}
\end{equation}

We verify that this is precisely the required identity for the product.
The coefficients of the fields $V_{c,0}$, $V_{c,-1}$ and $[V_{c,-1},X]$ are, respectively,
\[
 2L_cZ,\qquad -2(c\circ c),\qquad -4L_{c\circ c}Z.
\]
By convention \eqref{k3:flow:bracket-convention}, the coefficient of the left side of \eqref{k3:flow:jacobi-last} is equal to $8[L_c,L_{c\circ c}]Z$. That proves \eqref{k3:flow:jordan-identity}.
\end{proof}

{\it Power-associativity.}
Define the powers of a single vector recursively,
\[
 c^{\circ1}=c,\qquad
 c^{\circ(j+1)}=c\circ c^{\circ j}.
\]
We need the full formula
\begin{equation}
 c^{\circ a}\circ c^{\circ b}=c^{\circ(a+b)}
 \qquad(a,b\ge1).
 \label{k3:flow:powers-product}
\end{equation}
Let us give its proof, so as not to refer to the general theory of Jordan algebras.

\begin{proof}
From \eqref{k3:flow:jordan-identity} we obtain
\[
 L_{c^{\circ2}}L_c^j=L_c^jL_{c^{\circ2}},
 \qquad
 c^{\circ2}\circ c^{\circ b}=c^{\circ(b+2)}.
\]
Linearize identity $[L_{c\circ c},L_c]=0$ by replacing $c$ by $c+\delta y$ and comparing the coefficients of $\delta$. We obtain
\begin{equation}
 [L_{c^{\circ2}},L_y]+2[L_{c\circ y},L_c]=0.
 \label{k3:flow:linearized-jordan}
\end{equation}

Suppose by induction that $c^{\circ a}\circ c^{\circ b}=c^{\circ(a+b)}$ holds for all $b\ge1$ at a fixed $a$. Then, on each $c^{\circ b}$, the first commutator in \eqref{k3:flow:linearized-jordan}, with $y=c^{\circ a}$, is zero: both of its terms give $c^{\circ(a+b+2)}$.
So,
\[
 [L_{c^{\circ(a+1)}},L_c]c^{\circ b}=0
 \qquad\hbox{for all }b\ge1.
\]
Starting with $L_{c^{\circ(a+1)}}c=c^{\circ(a+2)}$ and applying this identity successively, we obtain
\[
 L_{c^{\circ(a+1)}}c^{\circ b}=c^{\circ(a+b+1)}.
\]
The base case $a=1$ follows from the definition of powers. Induction proves \eqref{k3:flow:powers-product} for all $a,b$.
\end{proof}

{\it The resolvent of a quadratic flow.}
For a variable point $Z\in\CC^{n+k}$, set
\begin{equation}
 L_Z=\frac12v'(Z).
 \label{k3:flow:L-definition}
\end{equation}
This matrix has entries linear in $Z$, and $L_Z^jZ=Z^{\circ(j+1)}$.

\begin{lemma}
\label{k3:lem:flow-resolvent}
The flow of the field $X_v$ is
\begin{equation}
 F_\varepsilon(Z)=(I-\varepsilon L_Z)^{-1}Z.
 \label{k3:flow:resolvent-formula}
\end{equation}
\end{lemma}

\begin{proof}
For small $Z,\varepsilon$ the right-hand side has a convergent expansion
\[
 F_\varepsilon(Z)=\sum_{j\ge0}\varepsilon^jZ^{\circ(j+1)}.
\]
By \eqref{k3:flow:powers-product}
\[
 v(F_\varepsilon)=F_\varepsilon\circ F_\varepsilon
   =\sum_{j\ge0}(j+1)\varepsilon^jZ^{\circ(j+2)}
   =\frac{\partial F_\varepsilon}{\partial\varepsilon}.
\]
The initial value is $Z$. The uniqueness of the solution of the analytic ordinary differential equation proves the formula.
For each fixed finite $\varepsilon$ it defines a germ at $Z=0$ since $\det(I-\varepsilon L_0)=1$.
\end{proof}

{\it Equality of the flow degree and the cyclic rank.}
Consider the space over the field of rational functions
\begin{equation}
 \mathcal C_v=\Span_{\CC(Z)}
       \{Z,L_ZZ,L_Z^2Z,\ldots\},
 \qquad r_{\rm cyc}=\dim_{\CC(Z)}\mathcal C_v.
 \label{k3:flow:cyclic-rank}
\end{equation}
In particular, $1\le r_{\rm cyc}\le n+k$.
We use the definition of Cremona degree given in the introduction.

\begin{theorem}
\label{k3:thm:cyclic}
For each $\varepsilon\ne0$ we have the exact equality
\begin{equation}
 \deg_{\Cr}F_\varepsilon=r_{\rm cyc}.
 \label{k3:flow:degree-equality}
\end{equation}
\end{theorem}

\begin{proof}
We first prove the upper bound. There is a unique monic polynomial of least degree
\[
 m(\theta)=\theta^{r_{\rm cyc}}+m_1(Z)\theta^{r_{\rm cyc}-1}
                    +\cdots+m_{r_{\rm cyc}}(Z)
 \quad\hbox{over }\CC(Z),
\]
for which $m(L_Z)Z=0$. As soon as the first relation between successive cyclic vectors appears, the multiplication by $L_Z$ expresses all subsequent vectors through the previous ones. Hence the degree of $m$ is $r_{\rm cyc}$. The polynomial $m$ divides the characteristic polynomial of $L_Z$. Indeed, the remainder of the division of the characteristic polynomial by $m$ would also annihilate $Z$ and have a smaller degree.

In fact, the coefficients $m_j(Z)$ are all polynomials.
We recall the version of Gauss's lemma that we need. Suppose a monic polynomial over the fraction field of the ring $\CC[Z]$ divides a monic polynomial in $\CC[Z][\theta]$. Clear denominators in both the divisor and the monic quotient, then divide the resulting polynomials by their contents.
Content here means the greatest common divisor of coefficients; primitiveness means that this divisor is a unit.
This gives primitive polynomials with leading coefficients $a,b\in\CC[Z]$. Their product is $ab$ times the original monic polynomial. A product of primitive polynomials is primitive. Otherwise, reduction modulo an irreducible common factor of its coefficients would yield two nonzero polynomials over an integral domain whose product is zero.
So $ab$ is a unit.
Hence $a,b$ are units, and the original monic divisor has polynomial coefficients.

Moreover, $m_j$ is homogeneous of degree $j$. To see this, replace $Z$ with $\delta Z$. Then $L_{\delta Z}=\delta L_Z$, and the uniqueness of the monic minimal polynomial gives
\[
 m_j(\delta Z)=\delta^j m_j(Z).
\]

Set
\[
 P_{0,\varepsilon}(Z)
 =1+m_1(Z)\varepsilon+\cdots
                  +m_{r_{\rm cyc}}(Z)\varepsilon^{r_{\rm cyc}}.
\]
Multiplying the series \eqref{k3:flow:resolvent-formula} by this polynomial cancels all powers of $\varepsilon$ starting at $r_{\rm cyc}$.
The coefficient of $\varepsilon^j$, where $0\le j<r_{\rm cyc}$, is
\[
 L_Z^jZ+\sum_{a=1}^j m_aL_Z^{j-a}Z
\]
and is homogeneous in $Z$ of degree $j+1$. Therefore, with a fixed $\varepsilon$, the common denominator and all numerators have degree at most $r_{\rm cyc}$. Cancelling common factors can only decrease this degree.

We now prove the reverse inequality. It suffices to consider $\varepsilon=1$. Indeed, \eqref{k3:flow:resolvent-formula} implies
\begin{equation}
 F_\varepsilon(Z)=\varepsilon^{-1}F_1(\varepsilon Z),
 \label{k3:flow:scaling}
\end{equation}
and for $\varepsilon\ne0$ these linear substitutions preserve degree.
Choose a reduced representation $F_1=P/P_0$ of degree $d$ normalized by $P_0(0)=1$. Cancel common factors in the representation constructed above. Since its denominator equals $1$ at $Z=0$, the reduced denominator is still nonzero there and can be normalized. That is $P(0)=0$.
Decompose the denominator into homogeneous components
\[
 P_0(Z)=1+P_{0,1}(Z)+\cdots+P_{0,d}(Z),
 \qquad \deg P_{0,j}=j
\]
allowing some components to vanish. From \eqref{k3:flow:scaling} we obtain the formal power series identity
\[
 P_0(\varepsilon Z)
   \sum_{j\ge0}\varepsilon^jL_Z^jZ
       =\varepsilon^{-1}P(\varepsilon Z).
\]
The right-hand side has degree at most $d-1$ in $\varepsilon$.
The coefficient of $\varepsilon^d$ on the left is therefore zero:
\[
 L_Z^dZ+P_{0,1}L_Z^{d-1}Z+\cdots+P_{0,d}Z=0.
\]
This is a monic cyclic relation of degree $d$.
By minimality of $m$ we have $r_{\rm cyc}\le d$, completing the proof.
The argument allows for additional cancellations at special parameter values.
\end{proof}

In particular, the cubic bound is equivalent to the following finite condition
\begin{equation}
 \rank\left[
 Z\quad v(Z)\quad\frac12v'(Z)v(Z)\quad
                  \frac14v'(Z)^2v(Z)
 \right]\le3
 \label{k3:flow:four-vectors}
\end{equation}
over the field $\CC(Z)$. Indeed, if the first four cyclic vectors are linearly dependent, the first dependence relation expresses one vector in terms of its predecessors. Multiplication by $L_Z$ shows that all subsequent vectors are in the same space. The converse is immediate.

{\it Why every element of the positive group is an exponential.}
We need this step to estimate \emph{the entire} group. Describing individual flows alone is not enough. We give a proof using finite weighted jets that does not assume the jet group to be algebraic.

Let $F\in G_{+}$ and let $U=F^*$ be the substitution operator on the formal power series ring $\CC[[z,w]]$. By Definition \ref{k3:def:gplus} the operator $U-I$ raises weight by at least one. It is nilpotent on the finite-dimensional quotient obtained by discarding all monomials of weight greater than $q$.
Thus the following finite sums are well defined on the quotient
\begin{equation}
 U^\rho=\sum_{j=0}^{q}\binom{\rho}{j}(U-I)^j,
 \qquad
 \log U=\sum_{j=1}^{q}\frac{(-1)^{j-1}}{j}(U-I)^j.
 \label{k3:flow:jet-binomial-log}
\end{equation}
For integral $\rho\ge0$ the first sum coincides with the ordinary power of the substitution operator and is therefore multiplicative.
For any two elements of the finite quotient, $U^\rho(ab)=U^\rho(a)U^\rho(b)$ is a polynomial identity in $\rho$. Since it holds for every nonnegative integer $\rho$, it holds identically. Differentiating at $\rho=0$, we obtain the Leibniz rule for $\log U$.

These operators are compatible as $q$ increases. Passing to the limit, $\log U$ is a continuous derivation of the formal power series ring, hence a formal vector field $X$ determined by $X(z_a)=(\log U)z_a$ and $X(w_b)=(\log U)w_b$.
Its weight is positive.

Let us check the tangency and reality of this formal field.
The complexified quadric is defined by the ideal
\[
 I_H=(w-\tau-2iH(z,\chi))
       \quad\hbox{in }\CC[[z,w,\chi,\tau]].
\]
The map $(F,F^\#)$ preserves this ideal. Here, $F^\#$ denotes the conjugation of coefficients with the replacement of variables by $(\chi,\tau)$. The assertion about the ideal follows directly from the complexified identity for the quadric, since substitution of $\tau=w-2iH(z,\chi)$ annihilates its left-hand side.

On every finite weighted quotient, all nonnegative integer powers of the paired operator preserve the image of $I_H$. The same polynomial identity argument in $\rho$ shows that the ideal is preserved for every $\rho$. Differentiating shows that the logarithm also preserves it. The logarithm of the paired operator is the sum of the field $X$ in the variables $(z,w)$ and its conjugate in $(\chi,\tau)$. This follows either from commutativity of the two substitution operators or from the polynomial identity for their powers.
Since the universal series $\log(1+t)$ has real coefficients, the second component of the paired logarithm is precisely $X^\#$.
Thus we have obtained a formal real vector field tangent to the quadric.

Let us decompose $X$ by weight:
\[
 X=\sum_{j\ge1}X_j.
\]
The ideal $I_H$ is weighted homogeneous, so each $X_j$ is separately tangent to the quadric. Its coefficients are finite homogeneous polynomials; therefore, $X_j\in g_j$.
It now follows from $\ell\le2$ that
\begin{equation}
 \log F^*=X_1+X_2.
 \label{k3:flow:log-two-weights}
\end{equation}
Thus the formal logarithm is a polynomial vector field and hence analytic. After shrinking the neighborhood of the origin, the flow exists up to time $1$. At time $1$ its Taylor series agrees with that of $F$ because the exponential and logarithm are mutually inverse on every finite quotient.
Equality of the analytic germs gives
\begin{equation}
 F=\exp(X_1+X_2).
 \label{k3:flow:every-element-exponential}
\end{equation}
In particular, we need no separate assumption that the normalized positive group is connected.

{\it Linear shear and one homogeneous quadratic flow.}

By \eqref{k3:eq:g1form} the field $X_1$ of weight $1$ has the form
\[
 X_1=S+T,
 \qquad S=(Aw)\frac{\partial}{\partial z},
\]
where the coefficients of $S$ are linear and those of $T$ are homogeneous of ordinary degree $2$. Both parts belong to $\mathcal V$ by construction in subsection~\ref{k3:flow:ordinary-grading}. Write $X_2$ as $Y$. By \eqref{k3:eq:g2form} this too is a homogeneous quadratic field.

Weight grading and $\ell\le2$ give
\[
 [S,Y]=[T,Y]=0,\qquad [S,T]\in g_2^{\CC},
\]
where the last commutator is central in the complex positive algebra. Here and below the complexified graded components in the vector field formulas stand for their images in $\mathcal V$.

\begin{lemma}
\label{k3:lem:factor}
Each $F\in G_{+}$ is a composition of an invertible linear shear and a single homogeneous quadratic flow. With the convention \eqref{k3:flow:bracket-convention} and composition from right to left, the exact formula is
\begin{equation}
 \exp(S+T+Y)
   =\exp S\ \circ\
      \exp\left(T+Y+\frac12[S,T]\right).
 \label{k3:flow:affine-quadratic-factorization}
\end{equation}
In particular, the degree of this element equals the degree of the second factor.
\end{lemma}

\begin{proof}
To check the sign, consider the substitution operator for the composition on the right. It is
\[
 \exp\left(T+Y+\tfrac12[S,T]\right)\exp S.
\]
If the commutator of two operators is central, then $\exp A\exp B=\exp(A+B+\tfrac12[A,B])$.
This equality is obtained by differentiating $\exp(\varepsilon A)\exp(\varepsilon B)$: its logarithmic derivative is $A+B+\varepsilon[A,B]$, and all subsequent commutators vanish. Applying this identity to the last substitution operator gives the exponent $S+T+Y$ and proves \eqref{k3:flow:affine-quadratic-factorization}.

The first factor in \eqref{k3:flow:affine-quadratic-factorization} is the invertible linear shear
\[
 (z,w)\longmapsto(z+Aw,w).
\]
The second factor is the flow of a single homogeneous quadratic field in $\mathcal V_1$. Its degree is therefore given exactly by \eqref{k3:flow:degree-equality} and is unchanged by composition with the first factor.
\end{proof}

Thus, to bound the degree of \emph{each}
element of $G_{+}$ by $3$, it suffices to prove \eqref{k3:flow:four-vectors} for all mixed quadratic fields
\[
 T+\widetilde Y,\qquad \widetilde Y\in g_2^{\CC}.
\]
Here the even parameter may be complex. Even for a real automorphism, splitting the odd field over the complex numbers introduces the central correction $\tfrac12[S,T]$. This leaves the original real group unchanged and is essential for applying the quadratic flow formula.

{\it Intersections of Segre linear spaces.}
In this section the codimension $k$ is arbitrary and we assume $g_j=0$ for $j\ge3$. Set
\[
 H_z\chi=H(z,\chi),\qquad
 \mathcal S=\Span_{\CC}\{H_1,\ldots,H_k\},\qquad
 \mathcal I_z=\mathcal Sz,
\]
\begin{equation}\label{k3:eq:Ezdef}
 E_z=\{\xi\in\CC^n:\mathcal S\xi\subset\mathcal I_z\}.
\end{equation}
All these spaces depend only on the original quadric and are independent of the positive field chosen.

\begin{lemma}\label{k3:lem:segre-preserve}
Each mixed field \eqref{k3:eq:mixed} preserves all the linear spaces
\begin{equation}\label{k3:eq:segreplanes}
 \mathcal L_\chi=\{(z,w):w=H(z,\chi)\},\qquad \chi\in\CC^n.
\end{equation}
\end{lemma}
\begin{proof}
For $w=H(z,\chi)$, equations \eqref{k3:eq:Tidentity} and \eqref{k3:eq:even-diagonal} give
\[
 H(v_z(z,w),\chi)=2iH(z,\alpha w)+b(w)=v_w(z,w).
\]
This is a condition of tangency to the linear space \eqref{k3:eq:segreplanes}; hence $v(\mathcal L_\chi)\subset\mathcal L_\chi$.
\end{proof}

With the standard normalization of the complexification, the planes corresponding to $\tau=0$ have the form $w=2iH(z,\chi)$. The change of parameter $\chi\mapsto2i\chi$ gives precisely the family of planes in \eqref{k3:eq:segreplanes}. The variable $\chi$ is independent and complex.

\begin{lemma}\label{k3:lem:segre-intersection}
Suppose that $H_z$ is surjective, $Z=(z,w)$ and $H_z\chi_0=w$. Then
\begin{equation}\label{k3:eq:intersection}
 \bigcap_{\chi:\,H_z\chi=w}\mathcal L_\chi
   =\{(\xi,H(\xi,\chi_0)):\xi\in E_z\}.
\end{equation}
\end{lemma}
\begin{proof}
All parameters of planes containing $Z$ are of the form $\chi_0+\eta$, where $\eta\in\ker H_z$. Therefore, the vector $(\xi,s)$ belongs to the intersection if and only if
\[
 s=H(\xi,\chi_0),\qquad
 H(\xi,\eta)=0\quad(\eta\in\ker H_z).
\]
The kernel of $H_z$ is the annihilator of $\mathcal I_z=\Span\{H_jz\}$ with respect to the bilinear pairing $(\eta,u)\mapsto\eta^\top u$. Therefore, the latter condition is equivalent to $H_j\xi\in\mathcal I_z$ for all $j$, that is, $\xi\in E_z$. That proves \eqref{k3:eq:intersection}.
\end{proof}

\begin{proposition}\label{k3:prop:segre-degree}
If $g_j=0$ with $j\ge3$ and $\rank_{\rm gen}H_z=k$, then
\begin{equation}\label{k3:eq:edegree}
 d_{\Cr}(G_{+})\le e(H),\qquad e(H)=\dim_{\rm gen}E_z.
\end{equation}
\end{proposition}
\begin{proof}
Let us fix the mixed field $v$ and define $L_Z=\tfrac12v'(Z)$.
If a linear subspace $\mathcal L$ contains $Z$ and is invariant under $v$, then it is invariant under $L_Z$. Indeed, differentiate $v(Z+\rho U)\in\mathcal L$ with respect to $\rho$ for $U\in\mathcal L$. So all vectors
\[
 Z,\quad L_ZZ,\quad L_Z^2Z,\quad\ldots
\]
lie in each plane \eqref{k3:eq:segreplanes} containing $Z$.
For generic $Z$, Lemma~\ref{k3:lem:segre-intersection} bounds the dimension of their span by $e(H)$. Theorem~\ref{k3:thm:cyclic} gives the same bound for the degree of the mixed flow, and Lemma~\ref{k3:lem:factor} extends it to every element of $G_{+}$.
\end{proof}

The number $e(H)$ is an invariant of the original linear action.
Replacement of the real basis of forms does not change $\mathcal S$.
A change of tangential coordinates transforms the matrices into $B^\dagger H_jB$, and \eqref{k3:eq:Ezdef} immediately gives $E_z^{\rm new}=B^{-1}E_{Bz}^{\rm old}$. Thus the generic dimension of $E_z$ is unchanged. Here the term ``congruence'' refers precisely to the transformation $H_j\mapsto B^\dagger H_jB$.

{\it A lemma on triples of Hermitian matrices.}

\begin{lemma}\label{k3:lem:pair-LLD}
Let $U_1,U_2:P\to K$ be linear maps between complex vector spaces. Suppose the vectors $U_1x,U_2x$ are linearly dependent for every $x\in P$.
Then either $U_1,U_2$ are proportional or their images lie in a common line.
\end{lemma}
\begin{proof}
If $\rank U_1\ge2$, choose $x_1,x_2$ with independent $U_1x_1,U_1x_2$. A comparison of the relation at $x_1$, $x_2$, and $x_1+x_2$ shows that the proportionality coefficients of $U_2x_j=cU_1x_j$ are the same. For any other $x$, a comparison with $x_1$ or $x_2$ yields the same coefficient if $U_1x\ne0$.
If $U_1x=0$, the comparison at $x+x_1$ and $x+x_2$ gives $U_2x=0$. So, $U_2=cU_1$.

If $\rank U_1=1$, its image is a line. The dependence at $x+\rho y$, where $U_1x\ne0$, $y\in\ker U_1$, shows that $U_2y$ lies in the same line; this is also true for $U_2x$.
Therefore, both images lie in a common line. If $U_1=0$, the maps are linearly dependent. We may interchange the indices.
\end{proof}

\begin{lemma}\label{k3:lem:hermitian-E}
Let $H_1,H_2,H_3$ be independent Hermitian matrices on $\CC^n$ with trivial common kernel. If $\dim\mathcal I_z=3$ for generic $z$, then
\begin{equation}\label{k3:eq:E3}
 \dim E_z\le3\quad\hbox{for generic }z.
\end{equation}
\end{lemma}
\begin{proof}
Choose a matrix of maximal rank in the entire complex space $\mathcal S$. We may take a real linear combination of the original Hermitian matrices, since a nonzero minor of maximal order is a polynomial in three parameters and cannot vanish identically on $\RR^3$.
Denote this combination by $\mathsf A_0$ and extend it to a real basis $\mathsf A_0,\mathsf A_1,\mathsf A_2$.

If $\mathsf A_0$ is invertible, then $E_z\subset\mathsf A_0^{-1}\mathcal I_z$ and the result is immediate.
Suppose that $\mathcal K=\ker\mathsf A_0\ne0$, $\mathcal P=\mathcal K^\perp$. In unitary coordinates we have
\[
 \mathsf A_0=\left(\begin{array}{cc}\Lambda&0\\0&0\end{array}\right),
 \qquad
 \mathsf A_j=\left(\begin{array}{cc}
          \Lambda_j&\Pi_j\\\Pi_j^\dagger&\Omega_j
          \end{array}\right),\quad j=1,2,
\]
where $\Lambda$ is an invertible Hermitian matrix on $\mathcal P$.
With a small real $\rho$, the upper left block $\Lambda+\rho\Lambda_j$ is invertible. Since the rank of $\mathsf A_0+\rho\mathsf A_j$ does not exceed that of $\Lambda$, taking the Schur complement of the upper left block gives the identity
\[
 \rho\Omega_j-\rho^2\Pi_j^\dagger
               (\Lambda+\rho\Lambda_j)^{-1}\Pi_j=0.
\]
The coefficients of $\rho$ and $\rho^2$ vanish, so
\begin{equation}\label{k3:eq:Schur}
 \Omega_j=0,\qquad \Pi_j^\dagger\Lambda^{-1}\Pi_j=0.
\end{equation}
In particular, $\operatorname{im}\Pi_j$ is a proper subspace of $\mathcal P$. Otherwise the second equality would imply that the nondegenerate form $\Lambda^{-1}$ vanishes on all of $\mathcal P$. Moreover,
\begin{equation}\label{k3:eq:offdiag-kernel}
 \ker\Pi_1\cap\ker\Pi_2=0\quad\hbox{in }\mathcal K,
\end{equation}
since the vector from this intersection would lie in the common kernel of $\mathsf A_0,\mathsf A_1,\mathsf A_2$.

Write $z=(x,y)\in\mathcal P\oplus\mathcal K$.
Two cases are possible.

\medskip\noindent\textbf{1. The lower components are independent for generic $x$.}
Suppose that $\Pi_1^\dagger x,\Pi_2^\dagger x$ are linearly independent.
The projection of $\mathcal I_z$ onto $\mathcal K$ has rank two, so
\[
 \mathcal I_z\cap\mathcal P=\CC(\Lambda x,0).
\]
If $\xi=(p,s)\in E_z$, then $\mathsf A_0\xi\in\mathcal I_z\cap\mathcal P$ and $p$ is a multiple of $x$.
Subtracting from $\xi$ the corresponding multiple of $z\in E_z$, we obtain the vector $(0,s_0)\in E_z$. For this element
\[
 \Pi_js_0\in\CC\Lambda x\cap\operatorname{im}\Pi_j,
 \qquad j=1,2.
\]
Choose a generic $x$ so that $\Lambda x$ lies in none of the proper subspaces $\operatorname{im}\Pi_j$.
Then $\Pi_1s_0=\Pi_2s_0=0$, and \eqref{k3:eq:offdiag-kernel} implies $s_0=0$. In fact, we even have $E_z=\CC z$.

\medskip\noindent\textbf{2. The lower components are dependent everywhere.}
In this case their rank is one for generic $x$. Rank zero would imply $\Pi_1=\Pi_2=0$, contradicting \eqref{k3:eq:offdiag-kernel}. Consequently,
\begin{equation}\label{k3:eq:Iz0}
 \mathcal I_z^0:=\mathcal I_z\cap\mathcal P,
 \qquad \dim\mathcal I_z^0=2,
 \qquad (\Lambda x,0)\in\mathcal I_z^0.
\end{equation}
Apply Lemma~\ref{k3:lem:pair-LLD} to $\Pi_1^\dagger,\Pi_2^\dagger$.

If their images are contained in a common line in $\mathcal K$, then the orthogonal complement of this line lies in $\ker\Pi_1\cap\ker\Pi_2$. So $\dim\mathcal K=1$.
Condition $\mathsf A_0E_z\subset\mathcal I_z^0$ now gives
\[
 \dim E_z\le\dim\mathcal I_z^0+\dim\mathcal K=3.
\]

If the maps are proportional, interchange the indices if necessary so that
\[
 \Pi_2^\dagger=c\Pi_1^\dagger,\qquad
 \Pi_2=\bar c\Pi_1,\qquad \Pi_1\ne0.
\]
The coefficient $c$ need not be real. We make no complex change of Hermitian basis here.
By \eqref{k3:eq:offdiag-kernel} the map $\Pi_1:\mathcal K\to\mathcal P$ is injective.
The projection of $E_z$ onto $\mathcal P$ has dimension at most two since $\Lambda p\in\mathcal I_z^0$.
For a vector $(0,s)$ in the kernel of this projection we have
\[
 \Pi_1s\in\mathcal I_z^0\cap\operatorname{im}\Pi_1.
\]
According to \eqref{k3:eq:Iz0}, the two-dimensional space $\mathcal I_z^0$ contains $\Lambda x$, and for generic $x$, this vector does not lie in $\operatorname{im}\Pi_1$. Therefore, the last intersection has a dimension at most one. The injectivity of $\Pi_1$ gives the same bound for the kernel of the projection of $E_z\to\mathcal P$.
Thus, $\dim E_z\le2+1=3$.

All genericity conditions used in the proof amount to the nonvanishing of finitely many polynomials. Each of them defines a nonempty open set, and their finite intersection with condition $\dim\mathcal I_z=3$ is not empty. This proves the lemma.
\end{proof}

\begin{corollary}\label{k3:cor:rank3}
Every nondegenerate quadric of type $(n,3)$ with $\rank_{\rm gen}H_z=3$ satisfies $d_{\Cr}(G_{+})\le3$.
\end{corollary}
\begin{proof}
The condition \eqref{k3:eq:fivegrade} allows us to apply Proposition~\ref{k3:prop:segre-degree}, and Lemma~\ref{k3:lem:hermitian-E} gives $e(H)\le3$.
\end{proof}

In particular, for every admissible mixed field all minors of order four vanish identically in the matrix
\begin{equation}\label{k3:eq:fourvectors}
 \left[Z,\ v(Z),\ \tfrac12v'(Z)v(Z),\
                         \tfrac14(v'(Z))^2v(Z)\right].
\end{equation}
The square in the last column means the product of the matrices, not the second derivative. These minors vanish on a nonempty open set of points $Z$ and hence vanish identically as polynomials.

\subsection[Generic rank two]{The case of generic rank two}\label{k3:sec:r2}
In this section $k=3$,
\[
 H(z,\chi)=
 \bigl(\chi^\top H_1z,\chi^\top H_2z,\chi^\top H_3z\bigr),
 \qquad H_\alpha^\dagger=H_\alpha,
\]
the matrices $H_1,H_2,H_3$ are linearly independent over $\RR$ and have trivial common kernel. We also assume $\ell\leq2$.
Set
\[
 \mathcal S=\Span_{\CC}\{H_1,H_2,H_3\},\qquad
 r=\max_z\dim_{\CC}\mathcal S z.
\]
Then $\dim_{\CC}\mathcal S=3$, and $\mathcal S$ is closed under $\dagger$.

{\it Classification of Hermitian triples of rank two.}
\begin{proposition}
\label{k3:r2:classification}
If $r=2$, then either $n=2$, or $n=3$ and the quadric is linearly equivalent to the model
\begin{equation}
 H(z,\chi)=i\,z\times\chi.
 \label{k3:eq:r2:cross-model}
\end{equation}
Here $\times$ denotes the usual complex bilinear cross product in $\CC^3$.
\end{proposition}

\begin{proof}
Consider the matrix of linear forms
\[
 \mathcal M(z)=[H_1z\ H_2z\ H_3z].
\]
Its rank over the field $\CC(z)$ is two. Choose two rows $\varpi_1(z),\varpi_2(z)$ that are linearly independent over this field. The vector $\mu(z)=\varpi_1(z)\times \varpi_2(z)$ is nonzero and has homogeneous quadratic components. Divide the components of $\mu$ by their homogeneous greatest common divisor. We obtain a primitive vector $\Upsilon(z)$: its nonzero components do not have a nonconstant common factor. Every row of $\mathcal M$ is orthogonal to $\Upsilon$ under the bilinear pairing.

The degree of $\Upsilon$ is zero, one, or two. Degree zero would give a nontrivial relation $\sum_\alpha\Upsilon_\alpha H_\alpha=0$ with constant coefficients. This leaves degrees one and two.

\paragraph{Degree two.}
In this case, the components of $\varpi_1\times \varpi_2$ no longer have a nonconstant common factor. Each row $a(z)$ of the matrix $\mathcal M$ can be written as
\[
 a=f \varpi_1+\psi \varpi_2,\qquad f,\psi\in\CC(z).
\]
We show that $f,\psi$ are constant. Write $f=f_0/d_0$, $\psi=\psi_0/d_0$ with $\gcd(d_0,f_0,\psi_0)=1$. If an irreducible polynomial $p$ divides $d_0$, then modulo $p$ at least one of $f_0,\psi_0$ is nonzero.
The equality
\[
 d_0a=f_0\varpi_1+\psi_0\varpi_2
\]
makes the rows $\varpi_1,\varpi_2$ linearly dependent over the fraction field of $\CC[z]/(p)$. So $p$ divides all of their minors of order two, that is, all of the components of $\varpi_1\times \varpi_2$. This contradicts the choice of $\varpi_1,\varpi_2$. Thus the common denominator is a unit and $f,\psi$ are polynomials.

Decompose $f,\psi$ into homogeneous parts. For each positive degree $j$ we obtain $f_j \varpi_1+\psi_j \varpi_2=0$, since $a,\varpi_1,\varpi_2$ are linear. The independence of $\varpi_1,\varpi_2$ over $\CC(z)$ gives $f_j=\psi_j=0$.
Hence $f,\psi$ are constant.

All rows of $\mathcal M$ are constant linear combinations of $\varpi_1,\varpi_2$. Therefore,
\[
 \mathcal M(z)=A_0
 \left(\begin{array}{c}\varpi_1(z)\\\varpi_2(z)\end{array}\right)
\]
with a constant matrix $A_0$ of size $n\times2$.
All the images of $H_\alpha$ lie in the same space $E=\im A_0$ of dimension at most two.
For $x\in E^\perp$ and any $y$, Hermitian symmetry gives $y^\dagger H_\alpha x=(H_\alpha y)^\dagger x=0$.
Therefore, $E^\perp$ lies in the common kernel of forms.
The common kernel is zero, so $n\leq2$; the independence of the three Hermitian forms excludes $n=1$.

\paragraph{Degree one and rank two.}
Assume that $\Upsilon$ is linear. The map $z\mapsto\Upsilon(z)$ cannot have rank one, since its components would then have a common linear factor.

If this rank is two, an auxiliary complex change of basis in $\mathcal S$ puts the relation vector in the form $(l_1,l_2,0)$, where $l_1,l_2$ are independent.
Denote the new basis matrices by $\widetilde H_\alpha$.
The matrices need not be Hermitian. In what follows we use only the invariance of the entire space $\mathcal S$ under $\dagger$.

For each row of the first two new columns we have $a_1l_1+a_2l_2=0$ with linear forms $a_1,a_2$.
Since $l_1,l_2$ are coprime, we have $a_1=c l_2$ and $a_2=-c l_1$ for some constant $c$.
Therefore, there is a constant nonzero vector $e$, for which
\[
 \widetilde H_1z=l_2(z)e,\qquad
 \widetilde H_2z=-l_1(z)e.
\]
Thus $\mathcal S$ contains the two-dimensional space
\[
 R=\{e\alpha^\dagger:\alpha\in U\},\qquad \dim U=2.
\]
It also contains $R^\dagger$. The intersection $R\cap R^\dagger$ has dimension at most one. Indeed, if $e\alpha^\dagger=\beta e^\dagger\ne0$, then $\beta$ is proportional to $e$ and the common operator is a multiple of $ee^\dagger$. But $\dim \mathcal S=3$ and $\dim R=\dim R^\dagger=2$, so the dimension of the intersection is one. Hence $e\in U$ and $\mathcal S=R+R^\dagger$.

The images of all operators in $\mathcal S$ lie in $U$.
Going back to the original Hermitian $H_\alpha$, we obtain $U^\perp\subset\bigcap_\alpha\ker H_\alpha$.
As above, this gives $n=2$.

\paragraph{Degree one and rank three.}
In this branch, we do not change the normal basis.
Write $\Upsilon(z)=Lz$ where $\rank L=3$.
Linear solutions
\[
 a_1(z)\Upsilon_1(z)+a_2(z)\Upsilon_2(z)
       +a_3(z)\Upsilon_3(z)=0
\]
are constant skew-symmetric combinations of the components of $\Upsilon$. Indeed, extend $\Upsilon_1,\Upsilon_2,\Upsilon_3$ to a system of linear coordinates. Comparing the coefficients of products of these coordinates with the remaining ones shows that $a_j$ depends only on $\Upsilon_1,\Upsilon_2,\Upsilon_3$. The coefficients of $\Upsilon_j^2$ are zero, and the coefficients of $\Upsilon_j\Upsilon_l$ are opposite.
So,
\[
 \mathcal M(z)=A[Lz]_\times
\]
with a constant matrix $A$ of size $n\times3$;
$[x]_\times y=x\times y$.
The ranges of all operators in $\mathcal S$ lie in $\im A$, so Hermitian symmetry and triviality of the common kernel imply $n\leq3$. On the other hand, $\rank L=3$, so $n=3$. The matrices $A,L$ are invertible.

Change only the tangential coordinates by $z=L^{-1}z'$.
The matrices of the forms transform by congruence
\[
 H_\alpha'=L^{-\dagger}H_\alpha L^{-1}.
\]
They remain Hermitian. Since $[z']_\times e_\alpha=-[e_\alpha]_\times z'$, we can write them as
\[
 H_\alpha'=K[e_\alpha]_\times,\qquad
 K=-L^{-\dagger}A.
\]
By $H_\alpha'e_\alpha=0$ and Hermitian symmetry, $e_\alpha^\dagger H_\alpha'=0$.
Hence row $\alpha$ of $K$ is proportional to $e_\alpha^\dagger$. Thus $K$ is diagonal.
If its diagonal entries are $k_1,k_2,k_3$, Hermitian symmetry of the three matrices $K[e_\alpha]_\times$ gives
\[
 k_j=-k_l^\#\qquad(j\ne l).
\]
Hence $k_1=k_2=k_3=ic$ with $c\in\RR\setminus\{0\}$.
Real rescaling of the normal coordinates gives (\ref{k3:eq:r2:cross-model}).
\end{proof}

{\it Field parameters and the case $n=2$.}
We use the equations of subsection~\ref{k3:sec:tangency}.
For a linear odd parameter $a(w)=Aw$, equation (\ref{k3:eq:Sidentity}) reads
\begin{equation}
 H(z,\eta_A(\chi,\chi))=-2iH(AH(z,\chi),\chi).
 \label{k3:eq:r2:odd-chi}
\end{equation}
In the corresponding real field (\ref{k3:eq:g1form}), we have $\Gamma=\eta_A^\#$.
Thus, the signs in (\ref{k3:eq:r2:odd-chi}) and (\ref{k3:eq:oddidentity}) are opposite.

We also record the exact formula underlying the column property (\ref{k3:eq:columns}).
For $c\in V$, the negative tangential translation is $K_c=(c,2iH(z,c^\#))$.
If $Y=(C(w)z,b(w))$ has a weight of two, then
\[
 [K_c,Y]^z=C(w)c+2iC(H(z,c^\#))z.
\]
Its normal component, by (\ref{k3:eq:even1}), is equal to $2iH(z,C^\#(w)c^\#)$.
Therefore, the linear odd parameter of the bracket is exactly $w\mapsto C(w)c$.

Now suppose that $n=2$. Write
\[
 H(z,\chi)=P(z\chi^\top),\qquad
 P:\CC^{2\times2}\longrightarrow\CC^3,\qquad
 P(M)=\bigl({\rm tr}(H_\alpha M)\bigr)_{\alpha=1}^3.
\]
On the real space of Hermitian matrices, $P$ has a one-dimensional real kernel by independence of the forms and nondegeneracy of the real trace pairing.
Therefore,
\[
 \ker P=\CC K_{\rm ker},\qquad K_{\rm ker}^\dagger=K_{\rm ker},\quad K_{\rm ker}\ne0.
\]

\begin{lemma}
\label{k3:r2:n2-odd}
The space $\mathcal A_1$ of admissible linear odd parameters is naturally isomorphic to $\ker K_{\rm ker}$,
\begin{equation}
 AP(M)=Mc,\qquad c\in\ker K_{\rm ker}.
 \label{k3:eq:r2:n2-factor}
\end{equation}
\end{lemma}

\begin{proof}
For generic $\chi$, the map $B_\chi:z\mapsto H(z,\chi)$ is injective. If $\rank K_{\rm ker}=2$, a nonzero rank-one matrix $z\chi^\top$ cannot belong to $\CC K_{\rm ker}$. If $\rank K_{\rm ker}=1$, the row $\chi^\top$ would have to belong to the fixed one-dimensional row space $K_{\rm ker}$, which is impossible for generic $\chi$.

Define $\eta(\chi)=\eta_A(\chi,\chi)$.
The equation (\ref{k3:eq:r2:odd-chi}) gives $\im B_{\eta(\chi)}\subset\im B_\chi$.
If $\eta(\chi)$ and $\chi$ are independent, then $\{z\chi^\top:z\in\CC^2\}$ and $\{z\eta(\chi)^\top:z\in\CC^2\}$ together span $\CC^{2\times2}$. Their images under $P$ would then span $\CC^3$, although both lie in $\im B_\chi$, which has dimension at most two.
Hence $\chi_1\eta_2-\chi_2\eta_1=0$.
Since the coordinates of $\chi_1,\chi_2$ are relatively prime, we obtain
\[
 \eta(\chi)=l(\chi)\chi
\]
with a linear form $l$.

Using the injectivity of $B_\chi$ in (\ref{k3:eq:r2:odd-chi}), we obtain
\[
 AB_\chi=-\frac{l(\chi)}{2i}I.
\]
Write $-l(\chi)/(2i)=\chi^\top c$.
Then $AP(z\chi^\top)=z\chi^\top c$.
Rank-one matrices span $\CC^{2\times2}$, so (\ref{k3:eq:r2:n2-factor}) holds.
It factors through $P$ if and only if $K_{\rm ker}c=0$.

Conversely, if $K_{\rm ker}c=0$, the formula (\ref{k3:eq:r2:n2-factor}) defines $A$. For this map $AH(z,\chi)=z(\chi^\top c)$, and (\ref{k3:eq:r2:odd-chi}) holds with
\[
 \eta_A(\chi,\chi)=-2i(\chi^\top c)\chi.
\]
According to the sufficiency of the equation (\ref{k3:eq:Sidentity}), proved in subsection~\ref{k3:sec:tangency}, this gives an admissible odd parameter.
\end{proof}

If $\rank K_{\rm ker}=2$, the lemma gives $g_1=0$.
The column property then gives $C(w)=0$ for every field of weight two. Equation (\ref{k3:eq:even1}) and linear independence of the forms give $b'(w)=0$. Homogeneity of $b$ implies $b=0$. Therefore, $g_2=0$, and the positive group is trivial.

Suppose that $\rank K_{\rm ker}=1$.
By congruence of tangential coordinates we bring the line $\CC K_{\rm ker}$ to $\CC e_{22}$. A real change of normal basis gives
\begin{equation}
 H(z,\chi)=
 (z_1\chi_1,\ z_2\chi_1+z_1\chi_2,\
       iz_2\chi_1-iz_1\chi_2).
 \label{k3:eq:r2:n2-model}
\end{equation}
Write
\[
 w_-=\frac{w_2-iw_3}{2},\qquad
 w_+=\frac{w_2+iw_3}{2},\qquad
 a_0(w)=\left(\begin{array}{c}w_1\\w_-\end{array}\right).
\]
The lemma gives $a(w)=\gamma a_0(w)$ and $\gamma\in\CC$.
In particular, $AH(z,\chi)=\gamma\chi_1z$ and $A^\#H(z,\chi)=\gamma^\#z_1\chi$.
Thus the full quadratic part of an odd field is
\begin{equation}
 \Gamma(z,z)=2i\gamma^\#z_1z.
 \label{k3:eq:r2:n2-gamma}
\end{equation}

\paragraph{Full computation of the even component.}
By the column property,
\[
 C(w)=a_0(w)(\eta_1,\eta_2)
\]
with constant $\eta_1,\eta_2\in\CC$.
For real $w$, the matrix form (\ref{k3:eq:even1}) is
\[
 \sum_\beta\frac{\partial b_\alpha}{\partial w_\beta}H_\beta
       =H_\alpha C(w)+C(w)^\dagger H_\alpha.
\]
The polynomial identities obtained for real $w$ extend to all complex $w$.

For $H_1=e_{11}$, the right-hand side is
\[
 \left(\begin{array}{cc}
  2\Re\eta_1\,w_1&\eta_2w_1\\
  \eta_2^\#w_1&0
 \end{array}\right).
\]
Since $H_2=e_{12}+e_{21}$, $H_3=i(e_{12}-e_{21})$, we obtain
\[
 b_1'=(2\Re\eta_1\,w_1,\ \Re\eta_2\,w_1,\
                                  \Im\eta_2\,w_1).
\]
Equality of the mixed derivatives with respect to $(w_1,w_2)$ and $(w_1,w_3)$ gives $\Re\eta_2=\Im\eta_2=0$.
So, $\eta_2=0$.

For the second form we now have
\[
 H_2C+C^\dagger H_2=
 \left(\begin{array}{cc}
  \eta_1w_-+\eta_1^\#w_+&\eta_1^\#w_1\\
  \eta_1w_1&0
 \end{array}\right),
\]
whence
\[
 b_2'=
 (\Re\eta_1\,w_2+\Im\eta_1\,w_3,\
                \Re\eta_1\,w_1,\ -\Im\eta_1\,w_1).
\]
The mixed derivatives with respect to $(w_1,w_3)$ are $\Im\eta_1$ and $-\Im\eta_1$, so $\eta_1$ is real.
Let us call it $\sigma$.
For the third form, we obtain
\[
 H_3C+C^\dagger H_3
 =\sigma\left(\begin{array}{cc}
       w_3&iw_1\\-iw_1&0
       \end{array}\right),
 \qquad b_3'=(\sigma w_3,0,\sigma w_1).
\]
The homogeneity of $b$ eliminates the constants, and we obtain the whole even component:
\begin{equation}
 C_\sigma(w)=\sigma
       \left(\begin{array}{cc}w_1&0\\w_-&0\end{array}\right),
 \qquad b_\sigma(w)=\sigma w_1w,\qquad \sigma\in\RR.
 \label{k3:eq:r2:n2-even}
\end{equation}
For $h=H(z,\chi)$, equation (\ref{k3:eq:r2:n2-model}) gives $h_1=z_1\chi_1$, $h_-=z_2\chi_1$, $h_+=z_1\chi_2$.
So $C_\sigma(h)z=\sigma h_1z$ and $C_\sigma^\#(h)\chi=\sigma h_1\chi$.
This also checks (\ref{k3:eq:even2}); therefore, all the fields found are actually tangent.

\paragraph{The mixed flow and the degree of the entire group.}
Introduce complex normal coordinates
\[
 \omega_{11}=w_1,\qquad
 \omega_{21}=w_-,\qquad
 \omega_{12}=w_+.
\]
In these coordinates $H=(z_1\chi_1,z_2\chi_1,z_1\chi_2)$.
The real structure acts as
\[
 (\omega_{11},\omega_{21},\omega_{12})
 \longmapsto
 (\overline{\omega_{11}},\overline{\omega_{12}},
                                  \overline{\omega_{21}}).
\]
In particular, the three new coordinates are not considered to be independently real. We derived the formulas for conjugation of coefficients before making this coordinate change.

In the complexified algebra the linear part of an odd field is the shear $\gamma(\omega_{11},\omega_{21})^\top\partial_z$.
Its quadratic part, according to (\ref{k3:eq:g1form}) and (\ref{k3:eq:r2:n2-gamma}), is equal to
\[
 v_\beta^z=\beta z_1z,\qquad
 v_\beta^\omega=\beta
  (z_1\omega_{11},z_2\omega_{11},z_1\omega_{12}),
 \qquad \beta=2i\gamma^\#.
\]
After complexification the parameters $\gamma,\beta$ are independent.
By Lemma~\ref{k3:lem:factor} it suffices to bound the degree of the flow of the general quadratic part $v_{\beta,\sigma}$ obtained by adding (\ref{k3:eq:r2:n2-even}). Here $\sigma$ may also be complex.

Set
\[
 Z=(z_1,z_2,\omega_{11},\omega_{21},\omega_{12}),\quad
 Z_1=\left(\begin{array}{c}z_1\\\omega_{11}\end{array}\right),
 \quad
 Z_2=\left(\begin{array}{c}z_2\\\omega_{21}\end{array}\right),
\]
\[
 \lambda=\beta z_1+\sigma\omega_{11},\qquad
 \mathsf M_{\rm red}=Z_1(\beta,\sigma).
\]
The flow equations are
\begin{eqnarray*}
 \dot Z_1&=&\lambda Z_1,\qquad
 \dot\lambda=\lambda^2,\\
 \dot Z_2&=&\mathsf M_{\rm red} Z_2,\qquad
 \dot\omega_{12}=\lambda\omega_{12}.
\end{eqnarray*}
Here $\mathsf M_{\rm red}^2=\lambda\mathsf M_{\rm red}$.
In the following formulas, all expressions on the right are taken at the starting point. Define $P_0=1-\varepsilon\lambda$. Then
\begin{equation}
 Z_{1,\varepsilon}=\frac{Z_1}{P_0},\qquad
 \omega_{12,\varepsilon}=\frac{\omega_{12}}{P_0},\qquad
 Z_{2,\varepsilon}=
       \left(I+\frac{\varepsilon\mathsf M_{\rm red}}{P_0}\right)Z_2.
 \label{k3:eq:r2:n2-mixed-flow}
\end{equation}
The first two equations follow from $\dot\lambda=\lambda^2$.
For the last equality, note that $\mathsf M_{{\rm red},\varepsilon}=\mathsf M_{\rm red}/P_0$ and
\[
 \frac{d}{d\varepsilon}
       \left(I+\frac{\varepsilon\mathsf M_{\rm red}}{P_0}\right)
 =\frac{\mathsf M_{\rm red}}{P_0^2}
 =\frac{\mathsf M_{\rm red}}{P_0}
       \left(I+\frac{\varepsilon\mathsf M_{\rm red}}{P_0}\right).
\]
Thus, (\ref{k3:eq:r2:n2-mixed-flow}) is verified by direct substitution into the flow system.

The common denominator $P_0$ is linear, and the numerators have degree at most two. The affine factor in Lemma~\ref{k3:lem:factor} preserves degree. So $d(G_{+})\leq2$.
For $\beta=0$, $\sigma\ne0$, the tangent coordinate $z_2$ has the form
\[
 \frac{z_2+\varepsilon\sigma
       (\omega_{21}z_1-\omega_{11}z_2)}
      {1-\varepsilon\sigma\omega_{11}}.
\]
For $\varepsilon\sigma\ne0$ its numerator has degree two, and no common factor cancels. Indeed, the numerator of the normal coordinate $\omega_{11}$ is $\omega_{11}$, which is coprime to the denominator. Therefore, in the nontrivial model $d(G_{+})=2$.

{\it The skew-symmetric model in dimension three.}
Now suppose that $H(z,\chi)=i z\times\chi$.
In our convention its Hermitian matrices are $H_\alpha=i[e_\alpha]_\times$.

\paragraph{All odd parameters.}
Substitute $H=i\,\times$ in (\ref{k3:eq:r2:odd-chi}).
We obtain
\[
 z\times\eta_A(\chi,\chi)
       =2(A(z\times\chi))\times\chi,
\]
or, in matrix form,
\begin{equation}
 -[\eta_A(\chi,\chi)]_\times
       =2[\chi]_\times A[\chi]_\times.
 \label{k3:eq:r2:skew-odd-matrix}
\end{equation}
The left side is skew-symmetric. Since $[\chi]_\times^\top=-[\chi]_\times$, this is equivalent to
\[
 [\chi]_\times(A+A^\top)[\chi]_\times=0
                   \quad\hbox{for all }\chi.
\]
For $\chi=e_1$ the block indexed by $2,3$ in the symmetric matrix $A+A^\top$ vanishes. Substituting $e_2,e_3$ determines the remaining entries. So $A+A^\top=0$.
So, $A=[\gamma]_\times$ with $\gamma\in\CC^3$.

Conversely, the identity
\[
 [\chi]_\times[\gamma]_\times[\chi]_\times
             =-(\gamma^\top\chi)[\chi]_\times
\]
follows from $[x]_\times[y]_\times=yx^\top-(x^\top y)I$.
It gives the solution
\[
 \eta_A(\chi,\chi)=2(\gamma^\top\chi)\chi,\qquad
 \Gamma(z,z)=2((\gamma^\#)^\top z)z.
\]
So these are all odd parameters. The corresponding fields are
\begin{eqnarray*}
 f(z,w)&=&\gamma\times w+
                         2((\gamma^\#)^\top z)z,\\
 \psi(z,w)&=&2\bigl(((\gamma^\#)^\top z)w
                              -\gamma^\#(z^\top w)\bigr).
\end{eqnarray*}
The last formula is derived from $\psi=2iH(z,A^\#w)=-2z\times(\gamma^\#\times w)$ and the identity of the triple vector product.

\paragraph{All even parameters.}
The column property gives $C(w)c=\gamma(c)\times w$, where $\gamma(c)$ depends linearly on $c$. Absorbing the minus sign into the constant matrix, we write
\[
 C(w)=[w]_\times T
\]
with a constant complex $T$.
Cancelling the factor $i$ in equation (\ref{k3:eq:even1}) gives
\[
 b'(w)(z\times\chi)
   =C(w)z\times\chi+z\times C^\#(w)\chi.
\]
The substitution of $\chi=z$ gives $((C-C^\#)z)\times z=0$ for all $z$.
A linear operator preserving every line is scalar. Applying it to the basis vectors shows that it is diagonal, and applying it to $e_j+e_l$ shows that its diagonal entries coincide. So $C-C^\#=\rho(w)I$.
But $C-C^\#=[w]_\times(T-T^\#)$ has a rank of at most two.
Hence $\rho=0$ and $[w]_\times(T-T^\#)=0$ for all $w$.
Each column of $T-T^\#$ must be simultaneously parallel to all of $w$, so $T=T^\#$.

Thus, $C$ has real coefficients.
For every linear operator $C$ we have
\[
 Cz\times\chi+z\times C\chi
          =({\rm tr}(C)I-C^\top)(z\times\chi).
\]
It suffices to compare the coefficients of $\varepsilon$ in
\[
 \det((I+\varepsilon C)z,(I+\varepsilon C)\chi,
                         (I+\varepsilon C)y)
   =\det(I+\varepsilon C)\det(z,\chi,y)
\]
for an arbitrary $y$.
Consequently,
\[
 b'(w)={\rm tr}(C(w))I-C(w)^\top.
\]
Since $C(w)^\top w=T^\top[w]_\times^\top w=0$, Euler's formula for quadratic $b$ gives
\[
 b(w)=\frac12{\rm tr}(C(w))\,w.
\]
Write $\mathop{\rm tr}(C(w))=\rho_0^\top w$ with constant real $\rho_0$. Differentiating the last formula and comparing it with the expression for $b'$ gives
\[
 C(w)=\frac12\bigl((\rho_0^\top w)I-\rho_0w^\top\bigr).
\]
Putting $\sigma=\rho_0/2$, we obtain the entire even component:
\begin{equation}
 C_\sigma(w)=(\sigma^\top w)I-\sigma w^\top,\qquad
 b_\sigma(w)=(\sigma^\top w)w,\qquad \sigma\in\RR^3.
 \label{k3:eq:r2:skew-even}
\end{equation}
For $h=i z\times\chi$ we have $h^\top z=h^\top\chi=0$.
So $C_\sigma(h)z=(\sigma^\top h)z$ and $C_\sigma^\#(h)\chi=(\sigma^\top h)\chi$.
This checks (\ref{k3:eq:even2}) and the sufficiency of the conditions found.

\paragraph{The full mixed flow.}
After complexification, we separate the linear shear $(\gamma\times w)\partial_z$.
With the parameter $\beta=2\gamma^\#$, the ordinary quadratic part of an odd field has coefficients
\[
 v_\beta^z=(\beta^\top z)z,\qquad
 v_\beta^w=(\beta^\top z)w-\beta(z^\top w).
\]
The parameters of the linear and quadratic parts are independent in the complexified algebra. Adding (\ref{k3:eq:r2:skew-even}) with complex $\sigma$, set
\[
 Z=(z,w),\qquad
 \Theta(Z)=z^\top w,\qquad
 Z_0=(\sigma,\beta),\qquad
 \lambda(Z)=\beta^\top z+\sigma^\top w.
\]
The full coefficient of the quadratic field is
\begin{equation}
 v_{\beta,\sigma}(Z)=\lambda(Z)Z-\Theta(Z)Z_0.
 \label{k3:eq:r2:skew-mixed}
\end{equation}
Its flow is given by
\begin{equation}
 F_\varepsilon(Z)=
 \frac{Z-\varepsilon\Theta(Z)Z_0}{P_0},\qquad
 P_0=1-\varepsilon\lambda(Z)
                 +\varepsilon^2(\beta^\top\sigma)\Theta(Z).
 \label{k3:eq:r2:skew-flow}
\end{equation}
Let us check the formula. Denote the numerator by $P$ and set $c_0=\beta^\top\sigma$. Bilinearity gives
\[
 \Theta(P)=\Theta(Z)P_0,\qquad
 \lambda(P)=\lambda(Z)-2\varepsilon c_0\Theta(Z).
\]
In addition, $\partial_\varepsilon P=-\Theta(Z)Z_0$ and $\partial_\varepsilon P_0=-\lambda(Z)+2\varepsilon c_0\Theta(Z)$.
Therefore,
\[
 \frac{\partial F_\varepsilon}{\partial\varepsilon}
 =
 \frac{(\lambda(Z)-2\varepsilon c_0\Theta(Z))P
                 -\Theta(Z)P_0Z_0}{P_0^2}
 =v_{\beta,\sigma}(F_\varepsilon(Z)).
\]
For $\varepsilon=0$, we have $F_0(Z)=Z$, which completes the flow check.

The numerators and the common denominator in (\ref{k3:eq:r2:skew-flow}) have degree at most two.
By Lemma~\ref{k3:lem:factor} this bounds the degree of every element of the full positive group, including arbitrary products of the chosen generators. We obtain $d(G_{+})\leq2$.
The bound is attained already for $\beta=0$ and $\sigma=e_1$. The first tangential coordinate has numerator $z_1-\varepsilon z^\top w$ of degree two and denominator $1-\varepsilon w_1$. The normal coordinate $w_1$ has numerator $w_1$ coprime to the denominator.
So, at $\varepsilon\ne0$, the degree is equal to two.

\begin{theorem}
\label{k3:r2:degree}
For a nondegenerate Hermitian quadric of codimension three with $\ell\leq2$ and $r=2$ we have
\[
 d(G_{+})\leq2.
\]
More precisely, for $n=2$ with $K_{\rm ker}$ nondegenerate, the positive group is trivial. In the second model with $n=2$ and in model $H(z,\chi)=i z\times\chi$ the positive group has degree two.
\end{theorem}

The theorem follows from Proposition~\ref{k3:r2:classification} and two calculated mixed flows.
There is no need to estimate the degree of a composition of arbitrary rational generators. Lemma~\ref{k3:lem:factor} separates the affine factor, and we compute the flow of the entire mixed quadratic part explicitly.

{\it Completion of the proof and sharpness of the bound.}
\begin{proof}
Let us prove Theorem~\ref{k3:thm:main}.
Set
\[
 r=\max_z\rank[H_1z\ H_2z\ H_3z].
\]
The number $r$ cannot be equal to one. Indeed, the vectors $H_1z,H_2z$ would then be linearly dependent for every $z$.
By Lemma~\ref{k3:lem:pair-LLD}, either $H_1,H_2$ are proportional or their images lie in a common line. In the latter case the two Hermitian matrices are real multiples of a single rank-one matrix and hence are again proportional. Both conclusions contradict linear independence of the original triple.

So $r=2$ or $r=3$. For $r=3$ we apply Corollary~\ref{k3:cor:rank3}. For $r=2$, Theorem~\ref{k3:r2:degree} gives even $d_{\Cr}(G_{+})\le2$. In particular, for $n=2$ we always have $r=2$, so the stronger bound applies. Rational flow formulas have rational inverses: it suffices to replace $\varepsilon$ with $-\varepsilon$. The linear factor in Lemma~\ref{k3:lem:factor} also has a rational inverse. Therefore, all elements of $G_{+}$ are birational.

It remains to prove that the bound $3$ is sharp for every $n\ge3$.
Partition $z$ into three nonempty blocks $z^{(1)},z^{(2)},z^{(3)}$ of sizes $n_1,n_2,n_3$, where $n_1+n_2+n_3=n$, and take
\begin{equation}\label{k3:eq:sharpquadric}
 \operatorname{Im}w_j=\sum_{\nu=1}^{n_j}|z^{(j)}_\nu|^2,
 \qquad j=1,2,3.
\end{equation}
The forms are independent and have no common kernel. For nonzero real $c_1,c_2,c_3$ the transformation
\begin{equation}\label{k3:eq:sharpmap}
 z^{(j)}\longmapsto\frac{z^{(j)}}{1-c_jw_j},
 \qquad
 w_j\longmapsto\frac{w_j}{1-c_jw_j}
\end{equation}
belongs to $G_{+}$. Preservation of each hyperquadric follows directly from the identity
\[
 \operatorname{Im}\frac{w_j}{1-c_jw_j}
       =\frac{\operatorname{Im}w_j}{|1-c_jw_j|^2}.
\]
The common denominator in \eqref{k3:eq:sharpmap} is equal to
\[
 P_0=\prod_{j=1}^3(1-c_jw_j),
\]
and the corresponding numerators are
\[
 z^{(j)}_\nu\prod_{m\ne j}(1-c_mw_m),
 \qquad
 w_j\prod_{m\ne j}(1-c_mw_m).
\]
Each linear factor $1-c_jw_j$ of the denominator does not divide the numerator $w_j\prod_{m\ne j}(1-c_mw_m)$.
No common factor cancels, so the degree is three.
This proves the theorem.
\end{proof}

{\it A finer invariant at full rank.}
For $r=3$ we have proved the bound
\[
 d_{\Cr}(G_{+})\le e(H)=\dim_{\rm gen}E_z\le3.
\]
Thus $e(H)=1$ forces every element of $G_{+}$ to be projective, while $e(H)=2$ gives a quadratic bound. An element of degree three can exist only if $e(H)=3$. This condition alone does not establish existence.
The definition of $E_z$ contains only the initial three matrices.
To compute $e(H)$, choose a generic $z$, find the kernel of $H_z$ and solve the linear system
\[
 H(\xi,\eta)=0\qquad(\eta\in\ker H_z)
\]
for $\xi$. The nonvanishing of the corresponding maximal minors verifies that the chosen $z$ is generic.

For $r=2$, Proposition~\ref{k3:r2:classification} gives $n\le3$. Every nontrivial positive group in this case has degree exactly two. In particular, for $n\ge4$, nondegeneracy of the Hermitian triple alone implies full rank $r=3$.

{\it Consequence for arbitrary codimension}

\begin{corollary}\label{k3:cor:general-k}
Suppose that $Q_H$ is a nondegenerate CR quadric of type $(n,k)$.
Suppose $\rank_{\rm gen}H_z=k$ and some real linear combination of the matrices $H_j$ is invertible.
Then
\[
 d_{\Cr}(G_{+})\le k.
\]
\end{corollary}
\begin{proof}
According to \cite[Proposition~6.3 and Theorem~5.2]{Tum22}, the condition $\rank_{\rm gen}H_z=k$ entails $g_3=0$.
We also explain why all higher weight components vanish.
Independence of the components of $H$ means $[g_{-1},g_{-1}]=g_{-2}$. A real functional annihilating all these brackets would annihilate every value of the corresponding Hermitian form, giving a linear dependence among the components of $H$.
If $g_{j-1}=0$ and $X\in g_j$, then $[X,g_{-1}]=0$, and Jacobi's identity gives $[X,g_{-2}]=0$. The complex span of negative fields contains all constant fields, as shown in the section on quadratic flows. Thus the coefficients of $X$ are constant.
With a positive weight, this is only possible for $X=0$.
Induction gives $g_j=0$ at $j\ge3$.

If $\mathsf A_*$ is an invertible combination of the original forms, then $E_z\subset\mathsf A_*^{-1}\mathcal I_z$ and hence $\dim_{\rm gen}E_z\le k$. Proposition~\ref{k3:prop:segre-degree} is now applicable.
\end{proof}

{\it The role of individual conditions.}
The weight bound allows us to separate the linear shear from the field homogeneous of ordinary degree two and derive the resolvent formula for its flow. The tangency equations ensure that both parts of the mixed field preserve the Segre planes.
Triviality of the common kernel makes $\xi\mapsto H(\xi,\cdot)$ injective, eliminates extraneous directions in the block argument, and completes the classification in the rank-two case. Hermitian symmetry is essential here. It relates the two off-diagonal blocks and converts a restriction on the joint image of the matrices into one on their common kernel.

\section{Complete types and boundary series}\label{app:lattice}
In this appendix $d$ denotes the Cremona degree and $\delta$ the maximum degree of the reduced common denominator. Here $\rho=r$ is the generic rank of the form, $M(z)\chi=H(z,\chi)$, and $\mathcal D(n,k,\ell)$ denotes the spectrum of realizable degrees.
In formulas with linear odd parameter $A$ we write $\alpha=2iA^\#$.
The necessary tangency equations for $\ell\le2$ are also given in Appendix A, subsection~\ref{app:k3}.
\subsection[Length one]{The length-one stratum and the degree-one slice}\label{lat:sec:one}
\begin{theorem}\label{lat:thm:ell1}Suppose $\ell=1$. For an admissible odd parameter, set $B(z)=2iM(z)A^\#$. Then
\[
 d=\max_A\deg_\lambda m_{B(z)}(\lambda)
 \le\min\{k,\rho+1\},
\]
where $m_B$ is the minimal polynomial over $\CC(z)$. In particular, the entire series of length one satisfies conjecture $d\le k$.\end{theorem}
\begin{proof}The linear and quadratic parts commute because $g_2=0$. For the quadratic part we have $\dot M=M\alpha M$, $\dot w=M\alpha w$, $\alpha=2iA^\#$. Hence $M_\varepsilon=(I-\varepsilon B)^{-1}M$, $w_\varepsilon=(I-\varepsilon B)^{-1}w$. The map $z\mapsto M(z)$ is injective. The minimal polynomial of $B$ gives a recurrence of degree $r=\deg m_B$ for all the coefficients of the flow. The normal variable $w$ is a generic vector for $B$ over $\CC(z)$. Its cyclic rank therefore equals the degree of the minimal polynomial, as one sees, for instance, from the rational canonical form. Thus the flow satisfies no cyclic relation of smaller degree. Now apply \eqref{ft:cyclic}. The bound $r\le k$ is immediate. The inequality $r\le\rho+1$ follows from $\rank B\le\rho$, since we can choose $r-1$ independent cyclic vectors in the image of $B$.\end{proof}

\begin{theorem}\label{lat:thm:d1}For $k\ge2$ a nonrigid quadric of degree $d=1$ exists if and only if $\ell=1$ and $n\ge k+1$.\end{theorem}
\begin{proof}For $d=1$, Proposition~\ref{cb:degree-and-jets} gives $\ell\le2$. If there is a nonzero field of weight two, its quadratic part is radial, $C(w)=L(w)I$, $b(w)=wL(w)$, where $L$ is real. Substitution in \eqref{ev:complex1} gives $wL(h)=L(w)h$ for all $h$, since the values of $H$ linearly generate $\CC^k$. For $k\ge2$, this is not possible for a nonzero $L$. Hence $\ell=1$.

Since the quadratic part of a nonzero odd field is radial, we have $M(z)A^\#=l(z)I$ for a nonzero linear form $l$. So $A$ is injective. For real $u,v$ we have $H(Au,\overline{Av})=l(Au)v$, so Hermitian symmetry gives $l(Au)v=\overline{l(Av)}u$. For $k\ge2$, this forces $lA=0$, and $n\ge k+1$.

For sufficiency we treat all $n\ge k+1$ simultaneously. Set $m=n-k-1\ge0$, $y\in\CC^k$, $\zeta\in\CC^m$ and consider the quadric
\[
 H_j=2\Rea(x\bar y_j)+\delta_{j1}\sum_{\alpha=1}^{m}|\zeta_\alpha|^2,
 \qquad j=1,\ldots,k.
\]
For $m=0$, there is no additional block. The forms are independent because the mixed monomials $x\bar y_j$ are independent. The off-diagonal blocks and the identity form on $\zeta$ in the first component ensure that the common kernel is trivial.
In the complexification $H((x,y,\zeta),(\xi,\eta,\theta))=x\eta+\xi y+e_1\theta^\top\zeta$. The matrix $M(z)$ has the block form $(y,\ xI_k,\ e_1\zeta^\top)$. Write the unknown $\alpha=2iA^\#$ in block form $\alpha=\left(\begin{array}{c}l\\ B\\ T\end{array}\right)$, where $l$ is a row vector, $B$ is a square matrix of order $k$, and $T$ is a matrix of size $m\times k$. Equation $M(\Gamma)=M(z)\alpha M(z)$ in $k$ columns of block $y$ gives
\[
 \Gamma_x I_k=x(y l+xB+e_1\zeta^\top T).
\]
Therefore, the matrix in brackets is scalar for all independent $x,y,\zeta$. For $k\ge2$ a scalar matrix of rank at most one vanishes. Thus $l=0$, $T=0$, and $B$ is scalar. Returning to $A$, we obtain precisely
\[
 a(w)=(0,cw,0),\qquad c\in\CC.
\]
Substitution back into the matrix equation gives $\Gamma=2i\bar c xz$. The auxiliary odd equation holds by linearity of $a$. Thus, $\dim_\RR g_1=2$.

By the column property the even tangential component has the form $(0,u f(z),0)$ with $u\in\RR^k$, where $f(z)=\alpha_0x+\beta^\top y+\gamma^\top\zeta$ is a linear form. The first even equation is written as
\[
 b'(u)[h]=2\Rea(\bar x f(z))u,\qquad h=H(z,\bar z).
\]
First, we define $\zeta=0$ and $x=1$. For $y=0$ we obtain $\Rea\alpha_0=0$, and for purely imaginary $y$ we obtain $\beta\in\RR^k$. For real $y$, the vector $h=2y$ is arbitrary, whence $b'(u)[h]=u(\beta^\top h)$ holds for all $u,h$. Second derivative symmetry requires $v(\beta^\top h)=h(\beta^\top v)$ for all $h,v\in\RR^k$. For $k\ge2$, this is only possible with $\beta=0$. Hence $b'=0$, and homogeneity gives $b=0$. The first even equation now gives $\Rea(\bar x\gamma^\top\zeta)=0$ identically for arbitrary $\zeta$, whence $\gamma=0$. This leaves $f(z)=i\lambda x$ and $\lambda\in\RR$. The second even equation gives $\lambda |x|^2h=0$ for all $z$, so $\lambda=0$. Thus $g_2=0$, and transitivity rules out all higher components.

All positive transformations have the form
\[
 F_c(x,y,\zeta,w)={ (x,y+cw,\zeta,w)\over 1-2i\bar c x},\qquad c\in\CC.
\]
Indeed, denoting the denominator by $R$, we obtain $|R|^2\Ima(w_j/R)=\Ima(w_j\bar R)=\Ima w_j+2\Rea(cw_j\bar x)$, which equals the corresponding form evaluated on the numerators. In addition, $F_c\circ F_b=F_{c+b}$ and $F_0=\Id$. Differentiating with respect to the real parameters at zero gives the entire component of weight one found above. Since there are no other positive components, this is the entire group $G_+$, isomorphic to the additive real group $\CC$. For $c\ne0$ the numerators and denominator are linear and have no common nonconstant factor. So,
\[
 (n,k,\ell,d,\delta)=(k+1+m,k,1,1,1),\qquad
 (\dim_\RR g_1,\dim_\RR g_2,\ldots)=(2,0,\ldots).
\]
\end{proof}

Rigid examples exist for $n\ge3$ and $2\le k<n^2$. For $k=2$ we use the diagonal example, for $3\le k\le n^2-3$ we use generic rigidity, and for $k=n^2-2,n^2-1$ we apply Theorem~\ref{lat:thm:band} below. For $n=2$ one rigid example is the quadric defined by the space of traceless Hermitian forms ($k=3$). This determines the slice $d=1$ of the five-dimensional lattice completely. In addition to the rigid types $(n,k,0,1,0)$ above, $A$ contains $(n,1,2,1,1)$ and $(n,k,1,1,1)$ for $2\le k<n$. Indeed, if the positive group is nontrivial and $d=1$, then $\delta=0$ is impossible. Otherwise all elements would be affine and their infinitesimal fields would have degree at most one, contradicting \eqref{cb:exact-D}. All other $d=1$ cells belong to $B$.

{\it Polynomial quadrics of length one and degree two.}
Here are two models that are important for the zone $A$. The first model has type $(4,3)$ (polynomial model E).
\[
 \begin{array}{l}
 H_1=2\Rea(\bar y_1x_1+\bar y_2x_2),\\
 H_2=2\Rea(i\bar y_1x_1+\bar y_1x_2+i\bar y_2x_2),\\
 H_3=|y_1|^2.
 \end{array}
\]
Its full odd parameter is $A(w)=cw_3e_{y_2}$, $g_2=0$. In the coordinate order $(x_1,x_2,y_1,y_2)$ the tangential coefficients are $(2i\bar c x_2y_1,0,0,cw_3)$, and the normal component is $(2i\bar c w_3x_2,-2\bar c w_3x_2,0)$. All coefficients depend only on the fixed coordinates $x_2,y_1,w_3$. Therefore, the flow is $Z+\varepsilon X(Z)$ and $(\ell,d,\delta)=(1,2,0)$.

\paragraph{Completeness of the computation for the first model.}
In the coordinate order $z=(x_1,x_2,y_1,y_2)$ the matrix $M(z)$ has rows
\[
 R_1=(y_1,y_2,x_1,x_2),\quad
 R_2=(-iy_1,y_1-iy_2,ix_1+x_2,ix_2),\quad R_3=(0,0,y_1,0).
\]
Assume that $(d_1,d_2,d_3)=R_1\alpha$ and $(e_1,e_2,e_3)=R_2\alpha$.
The first row of the equality $M(\Gamma)=M(z)\alpha M(z)$ gives
\[
 \begin{array}{ll}
 \Gamma_{y_1}=(d_1-id_2)y_1,&\Gamma_{y_2}=(d_1-id_2)y_2+d_2y_1,\\
 \Gamma_{x_1}=(d_1+id_2)x_1+d_2x_2+d_3y_1,&
 \Gamma_{x_2}=(d_1+id_2)x_2.
 \end{array}
\]
In the third row the zero entries require $\alpha_{31}=\alpha_{32}=0$, and the third entry gives $d_1-id_2=\alpha_{33}y_1$.
The first and fourth entries of the second row give $e_1=-d_2$ and $e_2=d_1$.
Its second position then gives $d_2=0$ and the third position gives $e_3=id_3$.
Since $R_1$ contains four independent coordinates, $d_2=0$ forces the second column of $\alpha$ to vanish. Hence $e_2=d_1=0$ and the first column also vanishes. So, $\alpha_{33}=0$. Comparing the coefficients of $y_1,y_2$ in $e_3=id_3$ gives $\alpha_{13}=\alpha_{23}=0$. The only free coefficient is $\alpha_{43}$. Direct substitution verifies the solution.
Thus the fields listed above exhaust the component of weight one.

For the second component the column property gives $C(w)z=w_3 f(z)e_{y_2}$.
The first even system and the symmetry of the second derivatives give $b=b_0w_3^2$, since $b'(w)$ depends only on $w_3$ and is homogeneous. In the first component of the same system we are left with the identity
\[
 \chi_2 f(z)+x_2 f^\#(\chi)=2(b_0)_1y_1\chi_3,
\]
where $\chi_2,\chi_3$ correspond to $x_2,y_1$, respectively. Comparison of monomials gives $(b_0)_1=0$, $f=i\lambda x_2$, $\lambda\in\RR$. For $w_3=|y_1|^2$ the second even equation gives $\lambda=0$, as one sees from the nonzero monomial $x_2\chi_2 y_1\chi_3$ in the complexification. Hence $C=0$ and $b=0$.
This directly verifies $\ell=1$, $d=2$ and $\delta=0$ for the first model without requiring a classification of all quadrics of type $(4,3)$.

The second model has type $(4,4)$.
\[
 \begin{array}{l}
 H_1=2\Rea(\bar y_1x_1+\bar y_2x_2),\\
 H_2=2\Ima(\bar y_1x_1+\bar y_2x_2),\\
 H_3=|y_1|^2,\qquad H_4=2\Rea(\bar y_1x_2).
 \end{array}
\]
In a complex normal basis, where the first two coordinates are conjugate, we have
\[
 M(z)=\left(\begin{array}{cccc}
 0&0&x_1&x_2\\ y_1&y_2&0&0\\0&0&y_1&0\\0&y_1&x_2&0
 \end{array}\right).
\]
Comparing coefficients in $M(\Gamma)=M\alpha M$ gives $\alpha_{ij}=0$ except for $\alpha_{43}=c$. To verify this, solve for the four components of $\Gamma$ using the entries in positions $(1,3),(1,4),(2,1),(2,2)$ and substitute the results into the remaining twelve equations. We obtain $B=M\alpha=cx_2 e_1 e_3^\top$, $B^2=0$. For an even field, the column property gives $C(w)z=w_3 f(z)e_{y_2}$. The first even equation and the symmetry of the second derivatives require $b=w_3^2b_0$. In the first complex component, $w_3 x_2 f^\#(\chi)=2(b_0)_1w_3 y_1\eta_1$ is obtained. Comparison of independent variables gives $f=0$, then $b=0$. Thus $\ell=1$, and Theorem~\ref{lat:thm:ell1} gives $d=2$.
Since $B^2=0$, we have $(I-\varepsilon B)^{-1}=I+\varepsilon B$.
The formulas in the proof of that theorem are therefore polynomial in the initial coordinates for both $M(z_\varepsilon)$ and $w_\varepsilon$.
The inverse of the linear injection $z\mapsto M(z)$ on its image is linear, and the remaining shear is linear as well. Hence $\delta=0$.

\begin{lemma}\label{lat:lem:extension}Suppose that the original quadric has a length of one. If the forms indexed by $i\ne j$ have trivial common kernel and $M(z)A^\# e_j=0$ for all odd parameters, adding a nondegenerate Hermitian form in new tangential variables to $H_j$ preserves $\ell,d,\delta$.\end{lemma}
\begin{proof}With the new variables $\zeta$, the matrix $M$ takes the form $(M^0(x),e_j\zeta^\top J^\top)$. Write $\alpha=(\alpha_0,\alpha_1)^\top$ in block form. Setting $\zeta=0$ in the odd equation recovers the original parameter $\alpha_0$. For arbitrary $\zeta$ the columns corresponding to the original variables give $M^0(\Gamma_x-\Gamma^0)=e_j\zeta^\top J^\top\alpha_1 M^0(x)$. The hypothesis on the forms implies $\Gamma_x=\Gamma^0$. Hence $\alpha_1M^0(x)=0$, and linear independence of the forms gives $\alpha_1=0$. The condition $M^0\alpha_0e_j=0$ implies $\Gamma_\zeta=0$. For an even field the column property rules out components in the new coordinate directions. Restriction to $\zeta=0$ gives the zero field in the original variables and $b=0$. Comparing the independent mixed monomials in the first even equation shows that the remaining coefficients linear in $\zeta$ vanish. So $\ell=1$. The new coordinates are fixed. Since $B$ has a zero eigenvalue, the denominator of each odd flow has degree at most one less than the degree of the minimal polynomial of this matrix. Indeed, the reciprocal polynomial $\varepsilon^r m_B(\varepsilon^{-1})$ has degree at most $r-1$. Adjoining fixed coordinates does not increase the degree, and the normal component remains unchanged.\end{proof}
In both models we may add a form to $H_1$, since the matrix of $H_2$ in the original real basis of normal coordinates is invertible on the original tangential space and the condition on the denominator column holds. We obtain $(n,3,1,2,0)$ and $(n,4,1,2,0)$ at $n\ge4$.

For example, \eqref{ft:product} yields the infinite series
\[
 \begin{array}{ll}
 (n,k,1,r),& k\ge2r,\ n\ge k+r,\ r\ge1;\\
 (n,k,1,r+2),& k\ge3+2r,\ n\ge k+r+1,\ r\ge1;\\
 (n,k,1,r+2),& k\ge4+2r,\ n\ge k+r,\ r\ge1.
 \end{array}
\]
The first row uses $r$ projective quadrics. In the remaining rows we add one polynomial model of degree two. Thus even for length one there is no absolute bound on the degree.

{\it Transition to the space of missing forms.}
Let $S_{\RR}\subset\Herm(n)$ be the space of the original forms. Take its orthogonal complement with respect to the trace pairing
\[
 \KK=S_{\RR}^\perp,\qquad a=\dim_\RR\KK=n^2-k,
 \qquad U=\bigcap_{K\in\KK}\ker K,\quad t=\dim_\CC U.
\]
In complex normal coordinates, the Levi form can be written as $H(z,\chi)=\pi(z\chi^\top)$, where $\pi:\Mat_n(\CC)\to\Mat_n(\CC)/\KK_\CC$. The normal variable $W$ is the class of a matrix modulo $\KK_\CC$. We choose a representative for matrix calculations. All formulas below are either independent of the representative or interpreted modulo $\KK_\CC$.

In this section and the next two we assume $a\le2n-1$ and $n\ge3$. By Theorem~\ref{weights:thm:hermitian}, $\rho=n$. For $k>(n-1)^2$ this follows directly from the inequality. For $k=(n-1)^2$ the equality case $\rho=n-1\ge2$ contradicts nondegeneracy. Tumanov's theorem therefore gives $\ell\le2$ throughout the band.

{\it Collinear branch.}
\begin{lemma}\label{lat:lem:col}If in every odd solution \eqref{ft:odd} the vector $\eta(\chi)$ is collinear with $\chi$, all odd parameters have the form $A(W)=Wc$, $c\in U$. For $a>0$ we have
\[
 \begin{array}{c|ccc|cc}
 &\ell&d&\delta&\dim_\RR g_1&\dim_\RR g_2\\\hline
 t=0&0&1&0&0&0\\
 t>0&2&t+1&t&2t&t^2
 \end{array}
\]
At $a=0$ we have $t=n$, $(\ell,d,\delta)=(2,n,n)$ and the same $(2n,n^2)$ profile.\end{lemma}
\begin{proof}For generic $\chi$, the map $B_\chi$ is injective. It follows from $\eta=l(\chi)\chi$ that $AB_\chi=l(\chi)I$. Linearity of $l$ gives $A\pi(z\chi^\top)=z\chi^\top c$ up to the factor in the odd equation. Rank-one matrices span the entire matrix space, so $A(W)=Wc$. The parameter is well defined on the quotient if and only if $c\in U$. Direct substitution verifies the odd equation.

The column property for an even field gives $C(W)z=WBz$ and $\im B\subset U$. The first even equation on rank-one matrices, and then on their linear span, takes the form
\[
 b'(W)[h]=\pi(WBh+hB^\dagger W).
\]
The symmetry of the second derivative means $\pi(hD_0k_0-k_0D_0h)=0$ for all matrices $h,k_0$, where $D_0=B-B^\dagger$. If $t=0$, we already have $B=0$. If $t>0$, setting $h=I$ and applying the result to a nonzero $u\in U$ gives $D_0k_0u=k_0D_0u$ for every matrix $k_0$. First, select $k_0u=0$, whence $D_0u\in\CC u$, then vary $k_0u$ arbitrarily: $D_0$ is scalar. For $a>0$, the block $D_0$ on $U^\perp$ is zero, so $D_0=0$. In $a=0,n\ge2$, this follows from the initial condition with two non-commuting matrices. For $n=1$ the second even equation implies that $B$ is Hermitian. Thus, $B=B^\dagger$ is supported on $U$, and
\[
 Y=(WBz,\ \pi(WBW)).
\]
Direct substitution into both even equations proves sufficiency. This gives the stated profile.

After the linear shear is separated, the mixed field is given by the equation for $R=(z\ W)$:
\[
 \dot R=RER,
 \qquad E=\left(\begin{array}{c}\alpha^\top\\ B\end{array}\right),
 \qquad \rank E\le t,
\]
where $\alpha^\top K=0$, $BK=KB=0$ for $K\in\KK_\CC$. The flow $R_\varepsilon=(I-\varepsilon RE)^{-1}R$ is well defined modulo $\KK_\CC$. Replacing $W$ by $W+K$ leaves $RE$ unchanged, and multiplying the inverse matrix by $K$ gives $K$. All minors of order greater than $t$ of the matrix $RE$ vanish. Thus the determinant $I-\varepsilon RE$ has degree at most $t$ and the adjugate has degree at most $t$. We obtain $\delta\le t$, $d\le t+1$. For $a=0$, the adjugate matrix has degree at most $n-1$, and $d\le n$.

We attain the bound by taking $B=\operatorname{pr}_U$ and setting the odd parameter equal to zero. On diagonal matrices with independent $u_1,\ldots,u_t$ coordinates in block $U$, we obtain $u'_j=u_j/(1-\varepsilon u_j)$. For $a>0$, the nonzero additional tangent block $U^\perp$ on the same cross-section is fixed. The denominator is a product of $t$ independent linear factors. Over this common denominator the numerators of the fixed coordinates have degree $t+1$. For $a=0$ the diagonal restriction shows that the degree bound $n$ is sharp. Restriction to a linear section cannot increase the degree, so these lower bounds apply to the full group.\end{proof}

{\it A dimension bound for noncollinear solutions.}
\begin{lemma}\label{lat:lem:planes}
Suppose that $a\le2n-2$, $n\ge3$, or $a=2n-1$, $n\ge4$. If an odd solution exists for which $\eta(\chi)$ is not collinear with $\chi$ for generic $\chi$, then $a\ge2n-2$. More precisely, the family of planes
\[
 P_\chi=\Span\{\chi^\top,\eta(\chi)^\top\}
\]
has a common line $L$, and $b=\dim\KK_\CC(L)=n-1$. Here, $\KK_\CC(P)$ denotes a subspace of matrices, all rows of which belong to $P$.\end{lemma}
\begin{proof}For every $z$, equation~\eqref{ft:odd} implies $z\eta(\chi)^\top-(AB_\chi z)\chi^\top\in\KK_\CC(P_\chi)$. By linear independence of the rows these matrices span a space of dimension $n$. So $\dim\KK_\CC(P_\chi)\ge n$. For generic $\chi$ this dimension is $n$. Indeed, the intersection with $\{z\chi^\top\}$ is trivial by injectivity of $B_\chi$, and the space of all matrices with rows in $P_\chi$ has dimension $2n$.

For two different planes, we have
\[
 \dim\KK_\CC(P_\chi\cap P_\psi)\ge 2n-a\ge1.
\]
Thus any two distinct planes intersect in a line. Such a family of planes either has a common line or lies in a single three-dimensional space. Indeed, choose $P_1,P_2$ with intersection $L$. Every plane that does not contain $L$ lies in $P_1+P_2$. If such a plane exists, all the other planes also lie in $P_1+P_2$. For $n\ge4$ the second possibility is excluded because $P_\chi$ contains the generic vector $\chi^\top$. For $n=3,a\le4$, three planes without a common line would give three linearly independent lines of pairwise intersection. Each corresponds to a matrix space of dimension at least two. These spaces form a direct sum, giving $a\ge6$, a contradiction.

In the quotient of the row space by $L$, the image of each $\KK_\CC(P_\chi)$ has dimension $n-b$. Choosing $n-1$ independent directions in the quotient gives
\begin{equation}\label{lat:eq:bineq}
 a-b\ge(n-1)(n-b),\qquad a\ge2b-1.
\end{equation}
The second inequality follows from invariance under the adjoint operation. In unitary coordinates with $L=\CC e_0^\top$, matrices in $\KK_\CC(L)$ are supported in the first column and their adjoints in the first row. The intersection therefore has dimension at most one.

For $a\le2n-2$ the inequalities give $b=n-1$ and $a=2n-2$. For $a=2n-1,n\ge4$, they give $n-1\le b\le n$. If $b=n$, all matrices supported on the first column or the first row belong to $\KK_\CC$ and span a space of dimension $2n-1=a$. Then all the original forms are supported on the additional $n-1$ variables, which contradicts nondegeneracy. So, $b=n-1$.\end{proof}

\begin{theorem}\label{lat:thm:band}For $n\ge3$ and $1\le a\le2n-3$ all the formulas of Lemma~\ref{lat:lem:col} hold. The realizable pairs are precisely $(0,1)$ and $(2,d)$ for $2\le d\le n+1-\lceil\sqrt a\rceil$. For $a=0$ the only realizable pair is $(2,n)$.\end{theorem}
\begin{proof}For $a>0$ collinearity follows from Lemma~\ref{lat:lem:planes}. For $a=0$ it is immediate, since $z\eta^\top=(AB_\chi z)\chi^\top$ for all $z$. Every $K\in\KK$ is supported on $U^\perp$, so $a\le(n-t)^2$. For $a=0$ we have $U=V$ and $t=n$. Conversely, for $a>0$ each integer $t$ between zero and $n-\lceil\sqrt a\rceil$ occurs. Choose an $a$-dimensional space of Hermitian matrices on $U^\perp$ containing the identity and extend its elements by zero on $U$. The original quadric is nondegenerate: if the forms had a common kernel, then $k\le(n-1)^2$, whereas here $k>(n-1)^2$. Now we use Lemma~\ref{lat:lem:col}. The same collinearity argument applies directly when $n=2,a=1$, since $a<n$. This also confirms the description of type $(2,3)$.\end{proof}

\subsection[First boundary]{First boundary $k=(n-1)^2+1$}\label{lat:sec:edge1}

\subsubsection[Structural reduction at the boundaries]{A common structural reduction for both boundaries}
For the next lemma, $a=2n-2$, $n\ge3$, or $a=2n-1$, $n\ge4$ are admissible.
\begin{lemma}\label{lat:lem:block}Suppose a noncollinear solution exists. After a linear change of coordinates $z=(x,y)$, $x\in\CC^m$, $m=n-1$, $y\in\CC$, the system contains all forms on $x$ if $a=2n-2$ and an $(m^2-1)$-dimensional real subspace of the Hermitian forms on $x$ if $a=2n-1$. In both cases, there is only one additional form.\end{lemma}
\begin{proof}By Lemma~\ref{lat:lem:planes} there is a common line $L=\CC e_0^\top$, and $\KK_\CC(L)=V e_0^\top$ with $\dim V=m$. Since $\eta(\chi)$ is quadratic and belongs to $\Span\{\chi,e_0\}$, we have $\eta(\chi)=l(\chi)\chi+q_2(\chi)e_0$, where $l$ is linear and $q_2$ is a nonzero quadratic form. Indeed, the remaining $m\ge2$ components are proportional to the corresponding coordinates of $\chi$, the coprimality of which gives the polynomial multiplier. Write
\[
 (AB_\chi z-l(\chi)z)\chi^\top-q_2(\chi)ze_0^\top\in\KK_\CC.
\]
Set $D_\chi=AB_\chi-l(\chi)I$. Deleting the first column on $\KK_\CC(P_\chi)$ gives a one-dimensional image, since the domain has dimension $n$ and the kernel has dimension $n-1$. Hence $\rank D_\chi\le1$. For generic $\chi$ and $q_2(\chi)\ne0$, equation $D_\chi z=0$ implies $z\in V$. Hence $\ker D_\chi=V$ and $D_\chi=v(\chi)f$, where $f$ is a constant linear form with the kernel $V$, $v$ is a linear vector polynomial.

Write $\chi=(\chi_0,\xi)$, $\xi\in\CC^m$, and let $\overline{\KK}$ denote the image of $\KK_\CC$ under deletion of the first column. Its dimension is equal to $m$ at $a=2n-2$ and $m+1$ at $a=2n-1$. It contains $v(\chi)\xi^\top$ for all $\chi$.

If $\rank v\ge2$ and $v$ depends only on $\xi$, choose two independent linear components $l_1,l_2$ of the vector $v$. The quadratic polynomials $l_i\xi_j$ span a space of dimension $2m-1$. Indeed, the two $m$-dimensional spaces of multiples of $l_i$ intersect in the line $\CC l_1l_2$. This bounds the dimension of the span of $v(\chi)\xi^\top$ from below. If $v=\chi_0u+T\xi$, $u\ne0$ and $\rank v\ge2$, the span contains $u\CC^{1\times m}$ by variation of $\chi_0$.
Since $\rank v\ge2$, the image of $T\xi$ in $\CC^n/\CC u$ has a nonzero linear component $l(\xi)$.
The products $l(\xi)\xi_j$, $1\le j\le m$, are linearly independent. Thus the projection of the span to the quotient by $u\CC^{1\times m}$ has dimension at least $m$. Thus in both cases rank at least two gives a lower bound of at least $2m-1$. But $2m-1>m$ at $m\ge2$ and $2m-1>m+1$ at $m\ge3$. Therefore, $v$ has a one-dimensional image.

Thus, $\overline{\KK}$ contains $u\CC^{1\times m}$ for a fixed nonzero $u$. Since $\KK_\CC$ is closed under taking adjoints, the image also contains the projection of $e_0 V^\dagger$, of dimension at least $m-1$. If $u,e_0$ are independent, the total dimension is at least $2m-1$, again impossible. Therefore, $u$ is proportional to $e_0$. Thus $\overline{\KK}$ contains all matrices supported in the first row. The projection of $\KK_\CC$ on the lower right block $m\times m$ is zero at $a=2n-2$ and one-dimensional at $a=2n-1$. In the latter case, it is generated by the nonzero Hermitian matrix $K$. Taking orthogonal complements proves the assertion.\end{proof}

{\it Normal forms at $a=2n-2$.}
Here, the subsystem on $x$ is complete, so the additional form after eliminating terms only from $x$ is $c_0|y|^2+2\Rea(\bar y L_0(x))$. If $c_0\ne0$, completing the square gives model I, the product of the full Hermitian quadric on $x$ and the hyperquadric on $y$. If $c_0=0$, nondegeneracy implies $L_0\ne0$ and we obtain model II
\[
 H((x,y),(\xi,\eta))=(x\xi^\top,\ y\xi_1+x_1\eta).
\]
For model I the product formula gives $(\ell,d,\delta)=(2,n,n)$ with profile $(2n,m^2+1)$. For model II the general calculation below, with $K=0$, gives the same profile and $(\ell,d,\delta)=(2,3,2)$.

\subsubsection{A universal test for odd parameters at the boundaries}
To check completeness of the calculations below, consider the matrix subsystem $\pi_0(x\xi^\top)$, where $\pi_0$ is either the identity or the quotient map modulo $\CC K$, $K=K^\dagger\ne0$. In the latter case, $m\ge3$ (if $m=2$, $\dim\ker\pi_0=1<m$ is sufficient). Suppose that the last form is of one of the following types
\[
 h_*=\xi^\top Jx+y\eta,\qquad
 h_*=\xi^\top Jx+y\xi_1+x_1\eta.
\]
Write $A_x(W,\tau)=A^0_x(W)+a_*\tau$, $A_y(W,\tau)=\tr(P_0 W)+\beta\tau$, where $\tr(P_0 K)=0$ in the quotient case. In the first odd equation $B_\chi A B_\chi=B_{\widetilde\chi}$, the matrix part on the right does not contain $y$. The coefficient of $y$ on the left is equal to $\pi_0(a_*\xi^\top)\eta$ in the first model or $\pi_0(a_*\xi^\top)\xi_1$ in the second. Since this coefficient vanishes for all $\xi,\eta$, we have $a_*=0$. Otherwise $a_*\xi^\top$ would span a space of dimension $m$ in the kernel of $\pi_0$, which has dimension at most one. Applying the collinearity lemma to the full or almost full matrix subsystem gives $A^0_x(W)=Wc$ and $Kc=0$ (the latter condition is vacuous for $K=0$). Comparing the matrix components determines $\widetilde\xi=(\xi^\top c)\xi$. Indeed, if $\pi_0(xv^\top)=0$ for all $x$, then $v=0$ by the same dimension argument.

In the first model, the last component of equality is now reduced to
\[
 \eta\xi^\top(P_0+\beta J)x+\beta y\eta^2=y\widetilde\eta.
\]
Hence $P_0=-\beta J$, $\widetilde\eta=\beta\eta^2$. For $\tr(JK)\ne0$ the parameter is well defined on the quotient only if $\beta=0$. In the second model, cancelling the common term $(\xi^\top c)\xi^\top Jx$ leaves
\[
 \xi_1\xi^\top(P_0+\beta J)x+\beta y\xi_1^2+
 \beta x_1\xi_1\eta+(\xi^\top c)x_1\eta
 =y\xi_1(\xi^\top c)+x_1\widetilde\eta .
\]
The coefficient of $y$ gives $c=\beta e_1$. Assuming $x_1=0$ and varying the other components of $x$, we obtain $P_0+\beta J=p e_1^\top$. Substitution back into the equations determines $\widetilde\eta$ and checks sufficiency. Thus in this case the remaining conditions are precisely
\[
 \beta Ke_1=0,\qquad e_1^\top Kp=\beta\tr(JK).
\]
These are universal polynomial identities that do not require fixing the size of matrices. In particular, they verify that the odd part has been fully determined for three special models on the second boundary, including the case $\beta=0$.

\subsubsection[Cross extension]{General computation for the cross extension}\label{lat:subsec:cross}
Let $m\ge2$, $e=e_1$, and let $K$ be a Hermitian matrix (possibly $K=0$) satisfying $Ke=0$. Write $\pi_0$ for the quotient map from $\Mat_m(\CC)$ modulo $\CC K$ (the zero subspace if $K=0$). Consider
\[
 H=(\pi_0(x\xi^\top),\ y\xi_1+x_1\eta).
\]
Below $W$ is the class of the matrix, $\tau$ is the last normal coordinate. All odd parameters have the form
\begin{equation}\label{lat:eq:crossodd}
 A_x(W,\tau)=\beta We,
 \qquad A_y(W,\tau)=e^\top Wp+\beta\tau.
\end{equation}
In fact, the comparison of the coefficient of $y$ in the matrix component excludes $\tau$ from $A_x$. The odd equation for the basic matrix quadric (full or with a one-dimensional space of missing forms, see Lemma~\ref{lat:lem:col} and Theorem~\ref{lat:thm:band}) gives $A_x=Wc$, $Kc=0$. For $m=2$, $K\ne0$, the argument $a<m$ from Theorem~\ref{lat:thm:band} also works. The second component of $A_y$ is written as $\tr(P_0 W)+\beta\tau$. Comparing the coefficients of $y$ in the last odd equation gives $c=\beta e$. Comparing terms linear in $x$ requires $P_0=p e^\top$. Substitution back into the equations is sufficient; therefore $\dim_\RR g_1=2(m+1)$.

Even fields have the form
\begin{equation}\label{lat:eq:crosseven}
 \begin{array}{ll}
 \dot x=cWe\,x_1,&\dot W=\pi_0(cWee^\top W),\\
 \dot y=e^\top WPx+cW_{11}y+c\tau x_1,
 &\dot\tau=e^\top WPWe+2cW_{11}\tau,
 \end{array}
\end{equation}
where $c\in\RR$, $P=P^\dagger$. For completeness, consider a general even parameter. By the column property it has the form $C_x=We\,L(x,y)$, $C_y=e^\top W(Px+vy)+\tau L(x,y)$. The matrix component of the first even equation and symmetry of the second derivatives show that $b_W$ is independent of $\tau$. Comparing terms involving $y,\eta$ eliminates these variables from $L$ by injectivity of the evaluation map at a generic point of the base quadric. Then the matrix equation is exactly the equation for the even base parameter $B=e l^\top$, where $L=l^\top x$. The proof of Lemma~\ref{lat:lem:col} shows that $B$ is Hermitian. Hence $L=cx_1$, $c\in\RR$ and $b_W=\pi_0(cWee^\top W)$.

In the last component of the first even equation, the coefficients of $y\xi_1,x_1\eta$ give $e^\top Wv=v^\dagger We$ for every representative $W$. Hence $v=d_0e$, $d_0\in\RR$. We have $\partial_\tau b_\tau=(d_0+c)W_{11}$, and the term in the derivative with respect to $W$ containing the factor $\tau$ equals $2c\tau h_{11}$. Symmetry gives $d_0=c$. Finally, for $W=x\xi^\top$ and $\tau=y\xi_1+x_1\eta$, cancelling the terms involving $c$ reduces the second even equation to $x_1\xi_1\xi^\top(P-P^\dagger)x=0$. Hence $P=P^\dagger$. Direct substitution verifies both equations. All formulas are well defined modulo $K$ since $Ke=0$. We obtain $\dim_\RR g_2=m^2+1$.

\paragraph{An arbitrary mixed flow.} Introduce the variables $R=(x\ W)$, $Y=(y,\tau)^\top$, $X=(x_1,W_{11})^\top$. After separating the linear shear, we may take $\beta,p,c,P$ to be complex. In the odd part we absorb the factor $2i$ and conjugation into the parameters. Set
\[
 \begin{array}{ll}
 V=\beta x+cWe,&\lambda=\beta x_1+cW_{11},\\
 N_0=X(\beta,c),&L=x_1p^\top+e^\top WP,\\
 F_0=(Lx,LWe)^\top.&
 \end{array}
\]
From the odd equation and \eqref{lat:eq:crosseven} we obtain
\[
 \dot R=Ve^\top R,\qquad \dot Y=(\lambda I+N_0)Y+F_0.
\]
For $W$, one can use the specified lift to the matrix space. Along the flow $N_0^2=\lambda N_0$, $\dot\lambda=\lambda^2$. If $\Delta=1-\varepsilon\lambda$, then
\begin{eqnarray*}
 R_\varepsilon&=&R+\varepsilon Ve^\top R/\Delta,\\
 Y_\varepsilon&=&(\Delta I+\varepsilon N_0)(Y+\varepsilon F_0)/\Delta^2.
\end{eqnarray*}
To verify this, observe that along the solution given by the first formula we have $L_\varepsilon=L/\Delta$, $N_{0,\varepsilon}=N_0/\Delta$ and $F_{0,\varepsilon}=(\Delta I+\varepsilon N_0)F_0/\Delta^2$. The matrix $(\Delta I+\varepsilon N_0)/\Delta^2$ solves the homogeneous equation in the second row, and the factor $Y+\varepsilon F_0$ accounts for the inhomogeneous term. This proves the formulas and the upper bounds $\delta\le2$ and $d\le3$. They remain valid on passing to the quotient.

To prove sharpness, take $c=1$, $P=0$, $\beta=0$, $p=0$ and $\varepsilon=1$. Then $\tau'=\tau/(1-W_{11})^2$ and $W'=W+Wee^\top W/(1-W_{11})$ modulo $K$. In the full case the numerator of the coordinate $W_{22}$ over the common denominator has a nonzero cubic term. In the quotient case with $m\ge3$ choose a nonzero linear form on the complementary $(m-1)\times(m-1)$ block that annihilates $K$. On the section $W_{1j}=W_{j1}=0$ for $j>1$ this coordinate is fixed and its numerator over the common denominator is cubic. The coordinate $\tau'$ prevents cancellation of the denominator. Thus $d=3$ and $\delta=2$ in the full case for $m\ge2$ and in the quotient case for $m\ge3$. (For $m=2,K\ne0$ the second argument does not apply. We do not need that case here.)

{\it Spectrum on the first boundary.}
\begin{theorem}\label{lat:thm:edge1}For $n\ge3$ and $k=(n-1)^2+1$ the four-parameter projections are completely determined. The pair $(\ell,d)=(0,1)$ is realizable, as are
\[
 \ell=2,\qquad d\in\{2,\ldots,n+1-\lceil\sqrt{2n-2}\rceil\}\cup\{3,n\}.
\]
All other pairs are forbidden.\end{theorem}
\begin{proof}The noncollinear branch is exhausted by the two models calculated above. In the collinear branch we use Lemma~\ref{lat:lem:col}. Every value of $t>0$ allowed by $a\le(n-t)^2$ occurs as in the proof of Theorem~\ref{lat:thm:band}. Take $\KK$ supported on $U^\perp$ and containing the identity on this block. Such examples cannot fall into the noncollinear branch: according to the proof of Lemma~\ref{lat:lem:block}, space $\KK_\CC$ contains nonzero $V e_0^\top$, and its image, after removing the first column, contains all the matrices $e_0\xi^\top$. A vector in the common kernel must have first coordinate zero and then all remaining coordinates zero. Hence $U=0$. To obtain a rigid example, choose $\KK$ containing $I_n$. In both exceptional models the compression of $\KK$ to some hyperplane is zero, which is impossible for $I_n$. The original system of forms is nondegenerate since $k>(n-1)^2$.\end{proof}

\paragraph{Gaps.} In particular, $\Dset(5,17,2)=\{2,3,5\}$. The four-parameter cells of degrees three and five belong to $A_4$, and the cell of degree four belongs to $B_4$. For each $n\ge5$ there is a gap of $\lceil\sqrt{2n-2}\rceil-2$ consecutive integers immediately below the maximum degree $n$. Its size grows without bound as $n$ increases. Therefore, the spectrum for a fixed triple $(n,k,\ell)$ does not have to be an integer interval.

\subsection[Second boundary]{Second boundary $k=(n-1)^2$}\label{lat:sec:edge2}
From now on let $n\ge4$ and $m=n-1\ge3$. If a noncollinear solution exists, Lemma~\ref{lat:lem:block} puts the quadric in the form
\[
 H=(\pi_0(x\xi^\top),\ \xi^\top Jx+a_0 y\eta+
                   \eta L_0(x)+y\overline L_0(\xi)),
 \qquad\ker\pi_0=\CC K,
\]
where $K=K^\dagger\ne0$, $J=J^\dagger$, $a_0\in\RR$. We denote $U_0=\ker K$, $t_0=\dim U_0$ (not to be confused with the common kernel of the total space of missing forms).

If $a_0\ne0$, eliminate the cross term by shifting $y$ and normalize the coefficient to one. If $a_0=0$, nondegeneracy implies $L_0\ne0$, which we can normalize to $L_0(x)=x_1$. The resulting forms fall into three cases. Case I is the direct product ($|y|^2$), case II is $|y|^2+x^\dagger Jx$ with $\tr(JK)\ne0$, and case III is $2\Rea(\bar y x_1)+x^\dagger Jx$.

{\it Case I. Direct product.}
The first factor has type $(m,m^2-1)$. Theorem~\ref{lat:thm:band} determines all its invariants. Adding a hyperquadric and applying Proposition~\ref{ft:product} gives
\[
 (n,(n-1)^2,2,t_0+2,t_0+1),\qquad 0\le t_0\le m-1.
\]
Thus, all degrees from two to $n$ are realized. This proves the existence part of the classification on the second boundary.

{\it Case II. An additional quadratic form.}
Suppose that $H=(\pi_0(x\xi^\top),\xi^\top Jx+y\eta)$, $\tr(JK)\ne0$. Comparing the coefficients of $y$ in the matrix part of the first odd equation shows that $A_x$ is independent of $\tau$ and gives $A_x=Wc$ and $Kc=0$. Write $A_y=\tr(P_0W)+\beta\tau$ and $\tr(P_0K)=0$. The last odd equation gives $P_0=-\beta J$. Hence $\beta=0$, $A_y=0$.

Combine the normal coordinates into a complete matrix $\widehat W$, defined by the equations $\pi_0(\widehat W)=W$, $\tr(J\widehat W)=\tau$. The Levi form is then $h=x\xi^\top+y\eta K/\tr(JK)$. By the column property, $C_x=\widehat W(Bx+vy)$, $\im B\subset U_0$, $v\in U_0$ and $C_y=0$. Comparison of terms for $y\xi$ and $x\eta$ in the first even equation gives $v=0$. The equation on the rank-one matrices and the symmetry of the second derivatives give $B=B^\dagger$ (as in the proof of Lemma~\ref{lat:lem:col}), therefore $BK=KB=0$, and
\[
 \dot x=\widehat W Bx,\quad \dot y=0,\quad
 \dot{\widehat W}=\widehat W B\widehat W.
\]
Direct substitution verifies both even equations. The mixed flow is the matrix flow of Lemma~\ref{lat:lem:col} with the fixed coordinate $y$. For $t_0=0$, the positive group is trivial; for $t_0>0$, we obtain $(\ell,d,\delta)=(2,t_0+1,t_0)$. Sharpness follows by restricting to diagonal matrices on $U_0$ and using the fixed coordinate $y$.

{\it Case III. Cross extension.}
Assume that $e=e_1$ and $H=(\pi_0(x\xi^\top),y\xi_1+x_1\eta+\xi^\top Jx)$. As in the previous cases, the matrix part of the odd equation gives $A_x=Wc$, $Kc=0$. For $A_y=\tr(P_0W)+\beta\tau$, compare the coefficient of $y$: it gives $c=\beta e$. The terms linear in $x$ require $P_0+\beta J=p e^\top$. Therefore, the entire odd component is described by formulas
\[
 \begin{array}{l}
 A_x=\beta We,\qquad A_y=e^\top Wp+\beta(\tau-\tr(JW)),\\
 \beta Ke=0,\qquad e^\top Kp=\beta\tr(JK).
 \end{array}
\]
Conversely, the same identities verify the odd equation.

If there is a parameter $\beta\ne0$, then $Ke=0$ and $\tr(JK)=0$. The latter means that the $\xi^\top Jx$ term belongs to the original subsystem and is removed by replacing $\tau$. We obtain exactly the model of subsection~\ref{lat:subsec:cross}, for which $(\ell,d,\delta)=(2,3,2)$.

If all parameters have $\beta=0$, then $A_x=0$, $A_y=e^\top Wp$, $e^\top Kp=0$. All odd fields leave $x,W$ fixed, and shift $y,\tau$ with coefficients that depend only on $x,W$. For an even field the column property gives $C_x=0$, $C_y=e^\top W(Px+vy)$ and $e^\top KP=e^\top Kv=0$. The first matrix component gives $b_W=0$ because $C_x=0$ and the values of $H$ span the normal space. In the last component of the first even equation, the right side is
\[
 \xi_1 e^\top W(Px+vy)+x_1(\xi^\top P^\dagger+\eta v^\dagger)We.
\]
It does not depend on $\tau$ (on the real form $W=W^\dagger$, then complexify). Linear independence of the components of $H$ shows that $b_\tau'$ is independent of $\tau$. The symmetry of the second derivatives and the homogeneity of $b_\tau$ give $\partial_\tau b_\tau=0$. Therefore, the left side depends only on $x,\xi,W$ and does not contain $y,\eta$. Comparison of these coefficients gives $e^\top Wv=0$ for all $W$, from which $v=0$. The second even equation at $W=x\xi^\top$ gives $x_1\xi_1\xi^\top(P-P^\dagger)x=0$, from which $P=P^\dagger$. Therefore,
\[
 \dot y=e^\top WPx,\qquad \dot\tau=e^\top WPWe,
 \quad P=P^\dagger,\quad PKe=0.
\]
All these fields are indeed tangent to the quadric. Nonzero choices of $P$ exist because $m\ge3$ and the condition $PKe=0$ requires at most one direction to be annihilated. Their coefficients are nonzero for a suitable $W$; for example, one can take an orthogonal projection on a nonzero line in $(Ke)^\perp$. All positive fields generate vertical translations with coefficients of degree at most two, so $(\ell,d,\delta)=(2,2,0)$.

{\it Rigidity and completion of the second boundary case.}
If all odd solutions are collinear, Lemma~\ref{lat:lem:col} gives only lengths of zero and two and degrees at most $n$. For a rigid example, choose a space of dimension $(2n-1)$, denoted by $\KK$, containing $I_n$ and a diagonal Hermitian matrix $J_0$ with distinct eigenvalues. The presence of $I_n$ in $\KK$ already implies nondegeneracy of the original quadric. Indeed, if a nonzero vector $v$ lay in the common kernel of the original forms, the trace pairing would put all matrices supported on the row or column corresponding to $v$ in $\KK_\CC$. They span a space of dimension $2n-1$. Then $\KK$ could not contain $I_n$. If a noncollinear solution existed, Lemma~\ref{lat:lem:block} would imply that the compressions of $\KK$ to some hyperplane span a one-dimensional space. Thus $J_0-\lambda I_n$ would have zero compression to that hyperplane and hence rank at most two. But its rank is at least $n-1\ge3$. Contradiction. Therefore, all odd solutions are collinear, and since $I_n\in\KK$, they are zero.

\begin{theorem}For $n\ge4$ and $k=(n-1)^2$ the realizable pairs are precisely $(\ell,d)=(0,1)$ and $(2,d)$ for $2\le d\le n$. In particular, the zone $C_4$ on this boundary is empty, and all intermediate degrees are realized.\end{theorem}
\begin{proof}The collinear branch and cases I--III exhaust all possibilities. None of them have a length of one or a degree higher than $n$. The rigid example is constructed, and all the above degrees are achieved in case I.\end{proof}

\paragraph{Failure of monotonicity.} For example, with $n=6$ we obtain
\[
 \begin{array}{c|l}
 k & \Dset(6,k,2)\\\hline
 27 & \{2,3,4\}\\
 26 & \{2,3,6\}\\
 25 & \{2,3,4,5,6\}
 \end{array}
\]
Therefore, realizability at fixed $n,\ell,d$ is not a monotone function of codimension.

\paragraph{Additional computations.}
As an additional check that we had found all odd and even components in Theorem~\ref{lat:thm:d1} and on the second boundary, we constructed finite coefficient matrices directly from $H$. For the odd system we computed the kernel of the conditions $M(z)\alpha M(z)\in M(V)$ by comparing all quadratic coefficients. For the even system we first applied the column property and then used both complexified even equations with independent $C,\widehat C$ and symmetric second derivatives $b$. In the second equation it suffices to substitute basis vectors and pairwise sums of basis vectors for $z,\chi$. This is equivalent to comparing all coefficients of bidegree $(2,2)$. We computed all ranks exactly over $\mathbf F_{101}$ with $i\mapsto10$, since $10^2=-1$ in this field.

For the family in Theorem~\ref{lat:thm:d1} and each of the choices $(k,m)=(2,0),(3,0),(3,2),(4,1)$, the dimensions of the complex space of odd parameters and of the complexified even component formed the pair $(1,0)$. For the second boundary we used $m=3$, $n=4$, $k=9$ and $e=e_1$. We give the results as pairs of these dimensions. Here $K,J$ denote the matrices of the corresponding models.
\begin{center}
\small
\begin{tabular}{|p{96mm}|c|c|}\hline
Model&$\dim\mathcal A_1$&$\dim g_{2,\CC}$\\\hline
I: $K=I_3$, $J=0$&1&1\\
II: $K=\op{diag}(0,1,1)$, $J=\op{diag}(0,1,0)$&1&1\\
III: $K=I_3$, $J=0$&2&4\\
III: $K=\op{diag}(0,1,1)$, $J=0$&4&10\\
III: $K=\op{diag}(0,1,1)$, $J=\op{diag}(0,1,0)$&3&9\\\hline
\end{tabular}
\end{center}
The dimensions agree with the analytic formulas, including the two distinct branches of $Ke=0$ (with $\tr(JK)=0$ and $\tr(JK)\ne0$). These finite calculations provide an additional check. For arbitrary $m,K,J$, completeness follows from the universal identities and the structural lemma above.

\subsection[Low codimensions]{Low codimensions}\label{lat:sec:small}
{\it Codimensions one, two and three.}
In codimension one the only possible pair is $(2,1)$. In codimension two we use Shevchenko's classification \cite{Shev} and the formulas of Ezhov and Schmalz \cite{ES}. Hyperbolic, elliptic, and parabolic quadrics have a nonzero second component and degree two; null quadrics have only a first component and a fractional-linear group. For $n=2$ all quadrics belong to the first three classes. For $n\ge3$, there are also rigid and null quadrics. Therefore, at $k=2$, the spectrum is completely defined.

In codimension three $\ell\le2$ holds universally, and subsection~\ref{app:k3} of Appendix A establishes $d\le3$. For $n=2$ the stronger bound $d\le2$ and the exact description follow from Theorem~\ref{lat:thm:band} ($a=1$). For $n=3$ we use Palinchak's classification \cite{Pal95}. All eight nonrigid models have nonzero second component (see also the profiles in \cite{B02}, p.~21). Degrees two and three are achieved respectively on the skew-symmetric model $H(z,\chi)=iz\times\chi$ of Appendix~\ref{k3:sec:r2} and on the product of three hyperquadrics. In $n\ge4$, length one is realized with degrees one and two (subsection~\ref{lat:sec:one}), length two with degrees two and three (Section~\ref{sec:full-types}).

\begin{center}
\small
\begin{tabular}{|c|c|p{68mm}|p{27mm}|}\hline
$k$&$n$&Pairs $(\ell,d)$ in region $A_4$&Zone $C_4$\\\hline
1&$\ge1$&$(2,1)$&no\\\hline
2&2&$(2,2)$&no\\\hline
2&$\ge3$&$(0,1),(1,1),(2,2)$&no\\\hline
3&2&$(0,1),(2,2)$&no\\\hline
3&3&$(0,1),(2,2),(2,3)$&no\\\hline
3&$\ge4$&$(0,1),(1,1),(1,2),(2,2),(2,3)$&$(1,3)$\\\hline
\end{tabular}
\end{center}
All pairs not listed in the two right columns are $B_4$. It also gives a complete description of the four-parameter projections at $n\le2$ after adding a single $(2,4,2,2)$ projection. For $k=3,n=3$ the published classification rules out length one. Our examples alone would not suffice.

{\it Universal bound for $(n,k)=(3,4)$.}
In the following proof, the completeness of the classification of Anisova \cite{An98} is not used. Our sole aim here is to prove the upper bound $d\le4$. The classification of all forms and the question of whether degree four occurs lie beyond the scope of this argument.

For $n=3,k=4$, Theorem~\ref{weights:thm:hermitian} gives $\rho=3$, since rank two would imply $k=\rho^2$ and $n=2$. Tumanov's theorem gives $\ell\le2$.

\begin{lemma}\label{lat:lem:kernelcurve}Suppose $M_0(z)=[H_1z\ \cdots\ H_4z]$ has generic rank three. Let $\Lambda(z)$ be a primitive homogeneous polynomial generator of the kernel (its components have no common nonconstant factor), $A_z=\sum_j\Lambda_j(z)H_j$. Then $1\le\deg\Lambda\le3$. For the closure $X$ of the image of the rational map $[z]\mapsto[A_z]\in\mathbf P(S)$ we have $\dim X=\rank_{\rm gen} A_z$. If $\deg\Lambda=3$, then $n=3$.\end{lemma}
\begin{proof}We obtain the generator from the maximal minors of three independent rows by dividing out their common factor. Linear independence of $H_j$ excludes degree zero. The fiber over a generic $[A]\in X$ is an open subset of $\mathbf P(\ker A)$, since the relation is unique for generic $z$. By the fiber dimension theorem the dimension of the image equals the rank.

For $\deg\Lambda=3$, the maximal minors of the selected three rows do not have a nonconstant common factor. Each remaining row is a rational linear combination of the selected rows. Write the coefficients over a common denominator in lowest terms. Reduction modulo any irreducible factor of this denominator yields a dependence among the chosen rows over the fraction field of the corresponding quotient ring. This factor would divide all their maximal minors. Contradiction. Consequently, the coefficients are polynomial and, by virtue of linear homogeneity, are constant. All the images of $H_j$ lie in one three-dimensional space. By Hermitian symmetry its orthogonal complement lies in the common kernel. So $n=3$.\end{proof}

\begin{theorem}\label{lat:thm:34}Every nondegenerate quadric of type $(3,4)$ satisfies $d\le4$.\end{theorem}
\begin{proof}By Lemma~\ref{lat:lem:kernelcurve} the generic rank of $A_z$ is one or two. If it is two, then for an odd field, multiplying the equations $M(\Gamma)=M\alpha M$ by the relation $\Lambda$ gives $A_z\Gamma(z)=0$. So, $\Gamma(z)=l(z)z$ with a linear form $l$. Since $M(z)$ is injective for generic $z$, we obtain $\alpha M(z)=l(z)I$. If $l\ne0$, the space $S$ contains all matrices $u l$, $u\in\CC^3$, and is closed under taking adjoints, so it contains their adjoints as well. The total dimension of these spaces is $3+3-1=5>4$. Thus $l=0$ and then $\alpha=0$, so the quadric is rigid.

Assume that the generic rank of $A_z$ is now equal to one. Then $X$ is a projective curve of rank-one matrices of the form $uv^\top$. The projection $[uv^\top]\mapsto[v]$ is nonconstant. Otherwise, for generic $z$ no such matrix could annihilate $z$. A generic projective line $v^\top z=0$ meets the image of the projection in exactly one point. Otherwise there would be two distinct relations for generic $z$. Therefore, the image is a projective line (the general hyperplane crosses the curve in the number of points equal to its degree). We denote the conjugate two-dimensional row space via $E$.

If the direction $u$ is constant, then $S$ contains $R=\{uv^\dagger:v\in E\}$ and $R^\dagger$. For $u\notin E$ we obtain $S=R\oplus R^\dagger$, the cross model $H=(2\Rea(z_1\bar z_3),2\Ima(z_1\bar z_3),2\Rea(z_2\bar z_3),2\Ima(z_2\bar z_3))$. The calculation in subsection~\ref{app:cross-three} of Appendix C gives degree three. For $u\in E$, the sum of $R+R^\dagger$ is three-dimensional and supported on $E$.

If the direction $u$ is not constant, then the conjugate curve $X^\dagger$ also has a nonconstant projection over the row space. Thus for generic $z$ there is a point $[A]\in X^\dagger$ with $Az=0$, since a generic hyperplane meets the projective curve. Uniqueness of the relation gives $X=X^\dagger$. Therefore, all its matrices are supported on one two-dimensional space $E$. Their span has dimension at least three. Otherwise $X$ would be a projective line of rank-one matrices. Such a line has a fixed row or column direction, since otherwise two of the matrices would have a sum of rank two. Dimension four is impossible, since all of $S$ would then be supported on $E$. Thus, we obtain a three-dimensional self-adjoint subsystem on $E$.

In both cases the system of forms has the form $H=(H^0(x,\xi),H^4(x,y,\xi,\eta))$, $x\in\CC^2,y\in\CC$, where $H^0$ defines a nondegenerate quadric of type $(2,3)$. Nondegeneracy of $H^0$ follows because the forms span a three-dimensional space on a two-dimensional vector space. Write $w=(p,w_4)$ and consider the projection $\pi_1:(x,y,p,w_4)\mapsto(x,p)$.

We prove that mixed quadratic fields are projectable. The first three components of the odd equation are
\[
 H^0(\Gamma_x,\xi)=H^0(x,\alpha_xH(z,\chi)).
\]
Comparing coefficients of $\eta$ and using injectivity of $H^0_x$ for generic $x$ gives $\alpha_x e_4=0$. The coefficient of $\eta$ in $H^4$ is a nonzero polynomial. Otherwise Hermitian symmetry would imply that the entire system has a nontrivial common kernel. $\Gamma_x$ therefore depends only on $x$; the corresponding normal part depends only on $x,p$. By the column property of even fields, the component $C_x(w)z$ is independent of $w_4$. The first even equation for the first three forms gives the independence of $b_p'(w)$ from $w_4$, and the symmetry of the second derivatives excludes the dependence of $b_p$ on $w_4$. Comparison of the remaining terms with $y,\eta$ shows that $C_x(w)z$ is independent of $y$. The projections satisfy both even equations of the base quadric (put $y=\eta=0$). Therefore, for the mixed quadratic field $V$, there is a mixed field $V_0$ of the base quadric with $\pi_1 V=V_0\pi_1$.

Differentiating, we obtain $\pi_1L_Z=L^0_{\pi_1Z}\pi_1$. The calculation in Appendix A, subsection~\ref{k3:sec:r2}, shows that every mixed field on the quadric of type $(2,3)$ has cyclic rank at most two. Thus, the image of the cyclic space of the initial field has a dimension at most two. The kernel of the projection has dimension two, so the original cyclic rank is at most four. The assertion follows from \eqref{ft:cyclic} and the factorization of the full positive group.\end{proof}

\section{Codimension four}\label{app:k4}
Let $H$ be a nondegenerate quadruple of Hermitian forms of generic rank $\varrho=r$, and set $S=\Span_\CC\{H_1,\ldots,H_4\}$.
Define $I_z=Sz$, $E_z=\{v:Sv\subset I_z\}$, $e(H)=\dim_{\rm gen}E_z$.
Let us prove that in $\varrho=4$ we have $d(G_{+})\le4$, and for $e(H)=5$ we have $d(G_{+})\le3$. All degrees are counted in one reduced representation. We do not assume below that the pencil contains an invertible form.
{\it Transition from positive fields to the whole group.}
This section assumes $\ell\le2$. For $\varrho=4$ this follows from Proposition 6.3 and Theorem 5.2 of \cite{Tum22}. For $n=3,k=4$ the generic rank is three, since Theorem~\ref{weights:thm:hermitian} rules out lower ranks. Thus the vanishing of the higher components follows here from Proposition 6.4 of \cite{Tum22} independently of the classification of quadrics of type $(3,4)$. Write
\[
                 g_{+}=g_1\oplus g_2.
\]
$G_2=\exp(g_2)$ is a subgroup of purely even positive transformations.
The standard tangency equations \cite{B22} give the following expressions for the fields
\[
 X_1=(Aw+\Gamma(z,z),\ 2iH(z,\bar A w)),\qquad
 X_2=(C(w)z,b(w)).
\]
Here, $A$ is constant, $\Gamma$ is quadratic, $C$ is linear, $b$ is quadratic. For $X_2$, the necessary and sufficient conditions are
\begin{equation}\label{k4:basic:E1}
 b'(w)H(z,\chi)=H(C(w)z,\chi)+H(z,\bar C(w)\chi),
\end{equation}
\begin{equation}\label{k4:basic:E2}
 H(C(H(z,\chi))z,\chi)=H(z,\bar C(H(z,\chi))\chi).
\end{equation}
In these formulas the bar conjugates only the coefficients.
After a complex change of normal basis we must express conjugation in the new basis. We specify this involution explicitly in the relevant sections.

Substituting $w=H(z,\chi)$ into \eqref{k4:basic:E1} and using Euler's formula for $b$ together with \eqref{k4:basic:E2} yields the useful identity
\begin{equation}\label{k4:basic:even-diagonal}
                  H(C(H(z,\chi))z,\chi)=b(H(z,\chi)).
\end{equation}

To calculate $g_1$, it is convenient to put $B_\chi z=H(z,\chi)$. The admissible $A$ are characterized by the linear condition that
\begin{equation}\label{k4:basic:odd}
      B_\chi A B_\chi\ \hbox{belong to the space}
                     \{B_\eta:\eta\in\CC^n\}
          \quad\hbox{for all }\chi.
\end{equation}
The quadratic coefficient $\Gamma$ is then determined unambiguously by virtue of $\bigcap_j\ker H_j=0$. This gives both necessity and sufficiency, and not just a convenient selection of candidates.
Taking the bracket of $X_2$ with a constant tangential field shows that each column $C(w)c$ belongs to the same space of linear odd parameters $A$.

\begin{lemma}\label{k4:basic:factor}
To bound the degrees of all elements of $G_{+}$, it suffices to bound the degree of the flow of an arbitrary complex homogeneous quadratic field
\[
       V=T+Y,
 \quad T=(\Gamma(z,z),2iH(z,\alpha w)),
 \quad Y=(C(w)z,b(w)),
\]
where $T$ is the quadratic half of an odd field and $Y$ belongs to the complexified even component. For $S=(Aw,0)$, the invertible linear shear $\exp S\colon(z,w)\mapsto(z+Aw,w)$ may occur as a left factor.
\end{lemma}

\begin{proof}
The complex image of the algebra contains the ordinary Euler field, a linear combination of the weighted Euler field and the phase rotation field $iz\partial_z$. Thus every homogeneous component of a field in the ordinary grading again belongs to the complex image of the algebra. In particular, $X_1=S+T$, and $S$ and $T$ can be chosen independently after complexification. Comparing weights,
\[
 [S,T]\in g_{2,\CC},\qquad
 [S,Y]=[T,Y]=[S,[S,T]]=[T,[S,T]]=0.
\]
With the convention $[U,V]=V'U-U'V$ the composition formula for flows gives
\[
 \exp(S+T+Y)=\exp S\circ
                \exp\bigl(T+Y+\tfrac12[S,T]\bigr).
\]
The first factor is the linear transformation $(z,w)\mapsto(z+Aw,w)$. The second has the required form.

It remains to show that this accounts for the entire group. For a positive automorphism $F$ the operator $F^*-I$ raises weight, so the formal logarithm is well defined on every finite weighted jet space.
Its exponential with an integer parameter $q$ coincides with $(F^*)^q$.
In a fixed jet, the coefficients of this exponential are polynomial in $q$. Since $(F^*)^q(fg)=(F^*)^q(f)(F^*)^q(g)$ is multiplicative for every integer $q\ge0$, polynomiality implies multiplicativity for every value of the parameter.
Its derivative at the origin gives Leibniz's rule: the logarithm is indeed a vector field.
The paired action $(F,F^\#)$ and all its integer iterates preserve the ideal of the complexified quadric. The same polynomial argument and differentiation at the origin show the tangency of the logarithm and the consistency of its coefficients with conjugation.
The higher weight components vanish, so the logarithm belongs to $g_1\oplus g_2$ and is a polynomial field. Thus, each $F\in G_{+}$ is an exponential of such a field. Thus the bound for mixed flows applies to the whole group.
\end{proof}

{\it Linear Segre spaces and a geometric bound.}
The necessary fragment of the Segre method is particularly simple. For each independent parameter $\chi$ consider the linear space
\[
              \mathcal L_\chi=\{(z,w):w=H(z,\chi)\}.
\]
These are Segre planes with conjugate normal parameter zero. A change of $\chi$ absorbs the usual factor $2i$.
The odd equation and \eqref{k4:basic:even-diagonal} show that every mixed field $V$ in Lemma~\ref{k4:basic:factor} preserves each $\mathcal L_\chi$.

\begin{proposition}\label{k4:basic:degree-e}
If $\ell\le2$ and $\varrho=k$, then
\[
                         d_{\Cr}(G_{+})\le e(H).
\]
\end{proposition}

\begin{proof}
Let $Z=(z,w)$ be a generic point and let $H(z,\chi_0)=w$.
Surjectivity in $\chi$ ensures the existence of $\chi_0$.
The intersection of all planes $\mathcal L_\chi$ containing $Z$ is
\[
       \{(v,H(v,\chi_0)):v\in E_z\}.
\]
Indeed, all suitable parameters are of the form $\chi_0+\eta$, $\eta\in\ker H_z$. The condition $H(v,\eta)=0$ for all such $\eta$ is equivalent to $H_jv\in\mathcal S z$ for each $j$, since $\ker H_z$ is the annihilator of $\mathcal S z$ under the bilinear pairing.

Define $L_Z=V'(Z)/2$. If a linear subspace containing $Z$ is invariant under the field $V$, differentiation along that subspace shows that it is also invariant under $L_Z$.
Hence the vectors $Z,L_ZZ,L_Z^2Z,\ldots$ lie in this intersection and their span has dimension at most $e(H)$. Theorem~\ref{k3:thm:cyclic} in Appendix A bounds the degree of the flow by this number.
Lemma~\ref{k4:basic:factor} completes the argument.
\end{proof}

When the tangential coordinates $z=Bz'$ are replaced, the matrices are transformed according to the rule $H_j\mapsto B^\dagger H_jB$. This is what is called congruence here. Direct substitution yields $E_{z'}^{\rm new}=B^{-1}E_{Bz'}^{\rm old}$, so that $e(H)$ is an invariant of the original linear action.

{\it A quadruple of Hermitian forms of full generic rank.}
Let $\mathcal S\subset\CC^{n\times n}$ be the complex span of four independent Hermitian matrices with trivial common kernel. Assume that for generic $z$
\[
 \dim\mathcal S z=4.
\]
Set
\[
 \mathcal I_z=\mathcal S z,\qquad
 E_z=\{\xi:\mathcal S\xi\subset\mathcal I_z\},\qquad
 e(H)=\dim_{\rm gen}E_z.
\]
We prove $e(H)\le5$ and identify the only block structure for which this dimension can exceed four.

{\it Two auxiliary results.}

\begin{lemma}
\label{k4:h4:rankone-family}
Let $U_1,U_2,U_3:P\to K$ be linear maps and suppose that
\[
 \dim\Span\{U_1x,U_2x,U_3x\}\le1\quad\hbox{for each }x.
\]
Then either the maps $U_i$ are all proportional to a single map or all their images lie on a common line.
Zero maps are allowed.
\end{lemma}

\begin{proof}
First consider two maps $U,V$.
If $\rank U\ge2$, choose $x_1,x_2$ with independent $Ux_1,Ux_2$. The equalities $Vx_j=c_jUx_j$ and linear dependence at $x_1+x_2$ imply $c_1=c_2$. Comparing an arbitrary $x$ to one of $x_1,x_2$ gives the same coefficient if $Ux\ne0$.
If $Ux=0$, comparing $x+x_1$ and $x+x_2$ gives $Vx=0$.
Hence $V=cU$.

If $\rank U=1$, then for $Ux\ne0$ the vector $Vx$ lies in the line $\im U$. For $y\in\ker U$, the comparison at $x+\rho y$ gives $Vy\in\im U$. So, $\im V\subset\im U$.
Case $U=0$ is eliminated by rearranging the maps.

For three maps, if one has rank at least two, the result for pairs shows that both others are proportional to it.
If all have rank at most one, the assertion is immediate when all vanish. Otherwise choose a nonzero $U_i$.
Every other map has image in the same line.
\end{proof}

\begin{lemma}
\label{k4:h4:three-linear-columns}
Suppose $U_1,U_2,U_3:P\to K$ are linearly independent and the matrix
\[
 \mathcal U(x)=[U_1x\ U_2x\ U_3x]
\]
has generic rank two. Then at least one of the following descriptions applies.
\begin{enumerate}
\item
All images of $U_i$ lie in a common space of dimension at most two.
\item
There exist fixed linear maps $A:\CC^3\to K$ and $L:P\to\CC^3$ with $\rank L=3$ such that
\[
 \mathcal U(x)=A[Lx]_\times.
\]
Here $[v]_\times w=v\times w$.
\item
After a complex change of basis in the span of $U_i$ we have
\[
 U_1x=l_2(x)e,\qquad U_2x=-l_1(x)e,\qquad U_3x=Tx,
\]
where $e\ne0$ and the two linear forms $l_1,l_2$ are linearly independent of each other.
\end{enumerate}
\end{lemma}

\begin{proof}
Choose two rows $\varpi_1,\varpi_2$ of the matrix $\mathcal U$ that are linearly independent over the field $\CC(x)$. Their vector product is nonzero. Divide the components by their homogeneous greatest common divisor.
This gives a primitive kernel vector $\Psi(x)$ of degree at most two.
Linear independence of $U_1,U_2,U_3$ rules out degree zero.

Suppose that $\deg\Psi=2$. Then the components of $\varpi_1\times\varpi_2$ do not have a nonconstant common factor.
Each row $a$ of the matrix $\mathcal U$ has the form $a=f\varpi_1+\psi\varpi_2$ with $f,\psi\in\CC(x)$.
Write $f=f_0/d_0$, $\psi=\psi_0/d_0$, where $\gcd(d_0,f_0,\psi_0)=1$.
If an irreducible $p$ divides $d_0$, then at least one of $f_0,\psi_0$ is not divisible by $p$. Reducing the equality
\[
 d_0a=f_0\varpi_1+\psi_0\varpi_2
\]
modulo $p$ makes the chosen rows linearly dependent over the fraction field of $\CC[x]/(p)$. So $p$ divides all their minors of order two, that is, all the components of the vector product. Contradiction.
Thus $f,\psi$ are polynomials. Comparing homogeneous parts and using independence of the rows shows that $f,\psi$ are constant.
Hence $\mathcal U=A_2R(x)$ with a constant two-column matrix $A_2$. All images of $U_i$ lie in $\im A_2$.
This gives the first description.

Suppose that $\deg\Psi=1$. The map $x\mapsto\Psi(x)$ cannot have rank one, since then the components of $\Psi$ would have a common linear factor.
If the rank is three, write $\Psi=Lx$.
Extend its three components to a linear coordinate system.
From the relation
\[
 a_1\Psi_1+a_2\Psi_2+a_3\Psi_3=0
\]
for a linear row $a$, comparison of the quadratic coefficients shows that the $a_j$ depend only on the components of $\Psi$, the coefficients of $\Psi_j^2$ vanish, and the mixed coefficients have opposite signs. Thus the rows are constant skew-symmetric combinations of the components of $\Psi$.
This gives the second description.

If the rank is two, a complex change of basis in the triple brings the vector of relations to $(l_1,l_2,0)$.
For each linear row we have $a_1l_1+a_2l_2=0$.
The coprimality of $l_1,l_2$ gives $a_1=c l_2$, $a_2=-c l_1$ with constant $c$.
Collecting these constants by rows, we obtain a third description.
\end{proof}

{\it Bounding the dimension of the intersection.}

\begin{theorem}
\label{k4:h4:bound5}
Under these conditions
\begin{equation}
 e(H)\le5.
 \label{k4:h4:edim5}
\end{equation}
If $e(H)=5$, choose a Hermitian matrix of maximal rank. In the decomposition described below, the three lower maps $U_i$ are scalar multiples of a single map.
\end{theorem}

\begin{proof}
Choose a matrix $\mathsf A_0$ of maximal rank in the entire complex space $\mathcal S$.
We can choose it to be Hermitian. Indeed, a nonzero minor of maximal order is a polynomial in the coefficients of the pencil and cannot vanish for all real choices of those coefficients.
Extend $\mathsf A_0$ to a real basis $\mathsf A_0,\mathsf A_1,\mathsf A_2,\mathsf A_3$.

If $\mathsf A_0$ is invertible, then $E_z\subset\mathsf A_0^{-1}\mathcal I_z$ and $e(H)\le4$.
Now suppose that
\[
 \mathcal K=\ker\mathsf A_0\ne0,\qquad
 \mathcal P=\mathcal K^\perp.
\]
In unitary coordinates we have
\[
 \mathsf A_0=
 \left(\begin{array}{cc}\Lambda&0\\0&0\end{array}\right),
 \qquad
 \mathsf A_i=
 \left(\begin{array}{cc}
 \Lambda_i&\Pi_i\\\Pi_i^\dagger&\Omega_i
 \end{array}\right),\quad i=1,2,3,
\]
where $\Lambda$ is invertible and Hermitian.
For small real $\rho$ the Schur complement and maximality of the rank give
\[
 \rho\Omega_i-\rho^2\Pi_i^\dagger
                  (\Lambda+\rho\Lambda_i)^{-1}\Pi_i=0.
\]
The coefficients of $\rho$ and $\rho^2$ vanish, so
\begin{equation}
 \Omega_i=0,\qquad
 \Pi_i^\dagger\Lambda^{-1}\Pi_i=0.
 \label{k4:h4:schur}
\end{equation}
In particular, every $\im\Pi_i$ is a proper subspace of $\mathcal P$.
Moreover,
\begin{equation}
 \bigcap_{i=1}^3\ker\Pi_i=0,\qquad
 \mathcal K=\sum_{i=1}^3\im\Pi_i^\dagger.
 \label{k4:h4:jointkernel}
\end{equation}
The first equality follows from the triviality of the common kernel of the original forms. Taking orthogonal complements gives the second.

Write
\[
 U_i=\Pi_i^\dagger:\mathcal P\to\mathcal K,\qquad
 t=\dim_{\rm gen}\Span\{U_1x,U_2x,U_3x\}.
\]
Here $1\le t\le3$: the value of zero would contradict (\ref{k4:h4:jointkernel}).
For generic $z=(x,y)\in\mathcal P\oplus\mathcal K$ set
\begin{equation}
 \mathcal I_z^0=\mathcal I_z\cap\mathcal P,\qquad
 \dim\mathcal I_z^0=4-t,\qquad
 \Lambda x\in\mathcal I_z^0.
 \label{k4:h4:topspace}
\end{equation}
Since $\mathsf A_0E_z\subset\mathcal I_z^0$, the projection of $E_z$ onto $\mathcal P$ has dimension at most $4-t$.
The kernel of this projection is identified with
\begin{equation}
 F_z=\{s\in\mathcal K:\Pi_i s\in\mathcal I_z^0
                         \ (i=1,2,3)\}.
 \label{k4:h4:fiberkernel}
\end{equation}
Next choose a generic $x$ such that $\Lambda x$ also avoids the proper subspaces $\im\Pi_i$.

\paragraph{Case $t=3$.}
Then $\mathcal I_z^0=\CC\Lambda x$.
Equation (\ref{k4:h4:fiberkernel}) implies $\Pi_iF_z\subset\CC\Lambda x\cap\im\Pi_i=0$.
By (\ref{k4:h4:jointkernel}) we obtain $F_z=0$, whence $e(H)\le1$.

\paragraph{Case $t=1$.}
Let us apply Lemma~\ref{k4:h4:rankone-family}.
If all images of $U_i$ are in one line, then (\ref{k4:h4:jointkernel}) gives $\dim\mathcal K=1$.
Consequently,
\[
 e(H)\le\dim\mathcal I_z^0+\dim\mathcal K=3+1=4.
\]
If all $U_i$ are proportional, choose a nonzero map $\Pi=\Pi_i$ among the original maps.
All $\Pi_i$ are multiples of $\Pi$, and (\ref{k4:h4:jointkernel}) implies that $\Pi$ is injective.
The condition for $F_z$ gives
\[
 \Pi F_z\subset\mathcal I_z^0\cap\im\Pi.
\]
The right side has a dimension at most two: $\mathcal I_z^0$ is three-dimensional and contains $\Lambda x\notin\im\Pi$.
So $\dim F_z\le2$ and $e(H)\le3+2=5$.

\paragraph{Case $t=2$ with dependent maps $U_i$.}
Now $\dim\mathcal I_z^0=2$.
If $U_1,U_2,U_3$ are linearly dependent, their linear span has a dimension of exactly two. Choose two independent maps from the original family. The corresponding $\Pi_i,\Pi_j$ have trivial common kernel, and
\[
 \Pi_iF_z\subset\mathcal I_z^0\cap\im\Pi_i,\qquad
 \Pi_jF_z\subset\mathcal I_z^0\cap\im\Pi_j.
\]
Each intersection on the right has dimension at most one. It cannot contain the entire two-dimensional space $\mathcal I_z^0$ because $\Lambda x$ lies outside the corresponding image.
The combined map $F_z\to\Pi_iF_z\oplus\Pi_jF_z$ is injective.
So, $\dim F_z\le2$ and $e(H)\le4$.

\paragraph{Case $t=2$ with independent maps $U_i$.}
Let us apply Lemma~\ref{k4:h4:three-linear-columns}.

In the first description, all images of $U_i$ lie in a plane.
By (\ref{k4:h4:jointkernel}) then $\dim\mathcal K\le2$, so $\dim F_z\le2$.

In the second description
\[
 [U_1x\ U_2x\ U_3x]=A[Lx]_\times,\qquad \rank L=3.
\]
The images of $U_i$ span $\im A$, so $\dim\mathcal K\le3$.
For $\dim\mathcal K\le2$, the result is already achieved.
If $\dim\mathcal K=3$, the matrix $A$ is invertible, and
\[
 \sum_i\im\Pi_i=\im L^\dagger,\qquad
 \dim\im L^\dagger=3.
\]
If $F_z=\mathcal K$, all these images would lie in the two-dimensional space $\mathcal I_z^0$. That is impossible.
Hence $\dim F_z\le2$ again.

In the third case, after the auxiliary complex change of basis, we have
\[
 U_1x=l_2(x)e,\qquad
 U_2x=-l_1(x)e,\qquad U_3x=Tx.
\]
In this substitution, we only describe the linear span of the lower maps and the conjugate span of $\Pi_i$.
After a complex change of basis we no longer assume that the new matrices replacing the original Hermitian matrices $\mathsf A_i$ are Hermitian.
The conditions $\Pi_iF_z\subset\mathcal I_z^0$ remain unchanged.

The first two adjoint maps have the form
\[
 \Pi_1s=a_1(e^\dagger s),\qquad
 \Pi_2s=a_2(e^\dagger s)
\]
with fixed linearly independent vectors $a_1,a_2\in\mathcal P$.
If $\dim\mathcal P>2$, choose a generic $x$ such that $\Lambda x\notin\Span\{a_1,a_2\}$.
The existence of $s\in F_z$ with $e^\dagger s\ne0$ would cause $\mathcal I_z^0$ to contain both $a_1,a_2$ and therefore coincide with their plane. This contradicts $\Lambda x\in\mathcal I_z^0$.
Hence $F_z\subset e^\perp$.
The restriction of $\Pi_3$ to $e^\perp$ is injective, since otherwise all $\Pi_i$ would have a nontrivial common kernel.
Since $\Pi_3F_z\subset\mathcal I_z^0$, we obtain $\dim F_z\le2$.

This leaves $\dim\mathcal P\le2$.
It follows from $\mathcal K=\CC e+\im T$ that $\dim\mathcal K\le3$, so $n\le5$.
For $n\le4$, the $e(H)\le4$ bound is automatic.
For $n=5$, the value of $e(H)=5$ would mean $E_z=\CC^n$, that is, all operator images from $\mathcal S$ would lie in a four-dimensional $\mathcal I_z$.
Since the original matrices are Hermitian, $\mathcal I_z^\perp$ would lie in their common kernel. Contradiction.

Thus $\dim F_z\le2$ in every branch with $t=2$, so $e(H)\le4$.
All the genericity conditions above require only that finitely many nonzero polynomials do not vanish. Their intersection with condition $\dim\mathcal I_z=4$ is not empty.
This proves the bound (\ref{k4:h4:edim5}) and shows that only the stated branch remains.
\end{proof}

Proposition~\ref{k4:basic:degree-e} gives $d_{\Cr}(G_{+})\le e(H)\le5$.
If $e(H)\le4$, this proves the main theorem.
For $e(H)=5$ the lower blocks in the decomposition relative to a matrix of maximal rank are proportional, and both dimensions $\dim\pi_{\mathcal P}E_z=3$ and $\dim(E_z\cap\mathcal K)=2$ attain their upper bounds. The next section makes use of these equations and describes the remaining geometry.

{\it Normal forms in the case $e(H)=5$.}
The previous estimate reduces a possible degree above four to the case of $e(H)=5$. We reduce this case to three explicit families. All changes of tangential coordinates are complex linear, and all changes of the original Hermitian forms are real linear.
We make no claim that the parameters are unique or the families disjoint.

\begin{theorem}
\label{k4:nf4:normalforms}
Let $\mathcal S$ be the complex span of four independent Hermitian matrices with trivial common kernel.
Suppose that
\[
 \varrho=\dim_{\rm gen}\mathcal S z=4,\qquad e(H)=5.
\]
Then the system of forms is reduced to one of the following types.
In all three cases, $x,y,s\in\CC^m$, $m\ge2$.
The additional variable $\zeta\in\CC^h$ may be absent.

\paragraph{Type I.}
\begin{equation}
 2\Re(x^\dagger y),\quad 2\Im(x^\dagger y),\quad
 2\Re(x^\dagger s),\quad 2\Im(x^\dagger s).
 \label{k4:nf4:type-a}
\end{equation}
Here $n=3m$.

\paragraph{Type II.}
\begin{equation}
 2\Re(x^\dagger y)+\zeta^\dagger J\zeta,\quad
 2\Re(x^\dagger s),\quad 2\Im(x^\dagger s),\quad x^\dagger Kx.
 \label{k4:nf4:type-b}
\end{equation}
Here, $J=J^\dagger$ is nondegenerate, $K=K^\dagger\ne0$.
The matrix $K$ may be degenerate.

\paragraph{Type III.}
\begin{equation}
 \begin{array}{rcl}
 F_0&=&2\Re(x^\dagger y)+\zeta^\dagger J\zeta,\\
 F_1&=&2\Re(x^\dagger s)+2\Re(\zeta^\dagger My)
                                      +\zeta^\dagger A\zeta,\\
 F_2&=&x^\dagger K_1x,\qquad F_3=x^\dagger K_2x.
 \end{array}
 \label{k4:nf4:type-c}
\end{equation}
Here $J=J^\dagger$ is nondegenerate, $A=A^\dagger$, the matrices $K_1,K_2$ are Hermitian and linearly independent, and
\begin{equation}
 MK_1=MK_2=0,\qquad
 M^\dagger(J+\rho A)^{-1}M\equiv0.
 \label{k4:nf4:constraints}
\end{equation}
The last equality is an identity of rational functions in the scalar parameter $\rho$ near zero.

When $h=0$, the blocks $J,A,M$ and all terms involving $\zeta$ are absent.
Conversely, under the stated conditions each of these systems is nondegenerate and satisfies $\varrho=4$ and $e(H)=5$.
\end{theorem}

{\it Two-dimensional space of forms with a common image.}
Choose a Hermitian matrix $\mathsf A_0$ of maximal rank and set
\[
 \mathcal K=\ker\mathsf A_0,\qquad
 \mathcal P=\mathcal K^\perp.
\]
When $e(H)=5$, Theorem~\ref{k4:h4:bound5} gives an injective map $\Pi:\mathcal K\to\mathcal P$ such that each matrix $B\in\mathcal S$ has the form
\begin{equation}
 B=\left(\begin{array}{cc}
 B_{\mathcal P}&\alpha(B)\Pi\\
 \beta(B)\Pi^\dagger&0
 \end{array}\right),\qquad
 \mathsf A_0=\left(\begin{array}{cc}\Lambda&0\\0&0\end{array}\right).
 \label{k4:nf4:blocks}
\end{equation}
The matrix $\Lambda$ is invertible and Hermitian, and $\alpha,\beta$ are complex linear functionals satisfying
\[
 \beta(B^\dagger)=\overline{\alpha(B)}.
\]
Moreover,
\begin{equation}
 U=\im\Pi,\qquad m=\dim U=\dim\mathcal K,\qquad
 \Pi^\dagger\Lambda^{-1}\Pi=0.
 \label{k4:nf4:isotropic}
\end{equation}
In particular, $\dim\mathcal P\ge2m$.

Define $\mathcal S_-=\ker\beta$. The functional $\beta$ is nonzero, so $\dim\mathcal S_-=3$.
For a generic point $z=(x_0,y_0)\in\mathcal P\oplus\mathcal K$ the map $B\mapsto Bz$ is injective on $\mathcal S$.
Consequently,
\[
 \mathcal I_z^0=\mathcal S z\cap\mathcal P=\mathcal S_-z,
 \qquad\dim\mathcal I_z^0=3,\qquad
 \Lambda x_0\in\mathcal I_z^0.
\]
The kernel of the $E_z\to\mathcal P$ projection is $\Pi^{-1}(\mathcal I_z^0\cap U)$.
Equality $e(H)=5$ forces both dimension bounds in the case $t=1$ of the proof of Theorem~\ref{k4:h4:bound5} to be equalities,
\begin{equation}
 \dim(\mathcal I_z^0\cap U)=2,\qquad
 \mathcal I_z^0\subset U+\CC\Lambda x_0.
 \label{k4:nf4:equality}
\end{equation}
Hence also $m\ge2$.

Suppose that $\pi:\mathcal P\to\mathcal P/U$ is a projection.
For $B\in\mathcal S_-$, equation (\ref{k4:nf4:equality}) gives
\[
 \pi B_{\mathcal P}x_0\in\CC\,\pi\Lambda x_0
\]
first for generic $x_0$ and then for all $x_0$.
The rank of $\pi\Lambda$ is $\dim\mathcal P-m\ge m\ge2$.
Applying Lemma~\ref{k4:h4:rankone-family} to the two pointwise proportional maps gives
\[
 \pi B_{\mathcal P}=c(B)\pi\Lambda
\]
with a constant scalar $c(B)$.
This scalar depends linearly on $B$, and $c(\mathsf A_0)=1$.

Define
\begin{equation}
 \mathcal R=\ker\beta\cap\ker c
     =\{B\in\mathcal S:\im B\subset U\}.
 \label{k4:nf4:R}
\end{equation}
The second equation follows directly from (\ref{k4:nf4:blocks}): the zero lower block stands for $\beta(B)=0$, and the image of the upper block lies in $U$ if and only if $c(B)=0$.
Thus, $\dim\mathcal R=2$.

The space $\mathcal R\cap\mathcal R^\dagger$ consists precisely of the matrices in $\mathcal S$ supported on $U$. Their ranges lie in $U$ and they annihilate $U^\perp$.
It is closed under $\dagger$.
Set
\[
 \delta_0=\dim_\CC(\mathcal R\cap\mathcal R^\dagger)
                    \in\{0,1,2\},\qquad
 \mathcal R_0=\mathcal R\cap\ker\alpha.
\]
Since $U\subset\mathcal P$, we have $\mathcal R\cap\mathcal R^\dagger\subset\mathcal R_0$.
If $\alpha|_{\mathcal R}\ne0$, then $\dim\mathcal R_0=1$.
If $\alpha|_{\mathcal R}=0$, then $\mathcal R,\mathcal R^\dagger\subset\mathcal S_-$, whence $\delta_0\ge1$.

{\it Case $\delta_0=0$: Type I.}
Now $\alpha|_{\mathcal R}\ne0$ and $\mathcal S=\mathcal R\oplus\mathcal R^\dagger$.
Hermitian symmetry of $\mathsf A_0$ and uniqueness of the decomposition give
\[
 \mathsf A_0=X+X^\dagger,\qquad X\in\mathcal R.
\]
The matrix $X^\dagger$ annihilates $\mathcal K$ because $\im X\subset U\perp\mathcal K$.
Since $\mathsf A_0\mathcal K=0$, then $X\mathcal K=0$, that is $X\in\mathcal R_0$.
Consequently,
\[
 \dim\mathcal P=\rank\mathsf A_0\le2\rank X\le2m.
\]
Together with (\ref{k4:nf4:isotropic}), this gives $\dim\mathcal P=2m$ and $n=3m$.

In orthogonal coordinates $\mathcal P=U\oplus U^\perp_{\mathcal P}$, with the added block $\mathcal K$, we have
\[
 X=\left(\begin{array}{ccc}A&B&0\\0&0&0\\0&0&0\end{array}\right).
\]
Nondegeneracy of $X+X^\dagger$ on $\mathcal P$ forces $B$ to be invertible. Otherwise a nonzero vector in the second block belonging to $\ker B$ would lie in the kernel of $X+X^\dagger$.
Choose $W\in\mathcal R$ with $\alpha(W)\ne0$.
After normalization
\[
 W=\left(\begin{array}{ccc}F&G&C\\0&0&0\\0&0&0\end{array}\right),
\]
where $C:\mathcal K\to U$ is invertible.
The change of variables
\[
 x'=x,\qquad y'=Ax+By,\qquad s'=Fx+Gy+Cs
\]
is invertible and takes $z^\dagger Xz,z^\dagger Wz$ to $x'^\dagger y',x'^\dagger s'$.
Since $\mathcal S=\Span\{X,X^\dagger,W,W^\dagger\}$, type I is obtained. Taking the real and imaginary parts of these two forms amounts to a real change of basis in the normal space.

{\it Case $\delta_0=1$ and $\alpha|_{\mathcal R}\ne0$.}
The space $\mathcal R_0=\mathcal R\cap\mathcal R^\dagger$ is a line with the nonzero Hermitian generator $K_0$.
Choose $W\in\mathcal R$ with $\alpha(W)=1$.
The matrices $K_0,W,W^\dagger$ are independent, and $\mathsf A_0$ lies outside their span.
Indeed, restricting a putative relation to $\mathcal K$ first forces the coefficient of $W$ to vanish. The lower block then forces the coefficient of $W^\dagger$ to vanish.
Then $\mathsf A_0$ would be a multiple of $K_0$ and would have rank at most $m$, which is impossible.
So,
\[
 \mathcal S=\Span\{\mathsf A_0,K_0,W,W^\dagger\}.
\]

We put $\Lambda$ and $U$ simultaneously into a convenient form.
The space $\Lambda^{-1}U$ is isotropic for the form $\Lambda$.
Choose a basis $f_1,\ldots,f_m$ of this space and vectors $e_j$ with $e_i^\dagger\Lambda f_j=\delta_{ij}$.
If $e^\dagger\Lambda e=B_0$, replace $e$ with $e-\frac12 fB_0$.
Both systems $e,f$ are now isotropic, and the matrix of pairings between them is the identity. The restriction to the orthogonal complement with respect to $\Lambda$ is a nondegenerate Hermitian form $J$.
In coordinates $(x,y,\zeta)$ we obtain
\begin{equation}
 \Lambda_{\rm new}=
 \left(\begin{array}{ccc}0&I&0\\I&0&0\\0&0&J\end{array}\right).
 \label{k4:nf4:witt}
\end{equation}

Here it is essential that the matrices of forms are transformed by congruence.
If the original coordinate vector is the product of $T$ and the new coordinate vector, then $\Lambda_{\rm new}=T^\dagger\Lambda T$ and $U_{\rm new}=T^\dagger U$.
Since $U=\Lambda(\Lambda^{-1}U)$, space $U_{\rm new}$ is the first coordinate block in \ref{k4:nf4:witt}.
Thus we can write $K_0$ as $x^\dagger Kx$, where $K=K^\dagger\ne0$.

Denote the coordinates of $\mathcal K$ by $s$.
The restriction $W:\mathcal K\to U$ is invertible.
First normalize this block. Then use the change of variables
\[
 s'=s+F_xx+F_yy+F_\zeta\zeta
\]
to transform $z^\dagger Wz$ into $x^\dagger s'$.
The forms $\mathsf A_0,K_0$ are independent of $s$ and remain unchanged.
Type II is obtained, including an arbitrary additional block $J$.

{\it Case $\delta_0=1$ and $\alpha|_{\mathcal R}=0$.}
Here $\mathcal S_-=\mathcal R+\mathcal R^\dagger$.
Choose a Hermitian matrix $K_0\in\mathcal R\cap\mathcal R^\dagger$ and a matrix $X\in\mathcal R$ outside this line.
The Hermitian matrix $\mathsf A_0$ can be written as
\[
 \mathsf A_0=aK_0+bX+\bar bX^\dagger,\qquad
 a\in\RR,\quad b\ne0.
\]
By replacing $X$ with $bX+(a/2)K_0$, we obtain $\mathsf A_0=X+X^\dagger$.
As in the case $\delta_0=0$, this gives $\dim\mathcal P=2m$.
By linear substitution we bring $z^\dagger Xz$ to $x^\dagger y$; the form $K_0$ remains $x^\dagger Kx$.
Thus, $\mathcal S_-$ is generated by $x^\dagger y,y^\dagger x,x^\dagger Kx$.

Choose a Hermitian matrix $\mathsf A_1\notin\mathcal S_-$.
Normalize $s$ to put the off-diagonal block in the form $2\Re(x^\dagger s)$.
The remaining part is a Hermitian form on $(x,y)$.
Its block $y\times y$ is zero.
For proof, consider $\mathsf A_0+\rho\mathsf A_1$, $\rho\ne0$.
The block $(x,s)$ is invertible of rank $2m$, and the $x\times x$ block of its inverse vanishes.
The Schur complement with respect to $(x,s)$ is therefore $\rho B_{yy}$.
Since $\mathsf A_0$ has maximal rank $2m$, we must have $B_{yy}=0$.

Eliminate the remaining terms $x^\dagger B_{xx}x+2\Re(x^\dagger B_{xy}y)$ by the substitution
\[
 s\longmapsto s+\frac12B_{xx}x+B_{xy}y.
\]
The forms of $\mathcal S_-$ do not change.
We thus obtain the full complex cross block $x^\dagger y$, the real cross block $x^\dagger s$ and $x^\dagger Kx$.
The permutation $y,s$ gives type II without additional variables.

{\it Case $\delta_0=2$: Type III.}
Now $\mathcal R=\mathcal R^\dagger$ and $\alpha|_{\mathcal R}=0$.
Two independent Hermitian operators supported on $U$ span $\mathcal R$.
As in (\ref{k4:nf4:witt}), transform $\mathsf A_0$ into
\[
 2\Re(x^\dagger y)+\zeta^\dagger J\zeta,
\]
and $\mathcal R$ into the forms $x^\dagger K_1x,x^\dagger K_2x$.
The space $\mathcal S_-$ is closed under $\dagger$.
Choose a Hermitian matrix $\mathsf A_1\notin\mathcal S_-$ and normalize its $x\times s$ block to $I$.
By shifting $s$, all other terms containing $x$ are removed.
Consequently,
\[
 \mathsf A_1:\quad
 2\Re(x^\dagger s)+y^\dagger B y+
       2\Re(\zeta^\dagger My)+\zeta^\dagger A\zeta,
 \qquad B=B^\dagger,\quad A=A^\dagger.
\]

For $\rho\ne0$ eliminate the invertible block $(x,s)$ in $\mathsf A_0+\rho\mathsf A_1$.
The $x\times x$ block of its inverse vanishes, so the Schur complement on $(y,\zeta)$ is
\[
 \left(\begin{array}{cc}
 \rho B&\rho M^\dagger\\
 \rho M&J+\rho A
 \end{array}\right).
\]
For small $\rho$, the matrix $J+\rho A$ is invertible.
Maximality of the rank of $2m+h$ gives
\[
 \rho B-\rho^2M^\dagger(J+\rho A)^{-1}M=0.
\]
Comparison of the coefficient of $\rho$ and division of the remainder by $\rho^2$ give
\begin{equation}
 B=0,\qquad M^\dagger(J+\rho A)^{-1}M\equiv0.
 \label{k4:nf4:schur-c}
\end{equation}

It remains to use $e(H)=5$.
The vectors $K_1x,K_2x$ are linearly independent for generic $x$.
Otherwise the lemma on pointwise dependent maps would imply that $K_1,K_2$ are proportional or have a common one-dimensional image.
In the latter case Hermitian symmetry again implies proportionality, since both matrices are real multiples of the same operator $vv^\dagger$.
Write
\[
 U_x=\Span\{K_1x,K_2x\},\qquad\dim U_x=2.
\]

For generic $z=(x,y,s,\zeta)$, space $\mathcal I_z^0$ in $(x,y,\zeta)$ coordinates is equal to
\[
 \Span\{(y,x,J\zeta),\ (K_1x,0,0),\ (K_2x,0,0)\}.
\]
If $\xi\in E_z$, condition $\mathsf A_0\xi\in\mathcal I_z^0$ forces its projection onto $(x,y,\zeta)$ to have the form
\[
 (c x,\ c y+\delta,\ c\zeta),\qquad \delta\in U_x.
\]
Subtract $cz$, which itself belongs to $E_z$.
This leaves $\xi_0=(0,\delta,s_0,0)$, with
\[
 \mathsf A_1\xi_0=(s_0,0,0,M\delta)
\]
in the order $(x,y,s,\zeta)$.
This vector has a zero block $s$, so it must lie in $\mathcal I_z^0$.
Its $y$ block forces the coefficient of $\mathsf A_0z$ to vanish.
We obtain $M\delta=0$ and $s_0\in U_x$.
Conversely, these conditions suffice for all four forms.
So,
\begin{equation}
 E_z=\{cz+(0,\delta,s_0,0):
             \delta\in U_x\cap\ker M,\ s_0\in U_x\}.
 \label{k4:nf4:Ez-c}
\end{equation}
Consequently,
\[
 e(H)=3+\dim(U_x\cap\ker M).
\]
The equality $e(H)=5$ is equivalent to $MK_1=MK_2=0$.
Together with (\ref{k4:nf4:schur-c}), this gives all Type III conditions.

{\it Verification of the converse and geometric interpretation of the conditions.}
In all three types the cross blocks and nondegeneracy of $J$ ensure that the common kernel is trivial.
The independence of the original forms is also immediate.

In type I, at a generic point $U_x^A=\Span\{y,s\}$ is two-dimensional and
\[
 E_z=\{(cx,\delta_1,\delta_2):
                 \delta_1,\delta_2\in U_x^A\}.
\]
Hence $e(H)=5$ and the generic rank is four.
In type II, at a generic point $U_x^B=\Span\{Kx,s\}$ is two-dimensional and
\[
 E_z=\{(cx,cy+\delta_1,\delta_2,c\zeta):
                   \delta_1,\delta_2\in U_x^B\}.
\]
Again $e(H)=5$ and $\varrho=4$.
In type III, the formula (\ref{k4:nf4:Ez-c}) for $MK_i=0$ gives $e(H)=5$, and the independence of $\mathsf A_0z,\mathsf A_1z,K_1x,K_2x$ gives $\varrho=4$.

For completeness, we verify that in type III condition (\ref{k4:nf4:constraints}) ensures that $\mathsf A_0$ has maximal rank in the entire pencil.
In the matrix $a\mathsf A_0+b\mathsf A_1+cF_2+dF_3$, for generic $a,b$, elimination of the block $(x,s)$ leaves
\[
 \left(\begin{array}{cc}
 0&bM^\dagger\\bM&aJ+bA
 \end{array}\right).
\]
Its rank is equal to $h$ by (\ref{k4:nf4:constraints}) with $\rho=b/a$.
Thus the maximum rank in the pencil is $2m+h$.
All larger minors vanish on an open set of coefficients and hence vanish identically. The rank therefore cannot increase under specialization.
This completes the proof of Theorem~\ref{k4:nf4:normalforms}.

\paragraph{Checking that the normal forms exhaust all cases.}
The dimension $\dim(\mathcal R\cap\mathcal R^\dagger)$ and the restriction $\alpha|_{\mathcal R}$ give exactly four cases. In the tables of this appendix A, B and C denote types I, II and III, respectively.
\begin{center}
\begin{tabular}{|c|c|c|}\hline
$\dim(\mathcal R\cap\mathcal R^\dagger)$&$\alpha|_{\mathcal R}$&Normal form\\\hline
0&$\ne0$&A\\
1&$\ne0$&B\\
1&$=0$&B ($h=0$)\\
2&$=0$&C\\\hline
\end{tabular}
\end{center}
Indeed, when $\alpha|_{\mathcal R}=0$, the two planes $\mathcal R,\mathcal R^\dagger$ lie in the three-dimensional space $\mathcal S_-$ and hence have nonzero intersection. When $\alpha|_{\mathcal R}\ne0$, the intersection lies in the one-dimensional space $\mathcal R\cap\ker\alpha$. This eliminates the two missing combinations. We analyzed each remaining case above by congruence. Verification of the converse requires no nondegeneracy assumption on $K$ or $K_j$. Thus the normal forms exhaust the geometric branch $e(H)=5$. They do not classify all quadrics with $k=4$.

The conditions for type III have a simple interpretation.
By $MK_i=0$, a nonzero $M$ is possible only if $K_1,K_2$ have a nontrivial common kernel.
By $M^\dagger J^{-1}M=0$, if $J$ is definite then $M$ vanishes.
The condition involving a rational function admits a finite test.
If
\[
 T=J^{-1}A,\qquad N=J^{-1}M,
\]
then it is equivalent to
\[
 N^\dagger JT^jN=0,\qquad 0\le j<h.
\]
The characteristic polynomial of $T$ expresses the subsequent powers in terms of the first $h$.
Since $T^\dagger J=JT$, this also means that $\Span\{T^j\im N:j\ge0\}$ is totally isotropic with respect to $J$.

{\it Type I: Two complex cross-blocks.}
Consider the family (\ref{k4:nf4:type-a}), where $m\ge2$.
We first determine all fields of positive weight and then integrate a general mixed quadratic field.
In complex normal coordinates $w=(u,v,a,t)$ set
\begin{equation}
 H(z,\chi)=(\xi^\top y,\eta^\top x,\xi^\top s,\theta^\top x),
 \quad z=(x,y,s),\quad\chi=(\xi,\eta,\theta).
 \label{k4:typea:H}
\end{equation}
The real structure interchanges the entries of each of the pairs $u,v$ and $a,t$.
Thus the four components (\ref{k4:typea:H}) are complex linear combinations of the original Hermitian forms. We no longer assume that each component is Hermitian.

For generic $\chi$ the rows of $B_\chi$ are independent. Rows two and four are independent in the block $x$, while the blocks $y,s$ isolate rows one and three.
Hence the generic rank is $\varrho=4$ and the length is at most two.

{\it Full odd space}

\begin{proposition}
\label{k4:typea:odd}
All admissible odd linear parameters have the form
\begin{equation}
 A(w)=(v r+t q,\ u p,\ a p),\qquad p,q,r\in\CC^m.
 \label{k4:typea:A}
\end{equation}
In particular, $\dim_\CC\mathcal A_1=3m$.
\end{proposition}

\begin{proof}
The first odd equation is equivalent to the existence of $\widetilde\chi(\chi)$ satisfying $B_\chi A B_\chi=B_{\widetilde\chi}$. We then absorb the factor $-2i$ into the conjugate quadratic coefficient of the field.
In our basis
\[
 B_\chi=
 \left(\begin{array}{ccc}
 0&\xi^\top&0\\
 \eta^\top&0&0\\
 0&0&\xi^\top\\
 \theta^\top&0&0
 \end{array}\right).
\]
Define $D=B_\chi A$ and index its rows and columns in the order of $u,v,a,t$.
The first row of equation $DB_\chi=B_{\widetilde\chi}$ gives
\[
 D_{uv}\eta^\top+D_{ut}\theta^\top=0,\qquad
 D_{ua}=0,\qquad\widetilde\xi=D_{uu}\xi.
\]
For generic $\chi$ the vectors $\eta,\theta$ are independent, so $D_{uv}=D_{ut}=0$.
The third row gives
\[
 D_{av}=D_{at}=D_{au}=0,\qquad D_{aa}=D_{uu}.
\]
The second and fourth rows give $D_{vu}=D_{va}=D_{tu}=D_{ta}=0$.
Thus,
\[
 D=\left(\begin{array}{cccc}
 d&0&0&0\\0&E&0&F\\0&0&d&0\\0&G&0&R
 \end{array}\right).
\]
The second and fourth rows show that the output block $x$ in $A(w)$ depends only on $v,t$.
The first row forces the output block $y$ to depend only on $u$ and the third forces the block $s$ to depend only on $a$. The coefficients in these two blocks coincide.
This proves (\ref{k4:typea:A}).

Conversely, for this matrix we have
\[
 d=\xi^\top p,\quad E=\eta^\top r,\quad F=\eta^\top q,\quad
 G=\theta^\top r,\quad R=\theta^\top q.
\]
We may therefore take
\[
 \widetilde\chi=(d\xi,\ E\eta+F\theta,\ G\eta+R\theta).
\]
$\eta_A=-2i\widetilde\chi$ then satisfies the first odd equation. There are no further conditions on the parameters in (\ref{k4:typea:A}).
\end{proof}

{\it Full even component.}

\begin{proposition}
\label{k4:typea:even}
All real even fields are given by two complex scalars $\kappa_1,\kappa_2$:
\begin{equation}
 \begin{array}{rcl}
 C_xz&=&(\bar\kappa_1v+\bar\kappa_2t)x,\\
 C_yz&=&u(\kappa_1y+\kappa_2s),\\
 C_sz&=&a(\kappa_1y+\kappa_2s),
 \end{array}
 \label{k4:typea:C}
\end{equation}
\begin{equation}
 \begin{array}{ll}
 b_u=u(\kappa_1u+\kappa_2a),&
 b_a=a(\kappa_1u+\kappa_2a),\\
 b_v=v(\bar\kappa_1v+\bar\kappa_2t),&
 b_t=t(\bar\kappa_1v+\bar\kappa_2t).
 \end{array}
 \label{k4:typea:b}
\end{equation}
The real dimension of this layer is four.
\end{proposition}

\begin{proof}
The column property and Proposition~\ref{k4:typea:odd} give fixed linear maps $P,Q,R$ such that
\[
 C_xz=vRz+tQz,\qquad C_yz=uPz,\qquad C_sz=aPz.
\]
We use block notation such as $Q=(Q_x,Q_y,Q_s)$.

In component $u$ of the first even equation, the coefficient for $a$ is equal to
\[
 \chi^\top Q^\dagger y.
\]
It must lie in the span of the four forms (\ref{k4:typea:H}).
Comparison of blocks gives $Q_y=Q_s=0$, $Q_x=q_0I$.
The coefficient of $u$ is equal to
\[
 \xi^\top Pz+\chi^\top R^\dagger y.
\]
Since the original forms have no $\xi\times x,\eta\times y,\theta\times y$ blocks, we must have $P_x=R_y=R_s=0$.
The remaining blocks give
\[
 P_y+R_x^\dagger=\lambda I,\qquad P_s=\kappa_2I.
\]
In component $a$, the coefficient of $u$ is equal to $\chi^\top R^\dagger s=\xi^\top R_x^\dagger s$, so $R_x=r_0I$.
Hence $P_y=\kappa_1I$.

Now the first even equation in component $u$ takes the form
\[
 db_u=((\kappa_1+\bar r_0)u+\bar q_0a)\,du
                                             +\kappa_2u\,da.
\]
Integrability requires $\bar q_0=\kappa_2$.
In component $a$ we have
\[
 db_a=\kappa_1a\,du+
          ((\kappa_2+\bar q_0)a+\bar r_0u)\,da.
\]
Integrability requires $\kappa_1=\bar r_0$.
This proves (\ref{k4:typea:C}), and integration gives (\ref{k4:typea:b}). The remaining two components are the conjugates of these equations.

For sufficiency, we define $h=H(z,\chi)$.
Direct calculation gives
\[
 H(C(h)z,\chi)=
 \left(\begin{array}{c}
 h_u(\kappa_1h_u+\kappa_2h_a)\\
 h_v(\bar\kappa_1h_v+\bar\kappa_2h_t)\\
 h_a(\kappa_1h_u+\kappa_2h_a)\\
 h_t(\bar\kappa_1h_v+\bar\kappa_2h_t)
 \end{array}\right)=b(h).
\]
Together with the first even equation and the homogeneity of $b$, this gives the second equation. This completes the determination of the even component.
\end{proof}

{\it Arbitrary mixed flow.}

\begin{theorem}
\label{k4:typea:degree}
For every quadric of type I with $m\ge2$ we have
\[
 d(G_2)=d(G_{+})=3.
\]
\end{theorem}

\begin{proof}
Conjugate (\ref{k4:typea:A}), taking account of the permutation of the normal coordinates, and absorb the factor $2i$ into the parameters. Denote the parameters of the purely quadratic half of the odd field by $\alpha,\beta,\gamma\in\CC^m$.
It has the form
\[
 \begin{array}{rcl}
 T_x&=&(\alpha^\top x)x,\\
 T_y&=&(\beta^\top y)y+(\gamma^\top y)s,\\
 T_s&=&(\beta^\top s)y+(\gamma^\top s)s,
 \end{array}
\]
\[
 \begin{array}{ll}
 T_u=u\beta^\top y+a\gamma^\top y,&T_v=v\alpha^\top x,\\
 T_a=u\beta^\top s+a\gamma^\top s,&T_t=t\alpha^\top x.
 \end{array}
\]
The normal part is equal to $2iH(z,A^\#w)$; substituting the tangent part in $H$ gives the first odd identity. Thus, these formulas cover all of $T$.

After complexifying the even parameters, denote the independent parameters replacing $\bar\kappa_1,\bar\kappa_2$ by $\widehat\kappa_1,\widehat\kappa_2$.
Introduce
\[
 V=\left(\begin{array}{c}x\\v\\t\end{array}\right)
       \in\CC^{m+2},\qquad
 R=\left(\begin{array}{cc}y^\top&u\\s^\top&a\end{array}\right)
       \in\CC^{2\times(m+1)},
\]
\[
 D=\left(\begin{array}{cc}
 \beta&\gamma\\ \kappa_1&\kappa_2
 \end{array}\right),\qquad
 \ell(V)=\alpha^\top x+\widehat\kappa_1v+\widehat\kappa_2t.
\]
The size of $D$ is $(m+1)\times2$.
The direct sum of the formulas found for $T$ and $Y$ is
\begin{equation}
 \dot V=\ell(V)V,\qquad \dot R=RDR.
 \label{k4:typea:ODE}
\end{equation}
All $\ell,D$ coefficients are independent: their number is equal to $(m+2)+2(m+1)=3m+4$.
Thus (\ref{k4:typea:ODE}) describes an arbitrary mixed field.

At the initial point set $\lambda=\ell(V)$ and $B=RD$.
Then $\dot\lambda=\lambda^2$, $\dot B=B^2$, and
\begin{equation}
 V_\varepsilon=\frac{V}{1-\varepsilon\lambda},\qquad
 R_\varepsilon=(I_2-\varepsilon B)^{-1}R.
 \label{k4:typea:flow}
\end{equation}
The common denominator
\[
 (1-\varepsilon\lambda)\det(I_2-\varepsilon B)
\]
has degree at most three.
Over this denominator the first part has a numerator of degree at most $1+2=3$.
The numerator of the second part has degree at most $1+1+1=3$, since the adjugate of a two-by-two matrix with linear entries also has linear entries.
Therefore, each mixed flow has degree at most three.
The general factorization that reduces elements of the positive group to mixed flows preserves the degree, so the bound holds throughout $G_{+}$.

Equality is already achieved by a real even field: take $\kappa_1=1$, $\kappa_2=0$, $T=0$.
For
\[
 P_0=1-\varepsilon u,\qquad Q_0=1-\varepsilon v
\]
the flow formulas include
\[
 u_\varepsilon=u/P_0,\qquad
 v_\varepsilon=v/Q_0,\qquad
 s_\varepsilon=s+\varepsilon ay/P_0.
\]
The common denominator $P_0Q_0$ is reduced. The first coordinate requires the factor $P_0$ and the second requires $Q_0$.
Over the common denominator the numerator of $s$ is
\[
 (P_0s+\varepsilon ay)Q_0,
\]
and for $\varepsilon\ne0$ its cubic part $\varepsilon^2(uvs-avy)$ is nonzero.
Thus, the degree of this real even element is equal to three.
\end{proof}

{\it Type II. The full mixed flow.}

Consider (\ref{k4:nf4:type-b}), where $K=K^\dagger\ne0$ can be degenerate and $J=J^\dagger$ is nondegenerate.
The block $\zeta\in\CC^h$ may be missing.
In the complex normal basis $w=(u,a,v,t)$ write
\begin{equation}
 \begin{array}{rcl}
 H(z,\chi)&=&
 (\xi^\top Kx,\
  \xi^\top y+\eta^\top x+\theta^\top J\zeta,\
  \xi^\top s,\ \xi_s^\top x),\\
 z&=&(x,y,s,\zeta),\qquad
 \chi=(\xi,\eta,\xi_s,\theta).
 \end{array}
 \label{k4:typeb:H}
\end{equation}
Real conjugation fixes $u,a$ and interchanges $v,t$.
All conjugations below incorporate this permutation.

For generic $\chi$ the rows of $B_\chi$ are independent.
The block $y$ isolates row $a$ and the block $s$ isolates row $v$. Rows $u,t$ are independent in block $x$, since the vectors $\xi^\top K,\xi_s^\top$ are independent for generic $\xi,\xi_s$ by $K\ne0$ and $m\ge2$.
Therefore, $\varrho=4$ and the length of the grading does not exceed two.

{\it All odd linear parameters.}
\begin{proposition}
\label{k4:typeb:odd}
All admissible parameters of $A:W\to V$ have the form
\begin{equation}
 \begin{array}{rcl}
 A(w)&=&(ue+tf,\ aKe+up+tq,\ vKe,\ u\upsilon_0+t\upsilon_1),\\
 &&e,p,q\in\CC^m,\quad f\in\ker K,\quad
                         \upsilon_0,\upsilon_1\in\CC^h.
 \end{array}
 \label{k4:typeb:A}
\end{equation}
Hence $\dim_\CC\mathcal A_1=3m+\dim\ker K+2h$.
\end{proposition}

\begin{proof}
As with Type I, $B_\chi A B_\chi=B_{\widetilde\chi}$ is required.
Here
\[
 B_\chi=
 \left(\begin{array}{cccc}
 \xi^\top K&0&0&0\\
 \eta^\top&\xi^\top&0&\theta^\top J\\
 0&0&\xi^\top&0\\
 \xi_s^\top&0&0&0
 \end{array}\right).
\]
Set $D=B_\chi A$ and index its rows and columns in the order $u,a,v,t$.
The blocks $y,s$ in the first row give $D_{ua}=D_{uv}=0$.
In the second row they give $\widetilde\xi=D_{aa}\xi$ and $D_{av}=0$.
Comparison with the first row gives
\[
 (D_{uu}-D_{aa})\xi^\top K+D_{ut}\xi_s^\top=0.
\]
Generic linear independence of $\xi^\top K,\xi_s^\top$ gives $D_{uu}=D_{aa}$ and $D_{ut}=0$.
The third row gives $D_{va}=D_{vu}=D_{vt}=0$ and $D_{vv}=D_{aa}$.
The fourth row gives $D_{ta}=D_{tv}=0$.
So,
\begin{equation}
 D=\left(\begin{array}{cccc}
 d&0&0&0\\E&d&0&F\\0&0&d&0\\G&0&0&R
 \end{array}\right).
 \label{k4:typeb:D}
\end{equation}

Let $X_j,Y_j,S_j,Z_j$ denote the columns of the four output blocks of $A$.
It follows from $D_{ta}=D_{tv}=0$ that $X_a=X_v=0$.
Let us define $X_u=e$, $X_t=f$.
Then $D_{ut}=0$ gives $Kf=0$ and $d=\xi^\top Ke$.
The third row gives $S_u=S_a=S_t=0$ and $S_v=Ke$.
In the second row, columns $a,v$ give
\[
 Y_a=Ke,\qquad Z_a=0,\qquad Y_v=Z_v=0.
\]
The remaining $Y_u,Y_t,Z_u,Z_t$ are arbitrary.
That is exactly (\ref{k4:typeb:A}).

Conversely, in (\ref{k4:typeb:D}) we have
\[
 \begin{array}{lll}
 d=\xi^\top Ke,&
 E=\eta^\top e+\xi^\top p+\theta^\top J\upsilon_0,&
 F=\eta^\top f+\xi^\top q+\theta^\top J\upsilon_1,\\
 G=\xi_s^\top e,&R=\xi_s^\top f.&
 \end{array}
\]
We may therefore take
\[
 \widetilde\chi=
 (d\xi,\ EK^\top\xi+d\eta+F\xi_s,\
                  GK^\top\xi+R\xi_s,\ d\theta).
\]
$\eta_A=-2i\widetilde\chi$ then satisfies the first odd equation.
The proof never requires inverting $K$.
\end{proof}

Conjugating (\ref{k4:typeb:A}), taking account of the interchange of $v,t$ and absorbing the factor $2i$ into the parameters, we obtain independent complex vectors
\[
 \alpha,\delta,q\in\CC^m,\quad
 \beta\in\ker K^\top,\quad
 \gamma_0,\gamma_1\in\CC^h.
\]
Write
\[
 \lambda_T=\alpha^\top Kx,\quad
 E_T=\alpha^\top y+\delta^\top x+\gamma_0^\top J\zeta,\quad
 F_T=\beta^\top y+q^\top x+\gamma_1^\top J\zeta.
\]
All purely quadratic odd halves have the form
\begin{equation}
 \begin{array}{ll}
 T_x=\lambda_Tx,&T_\zeta=\lambda_T\zeta,\\
 T_s=(\alpha^\top s)Kx+(\beta^\top s)s,&
 T_y=\lambda_Ty+E_TKx+F_Ts,
 \end{array}
 \label{k4:typeb:T-tangent}
\end{equation}
\begin{equation}
 \begin{array}{ll}
 T_u=\lambda_Tu,&T_t=\lambda_Tt,\\
 T_v=(\alpha^\top s)u+(\beta^\top s)v,&
 T_a=\lambda_Ta+E_Tu+F_Tv.
 \end{array}
 \label{k4:typeb:T-normal}
\end{equation}
The normal part is equal to $2iH(z,A^\#w)$.
$\beta^\top K=0$ eliminates the term $v\beta^\top Kx$ in $T_u$.
Substitution (\ref{k4:typeb:T-tangent}) in $H$ checks the first odd identity.
This describes all $T$, including the additional parameters that occur when $K$ is degenerate.

{\it Full even component.}

\begin{proposition}
\label{k4:typeb:even}
All real even fields are given by the five real parameters $c,\rho,\sigma\in\RR$, $\alpha_0\in\CC$:
\begin{equation}
 \begin{array}{rcl}
 C_xz&=&cux,\qquad C_\zeta z=cu\zeta,\qquad C_sz=cvKx,\\
 C_yz&=&(ca+\alpha_0t+\rho u)Kx+cuy+
                                  (\sigma t+\bar\alpha_0u)s,
 \end{array}
 \label{k4:typeb:C}
\end{equation}
\begin{equation}
 \begin{array}{ll}
 b_u=cu^2,&b_v=cuv,\qquad b_t=cut,\\
 b_a=2cua+\alpha_0ut+\bar\alpha_0uv+\rho u^2+\sigma vt.&
 \end{array}
 \label{k4:typeb:b}
\end{equation}
This component has dimension five regardless of the rank of $K$ and the signature of $J$.
\end{proposition}

\begin{proof}
The column property and Proposition~\ref{k4:typeb:odd} give fixed linear maps $E,F,R,Q,G,L$ such that
\begin{equation}
 \begin{array}{ll}
 C_xz=uEz+tFz,\quad KF=0,&
 C_yz=aKEz+uRz+tQz,\\
 C_sz=vKEz,&C_\zeta z=uGz+tLz.
 \end{array}
 \label{k4:typeb:columns}
\end{equation}

In component $u$ of the first even equation, the right side is proportional to $u$: the terms with $F$ vanish because of $KF=0$, $F^\dagger K=0$.
The independence of the original forms and the integrability of the $b'_u$ row show that $b_u=cu^2$, $c\in\RR$.

In component $t$, the coefficient for $u$ is $\xi_s^\top Ez$.
The only original form with row $\xi_s$ is $\xi_s^\top x$.
Hence $E=(eI,0,0,0)$.
The coefficient of $t$ is then equal to
\[
 \xi_s^\top Fz+\bar e\,\xi^\top Kx.
\]
Comparison of rows gives $F=(f_0I,0,0,0)$.
Together $KF=0$ and $K\ne0$ imply $f_0=0$.
We obtain
\[
 db_t=e u\,dt+\bar e\,t\,du.
\]
Integrability gives $e=\bar e=c$.
So,
\[
 C_x=cux,\quad C_s=cvKx,\quad b_t=cut,\quad b_v=cuv.
\]

This leaves $C_y=caKx+uRz+tQz$ and $C_\zeta=uGz+tLz$.
In component $a$, the coefficient for $a$ is $2cH_u$.
The most general possible normal coefficient is
\[
 b_a=2cua+\rho u^2+\alpha_0ut+\bar\alpha_0uv+
                   \sigma vt+\tau t^2+\bar\tau v^2,
 \qquad \rho,\sigma\in\RR.
\]
The coefficient of $t$ on the right side of the first equation is equal to
\[
 \xi^\top Qz+\theta^\top JLz.
\]
Since it contains no rows of type $\eta,\xi_s$, the forms $H_a,H_t$ cannot occur in its expansion in terms of the original forms.
Consequently, $\tau=0$ and
\[
 Q=(\alpha_0K,0,\sigma I,0),\qquad L=0.
\]
The normal part is already the same as (\ref{k4:typeb:b}).

A particular solution for the remaining blocks is
\[
 R_0=(\rho K,cI,\bar\alpha_0I,0),\qquad
 G_0=(0,0,0,cI).
\]
For the difference $R-R_0,G-G_0$, the coefficient of $u$ in the first equation shows that the form
\[
 \xi^\top(R-R_0)z+\theta^\top J(G-G_0)z
\]
is skew-Hermitian. Its nonzero rows can only be $x,\zeta$.
The block comparison fully describes the remainder:
\begin{equation}
 \begin{array}{rcl}
 \Delta C_y&=&u(L_xx+D\zeta),\\
 \Delta C_\zeta&=&u(-J^{-1}D^\dagger x+L_\zeta\zeta),\\
 L_x^\dagger&=&-L_x,\qquad
 JL_\zeta+L_\zeta^\dagger J=0.
 \end{array}
 \label{k4:typeb:residual}
\end{equation}
Indeed, the column blocks of $y,s$ should be zero, since the conjugate form lacks rows of $y,s$.
The diagonal blocks $x,\zeta$ must be skew-Hermitian, and each off-diagonal block must be the negative adjoint of the other.
This gives (\ref{k4:typeb:residual}).

The second even equation forces the entire remainder to vanish.
Define $h=H(z,\chi)$ and
\[
 \mathcal F=
 \xi^\top L_xx+\xi^\top D\zeta-\theta^\top D^\dagger x
                                      +\theta^\top JL_\zeta\zeta.
\]
Then $H_a(\Delta C(w)z,\chi)=u\mathcal F$ and the conjugate part is equal to $-u\mathcal F$ in the first equation.
The second equation at $w=h$ gives
\[
 2h_u\mathcal F=0.
\]
The polynomial $h_u=\xi^\top Kx$ is nonzero.
Hence $\mathcal F=0$ and the comparison of independent blocks gives $L_x=D=L_\zeta=0$.
The conclusion is unchanged if $J$ is indefinite.

It remains to prove sufficiency.
For (\ref{k4:typeb:C}) direct calculation gives
\[
 H(C(w)z,\chi)=
 \left(\begin{array}{c}
 cuh_u\\
 cuh_a+(ca+\alpha_0t+\rho u)h_u+
                         (\sigma t+\bar\alpha_0u)h_v\\
 cvh_u\\
 cuh_t
 \end{array}\right).
\]
The sum with the conjugate part is equal to $b'(w)h$.
For $w=h$, the same formula is equal to $b(h)$.
Therefore, both even equations hold.
The independence of the five parameters is seen in \ref{k4:typeb:b}.
\end{proof}

{\it Explicit formula for the general mixed flow.}

\begin{theorem}
\label{k4:typeb:degree}
For every quadric of type II with $m\ge2$ we have
\[
 d(G_2)=d(G_{+})=3.
\]
\end{theorem}

\begin{proof}
Consider an arbitrary complex field $T+Y$.
After complexifying (\ref{k4:typeb:C}), denote the independent parameter replacing $\bar\alpha_0$ by $\widetilde\alpha_0$.
The scalar parameters $c,\rho,\sigma$ may also be complex.

Regroup the coordinates:
\[
 V=(x,\zeta,u,t),\quad
 X=(Kx,u),\quad Z_s=(s,v),\quad Y=(y,a).
\]
Here $X$ depends linearly on $V$, and the blocks $V,Z_s,Y$ together contain each coordinate exactly once.
Define linear scalar functions
\begin{equation}
 \begin{array}{ll}
 \lambda=\alpha^\top Kx+cu,&\mu=\beta^\top s,\\
 \omega=\alpha^\top s+cv,&
 e_0=\delta^\top x+\gamma_0^\top J\zeta+\alpha_0t+\rho u,\\
 f_0=q^\top x+\gamma_1^\top J\zeta+
                         \sigma t+\widetilde\alpha_0u,&
 E=\alpha^\top y+ca+e_0,\qquad F=\beta^\top y+f_0.
 \end{array}
 \label{k4:typeb:scalars}
\end{equation}
The sum of formulas (\ref{k4:typeb:T-tangent}), (\ref{k4:typeb:T-normal}), (\ref{k4:typeb:C}), (\ref{k4:typeb:b}) is now equal to
\begin{equation}
 \dot V=\lambda V,\qquad
 \dot Z_s=\mu Z_s+\omega X,\qquad
 \dot Y=\lambda Y+EX+FZ_s.
 \label{k4:typeb:ODE}
\end{equation}
In particular, $\dot X=\lambda X$.

Define $\ell_c=(\alpha^\top,c)$, $\ell_d=(\beta^\top,0)$ on $\CC^{m+1}$.
Then
\[
 \ell_cX=\lambda,\quad\ell_dX=0,\quad
 \ell_cZ_s=\omega,\quad\ell_dZ_s=\mu.
\]
The second equation follows from $\beta^\top K=0$.
$e_0,f_0$ functions are linear in $V$, so
\begin{equation}
 \begin{array}{lll}
 \dot\lambda=\lambda^2,&\dot\mu=\mu^2,&
 \dot\omega=(\lambda+\mu)\omega,\\
 \dot F=(\lambda+\mu)F,&
 \dot E=2\lambda E+\omega F.&
 \end{array}
 \label{k4:typeb:scalarODE}
\end{equation}
For example,
\[
 \dot F=\ell_d(\lambda Y+EX+FZ_s)+\lambda f_0
       =\lambda(F-f_0)+\mu F+\lambda f_0.
\]
For $E$, the same calculation with $\ell_c$ gives the last equality.

All values in the right-hand sides of the following formulas are calculated at the starting point. For
\[
 P_0=1-\varepsilon\lambda,\qquad
 Q_0=1-\varepsilon\mu
\]
the full flow is
\begin{equation}
 V_\varepsilon=V/P_0,\qquad
 (Z_s)_\varepsilon=
       \frac{P_0Z_s+\varepsilon\omega X}{P_0Q_0},
 \label{k4:typeb:flow1}
\end{equation}
\begin{equation}
 Y_\varepsilon=
 \frac{P_0Q_0Y+\varepsilon Q_0EX+
          \varepsilon P_0FZ_s+\varepsilon^2\omega FX}
      {P_0^2Q_0}.
 \label{k4:typeb:flow2}
\end{equation}
To verify the formulas, we first deduce from (\ref{k4:typeb:scalarODE}) that
\[
 \omega_\varepsilon=\frac{\omega}{P_0Q_0},\qquad
 F_\varepsilon=\frac F{P_0Q_0},\qquad
 E_\varepsilon=\frac{Q_0E+\varepsilon\omega F}{P_0^2Q_0}.
\]
The equation for $Z_s$ is integrated after multiplying by $Q_0$.
For $Y$, multiply the equation by $P_0$ and use
\[
 \left(\frac{\varepsilon}{P_0}\right)'=\frac1{P_0^2},
 \qquad
 \left(\frac{\varepsilon}{Q_0}\right)'=\frac1{Q_0^2},
 \qquad
 \left(\frac{\varepsilon^2}{P_0Q_0}\right)'
   =\frac{\varepsilon(P_0+Q_0)}{P_0^2Q_0^2}.
\]
This gives (\ref{k4:typeb:flow1}), (\ref{k4:typeb:flow2}) with the required initial values.

All the quantities $\lambda,\mu,\omega,E,F,X,Z_s,Y$ depend linearly on the initial point. Hence the common denominator $P_0^2Q_0$ has degree at most three, as do all the numerators when written over this denominator.
The derivation holds for arbitrary complex parameters $T,Y$. Passing from an element of $G_{+}$ to a mixed flow by an invertible linear factor preserves the degree. The bound therefore applies to the whole group.

For the lower estimate, take the real even field $c=1$, $\rho=\sigma=\alpha_0=0$, $T=0$.
Then $P_0=1-\varepsilon u$, $Q_0=1$, and the formulas contain
\[
 a_\varepsilon=\frac a{P_0^2},\qquad
 s_\varepsilon=s+\frac{\varepsilon vKx}{P_0}.
\]
The common denominator $P_0^2$ is reduced since the numerator $a$ is not divisible by $P_0$.
Over the common denominator the numerator of $s$ is
\[
 P_0^2s+\varepsilon vKxP_0.
\]
Its homogeneous component of degree three is $\varepsilon^2u(us-vKx)$, which is nonzero.
Thus this real even transformation has degree three, proving both equalities.
\end{proof}

{\it Type III: The exact degree of the positive group.}
Consider the normal form of type III from Theorem~\ref{k4:nf4:normalforms}.
We order the tangential coordinates as $z=(x,y,s,\zeta)$, where $x,y,s\in\CC^m$ and $m\ge2$, and denote the normal coordinates by $(w_0,w_1,p_1,p_2)$. The forms are
\begin{equation}\label{k4:typec:forms}
\begin{array}{l}
H_0=2\Re(x^\dagger y)+\zeta^\dagger J\zeta,\\
H_1=2\Re(x^\dagger s)
       +2\Re(\zeta^\dagger My)+\zeta^\dagger A\zeta,\\
H_2=x^\dagger K_1x,\qquad H_3=x^\dagger K_2x.
\end{array}
\end{equation}
The matrices $K_1,K_2$ are linearly independent and Hermitian, $J$ is invertible and Hermitian, and $A$ is Hermitian. In particular, $MK_1=MK_2=0$ holds; the rest of the normal form conditions are indicated in (\ref{k4:nf4:constraints}).

Let $G_2=\exp(g_2)$ denote the subgroup of flows of even fields of weight two. These flows form a subgroup since $[g_2,g_2]\subset g_4=0$.

\begin{theorem}\label{k4:typec:degree}
For each quadric of type III we have
\[
d(G_{+})=d(G_2)=2.
\]
The even component has real dimension eight and is parametrized by two arbitrary Hermitian matrices of order two.
The assertion also holds for $M\ne0$ and for an indefinite matrix $J$.
\end{theorem}

We will first prove the completeness of the description of the odd and even layers, and then integrate an arbitrary mixed quadratic field.
The generic rank of this normal form is $\varrho=4$.
Thus the odd parameters are linear in the normal variables, all components of weight greater than two vanish, and every element $G_{+}$ factors as a linear shear on the left and the flow of a quadratic field $T+Y$ on the right. We allow arbitrary complex parameters. This covers all fields arising from the Baker--Campbell--Hausdorff correction for a real group element.

{\it Full odd component.}
For a linear odd parameter $a(w)$ let $\alpha(w)$ denote the result of conjugating its coefficients, and write
\[
\alpha(w)=w_0\alpha_0+w_1\alpha_1+p_1\alpha_2+p_2\alpha_3.
\]
The purely quadratic half of the odd field has the tangential component $\Gamma(z)$ and the normal components $2i\alpha(w)^\top H_jz$.
The first odd system is equivalent to matrix identities
\begin{equation}\label{k4:typec:odd-identity}
H_j\Gamma(z)=2i\sum_{l=0}^3
       H_lz\,\bigl(\alpha_l^\top H_jz\bigr),
\qquad j=0,1,2,3.
\end{equation}
Here $H_j$ also denote the matrices of the forms.

\begin{lemma}\label{k4:typec:odd}
The columns describing all odd parameters are
\begin{equation}\label{k4:typec:odd-columns}
\begin{array}{l}
\alpha_0=(0,\nu,0,0)^\top,\qquad
\alpha_1=(0,0,\nu,0)^\top,\\
\alpha_{j+1}=(a_j,q_j,c_j,u_j)^\top,
\qquad j=1,2,
\end{array}
\end{equation}
where $a_j,q_j,c_j,\nu\in\CC^m$, $u_j$ has the same dimension as $\zeta$, and the only constraints are
\begin{equation}\label{k4:typec:odd-constraints}
a_i^\top K_j=\delta_{ij}\nu^\top,
\qquad i,j=1,2.
\end{equation}
If $\varphi=2i\nu^\top x$, then the quadratic coefficient is
\begin{equation}\label{k4:typec:Gamma}
\begin{array}{l}
\Gamma_x=\varphi x,\qquad \Gamma_\zeta=\varphi\zeta,\\
\Gamma_y=\varphi y+\displaystyle 2i\sum_{j=1}^2K_jx
       (a_j^\top y+q_j^\top x+u_j^\top J\zeta),\\
\Gamma_s=\varphi s+\displaystyle 2i\sum_{j=1}^2K_jx
       (a_j^\top s+q_j^\top M^\dagger\zeta
         +c_j^\top x+u_j^\top(My+A\zeta)).
\end{array}
\end{equation}
\end{lemma}
\begin{proof}
According to the formula (\ref{k4:nf4:Ez-c}), the tangential component of a quadratic field that preserves the linear planes of Segre belongs to
\[
E_z=\{cz+(0,\delta_1,\delta_2,0):
          \delta_1,\delta_2\in\Span(K_1x,K_2x)\}.
\]
In particular, $\Gamma_x=\varphi(z)x$ and $\Gamma_\zeta=\varphi(z)\zeta$. Since $\Gamma$ is quadratic and $x$ coordinates are independent, $\varphi$ is a linear polynomial.
The normal components indexed by $2,3$ have the form $2i\alpha(w)^\top H_jz$ and depend only on $x,w$.
On the planes of Segre they are equal to $\varphi(z)p_j$.
For generic $z$ the map $\chi\mapsto H(z,\chi)$ is surjective, so the equality holds for all normal variables $w$.
Therefore, $\varphi$ depends only on $x$.

For completeness, we compare the blocks in (\ref{k4:typec:odd-identity}).
We have
\[
H_0z=(y,x,0,J\zeta)^\top,\qquad
H_1z=(s,M^\dagger\zeta,x,My+A\zeta)^\top.
\]
In equality with $j=0$, block $s$ of the left side is zero. Therefore, $\alpha_1^\top H_0z=0$, that is, the blocks $x,y,\zeta$ of column $\alpha_1$ are zero.
Block $y$ of the same equation gives $\Gamma_x=2ix(\alpha_0^\top H_0z)$.
Since $\varphi$ depends only on $x$, the blocks $x,\zeta$ of column $\alpha_0$ vanish. Its block $y$ is denoted by $\nu$.

In equality with $j=1$, block $s$ shows that block $s$ of column $\alpha_1$ is also equal to $\nu$.
Block $y$ then gives $\alpha_0^\top H_1z=0$, whence block $s$ of column $\alpha_0$ is equal to zero and $\nu^\top M^\dagger=0$.
This gives the first two columns of (\ref{k4:typec:odd-columns}).
The other two remain arbitrary for now. We denote them as in the statement.

Equations with $j=2,3$ now give
\[
K_ix\,\nu^\top x=
\sum_{j=1}^2K_jx\,(a_j^\top K_ix).
\]
The vectors $K_1x,K_2x$ are independent for generic $x$, so this is equivalent to (\ref{k4:typec:odd-constraints}).
In particular, $\nu^\top M^\dagger=a_1^\top K_1M^\dagger=0$ already follows from these limitations and $MK_1=0$.
The $x$ blocks of the first two matrix identities give the remaining formulas (\ref{k4:typec:Gamma}).

Conversely, substituting (\ref{k4:typec:odd-columns})--(\ref{k4:typec:Gamma}) into (\ref{k4:typec:odd-identity}) verifies all four identities.
When checking the last block of equality with $j=1$, the additional terms vanish by $MK_1=MK_2=0$.
The second odd system holds because the parameter is linear.
This proves the necessity and sufficiency of the description.
\end{proof}
{\it Full even component.}

\begin{lemma}\label{k4:typec:coprime}
If $K_1,K_2$ are independent Hermitian matrices, the bilinear polynomials $h_j=\xi^\top K_jx$ are relatively prime.
\end{lemma}
\begin{proof}
A bilinear polynomial of rank at least two is irreducible. Any nontrivial factorization would be the product of a linear form in $x$ and a linear form in $\xi$, giving a matrix of rank one.
Thus, a nontrivial common factor in two independent forms is possible only when the rank is one in both and when one of the linear factors coincides. For rank-one Hermitian matrices, coincidence of one pair of lines forces coincidence of the conjugate lines as well. The matrices are therefore proportional. This contradicts linear independence.
\end{proof}

\begin{lemma}\label{k4:typec:even}
All real fields $Y\in g_2$ are given by two matrices $\Theta=(\theta_{hj})\in\Herm_2$ and $\Psi=(\psi_{hj})\in\Herm_2$:
\begin{equation}\label{k4:typec:even-form}
\begin{array}{l}
\dot x=0,\qquad\dot\zeta=0,\qquad\dot p_1=\dot p_2=0,\\
\dot y=\displaystyle\sum_{h,j=1}^2\theta_{hj}p_hK_jx,
\qquad
\dot s=\displaystyle\sum_{h,j=1}^2\psi_{hj}p_hK_jx,\\
\dot w_0=\displaystyle\sum_{h,j=1}^2\theta_{hj}p_hp_j,
\qquad
\dot w_1=\displaystyle\sum_{h,j=1}^2\psi_{hj}p_hp_j.
\end{array}
\end{equation}
In particular, $\dim_{\RR}g_2=8$.
\end{lemma}
\begin{proof}
Write an even field as $(C(w)z,b(w))$, where $C$ is linear, $b$ is quadratic. The first and second even systems together with homogeneity give
\[
b(h)=H(C(h)z,\chi),\qquad h=H(z,\chi).
\]
Therefore, the field preserves every linear Segre plane.
Fix a generic $z$ and an arbitrary $w$. Varying $\chi$ in the fiber $H(z,\chi)=w$ gives $C(w)z\in E_z$.
By the formula for $E_z$ and linearity of $C(w)z$ in $z$, we have
\[
(C(w)z)_x=\kappa(w)x,\qquad
(C(w)z)_\zeta=\kappa(w)\zeta
\]
with a linear scalar function $\kappa$.
Hence the normal components of $b_2,b_3$ are equal to $\kappa(w)p_1,\kappa(w)p_2$, respectively.
The first even system in these two components gives
\[
\kappa(h)p_i=\kappa^\#(w)h_{i+1},\qquad i=1,2,
\]
where $\#$ means the conjugation of coefficients.
The image of $h$ contains an open subset of $\CC^4$.
The first of these identities causes $\kappa(h)$ to be a multiple of $h_2$, the second a multiple of $h_3$. Therefore, $\kappa=0$ and
\begin{equation}\label{k4:typec:even-zero-blocks}
(Cz)_x=(Cz)_\zeta=0,\qquad b_2=b_3=0.
\end{equation}

Each column $C(w)c$ is an admissible odd parameter.
Apply Lemma~\ref{k4:typec:odd} and conjugate the coefficients in the resulting description. Equation (\ref{k4:typec:even-zero-blocks}) gives $a_1=a_2=\nu=u_1=u_2=0$ for each column. Therefore, $C(w)$ depends only on $p_1,p_2$.
The first even system and the linear independence of the $H_j$ forms mean that $b'(w)$ depends only on these variables.
The symmetry of the second derivatives of quadratic $b$ now shows that $b$ itself depends only on $p_1,p_2$.

In component $H_0$, the right-hand side of the first system therefore does not contain monomials with $y,s,\zeta$ and their independent conjugate variables.
Comparison of such monomials gives
\[
(Cz)_y=P(p)x,\qquad P(p)=p_1P_1+p_2P_2.
\]
Write the real quadratic function $b_0$ as $b_0(p)=p^\top Bp$, where $B$ is real and symmetric.
Subtract the expression $\sum_{h,j}B_{hj}p_hK_j$ from $P$ and denote the remaining coefficients via $D_1,D_2$. The first system gives $D_j^\dagger=-D_j$, and the second, together with homogeneity, gives equality
\[
h_1\xi^\top D_1x+h_2\xi^\top D_2x=0,
\qquad h_j=\xi^\top K_jx.
\]
Since the bidegrees agree, Lemma~\ref{k4:typec:coprime} gives
\[
D_1=\lambda K_2,\qquad D_2=-\lambda K_1
\]
with constant $\lambda$. Skew-Hermitian symmetry requires $\lambda=-\bar\lambda$.
This is precisely the parametrization by a single matrix $\Theta\in\Herm_2$ in (\ref{k4:typec:even-form}).

In particular, $MP(p)=0$.
Therefore, in transition to component $H_1$, all additional terms containing $M(Cz)_y$ vanish.
The same argument shows that $(Cz)_s$ depends only on $x,p$ and is given by a second, independent matrix $\Psi\in\Herm_2$.
Direct substitution into the even systems verifies all the fields in (\ref{k4:typec:even-form}). The third derivative of $b$ vanishes.
Two independent Hermitian matrices of order two give eight real parameters.
\end{proof}

{\it Explicit flow of an arbitrary mixed field.} 
After complexification, $\Theta,\Psi$ in (\ref{k4:typec:even-form}) become arbitrary complex matrices of order two.
Take any such matrices and any parameters (\ref{k4:typec:odd-columns}), (\ref{k4:typec:odd-constraints}).
Denote the corresponding mixed quadratic field by $Q=T+Y$.

Introduce the auxiliary tuple
\[
\mathcal B=(x,\zeta,My,p_1,p_2),
\qquad\varphi=2i\nu^\top x.
\]
$My$ is not a new independent coordinate; it is a convenient linear function of the original coordinates.
By $MK_j=0$ we have
\begin{equation}\label{k4:typec:base-ode}
\dot{\mathcal B}=\varphi\mathcal B,\qquad
\dot\varphi=\varphi^2.
\end{equation}

Set
\begin{equation}\label{k4:typec:block-definitions}
\begin{array}{l}
V_j=\left(\begin{array}{c}K_jx\\p_j\end{array}\right),
\qquad \ell_j=(2ia_j^\top,0),\qquad
N=\displaystyle\sum_{j=1}^2V_j\ell_j,\\[4pt]
\mathcal Y_0=\left(\begin{array}{c}y\\w_0\end{array}\right),
\qquad \mathcal Y_1=\left(\begin{array}{c}s\\w_1\end{array}\right).
\end{array}
\end{equation}
The linear functions of $\mathcal B$
\begin{equation}\label{k4:typec:forcing-coefficients}
\begin{array}{l}
\beta_j=2i(q_j^\top x+u_j^\top J\zeta)
                 +\displaystyle\sum_{h=1}^2\theta_{hj}p_h,\\
\gamma_j=2i(q_j^\top M^\dagger\zeta+c_j^\top x
                       +u_j^\top(My+A\zeta))
                 +\displaystyle\sum_{h=1}^2\psi_{hj}p_h
\end{array}
\end{equation}
define the quadratic vectors
\[
F_0=\sum_{j=1}^2V_j\beta_j,\qquad
F_1=\sum_{j=1}^2V_j\gamma_j.
\]
Formulas (\ref{k4:typec:Gamma}) and (\ref{k4:typec:even-form}) give
\begin{equation}\label{k4:typec:block-ode}
\dot \mathcal Y_0=(\varphi I+N)\mathcal Y_0+F_0,\qquad
\dot \mathcal Y_1=(\varphi I+N)\mathcal Y_1+F_1.
\end{equation}

All the structure necessary for integration is contained in simple identities
\begin{equation}\label{k4:typec:N-identities}
N^2=\varphi N,\qquad NF_0=\varphi F_0,\qquad
NF_1=\varphi F_1.
\end{equation}
Indeed, (\ref{k4:typec:odd-constraints}) implies $\ell_iV_j=2ia_i^\top K_jx=\delta_{ij}\varphi$.
In addition, along the flow (\ref{k4:typec:base-ode})
\[
\dot N=\varphi N,\qquad
\dot F_0=2\varphi F_0,\qquad
\dot F_1=2\varphi F_1.
\]

Let $P_0=1-\varepsilon\varphi$. All quantities on the right below are evaluated at the initial point. The full flow is
\begin{equation}\label{k4:typec:flow}
\begin{array}{l}
x_\varepsilon=x/P_0,\qquad
\zeta_\varepsilon=\zeta/P_0,\qquad
(p_j)_\varepsilon=p_j/P_0,\\[3pt]
(\mathcal Y_0)_\varepsilon=\mathcal Y_0/P_0+
             \varepsilon(N\mathcal Y_0+F_0)/P_0^2,\\[3pt]
(\mathcal Y_1)_\varepsilon=\mathcal Y_1/P_0+
             \varepsilon(N\mathcal Y_1+F_1)/P_0^2.
\end{array}
\end{equation}

The verification requires no inversion of large matrices.
For one of the two blocks, define $W=N\mathcal Y_0+F_0$.
Then (\ref{k4:typec:N-identities}) gives $NW=\varphi W$.
Direct differentiation of $\mathcal Y_0/P_0+\varepsilon W/P_0^2$ shows that its derivative is equal to the right side (\ref{k4:typec:block-ode}), where $\varphi_\varepsilon=\varphi/P_0$, $N_\varepsilon=N/P_0$, $(F_0)_\varepsilon=F_0/P_0^2$.
The second block is tested by the same equality.
Finally, multiplying the component $y_\varepsilon$ by $M$ gives $(My)_\varepsilon=My/P_0$ as $MK_j=0$.
Thus the flow preserves the auxiliary relation within $\mathcal B$.

\begin{proof}
Let us complete the proof of Theorem~\ref{k4:typec:degree}.
In (\ref{k4:typec:flow}) the denominator $P_0^2$ has degree at most two.
Over this common denominator each numerator also has degree at most two, since $\varphi,N$ are linear and $F_0,F_1$ are quadratic.
The formula holds for all parameters $T+Y$. The linear factor in the factorization of an element of $G_{+}$ does not increase its degree.
We obtain $d(G_{+})\le2$.

To attain the bound, take $\theta_{11}=1$ and set all other even and odd parameters to zero. This is a real field (\ref{k4:typec:even-form}) with a flow
\[
y\longmapsto y+\varepsilon p_1K_1x,
\qquad w_0\longmapsto w_0+\varepsilon p_1^2,
\]
with the rest of the coordinates fixed.
For $\varepsilon\ne0$, its degree is exactly two.
Hence both bounds in the statement are sharp.
\end{proof}

\paragraph{Additional computations for the three normal forms.}
As in Appendix B, we independently constructed the coefficient matrices of the first odd equation and both even equations over $\mathbf F_{101}$ for representatives of all three geometric branches. For type II we chose $m=2$, $h=1$, $K=\op{diag}(1,0)$ and $J=(1)$. For type III we took $m=3$, $h=2$, $K_1=\op{diag}(1,0,0)$, $K_2=\op{diag}(0,1,0)$, $J=\op{diag}(1,-1)$ and $A=0$, with $M$ mapping $e_3$ to $(1,1)^\top$ and annihilating $e_1,e_2$. This gives an example with $M\ne0$ satisfying both constraints in \eqref{k4:nf4:constraints}.
\begin{center}
\small
\begin{tabular}{|l|c|c|c|}\hline
Type&$n$&$\dim\mathcal A_1$&$\dim g_{2,\CC}$\\\hline
A, $m=2$&6&6&4\\
A, $m=3$&9&9&4\\
B, $m=2$, $h=1$&7&9&5\\
C, $m=3$, $h=2$&11&18&8\\\hline
\end{tabular}
\end{center}
All the dimensions agree with the analytic parametrization. These calculations rule out additional solutions for the systems tested over the finite field. They check the formulas in these examples. Completeness for arbitrary parameters requires the proof above. In particular, the tests included a singular $K$ and a nonzero isotropic block $M$.

{\it Derivation of the general bound.}
For $\varrho=4$, the length does not exceed two by Tumanov \cite{Tum22}.
The geometric bound gives $d\le e(H)\le5$. If $e(H)\le4$, the required inequality has already been proven. When $e(H)=5$ the three normal forms I, II and III have degrees 3, 3 and 2, respectively.
Thus $d\le4$ in the full-rank case. Sharpness is given by the product of four hyperquadrics (Proposition~\ref{ft:product}).
For $\varrho=2,k=4$ the equality case of Theorem~\ref{weights:thm:hermitian} reduces the quadric to the full Hermitian quadric of type $(2,4)$, of degree two.
\
\subsection[The cross model]{The cross model of type $(3,4)$}\label{app:cross-three}
The following special case suffices for Appendix B, subsection~\ref{lat:sec:small}. Let $x\in\CC^2$ and $s\in\CC$. Choose the complex normal basis $(U,V)\in\CC^2\oplus\CC^2$ so that conjugation interchanges $U,V$. The Levi form is
\[
 H((x,s),(\xi,\eta))=(x\eta,s\xi).
\]
These are two complex cross forms and their conjugates. The generic rank is three, which means $\ell\le2$ by \cite{Tum22}.
In the odd system
\[
 B_\chi=\left(\begin{array}{cc}\eta I_2&0\\0&\xi\end{array}\right),
 \qquad A(U,V)=(P U+Q V,\ r^\top U+q^\top V)
\]
comparing the four blocks $B_\chi A B_\chi=B_{\widetilde\chi}$ gives $P=pI_2$, $Q=0$ and $r=0$, with $p,q$ arbitrary.
After conjugation, taking the permutation of the normal coordinates into account and absorbing the factor $2i$, the quadratic half takes the form
\[
 \dot x=(\alpha^\top x)x,\quad \dot U=x\alpha^\top U,
 \qquad \dot s=\beta s^2,\quad \dot V=\beta sV.
\]
According to the column property, an even field is written as $C_x=U f(x,s)$, $C_s=g(x,s)^\top V$ with linear $f,g$.
In the first complex component of the first even equation, the comparison of coefficients at $s\eta$ and at $x_i\xi_j$ excludes the dependence of $f$ on $s$ and $g$ on $x$. We obtain $C_x=U\ell^\top x$, $C_s=s r^\top V$. The derivative of the normal part with respect to $U$ is $U\ell^\top h_U+h_U\bar r^\top U$.
Symmetry of the second derivatives gives $\ell=\bar r$. Indeed, $h_U(\ell-\bar r)^\top h_U'=h_U'(\ell-\bar r)^\top h_U$ for all $h_U,h_U'$, which in dimension two is possible only if the rows coincide.
Hence $b_U=U\ell^\top U$, $b_V=V\bar\ell^\top V$.
Substituting $h_U=x\eta$ and $h_V=s\xi$ verifies the second even equation. Both sides equal the corresponding $b(h)$.

After complexification and separation of the linear shear, the full mixed field is conveniently written through the matrix $R=(x\ U)$ and the vector $Z=(s,V)$:
\[
 \dot R=RER,\quad E=\left(\begin{array}{c}\alpha^\top\\\ell^\top\end{array}\right),
 \qquad \dot Z=\lambda Z,\quad \lambda=\beta s+\widetilde\ell^\top V.
\]
Its flow is of the form $R_\varepsilon=R(I_2-\varepsilon ER)^{-1}$, $Z_\varepsilon=Z/(1-\varepsilon\lambda)$.
The common denominator $\det(I_2-\varepsilon ER)(1-\varepsilon\lambda)$ and all numerators over this denominator have degree at most three.
For sharpness, we take only the real even field $\ell=(1,0)^\top$, $\widetilde\ell=\bar\ell$. For $\varepsilon=1$, we have
\[
 U'=\frac{U}{1-U_1},\quad V'=\frac{V}{1-V_1},\quad
 x_2'=x_2+\frac{U_2x_1}{1-U_1}.
\]
The normal coordinates prevent cancellation of either factor of the denominator, and the numerator of $x_2'$ over this denominator has a nonzero cubic term.
So the degree of the full positive group of this model is three.

\section{The exceptional quadric of codimension four and its extensions}\label{app:exceptional-four}

{\it Exact degree for the exceptional quadric of type $(4,4)$.}

\begin{theorem}\label{exc:q44:main}

For the quadric

\[
\begin{array}{l}
\operatorname{Im}w_1=z_1\bar z_2+z_2\bar z_1,\\
\operatorname{Im}w_2=i z_1\bar z_2-i z_2\bar z_1,\\
\operatorname{Im}w_3=|z_2|^2,\\
\operatorname{Im}w_4=z_1\bar z_4+z_4\bar z_1+z_2\bar z_3+z_3\bar z_2
\end{array}
\]

we have the exact equality

\[
\boxed{d(G_{+}(Q_{4,4}))=4.}
\]

\end{theorem}

We compute the degree after writing all coordinates over a common denominator and cancelling common factors. The proof describes the full positive group.

\subsubsection[Coordinates of the quadric $(4,4)$]{Coordinates and real structure}\label{exc:q44:coordinates}
Set
\[
\begin{array}{l}
x=(z_2,z_1),\qquad y=(z_3,z_4),\\
u=w_3,\quad v=(w_1-iw_2)/2,\quad s=(w_1+iw_2)/2,\quad\tau=w_4.
\end{array}
\]

Set $M=(u,v,s)$ and define

\[
\pi\left(\begin{array}{cc}a&c\\b&d\end{array}\right)=(a,b,c).
\]

The complexified form of the quadric is

\begin{equation}\label{exc:q44:eq1}
H((x,y),(\xi,\eta))=
\bigl(\pi(x\xi^\top),\ x^\top\eta+y^\top\xi\bigr),
\qquad \pi(x\xi^\top)=(x_1\xi_1,x_2\xi_1,x_1\xi_2).
\end{equation}

The real structure in the normal coordinates is given by $u^\#=u$, $v^\#=s$, $s^\#=v$ and $\tau^\#=\tau$. In particular, for a function of $M$

\begin{equation}\label{exc:q44:eq2}
G^\#(u,v,s)=\overline{\mbox{coefficients }G}(u,s,v).
\end{equation}

On the quadric itself

\begin{equation}\label{exc:q44:eq3}
u-\bar u=2i x_1\bar x_1,\quad
v-\bar s=2i x_2\bar x_1,\quad
s-\bar v=2i x_1\bar x_2,
\quad
\tau-\bar\tau=2i(x^\top\bar y+y^\top\bar x).
\end{equation}

All parameters described below as real are real with respect to this structure. The complex coordinates $v,s$ are not independently real.

We use the full standard tangency system for CR quadrics from \cite[Proposition~1]{B22}.
An odd field is determined by the parameter $a(w)$. Its tangential component is $a+\Gamma(z,z)$ and its normal component is $2iH(z,a^\#)$. The conditions on $a$ are

\begin{equation}\label{exc:q44:eq4}
H(z,\Gamma^\#(\chi,\chi))=-2iH(a'(w)H(z,\chi),\chi),
\qquad H(a''(w)[h,h],\chi)=0,\quad h=H(z,\chi).
\end{equation}

For an even field $(C(w)z,b(w))$ we use

\begin{equation}\label{exc:q44:eq5}
b'(w)H(z,\chi)=H(C(w)z,\chi)+H(z,C^\#(w)\chi),
\end{equation}

\begin{equation}\label{exc:q44:eq6}
H((\partial_h C)z,\chi)=H(z,(\partial_h C^\#)\chi),
\qquad \partial_h^3b=0,
\end{equation}

with the real normal component $b$. In particular, nondegeneracy ensures that the first equation determines $\Gamma$ uniquely.

{\it Complete classification of odd parameters}

\begin{lemma}\label{exc:q44:odd-lemma}
All positive odd fields are determined by the parameters in \eqref{exc:q44:eq8} and \eqref{exc:q44:eq10} subject to $c_x=c_y=0$.
The nonzero base component has weight one and is determined by the scalar $b\in\CC$.
\end{lemma}
\begin{proof}

Write $a=(a_x,a_y)$. In the first, three-dimensional part of \eqref{exc:q44:eq4}, the coefficients for $y$ give

\[
\partial_\tau a_x=0.
\]

Indeed, for generic $\xi$, the map $B_\xi:x\mapsto \pi(x\xi^\top)$ is injective. The right-hand side contains the term $(y^\top\xi)B_\xi(\partial_\tau a_x)$ involving $y$. There is no such term on the left.

For each fixed $w$, the remaining base system for $A=\partial_M a_x$ gives

\begin{equation}\label{exc:q44:eq7}
A \pi(N)=Nc(w),\qquad c(w)\in\ker E_{22}=\CC e_1.
\end{equation}

Concise proof of \eqref{exc:q44:eq7}. The first equation requires $\operatorname{im}B_{\eta(\xi,\xi)}\subset\operatorname{im}B_\xi$.
If $\eta(\xi,\xi)$ and $\xi$ are independent, the matrix spaces $\{x\xi^\top\}$ and $\{x\eta^\top\}$ together span $\operatorname{Mat}_2$, yet their images under $\pi$ must lie in a two-dimensional space. That is impossible.
Hence $\eta(\xi,\xi)=l(\xi)\xi$. Cancelling the injective map $B_\xi$ gives $A\pi(x\xi^\top)=x\xi^\top c$ and then \eqref{exc:q44:eq7}.
Factorization through $\pi$ is equivalent to $E_{22}c=0$.

So,

\[
\partial_u a_x=b(w)e_1,\quad
\partial_v a_x=b(w)e_2,\quad \partial_s a_x=0.
\]

Comparing mixed derivatives with respect to $u,v$ gives $b_u=b_v=0$. Differentiating with respect to $s,\tau$ gives the remaining identities. Therefore, $b$ is constant and

\[
a_x=c_x+b(u,v)^\top.
\]

The basic quadratic component in \eqref{exc:q44:eq4} is equal to $-2ib\xi_1\xi$.
Comparison of coefficients at $y$ in the last, scalar part of \eqref{exc:q44:eq4} now gives

\[
\partial_\tau a_y=b e_1.
\]

The full form of the first system is obtained:

\begin{equation}\label{exc:q44:eq8}
\boxed{a_x=c_x+b(u,v)^\top,\qquad
a_y=c_y+b\tau e_1+G(u,v,s).}
\end{equation}

The constants $c_x,c_y$ have negative weight and will be omitted.

\paragraph{Degree of the odd parameters}

The second system \eqref{exc:q44:eq4} for \eqref{exc:q44:eq8} is equal to

\[
\xi^\top\partial_h^2G=0,
\qquad h=(x_1\xi_1,x_2\xi_1,x_1\xi_2).
\]

Every generic $h=(h_u,h_v,h_s)$ with $h_u\ne0$ is obtained by taking $x_1=1$, $\xi_1=h_u$, $\xi_2=h_s$ and $x_2=h_v/h_u$. Thus the condition is equivalent to

\begin{equation}\label{exc:q44:eq9}
h_u\partial_h^2G_1+h_s\partial_h^2G_2=0\quad\mbox{for all }h\in\CC^3.
\end{equation}

Embed $G$ in the three-dimensional vector $\alpha=(G_1,0,G_2)$.
Differentiating \eqref{exc:q44:eq9} with respect to $M$ in an arbitrary direction $k$ gives

\[
T(h,h,k;h)=0,\qquad
T(a,b,c;d)=d^\top D^3\alpha[a,b,c].
\]

The tensor $T$ is symmetric in its first three arguments. Polarizing in the three occurrences of $h$ shows that for four arbitrary vectors the sum of any three of the numbers

\[
T(a,b,c;d),\quad T(a,b,d;c),\quad T(a,c,d;b),\quad T(b,c,d;a)
\]

vanishes. Subtracting these equations shows that all four numbers are equal, and hence all four vanish. So, $D^3G=0$.

The linear part of $G$ is arbitrary. For a homogeneous quadratic part, \eqref{exc:q44:eq9} gives

\[
uG_{2,1}+sG_{2,2}=0.
\]

Since $u,s$ are coprime, we have

\begin{equation}\label{exc:q44:eq10}
\boxed{G(M)=G_1(M)+(-s,u)^\top r(M),}
\end{equation}

where $G_1$ is an arbitrary linear map $\CC^3\to\CC^2$ and $r$ an arbitrary linear form on $\CC^3$. Positive weight again rules out the constant term. All parameters of \eqref{exc:q44:eq10} satisfy both systems of \eqref{exc:q44:eq4}: the first only defines the second tangential component, and the second is checked by the given identity.

\end{proof}

\paragraph{Explicit vertical odd fields}

Suppose that $g=G^\#$ in the sense of \eqref{exc:q44:eq2}. Define

\begin{equation}\label{exc:q44:eq11}
\begin{array}{l}
(\Gamma_G)_1=2i(x_1\partial_u+x_2\partial_v)(x^\top g),\\
(\Gamma_G)_2=2ix_1\partial_s(x^\top g).
\end{array}
\end{equation}

The corresponding real odd vertical field is then

\begin{equation}\label{exc:q44:eq12}
\dot y=G+\Gamma_G,\qquad \dot\tau=2ix^\top G^\#,
\qquad \dot x=\dot M=0.
\end{equation}

Its coefficients do not depend on $y,\tau$, and the ordinary degree is at most three.
There are nine complex parameters, or equivalently eighteen real parameters.

{\it Projection of the positive algebra onto the base.}

\begin{lemma}\label{exc:q44:projection-lemma}
All positive fields are projectable onto the coordinates $(x,M)$.
The odd part of the image is given by the parameter $b$ from \eqref{exc:q44:eq8}. The even part has the form \eqref{exc:q44:eq14} and has dimension one over $\RR$.
\end{lemma}
\begin{proof}

By \eqref{exc:q44:eq8} the odd fields project onto $(x,M)$. Only the parameter $b$ in weight one can give a nonzero projection.

For an even field, each column of $C(w)c$ is an odd parameter: this is obtained from a commutator with a negative tangent translation.
Thus in weight two we have

\begin{equation}\label{exc:q44:eq13}
f_x=(u,v)^\top(p^\top x+q^\top y)
\end{equation}

with constant $p,q\in\CC^2$, whereas in higher positive even weights $f_x=0$.

The coefficients for $y$ in the base part of \eqref{exc:q44:eq5} for \eqref{exc:q44:eq13} have the form

\[
(q^\top y)\pi((u,v)^\top\xi^\top)
       =(y^\top\xi)\partial_\tau b_M.
\]

If $q\ne0$, select $\xi$ not parallel to $q$, and then $y\in\ker q^\top$ with $y^\top\xi\ne0$. This gives $\partial_\tau b_M=0$, and the remaining identity contradicts nondegeneracy of the base form. Hence $q=0$ and $\partial_\tau b_M=0$.

Now $(f_x,b_M)$ is the even positive field of the base quadric $H_0(x,\xi)=\pi(x\xi^\top)$. Its first system gives

\[
d(b_M)_u=(p_1+\bar p_1)u\,du+p_2u\,dv+\bar p_2u\,ds.
\]

Integrability requires $p_2=0$. The next component gives $d(b_M)_v=p_1v\,du+\bar p_1u\,dv$, whence $p_1=\bar p_1$.
Thus the even projection is one-dimensional and is given by

\begin{equation}\label{exc:q44:eq14}
f_x=t x_1(u,v)^\top,\qquad b_M=t uM,\qquad t\in\RR.
\end{equation}

If $f_x=0$, the base part of \eqref{exc:q44:eq5} and linear independence of the components of $H$ imply $b_M=0$ for a positive field.

\end{proof}

{\it All vertical even fields}

\begin{lemma}\label{exc:q44:even-lemma}
All vertical positive even fields are of the form \eqref{exc:q44:eq15}, where $P=\tfrac12Q_B+A$, $Q_B$ is given in \eqref{exc:q44:eq16}, and $A$ is given in \eqref{exc:q44:eq19}.
\end{lemma}
\begin{proof}

Subtracting the lift \eqref{exc:q44:eq14} leaves a vertical field. The column property and \eqref{exc:q44:eq8} imply

\[
f_y=P_1(M)x+Q_1(M)y,\qquad b_\tau=B(M,\tau),
\]

where $P_1,Q_1$ are independent of $\tau$. The coefficients of $y,\eta$ in \eqref{exc:q44:eq5} force $Q_1=B_\tau I$. So, $B=c(M)\tau+B_0(M)$. The coefficient of $\tau$ in the remaining part of \eqref{exc:q44:eq5} gives $dc=0$, since the values of the base form linearly generate $\CC^3$. The positive weight excludes the nonzero constant $c$.
So,

\begin{equation}\label{exc:q44:eq15}
f_y=P(M)x,\qquad b_\tau=B(M),
\qquad \dot x=\dot M=0.
\end{equation}

The third condition in \eqref{exc:q44:eq6} and density of the image of $\pi(x\xi^\top)$ in $\CC^3$ give $D^3B=0$. The positive even part of $B$ is therefore an arbitrary homogeneous quadratic polynomial with $B^\#=B$.
The first system is equivalent to

\begin{equation}\label{exc:q44:eq16}
P+P^{\#\top}=Q_B,
\qquad Q_B=\left(\begin{array}{cc}B_u&B_v\\B_s&0\end{array}\right).
\end{equation}

The matrix $Q_B$ satisfies $Q_B^{\#\top}=Q_B$. Therefore, we define $P=\tfrac12Q_B+A$, where $A^{\#\top}=-A$. The second system \eqref{exc:q44:eq6} is equal to

\begin{equation}\label{exc:q44:eq17}
\xi^\top(\partial_h A)x=0,
\qquad h=(x_1\xi_1,x_2\xi_1,x_1\xi_2).
\end{equation}

If $A=\left(\begin{array}{cc}a&b\\c&d\end{array}\right)$, the comparison of monomials in \eqref{exc:q44:eq17} gives exactly

\begin{equation}\label{exc:q44:eq18}
a_u=0,\ a_v+b_u=0,\ b_v=0,\ a_s+c_u=0,
\ b_s+c_v+d_u=0,\ d_v=c_s=d_s=0.
\end{equation}

This system is integrated directly. The first equations give $a=a(v,s)$, $b=b(u,s)$, $c=c(u,v)$ and $d=d(u)$.
The equation $a_v=-b_u$ gives $a=f(s)v+g(s)$, $b=-uf(s)+b_0(s)$. The equality $a_s=-c_u$ forces $f',g'$ to be constant. The last nontrivial equality in \eqref{exc:q44:eq18} then forces $b_0',c_0'$ to be constant and determines $d$ as a quadratic polynomial in $u$. Since the weight is positive, the constant terms vanish. Imposing $A^{\#\top}=-A$, we obtain

\begin{equation}\label{exc:q44:eq19}
\begin{array}{l}
A=A_{\alpha,\beta}+i\lambda R,\qquad \alpha,\beta\in\CC,
\quad\lambda\in\RR,\\
A_{\alpha,\beta}=
\left(\begin{array}{cc}
\alpha v-\bar\alpha s&-\alpha u+\beta s\\
\bar\alpha u-\bar\beta v&(\bar\beta-\beta)u
\end{array}\right),\\
R=\left(\begin{array}{cc}-vs&us\\uv&-u^2\end{array}\right).
\end{array}
\end{equation}

These are all vertical even fields. They have 6 real parameters in $B$, 4 in $A_{\alpha,\beta}$, and one in $i\lambda R$.
They all satisfy \eqref{exc:q44:eq5} and \eqref{exc:q44:eq6}, as can also be checked using \eqref{exc:q44:eq16}--\eqref{exc:q44:eq19}.

\end{proof}

{\it The full abelian vertical ideal.}
Combining \eqref{exc:q44:eq12} and \eqref{exc:q44:eq15}--\eqref{exc:q44:eq19}, we obtain all positive vertical fields
\begin{equation}\label{exc:q44:eq20}
Z_{F,\Phi}=F(x,M)\partial_y+\Phi(x,M)\partial_\tau,
\end{equation}
where the complete, explicit parameterization is as follows:
\begin{equation}\label{exc:q44:eq21}
\begin{array}{l}
G=G_1+(-s,u)^\top r,\\
P=\tfrac12Q_B+A_{\alpha,\beta}+i\lambda R,\\
F=G+\Gamma_G+Px,\\
\Phi=B+2ix^\top G^\#.
\end{array}
\end{equation}

Here $G_1$ is an arbitrary linear map, $r$ an arbitrary linear form, $B$ an arbitrary homogeneous quadratic polynomial satisfying $B^\#=B$, $\alpha,\beta$ arbitrary complex numbers, and $\lambda$ real.
Thus, the vertical ideal has the dimension $29$ over $\RR$. The coefficients are independent of $y,\tau$ and have degree at most $3$. The fields \eqref{exc:q44:eq20} commute, and their group consists precisely of the polynomial translations

\begin{equation}\label{exc:q44:eq22}
V_{F,\Phi}:(x,y,M,\tau)\longmapsto
(x,y+F(x,M),M,\tau+\Phi(x,M)).
\end{equation}

This description also rules out all positive weights greater than four. Weight four occurs since $iRx\partial_y\ne0$. Thus this quadric has length four. The proof of the degree bound requires no separate appeal to the earlier general length estimate.

{\it A three-dimensional subgroup acting on the base.}
For $b\in\CC$, we define the real field $X_b$:
\begin{equation}\label{exc:q44:eq23}
\begin{array}{l}
\dot x=b(u,v)^\top+2i\bar b x_1x,\\
(\dot u,\dot v,\dot s)=2i\bar b(x_1u,x_2u,x_1s),\\
\dot y=b\tau e_1+4i\bar b x_1y,\\
\dot\tau=2i\bar b(x_1\tau+uy_1+sy_2).
\end{array}
\end{equation}
Its parameter in \eqref{exc:q44:eq8} has $G=0$, so tangency follows from \eqref{exc:q44:eq4}.
For $t\in\RR$, we define $tY$:
\begin{equation}\label{exc:q44:eq24}
\begin{array}{l}
\dot x=t x_1(u,v)^\top,\qquad
(\dot u,\dot v,\dot s)=t u(u,v,s),\\
\dot y=t(\tau x_1+uy_1-sy_2,\ 2uy_2)^\top,\\
\dot\tau=2tu\tau.
\end{array}
\end{equation}

Substitution in \eqref{exc:q44:eq5} and \eqref{exc:q44:eq6} verifies tangency. Direct calculation of the brackets with the convention $[X_v,X_w]=X_{w'v-v'w}$ gives

\begin{equation}\label{exc:q44:eq25}
[X_b,X_c]=2i(b\bar c-c\bar b)Y,\qquad [X_b,Y]=0.
\end{equation}

These fields form a three-dimensional real Heisenberg algebra.
Let us denote this algebra by $\mathcal N_+$ and its positive group by $N_+$. The vertical ideal is denoted by $\mathcal V_+$.

Lemmas \ref{exc:q44:odd-lemma}--\ref{exc:q44:even-lemma} show that the full positive algebra projects onto the coordinates $(x,M)$. The image is precisely the projection of the fields \eqref{exc:q44:eq23} and \eqref{exc:q44:eq24}, and the kernel is \eqref{exc:q44:eq20}. Therefore,

\begin{equation}\label{exc:q44:eq26}
g_{+}=\mathcal N_++\mathcal V_+,\quad\mathcal N_+\cap\mathcal V_+=0,
\qquad \dim_{\RR}g_{+}=3+29=32.
\end{equation}

The sum \eqref{exc:q44:eq26} is semidirect, since $\mathcal V_+$ is the kernel of the Lie algebra projection and hence an ideal. All its parameters are listed in \eqref{exc:q44:eq21}.

To pass from the Lie algebra to the full normalized group, we recall the standard argument using the finite logarithm.
If $F\in G_{+}$, the operator $F^*-I$ raises weight. It is nilpotent on every finite weighted quotient. Multiplicativity of $(F^*)^\rho=\sum_j\binom\rho j(F^*-I)^j$ is a polynomial identity in $\rho$ that holds for every integer $\rho\ge0$ and hence identically. Differentiating at zero shows that $\log F^*$ is a derivation. Applying the same argument to the paired action $(F,F^\#)$ on the ideal of the complexified quadric shows that the logarithm is real and tangent to the quadric. Each of its graded components is an infinitesimal field; the classification above excludes weights above 4.
Therefore, the logarithm is finite and analytic, and $F$ is its flow at time 1.
Applying this to the projection and its kernel, we obtain for each element

\begin{equation}\label{exc:q44:eq27}
\boxed{F=N_{b,t}\circ V_{F_0,\Phi_0},\qquad
N_{b,t}=\exp(tY)\exp(X_b),}
\end{equation}

where $b\in\CC$, $t\in\RR$, and $(F_0,\Phi_0)$ are exactly \eqref{exc:q44:eq21}. The two exponential factors in $N_{b,t}$ commute.

{\it The exact rational formula of the base subgroup.}
Introduce
\[
J=ux_2-vx_1,\qquad K=uy_1+sy_2-x_1\tau,
\qquad \Delta_b=1-2i\bar b x_1-(t+i|b|^2)u.
\]
Then
\begin{equation}\label{exc:q44:eq28}
\begin{array}{l}
x_1'=(x_1+bu)/\Delta_b,\\
x_2'=\bigl(x_2+bv+(i|b|^2-t)J\bigr)/\Delta_b,\\
u'=u/\Delta_b,\qquad s'=s/\Delta_b,\\
v'=(v+2i\bar b J)/\Delta_b,\\
y_1'=\bigl(y_1+b\tau+(i|b|^2-t)K\bigr)/\Delta_b^2,\\
y_2'=y_2/\Delta_b^2,\\
\tau'=(\tau+2i\bar b K)/\Delta_b^2.
\end{array}
\end{equation}

We derive the entire formula, including the higher-order terms.
Along \eqref{exc:q44:eq23} we have

\[
\dot J=2i\bar b x_1J,\qquad \dot K=4i\bar b x_1K.
\]

For $t=0$ and $b\mapsto\varepsilon b$, formula~\eqref{exc:q44:eq28} satisfies $\delta_\varepsilon=1-2i\varepsilon\bar b x_1-i\varepsilon^2|b|^2u$.
The direct differentiation of all eight coordinates gives \eqref{exc:q44:eq23}.
In particular, $J_\varepsilon=J/\delta_\varepsilon$, $K_\varepsilon=K/\delta_\varepsilon^2$; these two equations make it easier to check the remaining coordinates.

For $b=0$, formula~\eqref{exc:q44:eq28} gives the time-one flow of \eqref{exc:q44:eq24}. For arbitrary time replace $t$ by $\varepsilon t$.
After the first flow at $\varepsilon=1$, the $u$-coordinate is $u/\delta_1$.
The second flow introduces the factor $1-tu/\delta_1$, so the denominator for the base coordinates is
\[
 \delta_1(1-tu/\delta_1)=\delta_1-tu
 =1-2i\bar b x_1-(t+i|b|^2)u=\Delta_b.
\]
Substitution gives \eqref{exc:q44:eq28}, with denominator $\Delta_b^2$ for $y_1,y_2,\tau$.

{\it Proof of the degree bound.}

\begin{proof}
We prove Theorem~\ref{exc:q44:main} by first establishing an upper estimate.

Substitute \eqref{exc:q44:eq22} in \eqref{exc:q44:eq28}. The transformation $V$ fixes the base coordinates $x,M$. The only additional combination in the numerators is

\begin{equation}\label{exc:q44:eq29}
K_V=u(F_0)_1+s(F_0)_2-x_1\Phi_0.
\end{equation}

We have $\deg F_0,\deg\Phi_0\le3$, so we have $\deg K_V\le4$.
The formulas for the last three coordinates of the generic element are now as follows:

\begin{equation}\label{exc:q44:eq30}
\begin{array}{l}
y_1'=\frac{y_1+(F_0)_1+b(\tau+\Phi_0)
                    +(i|b|^2-t)(K+K_V)}{\Delta_b^2},\\
y_2'=\frac{y_2+(F_0)_2}{\Delta_b^2},\\
\tau'=\frac{\tau+\Phi_0+2i\bar b(K+K_V)}{\Delta_b^2}.
\end{array}
\end{equation}

All the numerators in \eqref{exc:q44:eq30} have degree at most four. When written over the same denominator $\Delta_b^2$, the base coordinates \eqref{exc:q44:eq28} have numerators of degree at most three. The denominator itself has degree at most 2.
The full parametrization \eqref{exc:q44:eq27} therefore gives

\begin{equation}\label{exc:q44:eq31}
d(G_{+}(Q_{4,4}))\le4.
\end{equation}

\medskip\noindent\textbf{Attainment of the bound.}\label{exc:q44:lower}

In \eqref{exc:q44:eq21} take $G=(-s^2,us)^\top$ and set all other vertical parameters to zero. Then

\begin{equation}\label{exc:q44:eq32}
F_0=(-s^2+2ix_2J,\ us)^\top,
\qquad \Phi_0=2ivJ,
\qquad K_V=2iJ^2.
\end{equation}

It is a real infinitesimal CR field in the sense of \eqref{exc:q44:eq3}, despite the complex appearance of its coefficients. Its flow is exactly \eqref{exc:q44:eq22}.
Tangency also follows directly from \eqref{exc:q44:eq4}.

Now take $b=0$ and any real $t\ne0$.
The denominator is $\Delta_b^2=(1-tu)^2$ and the numerator $y_1'$ is

\begin{equation}\label{exc:q44:eq33}
y_1-s^2+2ix_2J-tK-2itJ^2.
\end{equation}

Its homogeneous part of degree 4 is $-2itJ^2\ne0$.
No common factor cancels from the denominator. The numerator $y_2'$ equals $y_2+us$ and is not divisible by $1-tu$, since for $u=1/t$ it becomes the nonzero polynomial $y_2+s/t$.
There are no other irreducible factors in the denominator.
Therefore, this particular element has degree exactly 4.
Together with \eqref{exc:q44:eq31} this proves the claimed equality.
\end{proof}

{\it Extensions of the exceptional quadric by a nondegenerate form.}
Keep the coordinates and real structure of subsection~\ref{exc:q44:coordinates}.
Add tangential variables $\zeta\in\CC^m$ and set
\begin{equation}\label{exc:ext:form}
\begin{array}{l}
H_M=\pi(x\xi^\top)=(x_1\xi_1,x_2\xi_1,x_1\xi_2),\\
H_\tau=x^\top\eta+y^\top\xi+\zeta^\top E\theta.
\end{array}
\end{equation}
Here $M=(u,v,s)$ and $E$ is an arbitrary nondegenerate Hermitian matrix of order $m$. At $m=0$ we obtain the original quadric $Q44$.
For $m>0$ a constant linear change of $\zeta$ reduces $E$ to a diagonal matrix with entries $+1,-1$. This change preserves the Cremona degree. We assume this reduction throughout what follows. In particular, $E=E^\top=E^\#$. We retain $E^{-1}$ in the formulas to make explicit where nondegeneracy is used.
Denote the resulting quadric by $Q_E$. Its type is equal to $(4+m,4)$.

\begin{theorem}\label{exc:ext:main}
For every $m\ge0$ and every nondegenerate Hermitian form $E$ the quadric \eqref{exc:ext:form} satisfies
\begin{equation}\label{exc:ext:degree-length}
\boxed{\ell(Q_E)=4,\qquad d(G_{+}(Q_E))=4.}
\end{equation}
The dimensions of the positive homogeneous components are
\begin{equation}\label{exc:ext:profile}
\begin{array}{c}
(\dim_{\RR}g_1,\dim_{\RR}g_2,
  \dim_{\RR}g_3,\dim_{\RR}g_4)
       =(14+6m,\ 11+2m,\ 6,\ 1),\\[2pt]
\dim_{\RR}G_{+}(Q_E)=32+8m=8n,\qquad n=4+m.
\end{array}
\end{equation}
\end{theorem}

We now describe all the new fields and the entire positive group.
The vertical ideal for $m\ge1$ is no longer Abelian.
Its triangular structure allows us to bound the degree of any composition.

{\it Full odd system}

\begin{lemma}\label{exc:ext:odd-lemma}
All positive odd parameters have the form
\begin{equation}\label{exc:ext:odd-parameters}
\begin{array}{l}
a_x=b(u,v)^\top,\qquad a_y=b\tau e_1+G(M),\qquad
a_\zeta=L(M),\\
G=G_1+(-s,u)^\top r.
\end{array}
\end{equation}
Here $b\in\CC$, and the map $G_1:\CC^3\longrightarrow\CC^2$, the function $r:\CC^3\longrightarrow\CC$ and the map $L:\CC^3\longrightarrow\CC^m$ are arbitrary linear maps.
\end{lemma}
\begin{proof}
Consider the full odd system \eqref{exc:q44:eq4} for $a=(a_x,a_y,a_\zeta)$. The calculation on the base is the same as in Lemma~\ref{exc:q44:odd-lemma}. The coefficients of $y$ first give $\partial_\tau a_x=0$. The first system on the base and equality of mixed derivatives then yield $a_x=c_x+b(u,v)^\top$ with constants $c_x,b$.

The coefficients for $y$ in the scalar first system require
\[
\xi^\top\partial_\tau a_y+
\theta^\top E\partial_\tau a_\zeta=b\xi_1.
\]
The variables $\xi,\theta$ are independent and $E$ is invertible. Therefore,
\[
a_y=c_y+b\tau e_1+G(M),\qquad
a_\zeta=c_\zeta+L(M).
\]
The second odd system is now equal to
\[
\xi^\top\partial_h^2G+
\theta^\top E\partial_h^2L=0,
\qquad h=\pi(x\xi^\top).
\]
Here we differentiate with respect to $M$. The second derivatives with respect to $\tau$ and the mixed derivatives involving $\tau$ already vanish.
The coefficient of $\theta$ gives $\partial_h^2L=0$.
The image of $\pi(x\xi^\top)$ contains an open subset of $\CC^3$, so all second derivatives of $L$ vanish.
Positive weight removes constants $c_x,c_y,c_\zeta$ and constants in $G,L$.
The equation for $G$ coincides with \eqref{exc:q44:eq9}; its complete solution \eqref{exc:q44:eq10} gives the formula.
Conversely, these parameters satisfy the second system, and the first unambiguously restores the quadratic coefficient $\Gamma$.
We give the new components explicitly below. They also establish sufficiency of the conditions.
\end{proof}

For $b=0$, the corresponding vertical odd field has the form
\begin{equation}\label{exc:ext:odd-field}
\begin{array}{l}
\dot x=0,\qquad\dot M=0,\qquad\dot\zeta=L(M),\\
\dot y=G+\Gamma_G+\mathcal A_L(x)\zeta,\\
\dot\tau=2ix^\top G^\#+\mathcal B_L(M)\zeta,
\end{array}
\end{equation}
where $\Gamma_G$ is defined by \eqref{exc:q44:eq11}, and the rows of the matrix $\mathcal A_L$ and the row $\mathcal B_L$ are given by
\begin{equation}\label{exc:ext:odd-matrices}
\begin{array}{l}
(\mathcal A_L)_1=2i(x_1\partial_u+x_2\partial_v)(L^{\#\top}E),\\
(\mathcal A_L)_2=2ix_1\partial_s(L^{\#\top}E),\\
\mathcal B_L=2iL^{\#\top}E.
\end{array}
\end{equation}
Indeed, in the scalar expression $x^\top G^\#$ of the first system, $\zeta^\top E L^\#$ is added; applying the same derivatives as in \eqref{exc:q44:eq11} gives \eqref{exc:ext:odd-matrices}.
The matrix $\mathcal A_L$ is linear in $x$, and the row $\mathcal B_L$ is linear in $M$.
The parameter $b$ specifies the field \eqref{exc:q44:eq23} with an additional component
\begin{equation}\label{exc:ext:base-odd}
(X_b)_\zeta=2i\bar b x_1\zeta.
\end{equation}

{\it Projection and all new even fields.}
The projection of the full positive algebra onto $(x,M)$ remains unchanged.
For odd fields, this follows from \eqref{exc:ext:odd-parameters}.
For an even field each column of $C(w)c$ is an odd parameter. Thus in weight two we initially allow
\[
f_x=(u,v)^\top(p^\top x+q^\top y+r_\zeta^\top\zeta),
\]
where $p,q\in\CC^2$ and $r_\zeta\in\CC^m$ are constant.
In higher positive even weights $f_x=0$.
Comparison of coefficients at $y$ in the base part of \eqref{exc:q44:eq5} gives the same equality as in the proof of Lemma~\ref{exc:q44:projection-lemma}, and therefore $q=0$, $\partial_\tau b_M=0$.
After that, the coefficients of $\zeta$ give $r_\zeta=0$.
This leaves the original base system, whose integrability gives $p_2=0$ and $p_1=\bar p_1$. Therefore, the even projection is still one-dimensional and given by \eqref{exc:q44:eq14}.

\begin{lemma}\label{exc:ext:even-lemma}
Every positive vertical even field is the sum of the previous field \eqref{exc:q44:eq15} and the field
\begin{equation}\label{exc:ext:even-new}
\begin{array}{l}
\dot x=0,\qquad\dot M=0,\qquad\dot\tau=0,\\
\dot\zeta=J E^{-1}\bar\kappa,\qquad
\dot y=(s,-u)^\top(\kappa^\top\zeta),\\
J=ux_2-vx_1,\qquad\kappa\in\CC^m.
\end{array}
\end{equation}
This description holds for every nondegenerate $E$ regardless of signature.
\end{lemma}
\begin{proof}
Assume that an even field is vertical, that is, $f_x=b_M=0$.
In applying the column property to $C(w)c$ we now omit the parameter $b$ of \eqref{exc:ext:odd-parameters}. All $C$ coefficients are therefore independent of $\tau$.
Compare the coefficients of $y,\eta,\zeta,\theta$ in the first even system.
Initially, the block at $y$ in $\dot y$ is equal to $c(M)I$, where $\partial_\tau b_\tau=c(M)$, and the block at $y$ in $\dot\zeta$ is equal to zero.
So, $b_\tau=c(M)\tau+B_0(M)$.
The right-hand side of the first system is independent of $\tau$; its coefficient at $\tau$ gives $dc=0$. Positive weight excludes constant $c$.
We obtain
\begin{equation}\label{exc:ext:even-blocks}
\begin{array}{l}
\dot y=P(M)x+\mathcal R(M)\zeta,\qquad
\dot\zeta=\mathcal U(M)x+\mathcal W(M)\zeta,\\
\dot\tau=B(M),\qquad
\mathcal U=-E^{-1}\mathcal R^{\#\top},\qquad
E\mathcal W+\mathcal W^{\#\top}E=0.
\end{array}
\end{equation}

Now we use the second even system \eqref{exc:q44:eq6}.
The term of degree one in each of the variables $\zeta,\theta$ is
\[
\theta^\top\{E\partial_h\mathcal W-
       (\partial_h\mathcal W^\#)^\top E\}\zeta,
\qquad h=\pi(x\xi^\top).
\]
There are no other terms of this multidegree, since $C$ is independent of $\tau$ and $h$ depends only on $x,\xi$.
Differentiation of the last equation~\eqref{exc:ext:even-blocks} turns this expression into $2\theta^\top E(\partial_h\mathcal W)\zeta$.
The invertibility of $E$ and the presence of an open set of values of $h$ give $d\mathcal W=0$. A constant block has a weight of zero, so
\begin{equation}\label{exc:ext:rotation-zero}
\mathcal W=0.
\end{equation}
This follows from the equation itself and does not require $E$ to be positive definite.

The remaining mixed term of the second system requires
\begin{equation}\label{exc:ext:cross-pde}
\xi^\top\partial_h\mathcal R=0,
\qquad h=(x_1\xi_1,x_2\xi_1,x_1\xi_2).
\end{equation}
For each column $(r_1,r_2)^\top$ of $\mathcal R$ this is equivalent to
\[
(r_1)_u=(r_1)_v=(r_2)_v=(r_2)_s=0,
\qquad (r_1)_s+(r_2)_u=0.
\]
The first equations give $r_1=r_1(s)$ and $r_2=r_2(u)$. The last forces their derivatives to be opposite constants.
Positive weight removes the constants. Consequently,
\[
\mathcal R=(s,-u)^\top\kappa^\top,
\qquad
\mathcal U=E^{-1}\bar\kappa(-v,u),
\]
which gives \eqref{exc:ext:even-new}.

The terms that do not contain $\zeta,\theta$ specify exactly the previous system for the $P,B$ pair.
In particular, the third derivative of $B$ in each direction $h$ is zero; the openness of the set of values $h$ and positive weight give an arbitrary quadratic $B$ with $B^\#=B$.
The remaining conditions and their general solution are given in \eqref{exc:q44:eq16}--\eqref{exc:q44:eq19}.
Conversely, \eqref{exc:ext:even-new} fields satisfy \eqref{exc:ext:even-blocks}, \eqref{exc:ext:cross-pde}, and both even systems.
Thus, the enumeration is necessary and sufficient.
\end{proof}

{\it Full vertical group.}
Let $F_0,\Phi_0$ be arbitrary vertical coefficients from \eqref{exc:q44:eq21} for the original quadric. By the preceding two lemmas every positive vertical field of the extended quadric has the form
\begin{equation}\label{exc:ext:vertical-field}
\begin{array}{l}
\dot x=0,\qquad\dot M=0,\qquad\dot\zeta=V(x,M),\\
\dot y=F_0(x,M)+\mathcal A(x,M)\zeta,\\
\dot\tau=\Phi_0(x,M)+\mathcal B(M)\zeta,
\end{array}
\end{equation}
where
\begin{equation}\label{exc:ext:vertical-coefficients}
\begin{array}{l}
V=L+J E^{-1}\bar\kappa,\\
\mathcal A=\mathcal A_L+(s,-u)^\top\kappa^\top,
\qquad\mathcal B=\mathcal B_L.
\end{array}
\end{equation}
All these coefficients depend only on the fixed base $(x,M)$, and
\begin{equation}\label{exc:ext:coefficient-degrees}
\deg V\le2,\qquad
\deg\mathcal A,\deg\mathcal B\le1,\qquad
\deg F_0,\deg\Phi_0\le3.
\end{equation}

The commutator of two fields \eqref{exc:ext:vertical-field}, in the \eqref{exc:q44:eq25} convention, has zero $x,M,\zeta$ components and components
\[
\dot y=\mathcal A_2V_1-\mathcal A_1V_2,\qquad
\dot\tau=\mathcal B_2V_1-\mathcal B_1V_2.
\]
It does not depend on $\zeta,y,\tau$, so commutes with the entire vertical ideal. The ideal is nilpotent of class at most two.
In general, the commutator is nonzero. For example, if $Z_\kappa$ denotes the field \eqref{exc:ext:even-new}, then
\begin{equation}\label{exc:ext:nonzero-bracket}
[Z_\kappa,Z_\lambda]_y
=J(s,-u)^\top
  (\lambda^\top E^{-1}\bar\kappa-
   \kappa^\top E^{-1}\bar\lambda),
\end{equation}
and the other components are zero.
For $m\ge1$, $\kappa=e_1$ and $\lambda=i e_1$ this is a nonzero field of weight four.
The coefficient in brackets is purely imaginary, in accordance with the previous real parameterization of the highest even component.

Integrating \eqref{exc:ext:vertical-field} up to time one gives
\begin{equation}\label{exc:ext:vertical-flow}
\begin{array}{l}
x'=x,\qquad M'=M,\qquad \zeta'=\zeta+V,\\
y'=y+F_0+\mathcal A\zeta+\tfrac12\mathcal A V,\\
\tau'=\tau+\Phi_0+\mathcal B\zeta+\tfrac12\mathcal B V.
\end{array}
\end{equation}
At arbitrary time $\varepsilon$ the terms $V,F_0,\Phi_0,
\mathcal A\zeta,\mathcal B\zeta$ acquire a factor $\varepsilon$ and the final products a factor $\varepsilon^2/2$.
This follows first from $\zeta_\varepsilon=\zeta+\varepsilon V$ and then from the direct integration of the two remaining equations.
By \eqref{exc:ext:coefficient-degrees} the entire transformation \eqref{exc:ext:vertical-flow} has degree at most three.

The original parameters $F_0,\Phi_0$ contribute 29 real dimensions, $L$ contributes $6m$ and $\kappa$ contributes $2m$.
Therefore, the vertical ideal has the dimension $29+8m$.
Formula \eqref{exc:ext:vertical-flow} describes the entire group. The Baker--Campbell--Hausdorff series terminates after the commutator, so any composition of these flows is again the exponential of a field \eqref{exc:ext:vertical-field}.

{\it The base subgroup and completeness of the decomposition.}
The fields $X_b,Y$ in \eqref{exc:q44:eq23} and \eqref{exc:q44:eq24} lift to the extended quadric by adding
\begin{equation}\label{exc:ext:base-fields}
(X_b)_\zeta=2i\bar b x_1\zeta,\qquad Y_\zeta=u\zeta.
\end{equation}
The first formula was obtained from the odd system. The second also follows from $[X_1,X_i]=4Y$.
The rest of the coefficients are unchanged. The \eqref{exc:q44:eq25} brackets are retained, so the base subgroup is again three-dimensional over $\RR$.
Its rational expression $N_{b,t}$ agrees with \eqref{exc:q44:eq28}, with the sole addition of
\begin{equation}\label{exc:ext:base-flow}
\zeta'=\zeta/\Delta_b,
\qquad\Delta_b=1-2i\bar b x_1-(t+i|b|^2)u.
\end{equation}
One can check this formula against both systems of ordinary differential equations.
For $\exp(\varepsilon X_b)$ the denominator is $1-2i\varepsilon\bar b x_1-i\varepsilon^2|b|^2u$. The negative of its logarithmic derivative is $2i\bar b(x_1)_\varepsilon$.
For $\exp(\varepsilon tY)$, the denominator is $1-\varepsilon tu$.
The composition gives \eqref{exc:ext:base-flow} and the same common denominator.

The classification excludes positive weights above four. The field $iRx\partial_y$ from \eqref{exc:q44:eq19} still has weight four and remains nonzero.
In particular, $\ell(Q_E)=4$.
The logarithm argument preceding \eqref{exc:q44:eq27} applies unchanged. The operator $F^*-I$ raises weight, its binomial powers on finite weighted quotients are multiplicative, and their derivative at zero is a real derivation tangent to the quadric.
All components of weight above 4 are equal to zero. Thus every $F\in G_{+}(Q_E)$ is the time-one map of the analytic flow of a positive field.

The image of the projection on $(x,M)$ has already been determined, and its kernel is exactly \eqref{exc:ext:vertical-field}. First choose $N_{b,t}$ with the same projection as $F$. Then $N_{b,t}^{-1}\circ F$ fixes the base; its logarithm lies in the vertical ideal and has a flow of \eqref{exc:ext:vertical-flow}. This gives the factorization of the entire group
\begin{equation}\label{exc:ext:whole-group}
\boxed{F=N_{b,t}\circ V_{\rm ext},}
\end{equation}
where $V_{\rm ext}$ is described by \eqref{exc:ext:vertical-flow}.

Weight counting is also direct.
Weight 1 contains two real parameters $b$, twelve parameters $G_1$ and $6m$ parameters $L$.
Weight 2 contains one basic parameter, six parameters $B$, four parameters $A_{\alpha,\beta}$ and $2m$ parameters $\kappa$.
Weight three contributes six parameters from the linear function $r$, and weight four contributes one parameter from $i\lambda R$.
This proves the \eqref{exc:ext:profile} profile.

{\it Degree of the full group and sharpness of the bound.}

\begin{proof}
Let us complete the proof of Theorem~\ref{exc:ext:main}.
Denote the increments of $y,\tau$ in \eqref{exc:ext:vertical-flow} by $\widetilde F,\widetilde\Phi$.
Both polynomials have degree at most 3.
Since the base remains fixed, substitution into \eqref{exc:q44:eq28} introduces only the additional expression
\begin{equation}\label{exc:ext:K-increment}
K_V=u\widetilde F_1+s\widetilde F_2-x_1\widetilde\Phi,
\qquad\deg K_V\le4.
\end{equation}
Thus the numerators of $y',\tau'$ over the common denominator $\Delta_b^2$ have degree at most four. Over the same denominator the original base coordinates have numerators of degree at most three.
The new coordinates are
\[
\zeta'=\frac{\zeta+V}{\Delta_b}
       =\frac{\Delta_b(\zeta+V)}{\Delta_b^2};
\]
their numerators over the common denominator have degree at most three.
The decomposition of \eqref{exc:ext:whole-group} thus proves $d(G_{+}(Q_E))\le4$.

For the reverse inequality set $L=0$, $\kappa=0$ and take the real vertical parameters of the original model from \eqref{exc:q44:eq32}
\[
F_0=(-s^2+2ix_2J,\ us)^\top,\qquad
\Phi_0=2ivJ,\qquad K_V=2iJ^2.
\]
After the composition with $N_{0,t}$, where $0\ne t\in\RR$, the numerator of coordinate $y_1'$ is equal to
\[
y_1-s^2+2ix_2J-tK-2itJ^2,
\qquad K=uy_1+sy_2-x_1\tau.
\]
Its highest homogeneous part $-2itJ^2$ is nonzero and has degree 4.
The denominator $(1-tu)^2$ has no factor common to all the numerators. Indeed, the numerator $y_2'$ equals $y_2+us$ and is not divisible by $1-tu$.
The additional $\zeta/\Delta_b$ coordinates do not change this conclusion.
This gives a real element of Cremona degree exactly four.
\end{proof}

The result holds for any number of additional tangential variables and for any nondegenerate signature of the form added to the fourth component alone.
The argument does not assume that every exceptional quadric of codimension four can be reduced to \eqref{exc:ext:form}.

\paragraph{The fifth parameter.} The formulas for the base group and its extensions in this appendix have a common denominator $\Delta_b^2$ of degree at most two. The element exhibited above with reduced denominator $(1-tu)^2$, $t\ne0$, retains this degree in the extension, since its restriction to the base coordinates already has a denominator of degree two. Thus $\delta=2$, and the entire series has complete type $(n,4,4,4,2)$ for $n\ge4$.

\section{The half-spin quadric $(10,12)$ of length three and degree three}\label{app:spinor}
This appendix verifies the exceptional complete type $(10,12,3,3,3)$ of odd length listed in the table. We use the published theory of abelian extensions of graded CR algebras to determine the structure. We also give a direct analytic proof that weight four cannot occur and compute the general element.
\begingroup
\def\salg{\mathcal S}\def\Vmod{\mathcal V}
\def\Pf{\op{Pf}}\def\Skew{\op{Skew}}\def\End{\op{End}}
\def\id{\op{id}}\def\aut{\op{aut}}\def\wgt{\op{wt}}
\def\re{\op{Re}}\def\im{\op{Im}}\def\barc#1{\overline{#1}^{\,c}}
{\it Equations, notation and main result.}
Consider the coordinates
\[
z=(z_1,\ldots,z_5),\quad
\zeta=(\zeta_1,\ldots,\zeta_5)\in\CC^5,\quad
W=(w_{ij})\in\Skew_5(\CC),\quad u,v\in\CC.
\]
The independent coordinates of the matrix \(W\) are \(w_{ij}\), \(i<j\);
we set \(w_{ji}=-w_{ij}\), \(w_{ii}=0\).
The quadric \(Q\) is defined by twelve real equations
\begin{eqnarray}
\im w_{ij}
 &=&i(z_i\bar z_j-z_j\bar z_i),\qquad 1\le i<j\le5, \label{sp:eq:QW}\\
\im u
 &=&\sum_{i=1}^5(z_i\bar\zeta_i+\zeta_i\bar z_i), \label{sp:eq:Qu}\\
\im v
 &=&i\sum_{i=1}^5(z_i\bar\zeta_i-\zeta_i\bar z_i). \label{sp:eq:Qv}
\end{eqnarray}
Thus, \(\dim_{\CC}^{CR}Q=10\), the real codimension is \(12\), \(\dim_{\RR}Q=32\).

The coordinate weights are
\[
\wgt z_i=\wgt\zeta_i=1,\qquad
\wgt w_{ij}=\wgt u=\wgt v=2.
\]
By \(g=\aut Q\) we mean the full real algebra of holomorphic vector fields whose real parts are tangent to \(Q\).
We specify a vector field by its holomorphic coefficients and take real time in its flow.
We use the grading
\[
g=\bigoplus_{j=-2}^{\ell}g_j,\qquad
g_{+}=\bigoplus_{j>0}g_j,\qquad G_{+}=\exp g_{+}.
\]
In the definition of \(G_{+}\) the degree-zero component is not involved.

\begin{theorem}\label{sp:thm:main}
The quadric \eqref{sp:eq:QW}--\eqref{sp:eq:Qv} is nondegenerate. Its full algebra is
\begin{equation}
g=\bigl(\mathrm{so}(5,7)\oplus\CC\pi\bigr)\mathbin{\triangleright}\Vmod,
\qquad
\Vmod=(\Lambda^\bullet\CC^5)_{\RR},                 \label{sp:eq:full}
\end{equation}
where \(\Vmod\) is abelian, \(\CC\pi\subset g_0\) acts on it by complex scalars, and
\begin{equation}
\Vmod_j=(\Lambda^{j+2}\CC^5)_{\RR},\qquad -2\le j\le3.
\label{sp:eq:Vgrading}
\end{equation}
The profile and total dimension are
\begin{equation}
(r_{-2},r_{-1},r_0,r_1,r_2,r_3)=(12,20,48,30,20,2),
\qquad \dim_{\RR}g=132.                         \label{sp:eq:profile}
\end{equation}
In particular, \(\ell=3\), \(\dim_{\RR}G_{+}=52\), and
\begin{equation}
\boxed{d(G_{+})=3.}                               \label{sp:eq:degree}
\end{equation}
Here \(d(G_{+})\) denotes the maximum ordinary projective degree of rational transformations in \(G_{+}\) in the specified coordinates.
A generic element of \(G_{+}\) has degree \(3\).
Each element of \(G_{+}\) is determined by its ordinary \(2\)-jet at the origin. The ordinary \(1\)-jet does not suffice. The nilpotency class of
\(G_{+}\) equals \(3\).
\end{theorem}

{\it Nondegeneracy.}
Set \(Z=(z,\zeta)\), \(w=(W,u,v)\) and write the quadric as
\(\im w=H(Z,\bar Z)\). The ten forms in \eqref{sp:eq:QW} are linearly independent. The two mixed forms \eqref{sp:eq:Qu} and \eqref{sp:eq:Qv} are independent of each other and of the first ten, as their off-diagonal blocks show.
All twelve Hermitian forms are independent.

The matrix of the form \eqref{sp:eq:Qu} is
\[
\left(\begin{array}{cc}0&I_5\\I_5&0\end{array}\right)
\]
and is invertible. Thus the common kernel of the forms is trivial.
Both nondegeneracy conditions are satisfied.

{\it Three different numerical characteristics.}
The length \(\ell\) refers to the weights of the fields. The order of the determining jet refers to the ordinary Taylor expansion of a map.
The degree \(d(G_{+})\) is computed after bringing the coordinates to a common denominator and cancelling common factors.
In computing the last degree \emph{each} of the coordinates
\(z_i,\zeta_i,w_{ij},u,v\) has ordinary degree \(1\).

For a rational map
\[
F=(P_1/R,\ldots,P_{22}/R),\qquad
\gcd(R,P_1,\ldots,P_{22})=1,
\]
the degree is the maximum of the ordinary degrees of these polynomials.
Equivalently, it is the degree of the reduced homogeneous representation of the extension of \(F\) to \(\mathbb P^{22}\).
Invertible constant linear changes of coordinates preserve degree.

{\it Pfaffian fields of weight three}

Set
\begin{equation}
p_i(W)=(-1)^{i+1}\Pf(W_{\widehat i}),\qquad
S(z,W)=\sum_{i=1}^5z_ip_i(W),                    \label{sp:eq:pS}
\end{equation}
where \(W_{\widehat i}\) is obtained by deleting row and column \(i\). Explicitly,
\begin{eqnarray*}
p_1&=&w_{23}w_{45}-w_{24}w_{35}+w_{25}w_{34},\\
p_2&=&-w_{13}w_{45}+w_{14}w_{35}-w_{15}w_{34},\\
p_3&=&w_{12}w_{45}-w_{14}w_{25}+w_{15}w_{24},\\
p_4&=&-w_{12}w_{35}+w_{13}w_{25}-w_{15}w_{23},\\
p_5&=&w_{12}w_{34}-w_{13}w_{24}+w_{14}w_{23}.
\end{eqnarray*}
For columns \(x,y\) we use the notation
\(x\wedge y=xy^T-yx^T\).

\begin{lemma}\label{sp:lem:pf}
For \(a=z\wedge\chi\) and any \(t\in\CC\) the following identities hold
\begin{equation}
z^Tp(W+ta)=z^Tp(W),\qquad
\chi^Tp(W+ta)=\chi^Tp(W).                        \label{sp:eq:pfshift}
\end{equation}
\end{lemma}
\begin{proof}
Let \(\Omega=\sum_{i<j}w_{ij}e_i\wedge e_j\).
The polynomial \(S(z,W)\) is the coefficient in the form
\(z\wedge\Omega\wedge\Omega/2\) of
\(e_1\wedge\cdots\wedge e_5\).
Upon replacing \(\Omega\) by \(\Omega+t z\wedge\chi\) every new term contains the repeated factor \(z\) and hence vanishes.
The second equality is proved with \(\chi\) instead of \(z\).
\end{proof}

{\it The field and its full flow.}
For \(\lambda\in\CC\) consider the field
\begin{equation}
\mathcal X_\lambda
=\lambda p(W)^T\frac{\partial}{\partial\zeta}
+2i\bar\lambda S(z,W)\frac{\partial}{\partial u}
-2\bar\lambda S(z,W)\frac{\partial}{\partial v}.   \label{sp:eq:topfield}
\end{equation}
Each term has weight \(3\).
Because the field leaves \(z,W\) fixed, its flow at time \(t\in\RR\) equals
\begin{equation}\label{sp:eq:topflow}\begin{array}{l}
z'=z,\qquad  W'=W,\\
\zeta'=\zeta+t\lambda p(W),\\
u'=u+2it\bar\lambda S(z,W),\qquad 
v'=v-2t\bar\lambda S(z,W).                      
\end{array}\end{equation}

We check directly that the quadric is preserved, independently of the Tanaka prolongation.
Set
\begin{equation}
U=u+iv,\qquad V=u-iv.                           \label{sp:eq:UV}
\end{equation}
Its equations are equivalent to
\begin{equation}
\bar W=W+2z\wedge\bar z,\quad
U-\bar V=4i\zeta^T\bar z,\quad
V-\bar U=4iz^T\bar\zeta.                        \label{sp:eq:Qcomplex}
\end{equation}
The flow \eqref{sp:eq:topflow} becomes
\begin{equation}
\zeta'=\zeta+t\lambda p(W),\qquad
U'=U,\qquad V'=V+4it\bar\lambda S(z,W).          \label{sp:eq:topUV}
\end{equation}
On \(Q\), by Lemma~\ref{sp:lem:pf},
\[
\overline{S(z,W)}
=\bar z^Tp(\bar W)=\bar z^Tp(W).
\]
Therefore, the increments of both sides of the second equality \eqref{sp:eq:Qcomplex} coincide; the third equality is obtained by conjugation. The first equality remains unchanged.

So, \(\mathcal X_\lambda\in g_3\), and
\(\mathcal X_1,\mathcal X_i\) are linearly independent over the reals.
This alone implies \(\dim_{\RR}g_3\ge2\).
For \(t\lambda\ne0\) the flow \eqref{sp:eq:topflow} is a polynomial automorphism of ordinary degree \(3\).
To obtain its inverse, replace \(t\) by \(-t\).

{\it The full Tanaka prolongation.}
The quadric in coordinates \((z,W)\), defined by \eqref{sp:eq:QW} has full algebra
\(\salg=\mathrm{so}(5,7)\) with the standard CR grading of depth \(2\); this is the base used in the orthogonal construction in \cite[Section 5]{GM22}.
Its profile is
\[
(\dim\salg_{-2},\dim\salg_{-1},\dim\salg_0,
\dim\salg_1,\dim\salg_2)=(10,10,26,10,10),
\]
moreover
\[
\salg_0=\mathrm{gl}(5,\RR)\oplus\mathrm{so}(2).
\]

Take the complex half-spin module
\(\Lambda^\bullet\CC^5\) for \(\salg\), regarded henceforth as a real module. Its complex dimension is \(32\),
and its real dimension is \(64\).
If \(N\) denotes the exterior degree operator, the grading element of the base acts by
\[
\rho(E_{\salg})=N-\frac52.
\]
Shifting the module grading gives
\[
E=E_{\salg}+\frac12\pi,\qquad E|_{\Vmod}=N-2,
\]
which is precisely \eqref{sp:eq:Vgrading}.
Here \(\pi\) is the identity on \(\Vmod\) and zero on \(\salg\).

We explain how the negative part corresponds to the equations of the quadric.
In the Fock model let \(P=(-1)^N\), and let \(\iota_a\)
denote contraction of an exterior form with \(a\in\RR^5\).
The negative direction \(x=a+ib\in\salg_{-1}\simeq\CC^5\)
acts, with compatible normalizations, by the operator
\begin{equation}
\rho(x)=\iota_a+iP\iota_b.                      \label{sp:eq:focknegative}
\end{equation}
On \(\Lambda^1\CC^5\) this is contraction with \(x\), on
\(\Lambda^2\CC^5\) -- it is contraction with \(\bar x\).
If \(y\in\Vmod_{-1}=\CC^5_{\RR}\), the mixed bracket has complex value \(x^Ty\in\Vmod_{-2}=\CC_{\RR}\).
The complex structure on the module summand is \(-i\),
so the holomorphic coordinate is \(\zeta=\bar y\).
After a fixed choice of basis in the two real normal directions, the real and imaginary parts of the mixed bracket give \eqref{sp:eq:Qu} and \eqref{sp:eq:Qv}.
Any two directions in the module commute.

{\it CR admissibility and completeness.}
We apply the results of Altomani and Nacinovich \cite{AN}.
At the beginning of their Section 3, they define the prolongation as the
\emph{maximal transitive CR prolongation of the negative part}. Thus the theorem applied below identifies the entire algebra and establishes completeness.

On a half-spin module, the element that defines the complex structure of the base acts as
\[
\rho(J_{\salg})=\frac{i}{2}P.
\]
The operator
\begin{equation}
J=\rho(J_{\salg})-\frac i2\pi                    \label{sp:eq:Jmodule}
\end{equation}
vanishes on \(\Lambda^0\CC^5\oplus\Lambda^2\CC^5\) and equals
\(-i\) on \(\Lambda^1\CC^5\).
Thus, the criterion of Proposition 3.19 of \cite{AN} holds:
\(\Vmod_{-2}\ne0\), \(\Vmod_{-1}\ne0\), and
\(\rho(J_{\salg})-ik\pi\) vanishes on
\(\Vmod_{-2}\oplus\Vmod_0\) for \(k=1/2\).

Contractions show that the module is fundamental and nondegenerate. The contractions \(\Lambda^1\to\Lambda^0\) span
\(\Vmod_{-2}\), and every nonzero exterior form of positive degree has a nonzero contraction. The latter also proves transitivity in nonnegative degrees.
The representation is faithful because \(\salg\) is simple and acts nontrivially.

For the application of the theorem, it is essential to establish
\emph{real} irreducibility and complex type.
The real volume element \(\omega\) of the Clifford algebra
\(\mathrm{Cl}(5,7)\) satisfies
\[
\omega^2=(-1)^{12\cdot11/2+7}=-1.
\]
On the chosen complex half-spin module it acts by \(i\) or \(-i\). Moreover, \(\omega\) is a product of real bivectors and belongs to the real associative algebra generated by the action of \(\salg\).
Therefore, any real invariant subspace is automatically complex. The complex irreducibility of the half-spin module gives its real irreducibility.
The same argument and Schur's lemma over the complex numbers show that
\begin{equation}
\End_{\salg,\RR}(\Vmod)=\CC.                       \label{sp:eq:commutant}
\end{equation}

The semisimple transitive nondegenerate CR algebra of depth \(2\)
\(\salg\) is itself a Levi--Tanaka algebra.
By Proposition 3.7 of \cite{AN}, this faithful nondegenerate extension is \emph{proper} in the sense that its full prolongation has no nonzero semisimple ideal.
Theorem 3.8(ii) of \cite{AN}, applied to this irreducible real module of complex type, now gives \eqref{sp:eq:full}. The two additional real directions
\(\CC\pi\) occur only in degree \(0\).

{\it Profile.} The table shows the real dimensions.
\begin{center}
\begin{tabular}{c|rrrrrr|r}
Component & \(-2\)&\(-1\)&\(0\)&\(1\)&\(2\)&\(3\)& Total\\ \hline
\(\mathrm{so}(5,7)\)&10&10&26&10&10&0&66\\
\(\Vmod\)&2&10&20&20&10&2&64\\
\(\CC\pi\)&0&0&2&0&0&0&2\\ \hline
\(g\)&12&20&48&30&20&2&132
\end{tabular}
\end{center}
The row for the module follows from
\(\dim_{\RR}\Vmod_j=2\binom5{j+2}\).
Consequently, \(g_3=\Vmod_3\simeq\CC_{\RR}\),
and \(g_j=0\) for \(j\ge4\).
The fields \eqref{sp:eq:topfield} exhaust \(g_3\).

\begin{corollary}
The implication \(g_3\ne0\Longrightarrow g_4\ne0\) fails for the full algebras of nondegenerate CR quadrics.
\end{corollary}

{\it Degree-zero component in coordinates.}
As a check on the structural description, we compute the linear part.
The Hermitian forms defining the quadric have matrices
\[
\left(\begin{array}{cc}iA&bI_5\\\bar bI_5&0\end{array}\right),
\qquad A\in\Skew_5(\RR),\quad b\in\CC.
\]
The matrix \(C_0\) of the linear part of the field with respect to \(Z=(z,\zeta)\)
in \(g_0\) has the form
\begin{equation}
C_0=
\left(\begin{array}{cc}
M+irI_5&0\\
R&-M^T+irI_5+\gamma I_5
\end{array}\right),                                 \label{sp:eq:g0matrix}
\end{equation}
where
\[
M\in\mathrm{Mat}_5(\RR),\quad r\in\RR,\quad
\gamma\in\CC,\quad R\in\Skew_5(\CC).
\]
Preservation of the space of forms uniquely determines the action on the normal coordinates. The number of parameters is
\(25+1+2+20=48\), in accordance with the table.

{\it Direct analytic proof that weight four is absent}


\begin{lemma}[Verification of the degree-zero component]
The matrices of the linear $z,\zeta$-components of elements of $g_0$ are precisely those of the form \eqref{sp:eq:g0matrix}.
\end{lemma}
\begin{proof}
The Hermitian matrices of the Levi forms constitute the space
\[
 \mathcal L=\left\{
 \left(\begin{array}{cc}iA&bI_5\\ \bar bI_5&0\end{array}\right):
 A\in\Skew_5(\RR),\quad b\in\CC\right\}.
\]
Write the linear matrix as $C=\left(\begin{array}{cc}P&Q\\ R&S\end{array}\right)$.
The condition $C^{\dagger}H+HC\in\mathcal L$ for all $H\in\mathcal L$, applied to matrices with $b=0$, gives $iAQ\in\CC I_5$ for all $A$.
The skew-symmetric matrix of order $5$ is degenerate, so this scalar is zero. Hence $AQ=0$ for all $A$, i.e. $Q=0$.
If $P=M+iN$, where $M,N$ are real, then the upper left block gives $N^tA=AN$ for all real skew-symmetric $A$.
Substituting $A=E_{ij}-E_{ji}$ first eliminates the off-diagonal elements of $N$, and then shows the equality of all its diagonal elements. Hence $P=M+irI_5$, $r\in\RR$.
Two matrices with $A=0$ and $b=1,i$ give
\[
 S=-P^\dagger+\gamma I_5,
 \qquad R^t=-R,
 \qquad \gamma\in\CC.
\]
Substitution back into the equations checks the sufficiency of these conditions.
The normal linear component is uniquely defined by the matrix $C$, since the Levi forms are linearly independent.
\end{proof}

\begin{proposition}[Direct analytic proof]
For the quadric of type $(10,12)$ considered here we have $g_4=0$. Therefore, $g_j=0$ for all $j\geq4$.
\end{proposition}
\begin{proof}
We use the full normal form for homogeneous vector fields on the quadric \cite[Proposition~1]{B22}. The field $X\in g_4$ has the form
\[
 \dot Z=C_2(w)Z,\qquad \dot w=b_3(w),
 \qquad Z=(z,\zeta),\quad w=(W,u,v),
\]
where $C_2$ is quadratic in $w$ and $b_3$ is a homogeneous cubic map with real coefficients. The first tangency system reads
\[
 Db_3(w)[H(Z,\bar Z)]
 =H(C_2(w)Z,\bar Z)+H(Z,\overline{C_2(w)}\bar Z)
 \qquad(w\in\RR^{12}).
\]
This system shows that for each real $w$ the
\emph{pair} $(C_2(w),Db_3(w))$ defines an element of $g_0$.
By the preceding lemma,
\[
 \dot z=(M(w)+ir(w)I_5)z,
 \qquad
 \dot\zeta=R(w)z+
 \bigl(-M(w)^t+ir(w)I_5+\gamma(w)I_5\bigr)\zeta.
\]
Here $M,r$ have real coefficients and $R^t=-R$.

\smallskip
\noindent\textit{Projection onto the orthogonal base.}
Denote the ten $W$-components of $b_3$ by $b_{\rm bas}$.
The same first system gives
\[
 \partial_u b_{\rm bas}=\partial_v b_{\rm bas}=0,
 \qquad
 D_Wb_{\rm bas}(W)[T]=M(w)T+TM(w)^t
 \quad(T\in\Skew_5(\CC)).
\]
The action of $M\mapsto(T\mapsto MT+TM^t)$ on $\Lambda^2\CC^5$ is faithful. So $b_{\rm bas}=b_{\rm bas}(W)$ and $M=M(W)$.
We must separately rule out dependence of $r$ on $u,v$.

Complexify the equations of the quadric. The variables $z,\zeta,\chi,\eta$ are independent, with $\chi,\eta$ replacing $\bar z,\bar\zeta$. Define $a=z\wedge\chi=z\chi^t-\chi z^t$.
Then $\bar W=W+2a$, and tangency to the base equations gives
\[\begin{array}{l}
 b_{\rm bas}(W)-b_{\rm bas}(W+2a)
 =-2\bigl(M(W)z\wedge\chi+z\wedge M(W+2a)\chi\\
          +i\bigl(r(w)-r(\bar w)\bigr)a\bigr).
\end{array}\]
Fix $z,\chi$ with $a\ne0$. By varying $\zeta,\eta$ independently we can prescribe both normal variables $\bar U,\bar V$ arbitrarily, by \eqref{sp:eq:Qcomplex}.
All the terms of the latter equality, except $r(\bar w)a$, are independent of them. Therefore, $r_u=r_v=0$, that is, $r=r(W)$.
Thus $(\dot z,\dot W)$ indeed defines a vector field of weight $4$ on the base quadric \eqref{sp:eq:QW}. The full algebra of this base is the $|2|$-graded algebra $\mathrm{so}(5,7)$ \cite{GM22}. Hence
\[
 M=r=b_{\rm bas}=0.
\]
The vertical field $\dot\zeta=R(w)z+\gamma(w)\zeta$, $\dot z=\dot W=0$ remains.

\smallskip
\noindent\textit{Vertical identity.}
In coordinates $U=u+iv$, $V=u-iv$ write
\[
 \dot U=B(W,U,V),\qquad
 \dot V=\bar B(W,V,U),
\]
where the bar over $B$ denotes conjugation of the coefficients.
The polynomial $B$ is homogeneous of ordinary degree $3$.
Let us define $t=\zeta^t\chi$, $s=z^t\eta$. Equations \eqref{sp:eq:Qcomplex} have the form
\[
 \bar W=W+2a,\qquad
 \bar V=U-4it,\qquad \bar U=V-4is.
\]
Tangency to the equation $U-\bar V=4i\zeta^t\chi$ gives the polynomial identity
\begin{equation}
 \begin{array}{rl}
 B(W,U,V)&-B(W+2a,U-4it,V-4is)\\
 &=4i\chi^tR(w)z+4i\gamma(w)t.
 \end{array}
 \label{sp:eq:analytic-vertical-identity}
\end{equation}
For $\chi=0$, the value of $s$ is arbitrary, from which $B_V=0$.
For $z=0$, the value of $t$ is arbitrary, so $B_{UU}=0$ and $\gamma=B_U$.
Comparing terms linear in $z$ at $\zeta=0$ gives
\[
 \frac{\partial B}{\partial w_{ij}}=2iR_{ij}
 \quad(i<j).
\]
Therefore, \eqref{sp:eq:analytic-vertical-identity} is equivalent to
\begin{equation}
 B(W+2a,U-4it)
 =B(W,U)+2D_WB(W,U)[a]-4itB_U(W,U).
 \label{sp:eq:analytic-B-identity}
\end{equation}
Since $B_{UU}=0$, the derivative $B_U$ depends only on $W$.
Comparison of coefficients at $t$ gives $B_U(W+2a)=B_U(W)$ for all decomposable $a$.
They span $\Lambda^2\CC^5$, so $B_U$ is constant.
But $B_U$ is homogeneous of degree $2$, so $B_U=0$.
Thus $B=B(W)$, and \eqref{sp:eq:analytic-B-identity} implies
\[
 D^2B(W)[a,a]=0
 \qquad\text{for all }W\text{ and decomposable }a.
\]

\smallskip
\noindent\textit{Last step: $\Lambda^6\CC^5=0$.}
Let $T$ be the symmetric trilinear polarization of $B$.
The resulting condition means $T(a,a,c)=0$ for all decomposable $a$ and all $c$. Polarizing in the decomposable bivectors $u\wedge v$ and $u\wedge w$, whose sum is also decomposable, gives
\[
 T(u\wedge v,u\wedge w,c)=0.
\]
Therefore, the six-linear form
\[
 \Phi(v_1,\ldots,v_6)
 =T(v_1\wedge v_2,v_3\wedge v_4,v_5\wedge v_6)
\]
vanishes whenever any two arguments coincide.
Within each pair this follows from the exterior product. For indices in different pairs it follows from the last identity and the symmetry of $T$. Thus $\Phi$ is totally skew-symmetric and hence belongs to $\Lambda^6(\CC^5)^*=0$.
Hence $T=B=0$, then $R=\gamma=0$ and $X=0$.
So, $g_4=0$. By transitivity of the prolongation, $[g_{j+1},g_{-1}]\subset g_j=0$ implies $g_{j+1}=0$. Thus all higher weight components vanish.
\end{proof}

{\it Full positive group and its degree}
Here the degree of a rational transformation is the ordinary projective degree of the corresponding Cremona transformation of $\mathbb P^{22}$. Each coordinate has ordinary degree $1$.
The weight grading $\operatorname{wt}(z,\zeta)=1$, $\operatorname{wt}(W,u,v)=2$ is used only to describe the algebra $g$ and its positive part. Set
\[
 G_{+}=\exp(g_1\oplus g_2\oplus g_3),\qquad
 d(G_{+})=\max_{F\in G_{+}}\deg F.
\]
In the notation of \eqref{sp:eq:UV} we make one more constant linear change of coordinates.
\begin{equation}
 X=\left(\begin{array}{cc}W&z\\-z^t&0\end{array}\right)\in\Skew_6(\CC),
 \qquad r=\binom{\zeta}{U/(2i)}\in\CC^6,
 \qquad s=V.
 \label{sp:eq:gr-coordinates}
\end{equation}
This preserves the ordinary projective degree. For columns $x,y$, we agree to write $x\wedge y=xy^t-yx^t$.

{\it Identifying the two positive summands.}
Let $H$ be the infinitesimal generator of the real dilations
\[
 (z,W,\zeta,U,V)\longmapsto
 (z,W,e^t\zeta,e^tU,e^tV),\qquad t\in\RR.
\]
These dilations preserve the quadric by \eqref{sp:eq:Qcomplex} and commute with the grading dilations, so $H\in g_0$.
With our convention for the bracket, $\operatorname{ad}(-H)$ acts on the negative part as zero on $\salg_-$ and as the identity on $\Vmod_-$.
Indeed, evaluation at the origin identifies the negative part with the tangent space of the quadric there.
For a negative field $Y$ we have $[-H,Y](0)=H'(0)Y(0)$.
Under the identification of the negative part above, the base directions are precisely those in $(z,W)$ and the module directions are those in $(\zeta,U,V)$.
Thus $-H$ and $\pi$ have the same adjoint action on $g_{-1}$, and transitivity gives $-H=\pi$.
It follows from \eqref{sp:eq:full} that the eigenspaces of $\operatorname{ad}(-H)$ on $g_+$ for the eigenvalues $1$ and $0$ are respectively
\[
 \Vmod_+=\Vmod_1\oplus\Vmod_2\oplus\Vmod_3,
 \qquad \salg_+=\salg_1\oplus\salg_2.
\]

{\it Abelian vertical subgroup.}
Choose independently
\[
 \tau\in\Lambda^3(\CC^5)^*,\qquad
 \beta\in\Lambda^4(\CC^5)^*,\qquad \lambda\in\CC.
\]
Extend the coefficients $\tau_{ijk}$ to all indices by skew-symmetry.
Define the vector-valued and scalar polynomials
\begin{eqnarray}
 q_i(W)&=&\sum_{j<k}\tau_{ijk}w_{jk}+\lambda p_i(W),
 \qquad i=1,\ldots,5,
 \label{sp:eq:gr-q}\\
 b(W)&=&\sum_{i<j<k<l}
 \beta_{ijkl}\Pf\bigl(W_{\{i,j,k,l\}}\bigr).
 \label{sp:eq:gr-b}
\end{eqnarray}
Here the $p_i$ are defined in \eqref{sp:eq:pS}. Suppose that $K_b(W)$ is a skew-symmetric matrix for which
\[
 (K_b)_{ij}=\frac{\partial b}{\partial w_{ij}}\quad(i<j).
\]
The bars in $\barc{q}(W)$ and $\barc{b}(W)$ conjugate the polynomial coefficients while leaving the argument $W$ unchanged.

Consider the transformation
\begin{equation}
 \begin{array}{rl}
 z'&=z,\qquad W'=W,\\
 \zeta'&=\zeta+q(W)+\frac{1}{2i}K_b(W)z,\\
 U'&=U+b(W),\\
 V'&=V+\barc{b}(W)+4i\,z^t\barc{q}(W).
 \end{array}
 \label{sp:eq:gr-vertical}
\end{equation}
In \eqref{sp:eq:gr-coordinates} coordinates, it has the form
\begin{equation}
 \begin{array}{rl}
 T:\quad& X'=X,\qquad r'=r+Q(X),\qquad s'=s+F(X),\\
 &\deg Q\le2,\qquad \deg F\le3.
 \end{array}
 \label{sp:eq:gr-vertical-short}
\end{equation}

\begin{lemma}
The transformations \eqref{sp:eq:gr-vertical} preserve the quadric and form a real abelian group of dimension $32$. This is the entire subgroup $\exp(\Vmod_1\oplus\Vmod_2\oplus\Vmod_3)$ in the decomposition \eqref{sp:eq:full}.
\end{lemma}

\begin{proof}
On the quadric set $\chi=\bar z$ and $T_0=W+2z\wedge\chi=\bar W$.
Exterior algebra gives the identities
\begin{equation}
 \chi^tq(T_0)=\chi^tq(W),\qquad
 z^tq(T_0)=z^tq(W),\qquad
 b(T_0)-b(W)=-2\chi^tK_b(W)z.
 \label{sp:eq:gr-exterior-identities}
\end{equation}
Indeed, adding $2z\wedge\chi$ to $W$ does not change the contraction with the exterior factor $z$ or $\chi$. For the last identity expand the quadratic Pfaffians and use $(z\wedge\chi)\wedge(z\wedge\chi)=0$.

The first transverse equation of \eqref{sp:eq:Qcomplex} is written as $U-\bar V=4i\zeta^t\chi$. After the substitution of \eqref{sp:eq:gr-vertical}, the difference between its left and right parts changes by
\[
 b(W)-b(T_0)+4i\chi^tq(T_0)-4i\chi^tq(W)
 -2\chi^tK_b(W)z=0.
\]
The conjugate equation is preserved at the same time. The base equations are preserved because $z,W$ remain unchanged.

Parameters are added in the composition; the inverse transformation is obtained by changing their signs. The dimension is $2\binom53+2\binom54+2=32$. The independence of the parameters is seen sequentially from $b(W)$, the $W$-linear part of $q(W)$ and its quadratic part.
Their weights are $2,1,3$, respectively.
Every infinitesimal generator $Y$ of \eqref{sp:eq:gr-vertical} differentiates only in the $\zeta,U,V$ directions and has coefficients depending only on $z,W$. Hence $[-H,Y]=Y$, so all these generators lie in $\Vmod_+$.
By \eqref{sp:eq:Vgrading}, $\dim_\RR\Vmod_+=20+10+2=32$. The generators therefore span $\Vmod_+$, and the subgroup is $\exp(\Vmod_+)$.
\end{proof}

{\it A twenty-dimensional subgroup acting on the base.}
The parameters of the next subgroup are $\alpha\in\CC^5$ and $B\in\Skew_5(\RR)$. Introduce the matrices
\begin{equation}
 \begin{array}{rl}
 L=L(\alpha)&=\left(\begin{array}{cc}I_5&0\\\alpha^t&1\end{array}\right),
 \qquad M=I_6+CX,\\
 C=C(\alpha,B)&=
 \left(\begin{array}{cc}
 B+\bar\alpha\wedge\alpha&2\bar\alpha\\
 -2\bar\alpha^t&0
 \end{array}\right).
 \end{array}
 \label{sp:eq:gr-LC}
\end{equation}
For arbitrary skew-symmetric matrices $C,X$ of order $6$ set
\begin{equation}
 \Delta(C,X)=
 \sum_{\substack{I\subset\{1,\ldots,6\}\\ |I|\text{ is even}}}
 (-1)^{|I|/2}\Pf(C_I)\Pf(X_I).
 \label{sp:eq:gr-delta}
\end{equation}
Pfaffians of empty matrices are considered equal to $1$.
Expanding the Pfaffian of the skew-symmetric block matrix $\left(\begin{array}{cc}C&-I_6\\I_6&X\end{array}\right)$ gives
\begin{equation}
 \Delta(C,X)^2=\det(I_6+CX),\qquad
 \Delta(C,0)=1,\qquad \deg_X\Delta\le3.
 \label{sp:eq:gr-delta-square}
\end{equation}
Thus the denominator below is a uniquely determined polynomial, with no choice of square root involved.

Define the rational transformation
\begin{equation}
 \mathcal N_{\alpha,B}:\quad
 \begin{array}{rl}
 X'&=LX(I_6+CX)^{-1}L^t,\\
 r'&=\frac{L^{-t}(I_6+CX)r}{\Delta(C,X)},\\
 s'&=\frac{s}{\Delta(C,X)}.
 \end{array}
 \label{sp:eq:gr-base-group}
\end{equation}
It is regular in a neighborhood of the origin.

\begin{lemma}
The transformations \eqref{sp:eq:gr-base-group} form a real two-step nilpotent group of dimension $20$, preserve the quadric and realize the positive part $\salg_1\oplus\salg_2$.
\end{lemma}

\begin{proof}
Direct multiplication of matrices gives the law of composition
\begin{equation}
 \begin{array}{rl}
 \mathcal N_{\alpha,B}\circ\mathcal N_{\alpha',B'}
 &=\mathcal N_{\alpha'',B''},\\
 \alpha''&=\alpha+\alpha',\\
 B''&=B+B'+\bar\alpha\wedge\alpha'-\bar\alpha'\wedge\alpha.
 \end{array}
 \label{sp:eq:gr-base-law}
\end{equation}
The last matrix in parameter $B$ is real. The required identity for the denominators follows from \eqref{sp:eq:gr-delta-square}, since both sides have the same square and both equal $1$ at $X=0$. The inverse is $\mathcal N_{-\alpha,-B}$. Formula \eqref{sp:eq:gr-base-law} shows that the group has dimension $2\cdot5+\binom52=20$ and nilpotency class two.

To check the preservation of the quadric, it suffices to check the generators at $B=0$. The infinitesimal generator $\mathcal L_\alpha$ has the form
\begin{equation}
 \begin{array}{rl}
 \dot z&=W\alpha+2(\bar\alpha^tz)z,\qquad
 \dot W=2(W\bar\alpha)\wedge z,\\
 \dot\zeta&=\frac i2\alpha U-2\bar\alpha(z^t\zeta)
                +2(\bar\alpha^tz)\zeta,\\
 \dot U&=-4i\bar\alpha^tW\zeta,\qquad
 \dot V=2(\bar\alpha^tz)V.
 \end{array}
 \label{sp:eq:gr-generator}
\end{equation}
Substitution into the base equation $W-\bar W+2z\wedge\bar z=0$ gives zero.
Using this equation, we find that the derivative of $U-\bar V-4i\zeta^t\bar z$ along the real flow \eqref{sp:eq:gr-generator} is
\[
 2(\alpha^t\bar z)
 \bigl(U-\bar V-4i\zeta^t\bar z\bigr).
\]
The conjugate equation is checked simultaneously. Thus $\mathcal L_\alpha$ is tangent to the quadric. Its weight is equal to $1$.
Their brackets generate all directions $B\in\Skew_5(\RR)$. Real $\alpha,\alpha'$ already suffice, since the matrices $\alpha\wedge\alpha'$ span $\Skew_5(\RR)$. These directions have the weight of $2$.
Hence the entire group \eqref{sp:eq:gr-base-group} preserves the quadric.
In the coordinates \eqref{sp:eq:gr-coordinates}, the dilations generated by $H$ fix $X$ and multiply both $r$ and $s$ by $e^t$.
Formula \eqref{sp:eq:gr-base-group} commutes with these dilations. Its infinitesimal generators thus belong to the zero eigenspace $\salg_+$ of $\operatorname{ad}(-H)$.
Since $\dim_\RR\salg_+=10+10=20$, they span $\salg_+$. The subgroup is connected and hence equals $\exp(\salg_+)$.
\end{proof}

{\it Generic element and exact degree.}
By \eqref{sp:eq:full}, $\Vmod_+$ is an ideal of $g_+$ and $g_+=\salg_+\oplus\Vmod_+$ as a vector space.
The exponential map is bijective on the nilpotent algebra $g_+$, and the projection onto $\salg_+$ induces a group homomorphism onto $\exp(\salg_+)$ by the Baker--Campbell--Hausdorff formula.
Its kernel is $\exp(\Vmod_+)$ and its restriction to $\exp(\salg_+)$ is the identity.
Consequently, every element of $G_+$ has a unique factorization $\mathcal N_{\alpha,B}\circ T_{\tau,\beta,\lambda}$.
Thus, the formulas above give all $20+32=52$ real parameters.

To control the ordinary degree, we must eliminate the matrix inverse in \eqref{sp:eq:gr-base-group}. For now treat the entries $c_{ij}$ above the diagonal of an arbitrary skew-symmetric matrix $C$ as independent. Differentiating \eqref{sp:eq:gr-delta-square} gives, for $i<j$,
\begin{equation}
 \frac{\partial\Delta}{\partial c_{ij}}
 =-\Delta\,[X(I_6+CX)^{-1}]_{ij}.
 \label{sp:eq:gr-delta-derivative}
\end{equation}
Indeed, the logarithmic derivative of the determinant is equal to $\tr((I_6+CX)^{-1}(\partial C)X)$, and the matrix $X(I_6+CX)^{-1}$ is skew-symmetric. We denote by $N(C,X)$ a skew-symmetric polynomial matrix with elements
\begin{equation}
 \begin{array}{rl}
 N_{ij}(C,X)&=-\frac{\partial\Delta(C,X)}{\partial c_{ij}}
                \quad(i<j),\\
 X(I_6+CX)^{-1}&=\frac{N(C,X)}{\Delta(C,X)},
 \qquad \deg_XN_{ij}\le3.
 \end{array}
 \label{sp:eq:gr-numerator}
\end{equation}
Only now do we substitute $C=C(\alpha,B)$.

The general element of the full positive group therefore has the form
\begin{equation}
 \boxed{\begin{array}{rl}
 X'&=\frac{L\,N(C,X)L^t}{\Delta(C,X)},\\
 r'&=\frac{L^{-t}(I_6+CX)\bigl(r+Q(X)\bigr)}{\Delta(C,X)},\\
 s'&=\frac{s+F(X)}{\Delta(C,X)}.
 \end{array}}
 \label{sp:eq:gr-full-map}
\end{equation}

\begin{theorem}
For the quadric of type $(10,12)$ under consideration,
\begin{equation}
 \boxed{d(G_{+})=3.}
 \label{sp:eq:gr-degree-three}
\end{equation}
Moreover, a generic element of $G_{+}$ has degree $3$.
\end{theorem}

\begin{proof}
In \eqref{sp:eq:gr-full-map} the denominator and the base numerators have degree at most $3$. The matrix $I_6+CX$ is linear in coordinates and $\deg Q\le2$, so the $r'$ numerator also has degree at most $3$.
Finally, $\deg(s+F)\le3$. Cancelling common factors and homogenizing gives $\deg G\le3$ for every $G\in G_{+}$.
The \eqref{sp:eq:topflow} flow has degree $3$, which already proves sharpness.

To prove the assertion about a generic element, note that
\[
 \Delta_3(C,X)=-\Pf(C)\Pf(X)
             =-\Pf(C)S(z,W).
\]
The condition $\Pf(C)\ne0$ can be met. Take $\alpha=e_5/2$ and $B=J_{12}+J_{34}$, where $J_{ij}=E_{ij}-E_{ji}$. Then $C=J_{12}+J_{34}+J_{56}$ and $\Pf(C)=1$.
That is $\deg\Delta=3$. The polynomial $s+F(X)$ is coprime to $\Delta(C,X)$ since the coefficient of the independent coordinate $s$ is $1$ and the denominator is independent of $s$. Hence there is no cancellation and the degree is $3$. Thus, the maximum degree of the reduced common denominator is also equal to three: $\delta=3$. $\Pf(C)\ne0$ defines an open dense set of real parameters.
\end{proof}

{\it Jets and nilpotency class.}
We write $j^k_0$ for the ordinary jet of order $k$, with all coordinates assigned degree one.
Let $q_{\mathrm{lin}}(W)$ be the linear part of the vector $q(W)$ in \eqref{sp:eq:gr-q}, so that $(q_{\mathrm{lin}})_i(W)=\sum_{j<k}\tau_{ijk}w_{jk}$.
Define $G_{\ge2}=\exp(g_2\oplus g_3)$.

\begin{proposition}
An element of $G_{+}$ is uniquely determined by its second jet, but its first jet does not suffice. More precisely,
\[
 \begin{array}{c}
 \ker(j^1_0|_{G_{+}})=G_{\ge2},\qquad
 \dim_\RR\ker(j^1_0|_{G_{+}})=22,\\
 \ker(j^2_0|_{G_{+}})=\{\id\}.
 \end{array}
\]
\end{proposition}

\begin{proof}
The first jet of \eqref{sp:eq:gr-full-map} has the form
\[
 \begin{array}{c}
 W'=W,\qquad U'=U,\qquad V'=V,\\
 z'=z+W\alpha,\qquad
 \zeta'=\zeta+q_{\mathrm{lin}}(W)-\frac{\alpha U}{2i}.
 \end{array}
\]
It is the identity if and only if $\alpha=0$ and $\tau=0$.
The remaining parameters $B,\beta,\lambda$ have dimensions $10,10,2$, respectively, and give precisely the group $G_{\ge2}$.

Now suppose that the second jet is also the identity. When $\alpha=\tau=0$ the base transformation gives
\[
 z'=z-WBz+\mathcal O_{\mathrm{ord}}(3),
\]
where the remainder consists of terms of ordinary order at least $3$.
The identity $WBz=0$ for every skew-symmetric $W$ and every $z$ implies $B=0$. Now $U'=U+b(W)$ forces $\beta=0$, and $\zeta'=\zeta+\lambda p(W)$ forces $\lambda=0$.
We obtain the identity transformation. Applying this conclusion to the quotient of two elements with the same second jet proves injectivity on the entire group.
\end{proof}

\begin{proposition}
The group $G_{+}$ has nilpotency class exactly $3$.
The subalgebra $g_3$ is central in $g_{+}$.
\end{proposition}

\begin{proof}
Since the positive weights are $1,2,3$ and $g_j=0$ for $j\ge4$, every iterated bracket of length $4$ vanishes and $g_3$ is central in $g_{+}$. To show that the class is sharp, we exhibit a nonzero triple commutator using the ordinary bracket of vector fields $[X,Y]=XY-YX$.

Let $\mathcal L_1,\mathcal L_2$ be the fields given by \eqref{sp:eq:gr-generator} for $\alpha=e_1,e_2$. Take the vertical field $\mathcal T$ from \eqref{sp:eq:gr-vertical} with $\tau_{345}=1$, $\beta=0$, $\lambda=0$; then
\[
 q(W)=(0,0,w_{45},-w_{35},w_{34})^t.
\]
For $Y=[\mathcal L_2,\mathcal T]$, a direct calculation gives
\[
 Y_U=4i(w_{23}w_{45}-w_{24}w_{35}+w_{25}w_{34})
     =4i p_1(W),\qquad Y_{\zeta_1}=0.
\]
Since
\[
 (\mathcal L_1)_{\zeta_1}
 =\frac i2U-2\sum_{j\ne1}z_j\zeta_j,
\]
in subspace $z=\zeta=U=V=0$ we have
\[
 [\mathcal L_1,Y]_{\zeta_1}
 =-\frac i2Y_U=2p_1(W)\ne0.
\]
Therefore, the class is at least $3$, and the upper estimate obtained above proves the assertion.
\end{proof}

\begin{remark}
The highest positive component is central in $g_{+}$. In the full algebra $g$ the grading element $E\in g_0$ satisfies $[E,X]=3X$ for $X\in g_3$.
The component of weight $3$ is also compatible with determination by the ordinary second jet, since its coefficients of $\partial/\partial\zeta$ contain the quadratic Pfaffians $p_i(W)$.
\end{remark}

\endgroup

\subsection[The general half-spin series]{The general half-spin series and arbitrary length}\label{sp:all-lengths-proof}
We prove formula~\eqref{eq:all-lengths} for all $m\ge4$.
For $m=5$, it gives the above quadric $(10,12)$.
We determine the full graded algebra here. The proof does not compute the Cremona degree for general $m$.

\paragraph{The orthogonal base.}
The quadric in coordinates $(z,(w_{ij})_{i<j})$ defined by the first $m(m-1)/2$ equations of Theorem~\ref{thm:all-lengths} has semisimple Levi--Tanaka algebra $\mathcal S=\mathrm{so}(m,m+2)$ with grading of depth two (the orthogonal base of \cite[Section 5]{GM22}).
The real dimensions of its components from weight $-2$ to weight $2$ are
\[
 \left({m(m-1)\over2},\ 2m,\ m^2+1,\ 2m,\ {m(m-1)\over2}\right).
\]
In particular, $\mathcal S_0=\mathrm{gl}(m,\RR)\oplus\mathrm{so}(2)$.

\paragraph{The module and its grading.}
Let $L=\Lambda^\bullet\CC^m$, regarded as a real vector space. This is one of the complex half-spin modules of $\mathrm{so}(2m+2,\CC)$ restricted to the real form $\mathcal S$. Recall its exterior algebra model. In the Fock realization on $\Lambda^\bullet\CC^{m+1}$ we take the subspace of fixed parity and identify it with $\Lambda^\bullet\CC^m$ by adjoining the last basis vector to monomials of the opposite parity.
For the exterior degree operator $N$ and the parity operator $P=(-1)^N$, the grading element $E_{\mathcal S}$ and the element $J_{\mathcal S}$ defining the complex structure of the base act by
\[
 \rho(E_{\mathcal S})=N-m/2,\qquad
 \rho(J_{\mathcal S})=iP/2.
\]
The sign of the last formula is matched to the choice of the half-spin module.
These formulas follow from the usual action of diagonal elements on exterior monomials: each of the first $m$ factors corresponds to a weight $1/2$ if present and $-1/2$ if absent; the rotation of the remaining two-dimensional plane has two weights $\pm i/2$, determined by the parity of the monomial.

Let $\pi$ denote the operator acting as the identity on $L$ and as zero on $\mathcal S$. The shift $E=E_{\mathcal S}+(m/2-2)\pi$ gives
\[
 L_j=(\Lambda^{j+2}\CC^m)_{\RR},\qquad -2\le j\le m-2.
\]
With this grading the negative part of the abelian extension $\mathcal S\mathbin{\triangleright} L$ is concentrated in weights $-2,-1$.

\paragraph{Complex structure and equations.}
Let $\iota_a$ denote contraction of an exterior form with a real vector $a$.
In the same Fock model, with compatible normalizations, the negative direction $x=a+ib\in\mathcal S_{-1}$ acts on $L$ by
\[
 \rho(x)=\iota_a+iP\iota_b.
\]
This action is obtained from Clifford multiplication by the elements of two negative root subspaces: the first term is an ordinary contraction, the second is a contraction multiplied by the parity operator. In particular, on $\Lambda^1$ it is equal to a contraction with $x$, and on $\Lambda^2$ it is equal to a contraction with $\bar x$.
The commutator of these operators is a combination of double contractions corresponding to the bracket in $\mathcal S_{-2}$.

The $\rho(J_{\mathcal S})-i\pi/2$ operator is zero on $L_{-2}\oplus L_0$ and equal to $-i$ on $L_{-1}$.
Hence in weight $-1$ the complex structure on the module summand is the negative of the standard one. Its holomorphic coordinate is $\zeta=\bar y$, where $y\in L_{-1}=\CC^m_{\RR}$.
The mixed bracket with $x\in\mathcal S_{-1}$ takes the value $x^\top y$ in $L_{-2}=\CC_{\RR}$. After a choice of basis in the normal space, its two real components give the forms
\[
 \sum_i(z_i\bar\zeta_i+\zeta_i\bar z_i),\qquad
 i\sum_i(z_i\bar\zeta_i-\zeta_i\bar z_i).
\]
Directions in the module commute. Thus the negative CR algebra coincides with the negative part of the algebra of the quadric in Theorem~\ref{thm:all-lengths}. The forms are independent. The first $m(m-1)/2$ are supported on the block $z$, while the last two have independent off-diagonal blocks. The form for $u$ has an invertible matrix $\left(\begin{array}{cc}0&I_m\\ I_m&0\end{array}\right)$, so that the common kernel is zero.

\paragraph{Real irreducibility.}
What matters is the type of module over $\RR$, not just irreducibility over $\CC$.
The real volume element $\omega$ of the Clifford algebra of signature $(m,m+2)$ satisfies
\[
 \omega^2=(-1)^{(2m+2)(2m+1)/2+m+2}=-1.
\]
On a complex half-spin module it acts by the scalar $\pm i$.
Since $\omega$ is the product of real bivectors, it belongs to the real associative algebra generated by the action of $\mathcal S$. Any real invariant subspace is therefore complex. Complex irreducibility of the half-spin module implies real irreducibility. For the same reason every real intertwining operator is complex linear, so Schur's lemma gives
\[
 \End_{\mathcal S,\RR}(L)=\CC.
\]
The representation is faithful since $\mathcal S$ is simple and acts nontrivially. Fundamentality and nondegeneracy also follow because contractions $\Lambda^1\to\Lambda^0$ span $L_{-2}$ and no nonzero exterior form of positive degree is annihilated by every contraction.

\paragraph{Completeness of the prolongation and the exact length.}
We apply the theory of Altomani and Nacinovich \cite{AN}.
The hypotheses of Proposition 3.19 hold. Indeed, $L_{-1},L_{-2}\ne0$ and $\rho(J_{\mathcal S})-i\pi/2$ vanishes on $L_0\oplus L_{-2}$.
By Proposition 3.7 the prolongation is proper since the base is a semisimple Levi--Tanaka algebra and the module is faithful and nondegenerate. For an irreducible real module of complex type, Theorem 3.8(ii) now determines the \emph{full}
prolongation, not merely a partial one,
\[
 g=(\mathcal S\oplus\CC\pi)\mathbin{\triangleright} L,
 \qquad \CC\pi\subset g_0.
\]
Hence $\ell=\max(2,m-2)=m-2$ for $m\ge4$.
All components of higher weight vanish.
The dimensions of the negative components are $\dim_\RR g_{-1}=4m$ and $\dim_\RR g_{-2}=m(m-1)/2+2$, giving the stated $n,k$.
The entire profile can be recorded compactly:
\[
 \dim_\RR g_j=\dim_\RR\mathcal S_j
           +2\binom{m}{j+2}+2\delta_{j0},
\]
where the binomial coefficient is taken to be zero outside the range $0\le j+2\le m$ and $\mathcal S_j=0$ for $|j|>2$.
Summing these dimensions gives $(m+1)(2m+1)+2^{m+1}+2$.
This proves Theorem~\ref{thm:all-lengths}.

\medskip
\noindent\textbf{Remark.}
For example, this gives the triples $(10,12,3)$, $(12,17,4)$, $(14,23,5)$, $(16,30,6)$, $(18,38,7)$, and so on.
Unlike the doubled half-spin construction underlying the orthogonal examples of \cite{GM22}, one complex half-spin module is used here as a real one.
Thus there is no parity restriction on $m$, and the highest weight $m-2$ runs through all integers greater than or equal to two.

\vspace{3ex}

The author used ChatGPT in preparing this article.

\clearpage
\section*{List of notation}
\addcontentsline{toc}{section}{List of notation}

This list collects the main notation used across several sections. The five parameters of a complete type are $n,k,\ell,d,\delta$.
Notation specific to individual computations is introduced in the relevant appendices. The indices $i,j,\alpha$ generally enumerate coordinates, summands, or basis elements.

\begin{description}
\item[$Q,H,H_\alpha$] The quadric, its vector-valued Hermitian form, and the matrices of its components.
\item[$V=\CC^n,\ W=\CC^k$] The complex tangent and normal spaces. Here $n$ is the CR dimension and $k$ the real codimension.
\item[$Z=(z,w)$] The full set of complex coordinates. $(\chi,\tau)$ are the independent variables of the complexification.
\item[$N=n+k$] Complex dimension of the ambient space.
\item[$g,\ g_j$] The real graded algebra of infinitesimal automorphisms of the quadric and its component of weight $j$, $g=\bigoplus_{j\ge-2}g_j$.
\item[$g_{-},\ g_{+}$] The negative and positive parts of the algebra, $g_{-}=g_{-2}\oplus g_{-1}$ and $g_{+}=\bigoplus_{j>0}g_j$. Neither includes the component $g_0$ of weight zero.
\item[$G_{-},\ G_{+}$] The corresponding groups, namely the translation group of the quadric and the positive group (germs at the origin), generated by the flows of fields in $g_{-}$ and $g_{+}$, respectively.
\item[$\ell$] Highest positive weight (length). If $g_{+}=0$, we set $\ell=0$ and call the quadric rigid.
\item[$A^\top$] Ordinary transpose.
\item[$A^\dagger$] Hermitian adjoint $\overline A^\top$.
\item[$F^\#$] Conjugation of the coefficients of a map, leaving the independent arguments unchanged.
\item[$V^*,\ B_\chi^*$] Space of complex linear functionals (dual space) and dual linear map. For a nonlinear map $F$, the notation $F^*$ in discussions of jets denotes the substitution operator $u\mapsto u\circ F$.
\item[$\partial_h$] Differentiation in the normal variables in the direction $h$.
\item[$a'(w),\ J_b(w)=b'(w)$] Differentials of the respective maps.
\item[$\varepsilon$] Real flow parameter.
\item[$t$] Real scalar parameter of a matrix pencil. In the discussion of missing forms this symbol has the meaning given below.
\item[$\omega^j$] Vector parameter of the $j$-th step of a Segre chain.
\item[$\kappa_j$] Scalar coefficients in a sum of normal directions.
\item[$\upsilon$] Formal variable of the Hilbert series.
\item[$w=(M,w_0)$] Normal coordinates of the matrix family. Here $w_0$ is a single scalar coordinate.
\item[$M,\ N_0$] In dimension counts, $M=\dim_\CC(g\otimes\CC)$ and $N_0=\dim_\RR g_0$.
\item[$K_\chi,\ \op{Syz}_j(B)$] Kernel of $B_\chi$ and space of its homogeneous polynomial syzygies of degree $j$ in $\chi$.
\item[$T_H,\ T_H^{(r)}$] Space of quadratic solutions of the auxiliary odd system and its $r$-th symmetric prolongation.
\item[$E_H,\ I(\Sigma)_2$] Substitution $a(w)\mapsto a(H(z,\chi))$ and quadratic part of the ideal of the normal image $\Sigma$.
\item[$\kappa(\chi),\ q_{\rm ker}$] Primitive polynomial generator of the generic one-dimensional kernel of $B_\chi$ and its degree, when such a kernel exists. The latter is distinct from the jet order $q$.
\item[$B_\chi$] Linear map $z\mapsto H(z,\chi)$.
\item[$r$] Generic rank of $B_\chi$.
\item[$\Sigma_j,\ s$] Zariski closure of the set of sums of $j$ values of the form and the least index for which this closure equals $W$.
\item[$\nu$] Least index for which the Segre map has full rank.
\item[$c$] Minimum number of parameters $\chi$ for which the kernels of $B_\chi$ have trivial intersection.
\item[$\delta_\Sigma$] Codimension of the normal image, $k-\dim\Sigma$.
\item[$p$] Ordinary homogeneous degree of a solution in the normal variables. Some local computations and Hilbert series formulas retain the conventional index $d$, which in this context does not denote the Cremona degree.
\item[$D$] Maximum ordinary degree of the coefficients of infinitesimal vector fields.
\item[$d$] Maximum Cremona degree of transformations in $G_{+}$.
\item[$q$] Least order of a determining jet.
\item[$\delta$] Maximum degree of the reduced common denominator of elements of $G_{+}$. This differs in meaning from the jet order $q$.
\item[$p_0(H)$] A priori upper bound for $p_1,p_2$, also written $p_0$. It need not be attained.
\item[$p_1,p_2$] Maximum ordinary degrees of nonzero polynomial parameters $a(w)$ of the auxiliary second odd system and the full odd system, respectively. If there are no nonconstant solutions, the corresponding number is zero. See also the discussion of the main results.
\item[$\mu_1(d),\mu_2(d),\mu_3(d)$] Dimensions of the solution spaces of the two odd systems (complex dimensions) and of the even system (real dimension), respectively.
\item[$\mathcal C_1,\mathcal C_2,\mathcal C_3$] Corresponding characteristic modules. The indices $1,2,3$ in the notation for Hilbert series refer to the same systems.
\item[$a=n^2-k$] Dimension of the space of missing forms. In the section on odd fields, $a(w)$ denotes a vector-valued polynomial parameter instead.
\item[$t=\dim_\CC\bigcap_{K\in\mathcal K}\ker K$] Dimension of the common kernel of the space $\mathcal K$ of missing forms.
\item[$A,B,C$] Regions of the lattice of complete types corresponding to realizable types, forbidden types, and types whose status remains open. $A_4,B_4,C_4$ are the analogous regions for four-parameter projections.
\item[$\mathcal D(n,k,\ell),\ \mathcal T(n,k,\ell)$] Spectra of realizable degrees $d$ and pairs $(d,\delta)$, respectively, for fixed $n,k,\ell$.
\end{description}

\end{document}